\documentclass[11pt,a4paper,reqno]{amsart}
\usepackage[margin=26mm,top=25mm,bottom=27mm]{geometry}
\usepackage[T1]{fontenc}
\usepackage{lmodern}
\usepackage{amsmath,amssymb,amsthm,mathtools}
\usepackage{mathrsfs}
\usepackage{microtype,enumitem,needspace,xcolor}
\setlist[enumerate]{itemsep=3pt,topsep=5pt}
\setlist[itemize]{itemsep=3pt,topsep=5pt}
\usepackage{tikz}
\usetikzlibrary{arrows.meta,calc}
\usetikzlibrary{patterns}
\usepackage[unicode=true]{hyperref}
\hypersetup{colorlinks=true,linkcolor=blue!55!black,citecolor=blue!55!black,urlcolor=blue!55!black}
\numberwithin{equation}{section}
\allowdisplaybreaks[2]
\newtheorem{theorem}{Theorem}[section]
\newtheorem{proposition}[theorem]{Proposition}
\newtheorem{lemma}[theorem]{Lemma}
\newtheorem{corollary}[theorem]{Corollary}
\theoremstyle{definition}

\theoremstyle{remark}
\newtheorem{remark}[theorem]{Remark}
\newcommand{\R}{\mathbb R}
\newcommand{\C}{\mathbb C}
\newcommand{\T}{\mathbb T}
\newcommand{\Z}{\mathbb Z}
\newcommand{\E}{\mathbb E}
\newcommand{\mc}{m_{\mathrm c}}
\newcommand{\V}{\mathcal V}

\newcommand{\Sg}{\mathcal S}

\newcommand{\Rea}{\operatorname{Re}}
\newcommand{\Ima}{\operatorname{Im}}

\newcommand{\dist}{\operatorname{dist}}
\newcommand{\ind}{\mathbf 1}

\newcommand{\ip}[2]{\langle #1,#2\rangle}
\title[Analyticity and soliton condensation]{Thermodynamic Analyticity, Gevrey Singularities, and Soliton Condensation for the Focusing Quintic NLS Gibbs Ensemble}
\date{}

\begin{document}

	\author[C. Zhang]{Chenyuan Zhang}
	\address{School of Mathematical Sciences,
		University of Science and Technology of China, Hefei 230026, Anhui, China}
	\email{roundround@mail.ustc.edu.cn}
	\author[L. Zhao]{Lifeng Zhao}
	\address{School of Mathematical Sciences,
		University of Science and Technology of China, Hefei 230026, Anhui, China}
	\email{zhaolf@ustc.edu.cn}
    	\author[Y. Zong]{Yiming Zong}
	\address{School of Mathematical Sciences,
		University of Science and Technology of China, Hefei 230026, Anhui, China}
	\email{zym28058@mail.ustc.edu.cn}

\begin{abstract}
We study the thermodynamic properties of the one dimensional focusing mass critical NLS Gibbs ensemble on torus. More precisely, we prove that the partition function is jointly real analytic on inverse temperature \(b\) and mass cutoff \(N\) throughout the subcritical region \(N<m_{\mathrm c}\) and remains real analytic as \(b\) varies along the boundary \(N=m_{\mathrm c}\), where \(m_{\mathrm c}\) is the mass of the ground state. The result is based on the method of holomorphic extension. In particular, we answer the question of Lebowitz, Rose, and Speer \cite{LRS} in 1988, concerning the analytic dependence on these thermodynamic parameters. In contrast, we also reveal a directional singularity transverse to the normalizable boundary. The optimal one-sided Gevrey-2 regularity is established both for the partition function and for the associated free energy by deriving the exact tail estimates. Moreover, conditioned on the large nonlinear potential, the field concentrates around one single mass saturating soliton. The same concentrating solitons govern the growth of high order partial derivatives, providing a statistical mechanism for the critical Gevrey singularity.

\end{abstract}
\maketitle
\section{Introduction}\label{sec:intro}

\subsection{Overview}

In their pioneering work on the statistical mechanics of the nonlinear Schr\"odinger equation in 1988, Lebowitz, Rose, and Speer asked whether physical quantities are analytic in the inverse temperature and the mass cutoff \cite[Section~5, question~3]{LRS}.  We answer their analyticity question for the one dimensional mass critical focusing NLS Gibbs ensemble on a fixed torus. More precisely, our results establish joint analyticity in the interior of the normalizable region and analyticity along the boundary curve. Meanwhile, we identify the optimal Gevrey-2 singularity transverse to its critical boundary. Furthermore, we clarify the phenomenon of soliton condensation under suitable conditions, which also serves as the mechanism behind the change of regularities.

\subsubsection{The Gibbs ensemble and its partition function}

For the NLS Gibbs ensemble, necessary physical quantities are encoded in the derivatives of the partition functions. On the unit circle $\T=\R/\Z$, the focusing quintic Hamiltonian and the conserved mass are
\begin{equation*}
H(\phi)=\frac12\int_\T|\partial_x\phi|^2\,dx -\frac16\int_\T|\phi|^6\,dx, \qquad M(\phi)=\int_\T|\phi|^2\,dx.
\end{equation*}
For inverse temperature $b>0$ and mass cutoff $N>0$, the corresponding partition functions can be formally written as
\begin{equation}
  Z^{\rm LRS}(b,N) = \int_{\{M(\phi)\le N\}} e^{-bH(\phi)}d\phi.
\end{equation}
Rigorously, write a loop as
\begin{equation*}
\phi(x)=a_\phi+\eta_\phi(x), \qquad a_\phi=\phi(0)\in\C, \qquad \eta_\phi(0)=\eta_\phi(1)=0,
\end{equation*}
where $a_\phi$ is the base point and $\eta_\phi$ is a Brownian bridge. In the Wiener loop convention of \cite{LRS}, the reference measure is written as
\begin{equation*}
d\nu_b^{\mathrm{WL}}(\phi)=d^2a_\phi\,d\mathbb P_b^{\mathrm{BB}}(\eta_\phi),
\end{equation*}
where $d^2a_\phi$ is Lebesgue measure on $\C$ and $\mathbb P_b^{\mathrm{BB}}$ is the Brownian bridge probability law at inverse temperature $b$. So
\begin{equation}
  Z^{\rm LRS}(b,N) = \int_{\{M(\phi)\le N\}} e^{\frac{b}{6}\|\phi\|^6_6}d\nu_b^{\mathrm{WL}}(\phi).
\end{equation}

The problem is that, the reference measure also depends on $b$. To resolve this, one may introduce the change of variables
\begin{equation*}
u=\sqrt b\,\phi,\qquad a_u=\sqrt b\,a_\phi,\qquad \eta_u=\sqrt b\,\eta_\phi.
\end{equation*}
The Brownian bridge scaling gives
\begin{equation*}
(\eta_\phi\mapsto\sqrt b\,\eta_\phi)_\# \mathbb P_b^{\mathrm{BB}} =\mathbb P_1^{\mathrm{BB}},
\end{equation*}
since $\frac b2\int_{\T}|\partial_x\eta_\phi|^2\,dx=\frac12\int_{\T}|\partial_x\eta_u|^2\,dx$. Thus, the rescaled bridge has unit inverse temperature. Moreover, $d^2a_\phi=b^{-1}d^2a_u$. The mass $M(\phi)$ and the potential $\V(\phi)=\|\phi\|^6_6$ scale according to
\begin{equation*}
M(u)=bM(\phi),\quad\V(u)=b^3\V(\phi).
\end{equation*}
Therefore, after the change of variables, the mass cutoff is $bN$, the inverse temperature is $1$, and the nonlinear coupling is $\lambda=b^{-2}$. We denote the resulting unit temperature partition function by
\begin{equation*}
\widetilde Z^{\mathrm{LRS}}(K,\lambda)
:=\int_{\C}d^2a_u\int d\mathbb P_1^{\mathrm{BB}}(\eta_u)\,\mathbf 1_{\{M(a_u+\eta_u)\le K\}}e^{\frac{\lambda}{6}\V(a_u+\eta_u)}
= \int_{\{M(u)\leq K\}} e^{\frac{\lambda \V(u)}{6}} d\nu^{\rm WL}_1(u).
\end{equation*}
In this manner, Lebowitz, Rose, and Speer established analyticity along scaling curves $bN=K$ within the strictly normalizable range of $Z^{\rm LRS}(b,N)$ in \cite[Proposition~3.1]{LRS}.

\subsubsection{The normalizability threshold}

The study on the normalizability threshold of the mass cutoff has a long history. Bourgain constructed periodic invariant Gibbs measures for small mass cutoffs \cite{Bourgain94} with the well-known Gagliardo--Nirenberg--Sobolev inequality. In fact, if we consider the one-dimensional focusing quintic NLS
\begin{equation}\label{nls-intro}
i\partial_tu+\partial_x^2u+\beta|u|^4u=0,\qquad \beta>0,
\end{equation}
with conserved mass and Hamiltonian
\begin{equation}\label{hamiltonian-beta}
M(u)=\int_\T|u|^2\,dx,\qquad H_\beta(u)=\frac12\int_\T|\partial_xu|^2\,dx -\frac\beta6\int_\T|u|^6\,dx.
\end{equation}
Recall the sharp Gagliardo--Nirenberg inequality on $\R$ \cite{Weinstein},
\begin{equation}\label{gns-beta}
\frac\beta6\|f\|_6^6\le \frac{\beta C_{\mathrm{GNS}}}{6}\|f\|_2^4\|f'\|_2^2, \qquad f\in H^1(\R).
\end{equation}
The quintic power is $L^2$-critical: the natural dilation $f(x)\mapsto\delta^{-1/2}f(x/\delta)$ preserves mass, while both kinetic energy and the sextic potential scale like $\delta^{-2}$. For small mass cutoff, the positive potential is absorbed by the kinetic energy.

As for the critical value, let $Q$ be the positive even ground state satisfying
\begin{equation}\label{eq:Q}
Q''+Q^5-2Q=0,\qquad Q\in H^1(\R),
\end{equation}
and write
\begin{equation*}
\mc=\|Q\|_{L^2(\R)}^2,\qquad A_6=\|Q\|_{L^6(\R)}^6.
\end{equation*}
Since $Q$ optimizes the sharp inequality and $C_{\mathrm{GNS}}\mc^2=3$, for $M(f)\le m$, the nonlinear term $\frac\beta6\|f\|_6^6$ in \eqref{gns-beta} can balance the kinetic cost $\frac12\|f'\|_2^2$ exactly when $\beta C_{\mathrm{GNS}}m^2=3$. This leads to
\begin{equation}\label{beta-critical}
\beta_{\mathrm c}(m) =\frac{3}{C_{\mathrm{GNS}}m^2} =\left(\frac{\mc}{m}\right)^2.
\end{equation}
Localizing the real line optimizers shows that the same balance governs the critical value on the fixed torus.

However, the rigorous proof was not established until the significant work of Oh, Sosoe, and Tolomeo \cite[Theorems~1.1 and~1.4]{OST}. In particular, use the centered complex Gaussian loop $\mu$ on $\T$ with covariance $\mathsf C=(1-\partial_x^2)^{-1}$, represented by
\begin{equation}\label{eq:gaussian}
X(x)=\sum_{n\in\Z}\frac{\xi_n+i\zeta_n}{\sqrt{1+4\pi^2n^2}}e^{2\pi inx}, \qquad \xi_n,\zeta_n\ \text{independent }\mathcal{N}(0,1).
\end{equation}
This Gaussian reference measure is supported on continuous functions and its Cameron--Martin space is $H^1(\T;\C)$; see \cite{BogachevGaussian}. If we define for $m>0$ and real $\beta$,
\begin{equation}\label{partition-function}
Z(m,\beta)
:=\int_{\{M(u)\le m\}}e^{\beta\V(u)/6}\,d\mu(u), \qquad d\rho_{m,\beta}(u)
:=\frac{\ind_{\{M(u)\le m\}}e^{\beta\V(u)/6}} {Z(m,\beta)}\,d\mu(u),
\end{equation}
whenever $0<Z(m,\beta)<\infty$, \cite[Theorem~1.2]{TolomeoWeber} says in summary: 
\begin{equation*}
0<Z(m,\beta)<\infty\quad(\beta\le\beta_{\mathrm c}(m)), \qquad Z(m,\beta)=\infty\quad(\beta>\beta_{\mathrm c}(m)).
\end{equation*}

Compared with the massless Wiener loop reference in \cite{LRS}, the covariance $(1-\partial_x^2)^{-1}$ adds a quadratic mass term. But the difference is not essential. In fact, comparing the Fourier-mode densities gives
\begin{equation*}
d\nu^{\rm WL}_1(u) = c_0 e^{\frac{M(u)}{2}}d\mu(u),
\end{equation*}
where the constant 
$$
c_0=\lim_{N\to\infty} 2\pi\prod_{0<|n|\leq N} \frac{4\pi^2n^2}{1+4\pi^2n^2} =\frac{\pi}{2\sinh^2{(\frac12})}>0
$$ 
is independent of $b,N$. Thus, if we add the mass weight 
\begin{equation*}
\widetilde Z(m,\beta) :=\int_{\{M(u)\le m\}}e^{M(u)/2+\beta\V(u)/6}\,d\mu(u),
\end{equation*}
in notions above, we actually have
\begin{equation}\label{rigorous-relation}
Z^{\mathrm{LRS}}(b,N)=b^{-1}\widetilde{Z}^{\mathrm{LRS}}(bN,b^{-2})=c_0b^{-1}\widetilde Z(bN,b^{-2}).
\end{equation}

Note that $Z(m,\beta)$ and $\widetilde{Z}(m,\beta)$ are related by a bounded, strictly positive mass weight on the fixed mass ball. On the other hand, if a different Wiener loop normalization are introduced into the base point measure $d a$, this Jacobian factor may be absorbed into that normalization. Such a change only introduces a nonzero analytic $b^{-1}$ and does not affect the analytic or Gevrey conclusions below.

\subsection{Main results}

\subsubsection{Analyticity and singularity in the temperature-mass variables}
\label{sec:thermo-endpoint}

We begin with the answer to the analyticity question for the one-dimensional mass critical focusing NLS Gibbs ensemble on a fixed torus in \cite[Section~5, question~3]{LRS}.

\begin{theorem}[Thermodynamic analyticity]
\label{thm:lrs-interior}
For the one-dimensional focusing quintic Gibbs ensemble,
\begin{equation}
(b,N)\longmapsto Z^{\mathrm{LRS}}(b,N),\qquad (b,N)\longmapsto\log Z^{\mathrm{LRS}}(b,N),
\end{equation}
are jointly real analytic on $\{(b,N):b>0,\ 0<N<\mc\}$. Moreover, 
\begin{equation}
b\longmapsto Z^{\mathrm{LRS}}(b,\mc), \qquad b\longmapsto\log Z^{\mathrm{LRS}}(b,\mc)
\end{equation}
are real analytic on $(0,\infty)$.
\end{theorem}

In particular, the response of partition functions to the inverse temperature remains smooth even along the normalizable boundary.

On the other hand, as noted by \cite{OST}, the critical boundary is an obstruction to global analyticity in the mass cutoff. Our results further determine the optimal one-sided singularity behavior transverse to this boundary.

\begin{theorem}[Gevrey singularity]
\label{thm:lrs-endpoint}
Fix $K>0$, set
\begin{equation*}
\mathcal Z_K(b):=Z^{\mathrm{LRS}}(b,K/b),\qquad b_*:=K/\mc.
\end{equation*}
The function $\mathcal Z_K$ is real analytic on $(b_*,\infty)$. It is finite and smooth from the right at $b=b_*$, but its endpoint Taylor series has zero radius of convergence. Moreover,
\begin{equation}
\lim_{n\to\infty}\left( \frac{(-1)^n\mathcal Z_K^{(n)}(b_*^+)}{(n!)^2} \right)^{1/n}
=2\mc, \qquad \frac{-\mathcal Z_K^{(n)}(b_*^+)} {\mathcal Z_K^{(n-1)}(b_*^+)}
\sim 2\mc\,n^2,
\end{equation}
independent of $K$. The same limit holds with $\mathcal Z_K$ replaced by $\log\mathcal Z_K$. Furthermore, both $\mathcal Z_K$ and $\log\mathcal Z_K$ have optimal one-sided Gevrey order two.
\end{theorem}

These endpoint results also sharpen the analytic dependence established in \cite[Proposition~3.1]{LRS}.

\subsubsection{Analyticity and singularity in the mass-coupling variables}
\label{sec:regularity-diagram}

To prove Theorem \ref{thm:lrs-interior}, we will first show the corresponding regularity results of \eqref{partition-function} in $(m,\beta)$. To start with, we can prove a joint analyticity theorem in the subcritical region. Put
\begin{equation*}
\mathcal D=\{(m,\beta)\in(0,\infty)^2:\beta m^2<\mc^2\}.
\end{equation*}

\begin{theorem}[Joint analyticity]
\label{thm:joint-analyticity}
The partition function defined in \eqref{partition-function} is jointly real analytic:
\begin{equation}
Z\in C^\omega(\mathcal D).
\end{equation}
More precisely, for every compact $K_0\Subset\mathcal D$ there is $C_{K_0}\ge1$ such that for all integers $j,k\ge0$,
\begin{equation}
\sup_{(m,\beta)\in K_0} |\partial_m^j\partial_\beta^k Z(m,\beta)| \le C_{K_0}^{j+k+1}j!k!.
\end{equation}
\end{theorem}

 In fact, for fixed $m$ and $\beta_0<\beta_{\mathrm c}(m)$, we can further obtain that the exact Taylor radius in $\beta$ is $\beta_{\mathrm c}(m)-\beta_0$; see Corollary~\ref{cor:trichotomy}.

\begin{remark}
In fact, our proof strategy of the analyticity in the subcritical region here can be also applied to other models. For example, setting $\V_4(u)=\int_\T|u|^4\,dx$ for $m>0$ and real $\beta$, we can define the partition function and Gibbs measure of 1D focusing NLS with cubic interaction
\begin{equation}
Z_4(m,\beta)
:=\int_{\{M(u)\le m\}}e^{\beta\V_4(u)/4}\,d\mu(u), \qquad d\rho^4_{m,\beta}(u)
:=\frac{\ind_{\{M(u)\le m\}}e^{\beta\V_4(u)/4}} {Z_4(m,\beta)}\,d\mu(u),
\end{equation}
then $Z_4(m,\beta)<\infty$ for any $m,\beta>0$. We can show that $Z_4(m,\beta)$ is joint analytic in $(m,\beta)\in (0,\infty)^2$.  
\end{remark}

A further question concerns regularity \emph{along} the critical boundary. If $m$ and $\beta$ are varied together while $\beta m^2=\mc^2$ is preserved, we surprisingly find that the leading kinetic--potential balance remains stable:

\begin{theorem}[Analyticity along the critical curve]
\label{thm:critical-curve}
Let
\begin{equation*}
\mathcal T(m)=Z(m,\beta_{\mathrm c}(m)).
\end{equation*}
It is real analytic on $(0,\infty)$. More precisely, for each $m_0>0$ there is $\varrho(m_0)>0$ such that it has a holomorphic extension to $|z-m_0|<\varrho(m_0)$. For every compact interval $I\Subset(0,\infty)$ there is $C_I\ge1$ such that
\begin{equation}\label{eq:critical-curve}
\sup_{m\in I}|\mathcal T^{(j)}(m)| \le C_I^{j+1}j!,\qquad j\ge0.
\end{equation}
\end{theorem}

On the other hand, an increase in $\beta$ with $m$ fixed moves \emph{transversely} toward the boundary. We will show that this direction has a smooth but nonanalytic response. 

\begin{theorem}[Optimal Gevrey-2 regularity]
\label{thm:critical-gevrey}
For any fixed $m>0$, the partition function $\beta\mapsto Z(m,\beta)$ has a $C^\infty$ extension from $\beta<\beta_{\mathrm c}(m)$ to $\beta\le \beta_{\mathrm c}(m)$, with
\begin{equation}\label{eq:endpoint-derivatives}
\left.\partial_\beta^n Z(m,\beta)\right|_{\beta=\beta_{\mathrm c}(m)^-}
=\frac{Z(m,\beta_{\mathrm c}(m))}{6^n} \E_{\rho_{m,\beta_{\mathrm c}(m)}}[\V^n],\qquad n
\ge0.
\end{equation}
The high order $\beta-$derivatives satisfy the following sharp asymptotic:
\begin{equation}\label{partition-log}
\log\bigl(\partial_\beta^n Z(m,\beta_{\mathrm c}(m)^-)\bigr) =\log((2n)!)-2n\log\!\left(\frac{2\mc}{m^{3/2}}\right)+o(n),
\end{equation}
and their consecutive ratios have the sharp asymptotic
\begin{equation}\label{partition-ratio}
\frac{\partial_\beta^n Z(m,\beta_{\mathrm c}(m)^-)} {\partial_\beta^{n-1} Z(m,\beta_{\mathrm c}(m)^-)} \sim \frac{m^3}{\mc^2}n^2.
\end{equation}
In particular, we have the exact growth constant
\begin{equation}\label{gevrey-constant}
\lim_{n\to\infty}\left( \frac{\partial_\beta^n Z(m,\beta_{\mathrm c}(m)^-)}{(n!)^2} \right)^{1/n}=\frac{m^3}{\mc^2}.
\end{equation}
Equivalently, for every $0<\varepsilon<m^3/\mc^2$, there is $n_\varepsilon$ such that for every $n\ge n_\varepsilon$,
\begin{equation}\label{sharp-two-sided}
\left(\frac{m^3}{\mc^2}-\varepsilon\right)^n(n!)^2
\le \left.\partial_\beta^nZ(m,\beta)\right|_{\beta=\beta_{\mathrm c}(m)^-}
\le \left(\frac{m^3}{\mc^2}+\varepsilon\right)^n(n!)^2.
\end{equation}
Consequently, $Z(m,\beta)$ has optimal one-sided Gevrey order 2 and its Taylor series at $\beta_{\mathrm c}(m)$ has zero convergence radius. Moreover, the Borel transform
\begin{equation}\label{borel-radius}
 \sum_{n=0}^\infty
 \frac{\partial_\beta^n Z(m,\beta_{\mathrm c}(m)^-)}{(n!)^2}s^n
\end{equation}
has exact convergence radius $\mc^2/m^3$. 
\end{theorem}

These regularity results can be organized in an intuitive manner. See Figure \ref{fig:parameter-plane} below.

\begin{figure}[htbp]
\centering
\begin{minipage}[t]{0.49\textwidth}
\centering
\begin{tikzpicture}[x=.83cm,y=.80cm,>=Stealth,font=\scriptsize]
  \path[use as bounding box] (-.32,-.49) rectangle (7.25,4.25);
  \fill[black!10] (0,0) rectangle (6.75,3.70);
  \fill[white] (0,1.90) rectangle (6.75,3.70);
  \draw[->] (0,0)--(7.00,0) node[right] {$b$};
  \draw[->] (0,0)--(0,4.05) node[above] {$N$};
  \draw[thick] (0,1.90)--(6.75,1.90);
  \node[anchor=east] at (0,1.90) {$m_{\mathrm c}$};
  \node at (2.9,.64) {jointly analytic};
  \node at (2.8,3.05) {non-normalizable};
  \coordinate (P) at (2.60,1.90);
  \fill (P) circle (1.05pt);
  \node[anchor=north east] at (2.50,1.82) {$b_*$};
  \draw[->,very thick] (2.72,1.90)--(4.00,1.90);
  \node[anchor=west] at (4.08,2.16) {analytic in $b$};
  \draw[thick,dashed]  plot[domain=2.60:6.20,samples=90] (\x,{4.94/\x});
  \draw[->,very thick,dashed] (3.0,1.65)--(2.66,1.86);
  \node[anchor=west] at (4.10,1.52) {$bN=K$: Gevrey-$2$};
\end{tikzpicture}
\par\smallskip (a) temperature-mass variables $(b,N)$
\end{minipage}\hfill
\begin{minipage}[t]{0.49\textwidth}
\centering
\begin{tikzpicture}[x=.83cm,y=.80cm,>=Stealth,font=\scriptsize]
  \path[use as bounding box] (-.32,-.49) rectangle (7.25,4.25);
  \pgfmathsetmacro{\mleft}{sqrt(5/3.7)}
  \fill[black!10] (0,0) rectangle (6.75,3.7);
  \fill[white](\mleft,3.7) plot[domain=\mleft:6.75,samples=120] (\x,{5.0/(\x*\x)})  -- (6.75,3.7) -- cycle;
  \draw[->] (0,0)--(7.00,0) node[right] {$m$};
  \draw[->] (0,0)--(0,4.05) node[above] {$\beta$};
  \draw[thick]
    plot[domain=\mleft:6.75,samples=120]
      (\x,{5.0/(\x*\x)});
  \node[align=center] at (0.98,1.52) {jointly\\analytic};
  \node[align=center] at (4.60,2.81) {non-normalizable};
  \node[anchor=west,rotate=-11] at (3.03,0.70) {$\beta=\beta_{\mathrm c}(m)$};
  \coordinate (P) at (2.65,{5/(2.65*2.65)});
  \fill (P) circle (1.05pt);
  \draw[->,very thick] (P) -- (3.32,{5/(3.32*3.32)});
  \node[anchor=west] at (3.34,1.26) {analytic along curve};
  \draw[->,very thick,dashed] (2.65,.16) -- (2.65,.67);
  \node[anchor=west] at (.57,.27) {Gevrey-$2$};
\end{tikzpicture}
\par\smallskip (b) Coupling--mass variables $(m,\beta)$
\end{minipage}
\caption{The regularity diagram.}
\label{fig:parameter-plane}
\end{figure}
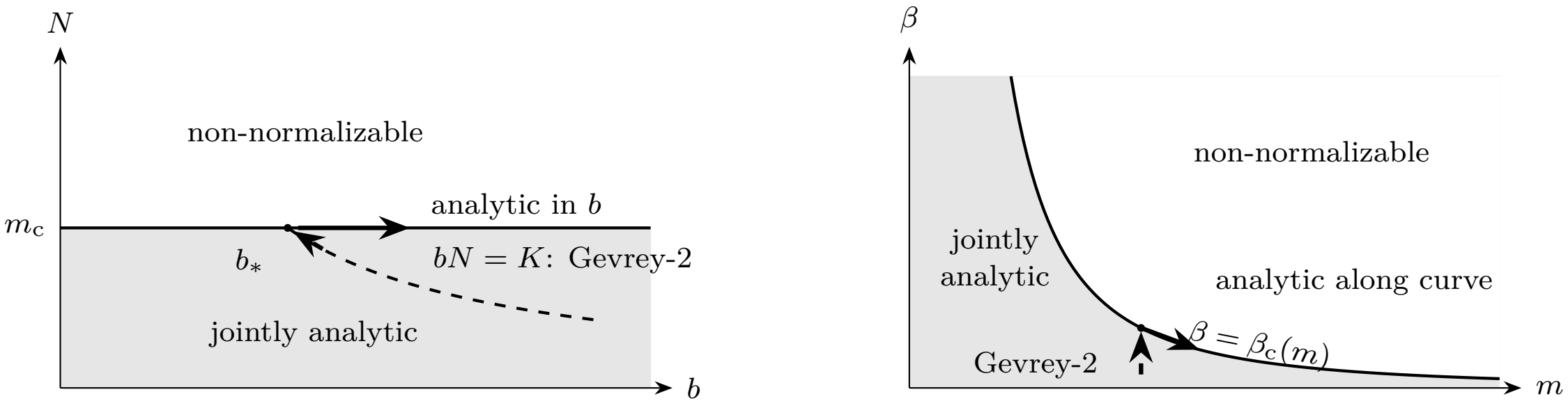

\begin{remark}
Despite the change in regularity when approaching the boundary, the base Gibbs measure does not undergo an abrupt change. Indeed, endpoint normalizability implies
\begin{equation*}
\rho_{m,\beta}\longrightarrow\rho_{m,\beta_{\mathrm c}(m)} \quad\text{in total variation as }\beta\uparrow\beta_{\mathrm c}(m).
\end{equation*}
The subcritical law can therefore approach the critical one continuously.     
\end{remark}

\smallskip

For a real random variable $X$ with moments of all orders, the classical cumulants are defined by the formal power series identity
\begin{equation*}
\log\!\left(\sum_{j\ge0}\frac{\E[X^j]}{j!}z^j\right) =\sum_{j\ge1}\frac{\kappa_j(X)}{j!}z^j.
\end{equation*}
Then we have similar results for the free energy

\begin{corollary}
\label{cor:free-energy}
Fix $m>0$. Then $\mathcal F_m(\beta)=\log Z(m,\beta)$ extends smoothly from the left to $\beta_{\mathrm c}(m)$, and for every $n\ge1$,
\begin{equation*}
\mathcal F_m^{(n)}(\beta_{\mathrm c}(m)^-) =\kappa_n^{\rho_{m,\beta_{\mathrm c}(m)}}(\V/6),
\end{equation*}
where $\kappa_n$ denotes the $n$-th cumulant.  As $n\to\infty$,
\begin{equation}\label{free-energy-leading}
\frac{\mathcal F_m^{(n)}(\beta_{\mathrm c}(m)^-)}{ Z(m,\beta_{\mathrm c}(m))^{-1} \partial_\beta^n Z(m,\beta_{\mathrm c}(m)^-)}
=1-\frac{\beta_{\mathrm c}(m)\,\E_{\rho_{m,\beta_{\mathrm c}(m)}}[\V]}{6mn}+o(n^{-1}).
\end{equation}
In particular, $\mathcal F_m^{(n)}(\beta_{\mathrm c}(m)^-)>0$ for all sufficiently large $n$, and
\begin{equation}\label{free-energy-growth}
\log \mathcal F_m^{(n)}(\beta_{\mathrm c}(m)^-)
=\log((2n)!)-2n\log\!\left(\frac{2\mc}{m^{3/2}}\right)+o(n), \qquad \frac{\mathcal F_m^{(n)}(\beta_{\mathrm c}(m)^-)}{\mathcal F_m^{(n-1)}(\beta_{\mathrm c}(m)^-)}
\sim\frac{m^3}{\mc^2}n^2.
\end{equation}
Consequently, $\mathcal F_m$ has optimal one-sided Gevrey order 2 and its Taylor series at $\beta_{\mathrm c}(m)$ has zero convergence radius. Moreover, its Borel transform as \eqref{borel-radius} has the same exact convergence radius $\mc^2/m^3$ .
\end{corollary}

\subsubsection{Sharp tails}
As stated in \eqref{eq:endpoint-derivatives}, the $\beta$-derivatives of the partition function for fixed $m>0$ are directly determined by the moments of the nonlinear potential. On the other hand, by the layer cake formula,
\begin{equation*}
\mathbb E_{\rho_{m,\beta_{\mathrm c}(m)}}\left[\V^n\right]=n\int_0^\infty R^{n-1}\rho_{m,\beta_{\mathrm c}(m)}(\V>R)\,dR.
\end{equation*}
Thus the growth of the high order $\beta$-derivatives is governed by the tail of the potential. So a meaningful critical question is: \emph{what is the statistical price for forcing the nonlinear potential to become stronger?}

To have an intuition, note that under the mass-preserving concentration scaling $u_\delta(x) = \delta^{-1/2}u(x/\delta)$, both the kinetic and potential energies scale like $\delta^{-2}$. Below criticality, there remains the residual energy penalty of order $(\beta_{\mathrm c}(m)-\beta)\delta^{-2}$. Meanwhile, the two leading terms cancel on the ground state family of mass $m$ at $\beta=\beta_{\mathrm c}(m)$. 

However, this cancellation does not immediately imply the exact probability of the tail event. To detect the high order remainder, a finer structure is required. Fix an even smooth cutoff $\chi$, as in \cite[(6.1.6)]{OST}, supported in $(-1/4,1/4)$, with $0\le\chi\le1$ and $\chi=1$ on $[-1/8,1/8]$.  For $0<\delta<d_0$ define
\begin{equation}\label{eq:bubbles}
q^{0}_{\delta,x}(y)
=\chi(y-x)\delta^{-1/2}Q((y-x)/\delta),\qquad \Sg(d_0)
=\{e^{i\theta}q^{0}_{\delta,x}:0<\delta<d_0, x\in\T,\ \theta\in\R\},
\end{equation}
where $y-x$ is represented in $[-1/2,1/2)$. Write $\dist_{L^2}(u,\Sg(d_0))$ for the distance from this orbit. For general $m>0$ define the corresponding cutoff profiles and orbit by
\begin{equation}\label{eq:bubbles-general}
q^{(m)}_{\delta,x}
:=\left(\frac{m}{\mc}\right)^{1/2}q^{0}_{\delta,x},\qquad \Sg_m(d)
:=\{e^{i\theta}q^{(m)}_{\delta,x}:0<\delta<d,\ x\in\T,\ \theta\in\R\}.
\end{equation}

Near $\Sg_m(d)$, we can construct a four-parameter tube coordinate system, analogous to the coordinates in \cite{OST}. In particular, the function $u$ is decomposed into the coherent soliton core $a\bar{q}_{\delta,x,\theta}$ and the Gaussian fluctuations $w$. At a heuristic level, the exact critical order comes from a competition in the mass allocation between $a\bar{q}_{\delta}$ and $w$. More precisely, we have the exact mass identity in the mass-orthogonal tube coordinates in Section \ref{sec:common-tube}:
\begin{equation*}
a^2m_{\mathrm c}+\|w\|_2^2=M(u)=m-D.
\end{equation*}
Thus, if the Gaussian fluctuation carries mass \(\|w\|_2^2\), the coherent core can carry only \(m-\|w\|_2^2-D\). At criticality, the leading kinetic and potential energies cancel only when the core carries the full mass \(m\). So the shifted exponent \eqref{eq:deficit-identity} actually leaves a penalty \(-(\|w\|_2^2+D)/\delta^2\).

On the other hand, forcing the Gaussian fluctuation mass \(\|w\|_2^2\) to be too small is itself statistically costly. By \eqref{eq:free-density}, the logarithm of the density of free Gaussian mass has leading behavior \(-1/(2s)\) as $s\to 0^+$. Heuristically, the cost of $\{\|w\|_2^2\leq s\}$ is roughly $ e^{-\frac{1}{2s}}$ and suggests the following optimization of the exponential cost:
\begin{equation*}
\inf_{s>0}\left\{\frac{s}{\delta^2}+\frac1{2s}\right\} =\frac{\sqrt2}{\delta}, \qquad s_*=\frac{\delta}{\sqrt2}.
\end{equation*}
The minimizing value $s_*$ identifies the most probable fluctuation mass at the exponential scale. Since \(\mathcal V\sim\delta^{-2}\) near the soliton, the resulting \(\delta^{-1}\) cost becomes a \(\sqrt R\) tail exponent.

In particular, there is a distinguished change from subcritical regime to the critical curve. Denote
\begin{equation}
\mathcal A_R=\{\V>R\}.
\end{equation} 
We can further show the following exact tail estimates:

\begin{theorem}[Exact tail estimates]
\label{thm:tail}
Fix $m>0$. For every fixed $\beta_-<\beta_{\mathrm c}(m)$,
\begin{equation}\label{tail-precise}
\lim_{R\to\infty}\sup_{\beta_-\le\beta\le\beta_{\mathrm c}(m)} \left|\frac{-\log\rho_{m,\beta}(\mathcal A_R) -(\beta_{\mathrm c}(m)-\beta)R/6}{\sqrt R} -\sqrt{\frac23}\,\frac{\mc}{m^{3/2}}\right|
=0.
\end{equation}
Equivalently, for every $\varepsilon>0$ there is $R_{m,\beta_-,\varepsilon}<\infty$ such that, for $R\ge R_{m,\beta_-,\varepsilon}$ and $\beta\in[\beta_-,\beta_{\mathrm c}(m)]$,
\begin{equation}\label{tail-two-sided}
\ e^{-\frac{\beta_{\mathrm c}(m)-\beta}{6}R -\left(\sqrt{\frac23}\,\frac{\mc}{m^{3/2}}+\varepsilon\right)\sqrt R}
\leq  \ \rho_{m,\beta}(\mathcal A_R)
\leq  \ e^{-\frac{\beta_{\mathrm c}(m)-\beta}{6}R -\left(\sqrt{\frac23}\,\frac{\mc}{m^{3/2}}-\varepsilon\right)\sqrt R}.
\end{equation}
In particular, at criticality,
\begin{equation}\label{tail-critical}
-\log\rho_{m,\beta_{\mathrm c}(m)}(\mathcal A_R) =\sqrt{\frac23}\,\frac{\mc}{m^{3/2}}\sqrt R+o_m(\sqrt R).
\end{equation}
\end{theorem}

\begin{remark}\label{predict-Gevrey}
The singularity class can also be predicted by the tail asymptotic cost. More generally, if a nonnegative random variable $Y$ has a tail $-\log\mathbb P(Y>r)\sim ar^\theta$ for $a>0$ and $0<\theta\le1$, the layer cake formula suggests
\begin{equation}
\E[Y^n] =n\int_0^\infty r^{n-1}\mathbb P(Y>r)\,dr, \qquad \log\E[Y^n] =\log\Gamma\!\left(1+\frac n\theta\right) -\frac n\theta\log a+o(n)
\end{equation}
where $\Gamma$ is the usual Gamma function. In particular, the localization cost exponent $\theta$ predicts the Gevrey order $1/\theta$ of the high order $\beta$-derivatives of the partition function. Ordinary exponential suppression ($\theta=1$) is consistent with analytic response, whereas the critical $\sqrt R$ cost ($\theta=1/2$) predicts Gevrey order two. Our theorems in Subsubsection \ref{sec:regularity-diagram} establish this prediction rigorously with the sharp constant in our ensemble.
\end{remark}

\subsubsection{Spatial soliton condensation}

These exact tail estimates provide more than the optimal Gevrey-2 singularity in Theorem \ref{thm:critical-gevrey}. They allow us to explore more physical phenomena. In fact, a statistically incoherent nonlinear wave field can be viewed as a superposition of many Fourier modes with fluctuating amplitudes and phases. Write $I(x)=|u(x)|^2$ for the local intensity. In the NLS setting, the conserved $L^2$ mass is also referred to as the \emph{wave action} in wave turbulence theory, or as the \emph{optical power} in nonlinear optics. By Parseval's identity, it represents the total occupation of the Fourier modes and can be redistributed among them while its total amount remains conserved \cite{Copie2020,Baudin2021}.

In the focusing quintic NLS ensemble, the Hamiltonian contains two competing contributions: the negative nonlinear interaction energy favors spatial concentration of intensity, whereas the positive gradient energy penalizes sharp localization. This competition underlies the emergence of coherent localized structures in focusing nonlinear wave systems. Indeed, mean-field statistical equilibrium models predict the coexistence of a coherent solitary wave component and fine scale Gaussian fluctuations \cite{JordanTurkingtonZirbel2000}, a picture further developed in the statistical-mechanical interpretation of soliton turbulence \cite{Picozzi2014}. Meanwhile, optical wave turbulence experiments have observed the formation of solitons from initially incoherent waves \cite{Laurie2012}.

These observations motivate a more specific statistical question for the mass critical quintic Gibbs ensemble: \emph{whether a many-mode ensemble can organize this finite amount of wave action into a coherent, localized structure.} More precisely, \emph{can finite wave action undergo strong spatial condensation, and what shape does it select?} 

\medskip

To give an accurate description, we define
\begin{equation}
p_u(x)=\frac{I(x)}{M(u)},\qquad \int_\T p_u(x)\,dx=1
\end{equation}
when $M(u)>0$, which is the spatial probability distribution of wave action. We then define
\begin{equation}\label{renyi-three}
S_3(u)=-\frac12\log\int_\T p_u(x)^3\,dx,\qquad \ell_3(u)=e^{S_3(u)} =\left(\frac{M(u)^3}{\V(u)}\right)^{1/2}.
\end{equation}

The quantity $\ell_3$ is a third-order participation length. More generally, it can be interpreted as the length of an interval supporting a uniform probability density with the same $L^3$ norm. For example, in the discrete case, the corresponding length for cells of length $h$ carrying masses $p_j$ is $h(\sum_jp_j^3)^{-1/2}$, which equals $hN_{\mathrm{cell}}$ for $N_{\mathrm{cell}}$ uniformly distributed cells. We regard these as the effectively occupied cells. As the mesh tends to zero, the corresponding discrete expression converges to
\eqref{renyi-three}, yielding its continuous version. This effective occupancy interpretation is standard for exponentiated R\'enyi entropies \cite{Renyi,Hill1973} and $\ell_2$ is the usual participation length \cite{EversMirlin}. We can also define a general $S_q(u) = \frac1{1-q}\log\int_\T p_u(x)^q\,dx$ for $q>1$ and the limit $q\to 1$ gives the spatial Shannon entropy \cite{Shannon}.

\smallskip

In particular, a fixed profile family $u_\delta(x) = \delta^{-1/2}u(x/\delta)$ of mass $m$ obeys
\begin{equation}
\V(u_\delta)\sim m^3\delta^{-2},\qquad \ell_3(u_\delta)\sim\delta.
\end{equation}
Thus, the participation length provides a physical observable of the spatial scale. Moreover,
\begin{equation}\label{renyi-potential}
\V(u)=\int_\T I(x)^3\,dx =M(u)^3e^{-2S_3(u)} =\frac{M(u)^3}{\ell_3(u)^2}
\end{equation}
makes the nonlinear potential $\V(u)$ a direct probe of spatial concentration. 

Meanwhile, on the mass ball $\{M\leq m\}$ , we have
\begin{equation}
\mathcal A_R=\{\V>R\} =\left\{\ell_3<\frac{M^{3/2}}{\sqrt R}\right\} \subseteq\left\{\ell_3<\frac{m^{3/2}}{\sqrt R}\right\}.
\end{equation}
Since $\V(u_\delta)\sim \delta^{-2}$, growing $R$ implies $\delta\lesssim R^{-1/2}$ tending to zero. We then aim to show that the condition $\mathcal A_{R}$ actually selects a specific condensation of the available mass. 

\medskip

Note that small participation length alone does not immediately prove this condensation. For example, a fraction $\vartheta\in(0,1)$ uniformly concentrated in an interval of length $\delta$, with the remainder uniform on its complement, gives
\begin{equation*}
\int_\T p_u^3 =\frac{\vartheta^3}{\delta^2} +\frac{(1-\vartheta)^3}{(1-\delta)^2}.
\end{equation*}
Thus $\ell_3$ can tend to zero while most mass stays extended. It also contains no phase information and does not distinguish one peak from several.

Despite this, our theorem does select precisely one specific condensation under the strong nonlinear interaction. Recall \eqref{eq:bubbles} and \eqref{eq:bubbles-general}, for each fixed $m$ we choose a sufficiently small $d_m>0$ and define a global Borel functional $\widehat\delta_m(u)$ in Subsection \ref{sec:scale}, which equals the scale coordinate near $\Sg_m(d_m)$. Then we have

\begin{theorem}[Uniform soliton condensation under strong interaction]
\label{thm:uniform-geometry}
Fix $m>0$. As $R\to\infty$, the following conclusions hold uniformly for $0\le\beta\le\beta_{\mathrm c}(m)$. 
\begin{enumerate}[label=(\roman*),leftmargin=*]
\item \emph{Single bubble profile rigidity.} For every $\varepsilon>0$, with the fixed small $d_m$ chosen above,
\begin{equation}\label{eq:profile-main}
\sup_{0\le\beta\le\beta_{\mathrm c}(m)}\rho_{m,\beta}\bigl( \dist_{L^2}(u,\Sg_m(d_m))>\varepsilon\mid\mathcal A_R\bigr)
\xrightarrow[R\to\infty]{}0.
\end{equation}
\item \emph{Collapsed scale localization.} There exist fixed $0<a_m<B_m<\infty$ such that
\begin{equation}\label{eq:scale-main}
\inf_{0\le\beta\le\beta_{\mathrm c}(m)}\rho_{m,\beta}\bigl( a_m R^{-1/2}\le\widehat\delta_m(u)\le B_m R^{-1/2} \mid\mathcal A_R\bigr)
\xrightarrow[R\to\infty]{}1.
\end{equation}
\item \emph{Mass saturation.} There is a fixed $A_m<\infty$ such that
\begin{equation}\label{eq:mass-main}
\inf_{0\le\beta\le\beta_{\mathrm c}(m)}\rho_{m,\beta}\bigl(0\le m-M(u)\le A_mR^{-1/2}\mid\mathcal A_R\bigr)
\xrightarrow[R\to\infty]{}1.
\end{equation}
In particular, $\widehat\delta_m=\Theta_{\mathbb P,m}(R^{-1/2})$ and $m-M=O_{\mathbb P,m}(R^{-1/2})$ under these conditional laws.
\item \emph{Spatial mass condensation.} For every sequence $\beta_R\in[0,\beta_{\mathrm c}(m)]$, under the conditional laws $\rho_{m,\beta_R}(\cdot \mid \mathcal A_R)$, the random finite measure $|u(x)|^2\,dx$ converges in law as $R\to\infty$, in the weak topology on finite measures on $\T$ to
\begin{equation*}
m\delta_U,\qquad U\sim\operatorname{Unif}(\T).
\end{equation*}

\item \emph{Exact participation length asymptotic.} For every $\eta>0$,
\begin{equation}\label{eq:participation-limit}
\sup_{0\le\beta\le\beta_{\mathrm c}(m)} \rho_{m,\beta}\!\left( \left|\sqrt R\,\ell_3(u)-m^{3/2}\right|>\eta \,\middle|\,\mathcal A_R\right)
\longrightarrow0 .
\end{equation}

\end{enumerate}

\end{theorem}

The limiting measure $m\delta_U$ is a \emph{real-space} condensate of almost the entire available wave action. Furthermore, the theorem shows that such spatial concentration selects one coherent ground state, rather than several arbitrary high intensity spikes. Its center is uniformly random.

Moreover, we may describe the behavior of $u$ under this strong interaction in different Sobolev spaces. See Corollary \ref{cor:sobolev-growth}.

\begin{remark}
Following the questions of Lebowitz, Rose, and Speer \cite{LRS} on the large volume limit, McKean studied the cubic focusing ensemble, and Rider analyzed its infinite volume limit \cite{McKean1995,Rider2002}. A phase transition in a different large torus scaling was recently established by Tolomeo and Weber \cite{TolomeoWeber}. 

Nevertheless, the large volume limit is ill-posed for critical Gibbs ensemble in the sense that: if we force the mass cutoff to increase in some powers of the volume $L$, the ensemble will eventually collapse due to the normalizability threshold. Our conditional limit serves as a replacement to some extent.
\end{remark}

\subsubsection{Soliton mechanism to the nonanalytic high order responses}

Approaching the boundary, the partition function $Z(m,\beta)$ is $C^\infty$ from the normalizable inner side but has zero Taylor radius. Then we may ask: \emph{Is this connected with the soliton concentration phenomenon above? Can the soliton concentration become visible in a thermodynamic response?} 

\smallskip

The answer requires looking beyond any single derivative. Every $\beta-$derivative inserts another copy of the nonlinear potential:
\begin{equation}
\partial_\beta^n Z(m,\beta) =\int_{\{M(u)\le m\}} \left(\frac{\V(u)}6\right)^n e^{\beta\V(u)/6}\,d\mu(u).
\end{equation}
By \eqref{renyi-potential}, the insertion can be written as
\begin{equation*}
\left(\frac{\V(u)}6\right)^n =\left(\frac{M(u)^3}{6\ell_3(u)^2}\right)^n.
\end{equation*}
So there is an increasingly strong localization bias: when two configurations have the same mass but participation lengths $\ell_3$ and $2\ell_3$, their $n$th-derivative insertion weights differ by the factor $2^{2n}$. Increasing the order $n$ raises the sensitivity of the thermodynamic response to \emph{spatially concentrated wave action}. In particular, high order derivatives act as a sequence of increasingly fine probes of the condensation phenomenon.

\smallskip

On the other hand, the same mechanism in Remark \ref{predict-Gevrey} also predict \emph{which spatial structures} dominate the $n$th derivative. Maximizing the integrand $ r^{n-1}\mathbb{P}(Y>r)\sim e^{ n\log r-ar^\theta}$ yields $r_n\sim n^{1/\theta}$. On the soliton family of mass $m$, $\ell_3\sim r^{-1/2}\sim \delta_n$, so we have
\begin{equation*}
\delta_n\sim n^{-1/(2\theta)}.
\end{equation*}
At strictly subcritical coupling, this gives $n^{-1/2}$. At criticality, the response probes $n^{-1}$-scale solitons.

To verify this rigorously, we introduce the moment tilted measures for fixed $m>0$ and $0\le\beta_0\le\beta_{\mathrm c}(m)$
\begin{equation}\label{weighted-derivative-measure}
d\rho^{[n]}_{m,\beta_0}(u) :=\frac{\V(u)^n}{\E_{\rho_{m,\beta_0}}[\V^n]} \,d\rho_{m,\beta_0}(u),\qquad n\ge1.
\end{equation}
The following Corollary confirms the corresponding soliton geometry under these laws.

\begin{corollary}
\label{cor:derivative-solitons}
Fix $m>0$ and $\beta_0\in[0,\beta_{\mathrm c}(m)]$, and set
\begin{equation*}
 \varkappa=\begin{cases}
 1,&0\le\beta_0<\beta_{\mathrm c}(m),\\
 2,&\beta_0=\beta_{\mathrm c}(m).
 \end{cases}
\end{equation*}
There are constants $0<a_{m,\beta_0}<b_{m,\beta_0}<\infty$ such that, for all sufficiently large $n$,
\begin{equation*}
a_{m,\beta_0}^n(n!)^\varkappa \le\E_{\rho_{m,\beta_0}}[\V^n] \le b_{m,\beta_0}^n(n!)^\varkappa.
\end{equation*}
There also exist constants $0<c_{m,\beta_0}<C_{m,\beta_0}<\infty$, independent of $n$, such that, as $n\to\infty$,
\begin{equation}\label{eq:derivative-scale}
\begin{aligned}
\rho^{[n]}_{m,\beta_0}\bigl(& c_{m,\beta_0}n^\varkappa\le\V(u)\le C_{m,\beta_0}n^\varkappa,\ c_{m,\beta_0}n^{-\varkappa/2}\le\widehat\delta_m(u) \le C_{m,\beta_0}n^{-\varkappa/2},\\
&\hspace{2cm} 0\le m-M(u)\le C_{m,\beta_0}n^{-\varkappa/2} \bigr)\longrightarrow1.
\end{aligned}
\end{equation}
Moreover, for every $\varepsilon>0$,
\begin{equation*}
\rho^{[n]}_{m,\beta_0}\bigl( \dist_{L^2}(u,\Sg_m(d_m))>\varepsilon\bigr) \longrightarrow0.
\end{equation*}
Under $\rho^{[n]}_{m,\beta_0}$, the random mass measures $|u(x)|^2\,dx$ converge in distribution, in the weak topology of finite measures on $\T$, to $m\delta_U$, where $U$ is uniformly distributed on $\T$.

At criticality, the interaction and participation length have the precise limits
\begin{equation}\label{eq:participation-moment}
\frac{\V}{6n^2}
\longrightarrow\frac{m^3}{\mc^2} \quad\text{in }L^2(\rho^{[n]}_{m,\beta_{\mathrm c}(m)}), \qquad n\ell_3
\longrightarrow\frac{\mc}{\sqrt6} \quad\text{in }\rho^{[n]}_{m,\beta_{\mathrm c}(m)} \text{-probability}.
\end{equation}
\end{corollary}

The proof is given in Section~\ref{sec:high-order}. To some degree, the mass saturating single-soliton geometry can be viewed as the mechanism behind the growth of high order $\beta$ responses.

\subsection{Main ideas}\label{sec:proof-strategy}

\subsubsection{Holomorphic extension}

For Theorem \ref{thm:joint-analyticity} and Theorem \ref{thm:critical-curve}, we begin with the partition function
\begin{equation*}
Z(m,\beta) =\int_{\{M(u)\le m\}} e^{\beta\V(u)/6}\,d\mu(u).
\end{equation*}
The two parameters enter this expression in rather different ways. Differentiation with respect to $\beta$ directly produces the moments of the nonlinear potential:
\begin{equation*}
\partial_\beta^k Z(m,\beta) =\int_{\{M(u)\le m\}} \left(\frac{\V(u)}6\right)^k e^{\beta\V(u)/6}\,d\mu(u).
\end{equation*}
Differentiation with respect to $m$, on the other hand, is delicate. To understand this, we formally disintegrate the Gaussian measure with respect to the mass map $M$. Writing $\nu_s$ for the conditional measure on the exact mass surface $\{M(u)=s\}$, we have
\begin{equation*}
Z(m,\beta)=\int_0^mp_0(s)\left(\int_{\{M(u)=s\}}e^{\beta\V(u)/6}\,d\nu_s(u)\right)ds=\int_0^m p_0(s) Z_{\mathrm{ex}}(s,\beta)\,ds,
\end{equation*}
where
\begin{equation*}
Z_{\mathrm{ex}}(s,\beta)
:=\int_{\{M(u)=s\}}e^{\beta\V(u)/6}\,d\nu_s(u)
\end{equation*}
is the partition function of the exact mass ensemble and $p_0(s)$ is the density of $M(u)$. Thus, formally, the first $m$-derivative gives
\begin{equation*}
\partial_m Z(m,\beta)=p_0(m)Z_{\mathrm{ex}}(m,\beta)=p_0(m)\int_{\{M(u)=m\}}e^{\beta\V(u)/6}\,d\nu_m(u).
\end{equation*}
However, further differentiation requires differentiating the exact mass ensemble with respect to its mass parameter, including the dependence of the conditional measures $\nu_m$ on $m$. Such derivatives are difficult to express explicitly in terms of the original Gaussian measure.

\medskip

On the other hand, holomorphic functions admit stronger rigidity than analytic ones. As in \cite{LRS}, we may approach analyticity through holomorphic extensions. \emph{Unlike} the analysis in \cite{LRS}, which is
restricted to the path $bN=K$, we treat $m$ and $\beta$ as independent variables.

More precisely, the holomorphic parameter integration principle (see Lemma~\ref{lem:parameter-integral}) reduces the problem to finding a suitable integral representation whose integrand admits a holomorphic extension with a common integrable majorant. However, there are still two main obstacles:

\paragraph{(1) The moving mass constraint.}

The first difficulty is the moving mass constraint $\{M(u)\le m\}$, whose indicator is not holomorphic in $m$.

In the strictly subcritical region, we exploit the independence and phase symmetry of the Gaussian Fourier coefficients. Combined with the classical size-biasing identity for exponential random variables, these properties yield a positive convolution representation of the partition function:
\begin{equation}\label{subcritical-convolution}
Z(m,\beta)=(F_0*\nu_\beta)(m)=\int_{[0,m]}F_0(m-t)\,\nu_\beta(dt).
\end{equation}
This representation absorbs the mass constraint into the convolution structure. See Section~\ref{sec:joint-analyticity}.

\smallskip

At the critical coupling $\beta=\beta_{\mathrm c}(m)$, such an integrability margin is no longer available globally. We follow the geometric decomposition of \cite{OST}, separating a small soliton tube $\mathcal U$ from its complement. Outside the tube, the strict GNS gap provides enhanced integrability beyond the critical coupling, as in Proposition~\ref{prop:inputs}. The moving mass constraint outside the tube is handled by a Ramer-type Gaussian substitution $S_t$, constructed to translate the mass exactly:
\begin{equation*}
M(S_tu)=M(u)+t.
\end{equation*}
Inside the tube, where the concentrating soliton family prevents such enhanced integrability, we instead refine the coordinates in \cite{OST} by treating the amplitude $a$ as an independent coordinate and imposing mass orthogonality on the normal direction:
\begin{equation*}
u=a\mathcal R_{x,\theta}\bar q_\delta+w,\qquad M(u)=a^2\mc+\|w\|_2^2.
\end{equation*}
Introducing the mass deficit $D=m-M(u)$, we can absorb the moving mass constraint into the amplitude:
\begin{equation*}
a(z,D,w)=\left(\frac{z-D-\|w\|_2^2}{\mc}\right)^{1/2},\qquad 0\le D\le d,
\end{equation*}
where the square root is chosen holomorphically for complex $z$ near a fixed positive mass. The integration domain and the normal Gaussian law are then independent of $z$, while the mass dependence is transferred to the integrand. See Section~\ref{sec:common-tube} and Section~\ref{sec:critical-analyticity} for the details.

\medskip

\paragraph{(2) Holomorphic integrands and a uniform integrable bound.}

A further difficulty is that, pointwise holomorphy of the integrand requires an exact integration formula. In particular, an upper bound for the Jacobian, as used in the estimates of \cite{OST}, is not sufficient for this purpose. 

\smallskip

In the subcritical region, \eqref{subcritical-convolution} already gives an exact formula. The free Gaussian mass distribution $F_0$ and the kernels appearing in $\nu_\beta$ can then be extended holomorphically, while the additional integrability margin provides uniform control of the resulting series. We thus obtain joint holomorphy by extending these components separately.

\smallskip

Along the critical curve, we derive the exact Jacobian $\mathcal J_a$ in the change of variables formula (Lemma~\ref{lem:exact-tube}), inside the tube. After passing to the mass deficit coordinate, it takes the form
\begin{equation*}
\mathcal J_D(z,D,\delta,x,\theta,w)=\frac{\mathcal J_a((a(z,D,w),\delta,x,\theta),w)}{2\mc a(z,D,w)}.
\end{equation*}
This exact representation, together with the complexified Gaussian exponent, yields a holomorphic integrand for each fixed $(D,\delta,x,\theta,w)$. 

\smallskip

As for the integrable majorant which is uniform in the complex parameter, we actually establish a stronger joint Gaussian integral bound that retains the sharp exponential cost of concentration while remaining uniform over a complex neighborhood of the critical mass. By translation and phase invariance, it suffices to use the crucial estimate \eqref{eq:joint}:
\begin{equation*}
\int_0^d\int_{\{\|w\|_2<r\}} e^{b_1D/\delta^2+\zeta\|w\|_6^6} \sup_{|z-m_0|<\varrho} |\mathcal K(z,D,\delta,x,\theta,w)| d\mu_{\delta,x,\theta}^{\mathrm n}(w)\,dD \le C\delta^{-8} e^{-(\sqrt2-\varepsilon)/\delta}.
\end{equation*}
Besides providing an integrable majorant for the holomorphic extension, this estimate retains quantitative information on the mass deficit and the normal fluctuation. Its restriction to real parameters will also be used in the proof of the sharp tail estimates and conditional condensation.

Outside the soliton tube, the mass changing substitution  $M(S_tu)=M(u)+t$ introduced above provides a complementary integral representation. Its locally finite rank derivative allows us to complexify the corresponding Jacobian directly and obtain a uniform integrable bound. See Lemma~\ref{lem:E-Ramer} and \eqref{eq:off-envelope}.

\subsubsection{From the partition function to the free energy}

For fixed $m>0$, the $\beta$-derivatives of the partition function are determined by the moments of $\V$. Indeed, writing $\mu_n=\mathbb E_{\rho_{m,\beta_{\mathrm c}(m)}}\left[\left(\frac{\V}{6}\right)^n\right]$, we have
\begin{equation*}
\left.\partial_\beta^n Z(m,\beta)\right|_{\beta=\beta_{\mathrm c}(m)^-}
=Z(m,\beta_{\mathrm c}(m))\mu_n.
\end{equation*}
Moreover,
\begin{equation*}
\mu_n=n\int_0^\infty r^{n-1}\rho_{m,\beta_{\mathrm c}(m)}(\V>6r)\,dr.
\end{equation*}
In particular, the Gevrey regularity in Theorem \ref{thm:critical-gevrey} is related to the tail of the potential.

The order of tail estimate at the critical mass $m=\mc$ can already be anticipated from the intermediate integrability estimates of H\"ofer--Nikov \cite{HN}. Indeed, their Orlicz integrability estimate \cite[Proposition~6 and Section~5]{HN} gives, for some sufficiently small $q>0$,
\begin{equation*}
 \int e^{\frac16\V(u)+q\sqrt{\V(u)}}\mathbf 1_{\{M(u)\leq\mc\}}\,d\mu(u)<\infty.
\end{equation*}
Consequently,
\begin{equation*}
 \rho_{\mc,\beta_{\mathrm c}(\mc)}(\V>R)\leq \frac{e^{-q\sqrt R}}{Z(\mc,\beta_{\mathrm c}(\mc))}\int e^{\frac16\V(u)+q\sqrt{\V(u)}}\mathbf 1_{\{M(u)\leq\mc\}}\,d\mu(u)\leq Ce^{-q\sqrt R}.
\end{equation*}

For a matching lower bound at the level of the exponential order, we can also present a short proof here. Write $q_\delta(x)=q^{0}_{\delta,0}(x)$ in \eqref{eq:bubbles} for the cut-off soliton profile. Set
\begin{equation*}
  a_\delta=\langle q_\delta,(1-\partial_x^2)^{-1}q_\delta\rangle^{1/2},
 \qquad e_\delta=(1-\partial_x^2)^{-1}q_\delta/a_\delta.   
\end{equation*}
Then $a_\delta\sim\sqrt\delta$, and the Gaussian field admits the decomposition
\begin{equation*}
 X=ge_\delta+W_\delta,
 \qquad g\sim \mathcal N(0,1),\qquad g\ \text{independent of }W_\delta.
\end{equation*}
Moreover, $\langle q_\delta,W_\delta\rangle=0$. The harmonic oscillator loop representation of the Gaussian law \cite{KP}
\begin{equation*}
 \mathbb P\big(\|\Rea X\|_{L^\infty(\T)}<z\big)
 =\frac{\operatorname{Tr}_{L^2((-z,z))}\left(e^{\tfrac12\partial_r^2-\tfrac12r^2}\right)}
{\operatorname{Tr}_{L^2(\R)}\left(e^{\tfrac12\partial_r^2-\tfrac12r^2}\right)}.
\end{equation*}
and the Anderson's inequality gives
\begin{equation*}
 \mathbb P(\|W_\delta\|_\infty\leq\kappa\sqrt\delta)
 \geq e^{-C/\delta}.
\end{equation*}
Choose $g$ in a negative interval of length comparable to $\sqrt\delta$ and restrict $W_\delta$ to this small ball, we define a ``good'' set. For sufficiently small fixed $\kappa$, the resulting configurations $u=q_\delta+ge_\delta+W_\delta$ satisfy
\begin{equation*}
 M(u)\leq\mc,\qquad
 \V(u)\geq\frac12\|Q\|_6^6\delta^{-2}.
\end{equation*}
On this ``good'' set, the leading $\delta^{-2}$ terms in the Cameron--Martin shifted Gibbs exponent cancel at criticality, leaving the lower bound
\begin{equation*}
 \frac16\V(q_\delta+v) -\frac12\|q_\delta\|_{H^1}^2-\langle(1-\partial_x^2)q_\delta,v\rangle\geq-\frac{C}{\delta},
 \qquad v=ge_\delta+W_\delta.
\end{equation*}
The Gaussian probability of the scalar interval contributes only a polynomial factor in $\delta$. Hence the Cameron--Martin formula yields
\begin{equation*}
 \int_{\{\V>R,\ M\leq\mc\}}e^{\V/6}\,d\mu
 \geq e^{-C/\delta_R},
 \qquad \delta_R\sim R^{-1/2},
\end{equation*}
where $\delta_R$ is chosen so that $\frac12\|Q\|_6^6\delta_R^{-2}>R$.
After normalization, this gives a lower bound matching in order.

Combining the two estimates, we obtain the rough critical tail bounds
\begin{equation*}
 e^{-C\sqrt R}
 \leq \rho_{\mc,\beta_{\mathrm c}(\mc)}(\V>R)
 \leq Ce^{-c\sqrt R}.
\end{equation*}
By the layer cake formula, these bounds imply
\begin{equation*}
 \mu_n\leq Cn\int_0^\infty r^{n-1}e^{-c\sqrt{6r}}\,dr\leq C_1^{n}(n!)^2.
\end{equation*}
The lower tail estimate similarly gives $\mu_n\geq c_1^n(n!)^2$ for sufficiently large $n$. This already identifies the $(n!)^2$ growth and explains the appearance of Gevrey order two at criticality. 

\medskip

From the viewpoint of equilibrium statistical mechanics, the logarithm of the partition function is a more natural quantity, since its derivatives represent the thermodynamic responses more directly. See, for example, \cite{LRS,Picozzi2014,Pruneau2017}.

In Corollary \ref{cor:free-energy}, we set $\mathcal F_m(\beta)=\log Z(m,\beta)$. Thus, if $\kappa_n$ denotes the $n$-th cumulant of $\V/6$ under $\rho_{m,\beta_{\mathrm c}(m)}$, the definition gives $\mathcal F_m^{(n)}(\beta_{\mathrm c}(m)^-)=\kappa_n$. Meanwhile, the classical recurrence says
\begin{equation*}
\kappa_n=\mu_n-\sum_{j=1}^{n-1}\binom{n-1}{j-1}\kappa_j\mu_{n-j}.
\end{equation*}
A natural idea is that the leading term in $n-$cumulant $\kappa_n$ is the $n-$moment $\mu_n$ itself. To show the remaining convolution is small in order, a key ingredient is the ratio 
\begin{equation*}
\frac{\mu_n}{\mu_{n-1}}
=\frac{\partial_\beta^n Z(m,\beta_{\mathrm c}(m)^-)}{\partial_\beta^{n-1}Z(m,\beta_{\mathrm c}(m)^-)}
\sim_m n^2.
\end{equation*}
This heuristic is suggested by the Gevrey-2 growth of $\beta-$derivatives. To give a rigorous verification, we further compute the exact exponential constant $c$ in the tail $e^{-c\sqrt{R}}$, rather than a rough two-sided bound. This is Theorem \ref{thm:tail}, which will be discussed below.

In this way, the sharp probability cost of tails determines the high order responses of both the partition function and the free energy. The same regularity result also holds for the temperature-mass formulation in \cite{LRS}. See Section \ref{sec:high-order}.

\subsubsection{Tails and soliton condensation}

As stated above, we actually determine the exact exponent constant of the tail in Theorem \ref{thm:tail}. 

For the upper bound, we build on the soliton neighborhood analysis of Oh, Sosoe, and Tolomeo \cite{OST}, which reveals an exponential cost of order $e^{-c/\delta}$ arising from the normal Gaussian integration \cite[Lemma~6.13, Proposition~6.14]{OST}.

To resolve this cost more precisely, we separate the quadratic Gaussian mass tilt from the localized quadratic corrections associated with the soliton.
The former admits an explicit determinant formula, while the latter can be controlled uniformly under the tilted normal Gaussian law.

Indeed, for the full and normal Gaussian measure, a quadratic tilt gives
\begin{equation*}
 \int e^{-\upsilon\delta^{-2}M(u)}\,d\mu^{\rm n}_\delta(u)\lesssim \delta^{-4} \int e^{-\upsilon\delta^{-2}M(u)}\,d\mu(u)=\delta^{-4}\prod_{n\in\mathbb Z}
\left(1+\frac{2\upsilon\delta^{-2}}{1+4\pi^2n^2}\right)^{-1}\lesssim \delta^{-4}e^{-\frac{\sqrt{2\upsilon}}{\delta}}.
\end{equation*}
In the estimate below, we may take $\upsilon$ arbitrarily close to $1$, so that the resulting exponential factor is $e^{-(\sqrt2-\varepsilon)/\delta}$ for every $\varepsilon>0$; see Lemma~\ref{lem:gaussian-cost} and Proposition~\ref{thm:joint}. Thus the constant $\sqrt2$ corresponds to a natural candidate for the sharp exponential cost of the critical tail.

For the matching lower bound, we work directly under the Gaussian law induced by the leading quadratic mass tilt. This makes it possible to construct a ``good'' set retaining the same exponential normalization as in the upper bound.

The construction is guided by the mass deficit expansion \eqref{eq:deficit-identity}. The leading negative term is $-\frac{\|w\|_2^2}{\delta^2}-\frac{D}{\delta^2}$. The first term is exactly the quadratic Gaussian tilt whose normalization satisfies
\begin{equation*}
\log \mathcal I^{\rm n}_\delta(1)=\log \int e^{-\delta^{-2}\|w\|_2^2}\,d\mu_\delta^{\mathrm n}(w)= -\frac{\sqrt2}{\delta}+o(\delta^{-1}).
\end{equation*}
Thus, to retain the coefficient $\sqrt2$, the logarithm of all remaining terms in $\Phi$ must contribute at most $o(\delta^{-1})$, and the ``good'' set should have at least subexponential probability under the corresponding tilted Gaussian law. 

The mass deficit term can be controlled easily. We can take $0\le D\le\delta^2$, so that $D/\delta^2=O(1)$. Under the tilted law, the typical size of $\|w\|_2^2$ is of order $\delta$. More precisely, its mean and variance are
\begin{equation*}
\mathbb E_{\gamma_{\delta,1}}[\|w\|_2^2]=\frac{\delta}{\sqrt2}+O(\delta^2),
\qquad
\operatorname{Var}_{\gamma_{\delta,1}}(\|w\|_2^2)=O(\delta^3),
\end{equation*}
We therefore center the normal mass at its typical size and impose a window of width $\delta^{5/4}$. The complementary probability is $O(\delta^{1/2})$ by Chebyshev's inequality. Moreover, since $D+ \|w\|_2^2 \sim\delta$, the remaining deterministic corrections in \eqref{eq:deficit-identity} are of $O(1)$, while $|t^2-1|\lesssim D+ \|w\|_2^2\lesssim\delta$.

\smallskip

Next, we consider the linear terms. The coefficient of the linear term
$a(t^2-1)\langle\bar q_\delta^5,w_1\rangle$ is of order $\delta$. Hence we may require
\[
\left|\delta\langle\bar q_\delta^5,w_1\rangle\right| \le\delta^\vartheta,
\]
where $0<\vartheta<1/4$. As a Gaussian variable, it has bounded variance, hence this restriction costs a factor of order $\delta^\vartheta$ in probability. For the quadratic and higher order terms,
\[
T_\delta(w)\sim \int\bar q_\delta^4|w|^2,
\qquad
|\mathscr R_{\ge3}|\le\varepsilon T_\delta(w)+C_\varepsilon\|w\|_6^6.
\]
We may therefore impose
\[
T_\delta(w)\le\delta^{-1+\vartheta},
\qquad
\|w\|_6^6\le\delta^{-1+\vartheta}.
\]
These bounds make the remaining terms at most of order
$\delta^{-1+\vartheta}=o(\delta^{-1})$ in the exponent. Since their tilted Gaussian expectations are respectively $O(1)$ and $O(\delta^3)$ by Lemma \ref{lem:sharp-gaussian}, these restrictions have complementary probabilities of smaller order than the $\delta^\vartheta$. Consequently, the only nontrivial Gaussian probability loss is $\delta^{\vartheta}$ from the linear terms.

Now we use the Gaussian coordinates
\[
u = \mathcal R_{x,\theta} (a\bar q_\delta+w)
\]
and impose the preceding restrictions on $w$. On the resulting ``good'' set $E_\delta$, the exponent satisfies
\[
\Phi\ge-\frac{\|w\|_2^2}{\delta^2}-o(\delta^{-1}).
\]
and the weighted Gaussian integral consequently retains the factor $e^{-\frac{\sqrt2}{\delta}-o(\delta^{-1})}$.

In fact, the construction also allows us to localize the nonlinear potential to a window of width $o(\sqrt R)$ above the threshold $R$, without
changing the leading exponential cost. This finer localization is useful when passing from the critical measure to the subcritical measures by exponential reweighting, and yields tail asymptotics uniform in the coupling parameter. For the detailed construction, see Section~\ref{sec:lower}.

\medskip

Once the matching tail bounds are established, they also provide an efficient way to study the conditional geometry of fields with large nonlinear potential within the Gibbs ensemble. We organize these results in Theorem \ref{thm:uniform-geometry}. Indeed, the lower tail bound controls the normalization of the conditional law on $\mathcal A_R=\{\V>R\}$. Together with the strict off-tube integrability and the joint tube estimates, this yields concentration near the soliton orbit, the scale law $\widehat\delta_m\sim R^{-1/2}$, and mass saturation $m-M(u)=O_{\mathbb P}(R^{-1/2})$. 

The spatial mass condensation, on the other hand, requires one further ingredient. The profile estimates show that the random measure $|u(x)|^2\,dx$ approaches the orbit $\mathcal O_m=\{m\delta_x:x\in\mathbb T\}$ in the weak topology. However, to identify the limiting distribution of the concentration point, we need the translation invariance of the Gaussian reference measure, the mass, the nonlinear potential, and even the event $\mathcal A_R$. Moreover, the map
\begin{equation*}
\iota_m:\mathbb T\longrightarrow\mathcal O_m,
\qquad
\iota_m(x)=m\delta_x,
\end{equation*}
is a translation equivariant homeomorphism. Consequently, the unique normalized Haar measure on $\mathbb T$ identifies the only possible limiting law as
\begin{equation*}
|u(x)|^2\,dx\Longrightarrow m\delta_U,
\qquad U\sim\operatorname{Unif}(\mathbb T).
\end{equation*}
See details in Section~\ref{sec:tails}.

\subsection{Organization}
Section~\ref{sec:common-tube} provides some necessary tools for the proof,  including the four normal tube coordinates and the sharp Gaussian estimates. Section~\ref{sec:lower} shows the lower bound of tails on a thin potential window. Section~\ref{sec:tails} finishes the proof of sharp tails and conditional condensation. Sections~\ref{sec:joint-analyticity} and \ref{sec:critical-analyticity} treat the analyticity in the subcritical region and along the critical curve respectively. Sections~\ref{sec:high-order} develop the Gevrey singularity and explain its mechanism with the soliton geometry. We revisit the temperature-mass formulation once the corresponding results are established under coupling-mass variables.

\subsection{Acknowledgment} L. Zhao was supported by National Natural Science Foundation of China (No. 12271497 and No. 12341102).

\vspace{0.2cm}

\paragraph{\textbf{Declaration of AI-assisted research and writing}} 
During the proof of analyticity, the authors sought suitable forms of the original Gaussian integrals, which can be extended holomorphically. We decided to follow the tube coordinates from \cite{OST} and ChatGPT assisted in the reconstruction, especially the calculations of the exact Jacobian in Lemma \ref{lem:exact-tube} and the asymptotics in Lemma \ref{lem:gaussian-cost}. Meanwhile, these exact calculations inspired us to derive the exact tail estimates, which contributed to the optimal Gevrey-2 singularity. ChatGPT was also used to assist with manuscript organization and language refinement.

\section{Preliminaries}\label{sec:common-tube}

\subsection{Notations and conventions}

Regard $E=L^2(\T;\C)$ as a real Hilbert space, with $\ip{u}{v}=\Rea\int_\T u\overline v$. Put $\mathsf A=1-\partial_x^2$ and $H=H^1(\T;\C)$, with $\|h\|_H^2=\ip{\mathsf Ah}{h}$. Let $P_{\leq N}$ denote the Fourier projection onto frequencies $|n|\leq N$ and $P_{>N} = I - P_{\leq N}$. We use $A\lesssim B$ to mean $A\leq CB$ for some constant $C>0$, and $A\sim B$ to mean $A\lesssim B$ and $B\lesssim A$.

The covariance of the Gaussian measure $\mu$ is $\mathsf C =\mathsf A^{-1}$ on each real component. Its samples belong to $H^\sigma$ for $\sigma<1/2$, and hence to $L^6$ almost surely.

\subsubsection{The ground state and normal vectors.}

Recall the sharp real-line GNS inequality
\begin{equation}\label{eq:gns}
\|f\|_6^6\le\frac{3}{\mc^2}\|f\|_2^4\|f'\|_2^2, \qquad f\in H^1(\R).
\end{equation}
Its nonzero optimizers are the translates, phases, dilates, and positive multiples of $Q$ \cite{Weinstein}. The solution $Q(x)=6^{1/4}\operatorname{sech}^{1/2}(2\sqrt2x)$ has exponential decay together with its derivatives. Moreover, multiplication of the equation \eqref{eq:Q} by $Q$ and by $xQ'$ gives
\begin{equation*}
-\|Q'\|_2^2+\|Q\|_6^6-2\|Q\|_2^2=0,\qquad -\tfrac12\|Q'\|_2^2-\tfrac16\|Q\|_6^6+\|Q\|_2^2=0.
\end{equation*}
Consequently
\begin{equation}
\|Q'\|_2^2=\mc,\qquad A_6=\|Q\|_6^6=3\mc.
\end{equation}

\medskip

Fix $m_0>0$ in Theorem \ref{thm:critical-curve}. All constants in the following construction can be chosen uniformly for real masses in a sufficiently small compact interval about $m_0$.

Let $q_\delta=q^{0}_{\delta,0}$ be the cutoff soliton from \eqref{eq:bubbles} with period 1. For convenience we normalize its mass agian:
\begin{equation*}
\bar q_\delta=\left(\frac{\mc}{M(q_\delta)}\right)^{1/2}q_\delta, \qquad M(\bar q_\delta)=\mc.
\end{equation*}
The normalization constant differs from 1 exponentially in $1/\delta$. All  scale and spatial derivatives at fixed values preserve this property, with harmless powers of $\delta^{-1}$ absorbed in the exponential. In particular,
\begin{equation}\label{eq:E-profile}
\|\bar q_\delta'\|_2^2
=\mc\delta^{-2}+O(e^{-c/\delta}),\quad \|\bar q_\delta\|_6^6
=3\mc\delta^{-2}+O(e^{-c/\delta}),\quad \|R_\delta\|_2
=O(e^{-c/\delta}),
\end{equation}
where $R_\delta=\bar q_\delta''+\bar q_\delta^5-2\delta^{-2}\bar q_\delta$. The scale derivative of the profile error is exponentially small as well. After decreasing $c>0$ if necessary,
\begin{equation}\label{profile-scale-derivative}
\frac{d}{d\delta}\left(\|\bar q_\delta\|_6^6 -3\mc\delta^{-2}\right)=O(e^{-c/\delta}).
\end{equation}
Fix a compact amplitude interval about $a_0=\sqrt{m_0/\mc}$, with its endpoints a positive distance from $a_0$. For $p=(a,\delta,x,\theta)$ write
\begin{equation*}
c(p)
=a e^{i\theta}\bar q_\delta(\cdot-x),\qquad n_0
=e^{i\theta}\bar q_{\delta,x},\quad n_1
=e^{i\theta}\mathsf A\partial_\delta\bar q_{\delta,x},\quad n_2
=-e^{i\theta}\mathsf A\bar q_{\delta,x}',\quad n_3
=i e^{i\theta}\mathsf A\bar q_{\delta,x}.
\end{equation*}
Then we can define the closed real subspace
\begin{equation*}
N_{\delta,x,\theta}=\{w\in E:\ip{w}{n_j}=0, 0\le j\le3\},
\end{equation*}
which is independent of $a$. For the tubular parameterization $u=c(p)+w$, let
\begin{equation*}
G_i(p,u)=\ip{u-c(p)}{n_i(p)},\qquad \mathsf B_{ij}(p,w)=\ip{\partial_{p_j}c(p)}{n_i(p)} -\ip{w}{\partial_{p_j}n_i(p)}.
\end{equation*}
The matrix $\mathsf B$ is the Jacobian of the normal-coordinate equations in the four modulation parameters.

\subsubsection{Conditional Gaussian law and symmetry.}

For the change of variables, we first give the strict definition of the conditional law of $w\in N_{\delta,x,\theta}$. Recall our notions $\mathsf C=\mathsf A^{-1}=(1-\partial_x^2)^{-1}$, acting on both real components, and define
\begin{equation}\label{covariance-projection}
\begin{aligned}
L_{\delta,x,\theta} u& =(\ip{u}{n_i(\delta,x,\theta)})_{i=0}^3,\\
\Sigma_{\delta,x,\theta}&=L_{\delta,x,\theta}\mathsf C L_{\delta,x,\theta}^*,\\[0.2cm]
\Pi_{\delta,x,\theta}&=I-\mathsf C L_{\delta,x,\theta}^*\Sigma_{\delta,x,\theta}^{-1}L_{\delta,x,\theta},\\
\mu_{\delta,x,\theta}^{\mathrm n}&=(\Pi_{\delta,x,\theta})_\#\mu,\\
\mathsf C_{\delta,x,\theta}^{\mathrm n}&=\mathsf C-\mathsf C L_{\delta,x,\theta}^*\Sigma_{\delta,x,\theta}^{-1}L_{\delta,x,\theta}\mathsf C.
\end{aligned}
\end{equation}

Since $X$ is Gaussian and $L_{\delta,x,\theta}$ is linear, $(\Pi_{\delta,x,\theta}X, L_{\delta,x,\theta}X)$ is jointly Gaussian.  For the finite dimensional $L_{\delta,x,\theta}X$, the normals are linearly independent, so $\Sigma_{\delta,x,\theta}$ is positive definite and represents its covariance matrix. On the other hand,
\begin{equation*}
\Pi_{\delta,x,\theta}X\sim\mu_{\delta,x,\theta}^{\mathrm n}, \quad L_{\delta,x,\theta}(\Pi_{\delta,x,\theta}X)=0.
\end{equation*}
The centered Gaussian $\mu_{\delta,x,\theta}^{\mathrm n}$ is supported on $N_{\delta,x,\theta}=\ker L_{\delta,x,\theta}$ and has covariance $\mathsf C_{\delta,x,\theta}^{\mathrm n}$. Since the subtracted term in \eqref{covariance-projection} is positive semidefinite, this formula also gives
\begin{equation}
0\le \mathsf C_{\delta,x,\theta}^{\mathrm n}\le\mathsf C=\mathsf A^{-1}.
\end{equation}
Its Cameron--Martin space is $H\cap N_{\delta,x,\theta}$, with the inherited $H$ norm. 

Meanwhile, we have
\begin{equation*}
\operatorname{Cov} (\Pi_{\delta,x,\theta} X,L_{\delta,x,\theta}X)=\Pi_{\delta,x,\theta}\mathsf CL_{\delta,x,\theta}^*=\mathsf C L_{\delta,x,\theta}^*-\mathsf C L_{\delta,x,\theta}^*\Sigma_{\delta,x,\theta}^{-1}\Sigma_{\delta,x,\theta}=0.
\end{equation*}
Thus $\Pi_{\delta,x,\theta} X$ and $L_{\delta,x,\theta}X$ are independent. Since
\begin{equation*}
X=\mathsf C L_{\delta,x,\theta}^*\Sigma_{\delta,x,\theta}^{-1}L_{\delta,x,\theta}X+\Pi_{\delta,x,\theta} X,
\end{equation*}
the conditional Gaussian law at $L_{\delta,x,\theta}X=\lambda\in \mathbb{R}^4$ is
\begin{equation}\label{conditional-gaussian-law}
\mathbb E[f(X)\mid L_{\delta,x,\theta}X=\lambda]= \int f(h_{p,\lambda}+w)\, d\mu_{\delta,x,\theta}^{\mathrm n}(w),
\end{equation}
where
\begin{equation*}
h_{p,\lambda}=\mathsf C L_{\delta,x,\theta}^*\Sigma_{\delta,x,\theta}^{-1}\lambda.
\end{equation*}
In other words, the conditional mean and covariance at $L_{\delta,x,\theta} X=\lambda$ are $h_{p,\lambda}$ and $\mathsf C_{\delta,x,\theta}^{\mathrm n}$. In particular, $w=\Pi_{\delta,x,\theta}X\sim\mu_{\delta,x,\theta}^{\mathrm n}$ can be realized as the conditional Gaussian law at $L_{\delta,x,\theta} X=0$. 

\bigskip

The map $(\delta,x,\theta,u)\mapsto\Pi_{\delta,x,\theta} u$ is continuous on each compact parameter region with $\delta>0$. Consequently $(\delta,x,\theta)\mapsto\mu_{\delta,x,\theta}^{\mathrm n}$ is a Borel probability kernel. Let
\begin{equation}\label{eq:moving-frame}
(\mathcal R_{x,\theta}v)(y)=e^{i\theta}v(y-x),\qquad (\mathcal R_{x,\theta}^{-1}w)(y)=e^{-i\theta}w(y+x).
\end{equation}
These real orthogonal maps commute with $\mathsf A$ and preserve $\mu$. In particular, writing $N_\delta=N_{\delta,0,0}$ and $\mu_\delta^{\mathrm n}=\mu_{\delta,0,0}^{\mathrm n}$, we have
\begin{equation}\label{eq:kernel-equivariance}
N_{\delta,x,\theta}
=\mathcal R_{x,\theta}N_\delta,\qquad \mu_{\delta,x,\theta}^{\mathrm n}
=(\mathcal R_{x,\theta})_\#\mu_\delta^{\mathrm n}.
\end{equation}

\subsubsection{Complexification.}

For the proof of analyticity, complex parameters are introduced by complexifying the two real components separately:
\begin{equation*}
M_\C(v)=\int_\T(v_1^2+v_2^2),\qquad \V_\C(v)=\int_\T(v_1^2+v_2^2)^3.
\end{equation*}
These polynomials restrict to $M$ and $\V$ on real pairs. Pairings are extended bilinearly when a parameter is complex. The complex linear extensions of \eqref{eq:moving-frame} act on the complexification of the two real components when parameters are complex. 

\subsection{A four-normal tube and change of variables.}

In this subsection, we construct the coordinates and change of variables formula used both for sharp tails and for critical-curve analyticity, which follows the three-normal version when establishing the fundamental endpoint normalization in \cite{OST}.

\smallskip

We begin with a uniform control of the gap between the cutoff soliton orbits.

\begin{lemma}\label{lem:profile-separation}
Fix an open interval $\mathcal A$ with $\overline{\mathcal A}\Subset(0,\infty)$ of amplitudes containing $a_0$. For every $\eta>0$ there are $\delta_*>0$ and $d_\eta>0$ such that the following implication holds for $0<\delta,\delta'<2\delta_*$, $a,a'\in\mathcal A$, and $x,x'\in\T$, $\theta,\theta'\in\R/(2\pi\Z)$:
\begin{equation}\label{eq:profile-separation}
\|a e^{i\theta}\bar q_{\delta,x} -a'e^{i\theta'}\bar q_{\delta',x'}\|_2
<d_\eta \quad
\Longrightarrow\quad |a-a'|+\left|\log\frac{\delta'}{\delta}\right| +\frac{\dist_{\T}(x,x')}{\min(\delta,\delta')} +\dist_{\R/(2\pi\Z)}(\theta,\theta')
<\eta.
\end{equation}
Here the two angular distances use their shortest representatives. The constants are uniform as both scales tend to zero.
\end{lemma}
The separation argument is given in Appendix~\ref{app:critical-analyticity}, Subsection~\ref{app:tube-geometry}. Based on this , we have

\begin{lemma}[Uniform four-normal coordinates]
\label{lem:E-tube}
Fix $0<\eta<\operatorname{dist}(a_0,\partial\mathcal A)$. Denote
\begin{equation*}
\mathcal U(\delta_0,r)
=\bigl\{c(p)+w: a\in\mathcal A,\ \delta\in (0,\delta_0), x\in\mathbb {T} \ \theta\in\mathbb R/(2\pi\mathbb Z), \ w\in N_{\delta,x,\theta},\ \|w\|_2<r\bigr\}.
\end{equation*}
For all sufficiently small $r>0$, there exist $\delta_0,\varepsilon,C>0$ such that the following holds:

\begin{itemize}
    \item \emph{ Unique smooth coordinates.} Every $u\in\mathcal U(2\delta_0,2r)$ admits a unique decomposition
\begin{equation*}
u=c(p(u))+w(u),\qquad w(u)\in N_{\delta(u),x(u),\theta(u)}.
\end{equation*}
Moreover, the tubes are open in $E$ and the coordinates depend $C^1$-smoothly on $u$ in local parameter charts, with
\begin{equation}\label{eq:coordinate-derivative}
|da|+\delta^{-1}|d\delta|+\delta^{-1}|dx|+|d\theta|\le C\|du\|_2.
\end{equation}
In particular, $c(p(u))$ satisfies
\begin{equation*}
\|D_E(c\circ p)(u)\|_{E\to E}\le C,\qquad\operatorname{rank}D_E(c\circ p)(u)\le4.
\end{equation*}
  \item \emph{ Uniform coverage.} The smaller tube contains a fixed $L^2$ neighborhood of the small scale soliton orbit:
\begin{equation*}
\bigcup_{\substack{|a-a_0|\le\eta,\ 0<\delta<\delta_0/2\\x\in\mathbb T,\ \theta\in\mathbb R/(2\pi\mathbb Z)}}B_E\bigl(c(a,\delta,x,\theta),\varepsilon\bigr)
\subset\mathcal U(\delta_0,r).
\end{equation*}
\end{itemize}
\end{lemma}

Under the coordinates, the amplitude normal gives the exact mass identity
\begin{equation}\label{eq:tube-mass}
M(c(p)+w)=a^2\mc+\|w\|_2^2,\qquad w\in N_{\delta,x,\theta},
\end{equation}
which connects the amplitude with the mass deficit. In particular, for sufficiently small $r$ and a sufficiently narrow mass band $|M(u)-m_0|<\eta_m$, the identity implies $|a(u)-a_0|<\eta$, so the amplitude endpoints of $\mathcal A$ will never be reached on this band. We provide the details in Appendix~\ref{app:critical-analyticity}, Subsection~\ref{app:tube-geometry}.

\medskip

\begin{lemma}[Change of variables with the exact Jacobian]
\label{lem:exact-tube}
For every nonnegative Borel function $F$ supported in $\mathcal U = \mathcal U(\delta_0,r)$,
\begin{equation}\label{eq:exact-tube}
\int F(u)\,d\mu(u)
=\int dp\int_{N_{\delta,x,\theta}}F(c(p)+w)\mathcal J_a(p,w) e^{-\|c(p)\|_H^2/2-\ip{\mathsf Ac(p)}{w}}\,d\mu_{\delta,x,\theta}^{\mathrm n}(w).
\end{equation}
where the integral on the right is over the parameters and remainders defining $\mathcal U$ with $dp=da\,d\delta\,dx\,d\theta$, and
\begin{equation*}
\mathcal J_a(p,w)=(2\pi)^{-2}\frac{\det \mathsf B(p,w)}{\sqrt{\det\Sigma_{\delta,x,\theta}}} \sim \delta^{-11/2}.
\end{equation*}
Moreover, $\mathcal J_a$ extends holomorphically in $a$ to a fixed complex neighborhood of the amplitude interval, with
\begin{equation}\label{eq:tube-J}
|\mathcal J_a(p,w)|\le C\delta^{-11/2},\qquad \|w\|_2<r.
\end{equation}
\end{lemma}

The Gaussian disintegration and the Jacobian bound are established in Appendix~\ref{app:critical-analyticity}, Subsection~\ref{app:tube-coordinates}.

\subsection{Gaussian integral estimates.}

\begin{lemma}[Gaussian concentration]\label{lem:gauss-concentration}
 If $F$ is $L$-Lipschitz along Cameron--Martin directions for a centered Gaussian measure $\nu$, then
\begin{equation}
\nu\bigl(|F-\mathbb E_\nu F|\ge t\bigr) \le 2\exp\!\left(-\frac{t^2}{2L^2}\right),\qquad t\ge0.
\end{equation}
It also applies to degenerate Gaussian measures on their support.     
\end{lemma}

This is a standard estimate for Gaussian measures, see, for example , Ledoux~\cite[Chapter~2]{Ledoux2001}. Based on this, we provide a detailed proof of the following strengthened version of \cite[Lemma~6.12]{OST}.

\begin{lemma}
\label{lem:E-smallmass}

For every $\lambda_0\ge0$ there are $r_{\lambda_0}>0$ and $C_{\lambda_0}<\infty$ such that every centered real Gaussian measure $\nu$ on $E$ with covariance $0\le \mathsf C_\nu\le \mathsf A^{-1}$ satisfies

\begin{equation}\label{eq:smallmass-general}
\int_{\{\|w\|_2\le r_{\lambda_0}\}}e^{\lambda_0\|w\|_6^6}\,d\nu(w) \le C_{\lambda_0}.
\end{equation}
\end{lemma}
\begin{proof}
By the layer cake formula
\begin{equation*}
\mathbb E_\nu[e^{\lambda_0\|w\|^6_6}\ind_{\|w\|_2\le r}]
= \nu(\|w\|_2\le r)+ 6\lambda_0 \int_{0}^\infty \lambda^5e^{\lambda_0\lambda^6}\nu\bigl(\|w\|_6>\lambda,\ \|w\|_2\le r\bigr)d\lambda.
\end{equation*}
So it suffices to bound the measure $\nu\bigl(\|w\|_6>\lambda,\ \|w\|_2\le r\bigr)$. To this end, first note that the covariance bound $\mathsf C_\nu\le \mathsf A^{-1}$ implies the uniform estimate
\begin{equation*}
\sup_{x\in\T}\mathbb E_\nu|P_{>N}w(x)|^2\le C\sum_{|n|>N}\frac1{1+(2\pi n)^2}\le CN^{-1}.
\end{equation*}
Therefore, the Jensen inequality, Tonelli theorem and the hypercontractivity give
\begin{equation}\label{6-expectation}
\begin{aligned}
\mathbb E_\nu\|P_{>N}w\|_6 &\leq (\mathbb E_\nu\|P_{>N}w\|_6^6)^{\frac{1}{6}}\leq \left(\int_{\mathbb{T}}\mathbb E_\nu|P_{>N}w(x)|^6 dx\right)^{\frac{1}{6}}\\
&\lesssim \left(\int_{\mathbb{T}}\left(\mathbb E_\nu|P_{>N}w(x)|^2\right)^3 dx\right)^{\frac{1}{6}} \lesssim N^{-\frac{1}{2}},
\end{aligned}
\end{equation}
uniformly in $\nu$. Note that the Cameron--Martin space $H_\nu$ embeds continuously into $H^1$, which follows from $\mathsf C_\nu\le \mathsf A^{-1}$ and includes degenerate Gaussian measures. Consequently, for every Cameron--Martin shift $h$,
\begin{equation*}
\big|\|P_{>N}(w+h)\|_6-\|P_{>N}w\|_6\big| \le\|P_{>N}h\|_6\le C\|P_{>N}h\|_{H^{1/3}} \le CN^{-2/3}\|h\|_{H_\nu},
\end{equation*}
where we used $H^{1/3}(\T)\hookrightarrow L^6(\T)$ and $\|h\|_{H^1}\le\|h\|_{H_\nu}$. Thus the Cameron--Martin Lipschitz constant of $F_N(w)=\|P_{>N}w\|_6$ is at most $CN^{-2/3}$. Applying Lemma \ref{lem:gauss-concentration} with $F=F_N$ and $L\le CN^{-2/3}$ gives
\begin{equation*}
\nu\left(\|P_{>N}w\|_6>\mathbb E_\nu\|P_{>N}w\|_6+\lambda\right)\le2\exp(-cN^{4/3}\lambda^2).
\end{equation*}

On the other hand, Bernstein's inequality gives $\|P_{\le N}w\|_6\le CrN^{1/3}$ on $\{\|w\|_2\le r\}$. For $\lambda\ge1$, choose $N=\varepsilon_0(\lambda/r)^3$ with a sufficiently small constant $\varepsilon_0$. By first taking $r$ smaller than a fixed constant, $\|P_{\le N}w\|_6$ and $E_\nu\|P_{>N}w\|_6$ are each at most $\lambda/4$. It follows that
\begin{equation*}
\nu\bigl(\|w\|_6>\lambda,\ \|w\|_2\le r\bigr)
\le \nu\bigl(\|P_{>N}w\|_6>\mathbb E_\nu\|P_{>N}w\|_6+\lambda/2\bigr)
\le 2\exp(-c\lambda^6/r^4),\qquad \lambda
\ge1.
\end{equation*}
For each fixed $\lambda_0$, decrease $r$ further so that $c/r^4>\lambda_0$. Integrating this tail by the layer cake formula proves \eqref{eq:smallmass-general}. 
\end{proof}

\smallskip

Then we aim to show a uniform quadratic estimate for the four-normal tube, which is an analogue of \cite[Lemma~6.13, Proposition~6.14]{OST} with an exact exponential decaying constant. By \eqref{eq:kernel-equivariance}, it suffices to prove the quadratic estimates in the frame $x=\theta=0$.

\begin{lemma}\label{lem:gaussian-cost}
For $\upsilon>0$, define the Gaussian integral
\begin{equation*}
\mathcal I_\delta(\upsilon)
=\int e^{-\upsilon\delta^{-2}M(u)}\,d\mu(u), \qquad \mathcal I_\delta^{\mathrm n}(\upsilon)
=\int e^{-\upsilon\delta^{-2}\|w\|_2^2}\,d\mu_\delta^{\mathrm n}(w).
\end{equation*}
Then
\begin{equation}\label{eq:full-cost}
\mathcal I_\delta(\upsilon)
= \left[\frac{\sinh(1/2)} {\sinh\bigl(\sqrt{1+2\upsilon\delta^{-2}}/2\bigr)}\right]^2, \qquad \mathcal I_\delta(\upsilon)
\le \mathcal I_\delta^{\mathrm n}(\upsilon)
\le C_\upsilon\delta^{-4}\mathcal I_\delta(\upsilon).
\end{equation}
In particular, locally uniformly for $\upsilon>0$,
\begin{equation}\label{eq:projected-cost}
\log \mathcal I_\delta^{\mathrm n}(\upsilon) =-\frac{\sqrt{2\upsilon}}{\delta}+O_\upsilon(\log(1/\delta)),
\end{equation}
and the tilted measure
\begin{equation}\label{eq:normal-law}
d\gamma_{\delta,\upsilon}(w)
=(\mathcal I_\delta^{\mathrm n}(\upsilon))^{-1}e^{-\upsilon\delta^{-2}\|w\|_2^2}\,d\mu_\delta^{\mathrm n}(w)
\end{equation}
has Cameron--Martin space $H\cap N_\delta$ with squared norm $\|h\|_H^2+2\upsilon\delta^{-2}\|h\|_2^2$. Its covariance is bounded above by $(\mathsf A+2\upsilon\delta^{-2})^{-1}$.
\end{lemma}
\begin{proof}
For a real Gaussian coordinate $Z$ of variance $\lambda$, direct one-dimensional Gaussian integration gives
\begin{equation*}
\mathbb E e^{-\upsilon\delta^{-2}Z^2} =(1+2\upsilon\delta^{-2}\lambda)^{-1/2}.
\end{equation*}
For \eqref{eq:gaussian}, each complex Fourier mode has two independent real coordinates with the same variance $(1+4\pi^2n^2)^{-1}$. Therefore, the independence of these modes and a limiting argument give
\begin{equation*}
\mathcal I_\delta(\upsilon)=\prod_{n\in\Z} \left(1+\frac{2\upsilon\delta^{-2}}{1+4\pi^2n^2}\right)^{-1}.
\end{equation*}
To evaluate the product, set $s=\sqrt{1+2\upsilon\delta^{-2}}$ and use $\sinh(z)/z=\prod_{n\ge1}(1+z^2/(\pi^2n^2))$. Separating the $n=0$ term and pairing $n$ with $-n$ gives
\begin{equation*}
\prod_{n\in\Z}\frac{1+4\pi^2n^2}{s^2+4\pi^2n^2} =\left[\frac{\sinh(1/2)}{\sinh(s/2)}\right]^2,
\end{equation*}
which is the first formula in \eqref{eq:full-cost}. As $s=\sqrt{2\upsilon}\,\delta^{-1}+O(\delta)$ and $\log\sinh(s/2)=s/2+O(1)$, it follows that
\begin{equation*}
\log \mathcal I_\delta(\upsilon) =-\frac{\sqrt{2\upsilon}}{\delta}+O(1)
\end{equation*}
locally uniformly for $\upsilon>0$.

To see the relation in \eqref{eq:full-cost}, first recall the covariance $\mathsf C=\mathsf A^{-1}$ as a positive trace-class operator on the Cameron--Martin space $H=H^1(\mathbb T;\mathbb C)$, which is viewed as a real Hilbert space with $\langle h,k\rangle_H=\operatorname{Re}\langle \mathsf Ah,k\rangle_2$. It satisfies $\langle \mathsf Ch,k\rangle_H=\operatorname{Re}\langle h,k\rangle_2, \ h,k\in H$ and $\langle \mathsf Ch,h\rangle_H=\|h\|_2^2$. Moreover,
\begin{equation*}
\operatorname{Tr}_H \mathsf C =2\sum_{n\in\mathbb Z}(1+4\pi^2n^2)^{-1}<\infty, \qquad \|\mathsf C\|=1.
\end{equation*}

Let $P_{N_\delta}$ denote the $H$-orthogonal projection onto the closed subspace $H\cap N_\delta$, and let $\mathsf C^{\mathrm n}=P_{N_\delta}\mathsf C|_{H\cap N_\delta}$ be the projection of $\mathsf C$ to this subspace. It is again positive and trace class. 

Denote $\{\lambda_j\}$ the eigenvalues of $\mathsf C$ and $\{\lambda_j^{\mathrm n}\}$ those of $\mathsf C^{\mathrm n}$. Since $H\cap N_\delta$ has codimension four, the eigenvalues, arranged in nonincreasing order and counted with multiplicity, satisfy the interlacing inequality $\lambda_j\ge\lambda_j^{\mathrm n}\ge\lambda_{j+4}$ by the min--max principle \cite[Theorem XIII.1]{ReedSimonIV}. The first interlacing inequality, together with the fact that each factor is decreasing in its eigenvalue, yields $\mathcal I_\delta(\upsilon)\le \mathcal I_\delta^{\mathrm n}(\upsilon)$. The second interlacing inequality gives
\begin{equation}\label{I^n-bound}
\frac{\mathcal I_\delta^{\mathrm n}(\upsilon)}{\mathcal I_\delta(\upsilon)}
\le \prod_{j\ge1} \left(\frac{1+2\upsilon\delta^{-2}\lambda_j}{1+2\upsilon\delta^{-2}\lambda_{j+4}}\right)^{1/2}
=\prod_{j=1}^4(1+2\upsilon\delta^{-2}\lambda_j)^{1/2}
\le (1+2\upsilon\delta^{-2})^2,
\end{equation}
where the infinite product telescopes, and $0<\lambda_j\le\|\mathsf C\|=1$. This ends the proof of \eqref{eq:full-cost}. Taking logarithms and using the preceding asymptotic for $\mathcal I_\delta(\upsilon)$ gives
\begin{equation*}
\log \mathcal I_\delta^{\mathrm n}(\upsilon)=-\frac{\sqrt{2\upsilon}}{\delta}+O_\upsilon(\log(1/\delta)),
\end{equation*}
locally uniformly for $\upsilon>0$.

Finally, the density defining $\gamma_{\delta,\upsilon}$ adds the quadratic form $2\upsilon\delta^{-2}\|h\|_2^2$ to the inverse covariance form, so its Cameron--Martin norm is $\|h\|_H^2+2\upsilon\delta^{-2}\|h\|_2^2$ on $H\cap N_\delta$. Equivalently, for $f\in E$, its covariance satisfies the variational bound
\begin{equation*}
\begin{aligned}
\langle \mathsf C_{\gamma_{\delta,\upsilon}}f,f\rangle &=\sup_{h\in H\cap N_\delta,\ h\ne0} \frac{|\langle f,h\rangle_2|^2} {\|h\|_H^2+2\upsilon\delta^{-2}\|h\|_2^2}\\
&\le\sup_{h\in H,\ h\ne0} \frac{|\langle f,h\rangle_2|^2} {\|h\|_H^2+2\upsilon\delta^{-2}\|h\|_2^2} =\langle(\mathsf A+2\upsilon\delta^{-2})^{-1}f,f\rangle.
\end{aligned}
\end{equation*}
This ends the proof.
\end{proof}

\smallskip

 Write $w=w_1+iw_2\in N_\delta$ and denote
\begin{equation*}
T_\delta(w)=\int\bar q_\delta^4\left(\frac52w_1^2+\frac12w_2^2\right)=\ip{V_\delta w}{w}_E.
\end{equation*}
Then we have

\begin{lemma}
\label{lem:four-coercivity}
There are $c_{0},\varepsilon_0,\delta_0>0$ such that for real $\upsilon,B$ with $|\upsilon-1|+|B-1|<\varepsilon_0$, $0<\delta<\delta_0$, and $w\in H\cap N_{\delta,0,0}$,
\begin{equation}\label{eq:four-coercivity}
\tfrac12\|w\|_H^2+\upsilon\delta^{-2}\|w\|_2^2-BT_\delta(w) \ge c_{0}\bigl(\tfrac12\|w\|_H^2+\upsilon\delta^{-2}\|w\|_2^2\bigr).
\end{equation}
Recall the notations $\mathcal I_\delta^{\mathrm n}(\upsilon)$ and $\gamma_{\delta,\upsilon}$ from Lemma~\ref{lem:gaussian-cost}, we have 
\begin{equation}\label{eq:four-determinant}
\mathcal I_\delta^{\mathrm n}(\upsilon)
\le C\delta^{-4}e^{-\sqrt{2\upsilon}/\delta}, \qquad \int e^{BT_\delta(w)}\,d\gamma_{\delta,\upsilon}(w)
\le C,
\end{equation}
uniformly for these parameters.
\end{lemma}
The coercivity and determinant estimates are proved in Appendix~\ref{app:critical-analyticity}, Subsection~\ref{app:tube-spectral}.

\medskip

Before ending this subsection, we present a uniform enhanced off-soliton estimate following the ideas in \cite[(6.2.3)]{OST} and \cite[Lemma~9]{HN}.

\begin{proposition}
\label{prop:inputs}
Fix $m>0$, $\varepsilon>0$, and a sufficiently small $d_*>0$. There exist $\eta,\sigma,C>0$ such that
\begin{equation}\label{off-uniformmoment}
\sup_{m\le m'\le m+\eta} \int_{\{M\le m',\ \dist_{L^2}(u,\Sg_{m'}(d_*))\ge\varepsilon\}} e^{(\beta_{\mathrm c}(m)+\sigma)\V(u)/6}\,d\mu(u)
\le C.
\end{equation}
In particular, for the fixed tube $\mathcal U$ around $m_0$ from Lemma~\ref{lem:E-tube}, there are an open interval $I$ about $m_0$ and $\beta_+>\beta_0:=\mc^2/m_0^2$ such that
\begin{equation}\label{eq:off-margin}
\int_{\mathcal U^c\cap\{M\in I\}} e^{\beta_+\V(u)/6}\,d\mu(u)<\infty.
\end{equation}
\end{proposition}

The proof is detailed in Appendix~\ref{app:critical-analyticity}, Subsection \ref{app:enhanced-integrability}.

\subsection{The joint Gaussian integral estimate}\label{sec:joint} In this subsection, we provide a joint estimate for the complexified normal Gaussian integral, which appears as real in Lemma \ref{lem:exact-tube}.

We work first in the frame $x=\theta=0$ as before. For $w\in N_\delta$, let $D=m-M(a\bar q_\delta+w)\in[0,d]$ be the total mass deficit. For $z$ in a fixed complex disk about $m_0$, set
\begin{equation}\label{eq:massidentity}
a=\sqrt{(z-D-\|w\|_2^2)/\mc},\qquad t=1-(D+\|w\|_2^2)/z,\qquad \beta_{\mathrm c}(z)=\mc^2/z^2.
\end{equation}
Choose the square root to be holomorphic near the positive real axis, with $d+r^2<m_0/4$ and a sufficiently small disk. Then
\begin{equation*}
M_\C(a\bar q_\delta+w)=z-D,\qquad \beta_{\mathrm c}(z)a^4=t^2
\end{equation*}
and the complex version of the Gaussian exponent in Lemma \ref{lem:exact-tube} is
\begin{equation}\label{eq:Phi}
\Phi(z,D,w)=\frac{\beta_{\mathrm c}(z)}6 \V_\C(a\bar q_\delta+w) -\frac{a^2}{2}\|\bar q_\delta\|_H^2 -a\ip{\mathsf A\bar q_\delta}{w_1}.
\end{equation}
Then the mass orthogonality $\ip{\bar q_\delta}{w_1}=0$ gives the expansion
\begin{equation} \label{eq:deficit-identity}
\begin{aligned}
\Phi={}&-\frac{D+\|w\|_2^2}{\delta^2}+\frac1{\delta^2}\left[ \frac{3(D+\|w\|_2^2)^2}{2z} -\frac{(D+\|w\|_2^2)^3}{2z^2}\right]\\
&-\frac{z-(D+\|w\|_2^2)}{2} +a(t^2-1)\ip{\bar q_\delta^5}{w_1} +t^2T_\delta(w)+\mathscr R_{\ge3}+\mathcal E_\delta,
\end{aligned}
\end{equation}
where
\begin{align*}
\mathscr R_{\ge3}=&\beta_{\mathrm c}(z)\int\bigl\{ a^3\bar q_\delta^3(\tfrac{10}3w_1^3+2w_1w_2^2) +a^2\bar q_\delta^2(\tfrac52w_1^4+3w_1^2w_2^2+\tfrac12w_2^4)\\ &+a\bar q_\delta(w_1^5+2w_1^3w_2^2+w_1w_2^4) +\tfrac16(w_1^2+w_2^2)^3\bigr\},\\
\mathcal E_\delta={}& \tfrac16\beta_{\mathrm c}(z)a^6 (\|\bar q_\delta\|_6^6-3\mc\delta^{-2}) -\tfrac12a^2(\|\bar q_\delta'\|_2^2-\mc\delta^{-2}) +a\ip{R_\delta}{w_1}.
\end{align*}
In particular $|\mathcal E_\delta|\le Ce^{-c/\delta}$ uniformly. For general $w\in N_{\delta,x,\theta}$, define
\begin{equation}\label{eq:frame-exponent}
\Phi_{\delta,x,\theta}(z,D,w)
=\Phi(z,D,\mathcal R_{x,\theta}^{-1}w),\qquad \mathcal J_D(z,D,\delta,x,\theta,w)
=\frac{\mathcal J_a((a,\delta,x,\theta),w)}{2\mc a}.
\end{equation}
Both factors are holomorphic in $z$ on the same disk. 

\begin{proposition}\label{thm:joint}
Fix $m_0>0$, $\zeta\ge0$, and $0<\varepsilon<\sqrt2$. There are $r,d,\delta_0,\varrho,b_1,c,C>0$ such that for $0<\delta<\delta_0$ and $0\le D\le d$,
\begin{equation}\label{eq:joint-sharp}
\int_{\|w\|_2<r}e^{b_1D/\delta^2+\zeta\|w\|_6^6}\sup_{|z-m_0|<\varrho}|e^{\Phi(z,D,w)}|\,d\mu_\delta^{\mathrm n}(w)
\le C\delta^{-4}e^{-(\sqrt2-\varepsilon)/\delta-cD/\delta^2}.
\end{equation}
Consequently, with $\mathcal K(z,D,\delta,x,\theta,w)=\mathcal J_D(z,D,\delta,x,\theta,w)e^{\Phi_{\delta,x,\theta}(z,D,w)}$,
\begin{equation}\label{eq:joint}
\int_0^d\int_{\|w\|_2<r}e^{b_1D/\delta^2+\zeta\|w\|_6^6}\sup_{|z-m_0|<\varrho}|\mathcal K(z,D,\delta,x,\theta,w)|\,d\mu_{\delta,x,\theta}^{\mathrm n}(w)\,dD
\le C\delta^{-8}e^{-(\sqrt2-\varepsilon)/\delta}.
\end{equation}
\end{proposition}
\begin{proof}

First note that $|e^{\Phi(z,D,w)}|\le e^{\Rea \Phi(z,D,w)}$. And we can choose $d,r$ and $\varrho$ small enough so that the amplitudes remain in the available range of \eqref{eq:tube-mass}. Then it suffices to estimate the real part of the expansion \eqref{eq:deficit-identity}. 

Throughout $z$ in the complex disk away from 0, we have $D+\|w\|_2^2\le d+r^2$ and $|t^2-1|\le C(D+\|w\|_2^2)$. Consequently, the quadratic and cubic mass deficit correction in \eqref{eq:deficit-identity} satisfies
\begin{equation*}
\left|\frac{1}{\delta^2}\left(\frac{3(D+\|w\|_2^2)^2}{2z}-\frac{(D+\|w\|_2^2)^3}{2z^2}\right)\right|
\le C(d+r^2)(D+\|w\|_2^2)\delta^{-2}.
\end{equation*}
Similarly, using $\|\bar q_\delta^5\|_2\le C\delta^{-2}$ and $\|w_1\|_2\le r$, we obtain
\begin{equation*}
|a(t^2-1)\langle\bar q_\delta^5,w_1\rangle|\le Cr(D+\|w\|_2^2)\delta^{-2}.
\end{equation*}
Choose a small $\eta>0$, such that $\upsilon=1-\eta$ satisfies $\sqrt{2\upsilon}>\sqrt2-\varepsilon$. Then choose $r,d$ sufficiently small so that
\begin{equation*}
C(d+r^2+r)\le\eta,\qquad|t^2|\le 1+\frac{\eta}{2}.
\end{equation*}
The two singular error terms estimated above are then bounded in sum by $\eta(D+\|w\|_2^2)\delta^{-2}$. Moreover, since $T_\delta(w)\ge0$,
\begin{equation*}
\operatorname{Re}(t^2T_\delta(w))\le |t^2|T_\delta(w) \le (1+\eta/2)T_\delta(w).
\end{equation*}

For the higher order remainder, all coefficients in $\mathscr R_{\ge3}$ are uniformly bounded on the complex disk. Its terms of degree $j=3,4,5$ in $w$ have the form $\bar q_\delta^{6-j}|w|^j$, while the remaining term is bounded by $C\|w\|_6^6$. Since
\begin{equation*}
\bar q_\delta^{6-j}|w|^j = (\bar q_\delta^4|w|^2)^{\frac{6-j}{4}} (|w|^6)^{\frac{j-2}{4}},
\end{equation*}
Young's inequality, together with $T_\delta(w)\ge\frac12\int_{\mathbb T}\bar q_\delta^4|w|^2$, gives
\begin{equation*}
|\mathscr R_{\ge3}|\le \frac{\eta}{2}T_\delta(w)+C_\eta\|w\|_6^6.
\end{equation*}

The remaining terms in \eqref{eq:deficit-identity} are uniformly bounded, since $z$ and $D+\|w\|_2^2$ are bounded and $|\mathcal E_\delta|\le Ce^{-c/\delta}$. Collecting these estimates, we obtain, pointwise throughout the complex disk,
\begin{equation}\label{eq:deficit-majorant}
\Rea\Phi\le C-\upsilon\delta^{-2}(D+\|w\|_2^2)+(1+\eta)T_\delta(w)+C_\eta\|w\|_6^6.
\end{equation}

Choose $p>1$ close to 1 so that $(\upsilon,p(1+\eta))$ lies in the range of Lemma~\ref{lem:four-coercivity}. Set $p'=p/(p-1)$, $b_1=\upsilon/2$, and recall the notation \eqref{eq:normal-law}, \eqref{eq:deficit-majorant} gives
\begin{equation*}
\begin{aligned}
&\int_{\|w\|_2<r}e^{b_1D/\delta^2+\zeta\|w\|_6^6}\sup_{|z-m_0|<\varrho}|e^{\Phi(z,D,w)}|\,d\mu_\delta^n(w)\\
\le& \ Ce^{-(\upsilon-b_1)D/\delta^2}\mathcal I_\delta^{\mathrm n}(\upsilon)\int_{\|w\|_2<r}e^{(1+\eta)T_\delta(w)+(C_\eta+\zeta)\|w\|_6^6}\,d\gamma_{\delta,\upsilon}(w)\\
\le & \ Ce^{-(\upsilon-b_1)D/\delta^2}\mathcal I_\delta^{\mathrm n}(\upsilon)\left(\int_{\|w\|_2<r}e^{p(1+\eta)T_\delta(w)}\,d\gamma_{\delta,\upsilon}(w)\right)^{1/p}\\
&\times\left(\int_{\|w\|_2<r}e^{p'(C_\eta+\zeta)\|w\|_6^6}\,d\gamma_{\delta,\upsilon}(w)\right)^{1/p'}.
\end{aligned}
\end{equation*}
The first factor is uniformly bounded by Lemma~\ref{lem:four-coercivity}. Moreover, the covariance of $\gamma_{\delta,\upsilon}$ satisfies $\mathsf C_{\gamma_{\delta,\upsilon}}\le \mathsf A^{-1}$ by Lemma~\ref{lem:gaussian-cost}. Hence, decreasing $r$ if necessary, Lemma~\ref{lem:E-smallmass} with $\lambda_0=p'(C_\eta+\zeta)$ uniformly bounds the second factor. More precisely, by \eqref{eq:four-determinant},
\begin{equation*}
\int_{\|w\|_2<r}e^{b_1D/\delta^2+\zeta\|w\|_6^6}\sup_{|z-m_0|<\varrho}|e^{\Phi(z,D,w)}|\,d\mu_\delta^n(w)
\le C\delta^{-4}e^{-(\sqrt{2}-\varepsilon)/\delta-cD/\delta^2},
\end{equation*}
where $c=\upsilon-b_1=\upsilon/2$. This proves \eqref{eq:joint-sharp}. Moreover, the invariance under $\mathcal R_{x,\theta}$ gives the same estimate in every frame. 

Multiplication by $|\mathcal J_D|\le C\delta^{-11/2}\le C\delta^{-6}$ and integration of $e^{-cD/\delta^2}$ over $D$ prove \eqref{eq:joint}. More explicitly, we can calculate that $\int_0^d e^{-cD/\delta^2}\,dD =\frac{\delta^2}{c}(1-e^{-cd/\delta^2})\le C\delta^2$.
\end{proof}

\begin{corollary}\label{cor:restrictions}
Consider real $m$ in the small neighborhood of $m_0$ on $\mathbb{R}$. For every nonnegative Borel weight $F$, the exact integral on the mass layer is
\begin{equation}\label{real-change-formula}
\begin{aligned}
&\int_{\mathcal U\cap\{m-d<M<m\}} F(u)e^{\beta_{\mathrm c}(m)\V(u)/6}\,d\mu(u)\\
=&\int_0^{\delta_0}\int_\T\int_0^{2\pi}\int_0^d \int_{\|w\|_2<r}F(a\mathcal R_{x,\theta}\bar q_\delta+w) \mathcal K(m,D,\delta,x,\theta,w)\,d\mu_{\delta,x,\theta}^{\mathrm n}(w)\,dD\,d\theta\,dx\,d\delta .
\end{aligned}
\end{equation}
Moreover, for $d_0,s_0\ge0$ and each $0<\delta<\delta_0$, the real tube integral restricted by $D\ge d_0$ and $\|w\|_6^6\ge s_0$ satisfies
\begin{equation}\label{eq:restrictions}
\int_\T\int_0^{2\pi}\int_{d_0}^{d}\int_{\substack{\|w\|_2<r \\ \|w\|_6^6\ge s_0}}\mathcal K(m,D,\delta,x,\theta,w)\,d\mu_{\delta,x,\theta}^{\mathrm n}(w)\,dD\,d\theta\,dx
\leq C\delta^{-8}e^{-\frac{\sqrt2-\varepsilon}{\delta}-\frac{b_1d_0}{\delta^2}-\zeta s_0}.
\end{equation}
The left hand side is understood to be zero when $d_0>d$. 
\end{corollary}
\begin{proof}
\eqref{real-change-formula} can be inferred from Lemma \ref{lem:exact-tube}. As for \eqref{eq:restrictions}, the identity also follows from Lemma~\ref{lem:exact-tube} and $da=-dD/(2\mc a)$. Just note that on the restricted domain $D\ge d_0$ and $\|w\|_6^6\ge s_0$,
\begin{equation*}
\mathcal K(m,D,\delta,x,\theta,w)
\le e^{-b_1d_0/\delta^2-\zeta s_0} e^{b_1D/\delta^2+\zeta\|w\|_6^6}|\mathcal K(m,D,\delta,x,\theta,w)|.
\end{equation*}
Enlarging the domain of integration to $0\le D\le d$ and $\|w\|_2<r$, then applying \eqref{eq:joint} at $z=m$, proves \eqref{eq:restrictions}.
\end{proof}

\subsection{Other tools for analyticity}\label{Gaussian-size-biasing}

Recall the Gaussian field $X$ from \eqref{eq:gaussian}, and write
\begin{equation*}
\lambda_n
=\frac{2}{1+4\pi^2n^2},\quad g_n
=\frac{\xi_n+i\zeta_n}{\sqrt{2}},\quad X(x)
=\sum_{n\in\mathbb Z}\sqrt{\lambda_n}\,g_n e^{2\pi inx}, \quad M(X)
=\sum_{n\in\mathbb Z}\lambda_n|g_n|^2.
\end{equation*}
For a finitely supported multi-index $\alpha=(\alpha_n)_{n\in\mathbb Z}\in\mathbb N_0^{\mathbb Z}$, set
\begin{equation*}
|\alpha|=\sum_n\alpha_n,\quad \alpha!=\prod_n\alpha_n!,\quad g^\alpha=\prod_n g_n^{\alpha_n}.
\end{equation*}

For $\ell\ge1$ and each finite $D\subset\mathbb Z$, let $h_{\ell,\alpha}\in L^2(\mathbb T^\ell)$ be the coefficients determined by
\begin{equation*}
\prod_{j=1}^{\ell} \left( \sum_{n\in D}\sqrt{\lambda_n}\,z_n e^{2\pi inx_j} \right)^3
= \sum_{\substack{|\alpha|=3\ell\\ \operatorname{supp}\alpha\subset D}} z^\alpha h_{\ell,\alpha}(x_1,\ldots,x_\ell),
\end{equation*}
where $z_n$ are formal variables. Note that the coefficients do not depend on $D$ once $\operatorname{supp}\alpha\subset D$. Then denote
\begin{equation*}
w_{\ell,\alpha} := \alpha!\, \|h_{\ell,\alpha}\|_{L^2(\mathbb T^\ell)}^2 \ge0.
\end{equation*}
Let $E_{n,j}$ be independent exponential random variables with rate 1, independent of $X$, and define
\begin{equation*}
T_\alpha=\sum_{n\in\mathbb Z}\lambda_n\sum_{j=1}^{\alpha_n}E_{n,j}.
\end{equation*}
We can show the following results

\begin{lemma}[Gaussian mass shift]
\label{lem:mass-shift}
For every integer $\ell\ge1$ and every nonnegative Borel function $\Phi:[0,\infty)\to[0,\infty]$,
\begin{equation*}
\mathbb E\bigl[\V(X)^\ell\Phi(M(X))\bigr] = \sum_{|\alpha|=3\ell} w_{\ell,\alpha}\, \mathbb E\bigl[\Phi(M(X)+T_\alpha)\bigr].
\end{equation*}
Both sides are understood as extended nonnegative quantities.
\end{lemma}

\begin{proof}
First let $ X_D=\sum_{n\in D}\sqrt{\lambda_n}g_ne^{2\pi inx}$ for a finite set $D\subset\mathbb Z$. Since $\Phi(M(X))$ is invariant under the independent uniform phases of the $g_n$, the coefficient expansion above gives
\begin{align*}
\mathbb E\bigl[\V(X_D)^\ell\Phi(M(X))\bigr] &=\int_{\mathbb T^\ell}\mathbb E\left[\left|\prod_{j=1}^\ell X_D(x_j)^3\right|^2\Phi(M(X))\right]dx_1\cdots dx_\ell\\
&=\int_{\mathbb T^\ell}\mathbb E\left[\left|\sum_{\substack{|\alpha|=3\ell\\ \operatorname{supp}\alpha\subset D}}g^\alpha h_{\ell,\alpha}(x_1,\ldots,x_\ell)\right|^2\Phi(M(X))\right]dx_1\cdots dx_\ell\\
&=\sum_{\substack{|\alpha|=3\ell\\ \operatorname{supp}\alpha\subset D}}\|h_{\ell,\alpha}\|_{L^2(\mathbb T^\ell)}^2\mathbb E\left[\prod_n|g_n|^{2\alpha_n}\Phi(M(X))\right]\\
&=\sum_{\substack{|\alpha|=3\ell\\ \operatorname{supp}\alpha\subset D}}w_{\ell,\alpha}\,\mathbb E\bigl[\Phi(M(X)+T_\alpha)\bigr].
\end{align*}
For the last equality, use $|g_n|^2\sim\mathrm{Exp}(1)$ and the classical form of size-biased law. In fact, for a nonnegative random variable $Y$ with $0<\mathbb E[Y^k]<\infty$, its $k$th size-biased version $Y^{(k)}$ is defined by
\begin{equation*}
\mathbb P(Y^{(k)}\in ds)= \frac{s^k}{\mathbb E[Y^k]}\,\mathbb P(Y\in ds),
\end{equation*}
or, equivalently,
\begin{equation*}
\mathbb E[Y^k f(Y)]=\mathbb E[Y^k]\,\mathbb E[f(Y^{(k)})]
\end{equation*}
for every nonnegative Borel function $f$. Thus, the identity simply expresses an expectation under the original distribution, weighted by $Y^k$, as an ordinary expectation under the size-biased distribution.

For a rate-one exponential variable $Y$, this change of measure has an especially useful form. Indeed, since $\mathbb E[Y^k]=k!$,
\begin{equation*}
\mathbb P(Y^{(k)}\in ds)=\frac{s^k e^{-s}}{k!}\,ds,
\end{equation*}
which is the $\mathrm{Gamma}(k+1,1)$ distribution. By the additivity of independent Gamma variables,
\begin{equation*}
Y^{(k)}\overset{d}{=}Y+E_1+\cdots+E_k,
\end{equation*}
where $E_1,\ldots,E_k$ are independent rate-one exponentials independent of $Y$. Consequently,
\begin{equation*}
\mathbb E[Y^k f(Y)]=k!\,\mathbb E\left[f\left(Y+\sum_{j=1}^k E_j\right) \right].
\end{equation*}
Since $|g_n|^2\sim\mathrm{Exp}(1)$ independently, we may apply this identity to each Fourier mode. For every finitely supported multi-index $\alpha$,
\begin{equation*}
\begin{aligned}
\mathbb E\left[\prod_n |g_n|^{2\alpha_n}\Phi(M(X))\right] &=\alpha!\,\mathbb E\left[\Phi\left(\sum_n\lambda_n\left(|g_n|^2+\sum_{j=1}^{\alpha_n}E_{n,j}\right)\right)\right]\\
&=\alpha!\,\mathbb E\bigl[\Phi(M(X)+T_\alpha)\bigr].
\end{aligned}
\end{equation*}
Here the additional exponential variables are independent of the original Gaussian field. 

\medskip

For bounded $\Phi$, Gaussian moment bounds and Fourier convergence in $L^{6\ell}$ give
\begin{equation*}
\V(X_D)^\ell\longrightarrow \V(X)^\ell \quad\text{in }L^1(\mu).
\end{equation*}
The nonnegative terms on the right increase over nested finite sets $D\uparrow\mathbb Z$, giving the claim by monotone convergence. Finally, approximate any nonnegative Borel $\Phi$ by $\Phi\wedge K$ and let $K\uparrow\infty$.
\end{proof}

Size-biasing originates in classical problems of biased sampling, including length-biased sampling and the inspection paradox; related early work appears in Wicksell~\cite{Wicksell1925}. For a systematic account, see \cite{ArratiaGoldsteinKochman2019}. The representation of size-biasing through independent increments is discussed in \cite{ArratiaGoldstein2010}.

\medskip

Before ending this section, we record a parameter integral lemma in a form that covers both one and several complex variables.

\begin{lemma}[{\cite[\S~5.5]{Copson1935}, \cite[Theorem~I.1.3]{Range1986}}]
\label{lem:parameter-integral}
Let $\Omega\subset\mathbb C^n$ be open, $n\ge1$, and let $(S,\Sigma,\nu)$ be a $\sigma$-finite measure space. Suppose that 

\begin{itemize}
    \item $f:\Omega\times S\to\mathbb C$ is jointly measurable and that, for $\nu$-almost every $\omega\in S$, the map $z\mapsto f(z,\omega)$ is holomorphic on $\Omega$.
    \item For every compact set $K\Subset\Omega$, there exists $g_K\in L^1(S,\nu)$ such that
\begin{equation*}
|f(z,\omega)|\le g_K(\omega), \qquad z\in K,
\end{equation*}
for $\nu$-almost every $\omega\in S$.
\end{itemize} 
Then
\begin{equation*}
F(z):=\int_S f(z,\omega)\,d\nu(\omega)
\end{equation*}
is well-defined and holomorphic on $\Omega$.
\end{lemma}

\section{The sharp lower bound on a thin potential window}\label{sec:lower}

In this section, we prove the sharp lower bound in \eqref{tail-two-sided} at $\beta = \beta_{\mathrm c}(m)$. In fact, we derive the bound on a shin potential window with $\V \sim R$. Fix $m>0$ and we work with the tube charts centered at this mass. The fluctuation $w\in N_{\delta,x,\theta}$ satisfy the following bounds.

\begin{lemma}\label{lem:sharp-gaussian}
Under $\gamma_{\delta,1}$, the squared mass $\|w\|_2^2$ satisfies
\begin{equation}\label{eq:mass-moments}
\E\|w\|_2^2=\frac{\delta}{\sqrt2}+O(\delta^2),\qquad \operatorname{Var}(\|w\|_2^2)=O(\delta^3).
\end{equation}
Moreover
\begin{equation*}
\operatorname{Var}\bigl(\delta\ip{\bar q_\delta^5}{w_1}\bigr)
\le C, \qquad \E\int\bar q_\delta^4|w|^2
\le C,\qquad \E\|w\|_6^6
\le C\delta^3.
\end{equation*}
For every fixed $0<\vartheta<1/4$, the event
\begin{equation}\label{eq:window-event}
 \begin{split}
 B_\delta=\left\{ w\in N_{\delta}: \left|\|w\|_2^2-\frac{\delta}{\sqrt2}\right|\le\delta^{5/4}, 
 |\delta\ip{\bar q_\delta^5}{w_1}|\le\delta^\vartheta,\int\bar q_\delta^4|w|^2\le\delta^{-1+\vartheta},
 \|w\|_6^6\le\delta^{-1+\vartheta}\right\}
 \end{split}
\end{equation}
has $\gamma_{\delta,1}(B_\delta)\ge c\delta^\vartheta$ for all sufficiently small $\delta$. Moreover, for every fixed $r>0$, $B_\delta\subset\{\|w\|_2<r\}$ once $\delta$ is small enough.
\end{lemma}
\begin{proof}
We define the unrestricted quadratic tilt
\begin{equation*}
d\tilde{\gamma}_{\delta} = \frac{1}{\mathcal I_\delta(1)} e^{-\delta^{-2}\|u\|^2_2}d\mu(u),
\end{equation*}
which has covariance $\mathsf C_\delta=(\mathsf A+2\delta^{-2})^{-1}$ on each real component. Then $\gamma_{\delta,1}$ is this Gaussian law conditioned on $L_{\delta,0,0}w=0$, and its real covariance is therefore
\begin{equation*}
\Gamma_\delta
=\mathsf C_\delta -\mathsf C_\delta L_{\delta,0,0}^* (L_{\delta,0,0}\mathsf C_\delta L_{\delta,0,0}^*)^{-1} L_{\delta,0,0}\mathsf C_\delta.
\end{equation*}
The subtracted term is nonnegative and has rank at most four. As $\|\mathsf C_\delta\|=(1+2\delta^{-2})^{-1}\le\delta^2/2$, we have
\begin{equation*}
0
\le\Gamma_\delta
\le\mathsf C_\delta,\qquad \operatorname{rank}(\mathsf C_\delta-\Gamma_\delta)
\le4,\qquad 0
\le\operatorname{tr}(\mathsf C_\delta-\Gamma_\delta)
\le4\|\mathsf C_\delta\|
\le2\delta^2.
\end{equation*}
On the other hand, Fourier summation gives
\begin{equation*}
\operatorname{tr}\mathsf C_\delta
=2\sum_{n\in\Z}\frac1{1+2\delta^{-2}+4\pi^2n^2}
=\frac{\coth(\sqrt{1+2\delta^{-2}}/2)} {\sqrt{1+2\delta^{-2}}}
=\frac{\delta}{\sqrt2}+O(\delta^3).
\end{equation*}
Consequently
\begin{equation*}
\E\|w\|_2^2=\operatorname{tr}\Gamma_\delta=\frac{\delta}{\sqrt2}+O(\delta^2).
\end{equation*}

For a centered real Gaussian variable in a Hilbert space, $\operatorname{Var}(\|w\|_2^2)=2\operatorname{tr}(\Gamma_\delta^2)$. Thus
\begin{equation*}
\operatorname{Var}(\|w\|_2^2)
\le2\operatorname{tr}(\mathsf C_\delta^2)
=4\sum_{n\in\Z}\frac1{(1+2\delta^{-2}+4\pi^2n^2)^2}
\le C\int_0^\infty\frac{dx}{(\delta^{-2}+x^2)^2}
\le C\delta^3.
\end{equation*}

The linear term $\ip{\bar q_\delta^5}{w_1}$ is centered Gaussian, and $\|\bar q_\delta^5\|_2^2\le C\delta^{-4}$ by scaling. Hence
\begin{equation}\label{linear-covariance}
\operatorname{Var}\bigl(\delta\ip{\bar q_\delta^5}{w_1}\bigr)
= \delta^2\ip{\Gamma_{\delta}\bar q_\delta^5}{\bar q_\delta^5}
\le\delta^2\|\mathsf C_\delta\|\|\bar q_\delta^5\|_2^2
\le C\delta^2\cdot\delta^2\cdot\delta^{-4}
\le C.
\end{equation}
Moreover, the trace of the matrix-valued covariance kernel $\mathsf C_\delta(x,x)$ on the space of two real components is
\begin{equation*}
\operatorname{tr}\mathsf C_\delta(x,x) = 2\sum_{n\in\Z}\frac1{1+2\delta^{-2}+4\pi^2n^2} \le C\delta.
\end{equation*}
As $\Gamma_\delta\le\mathsf C_\delta$, this yields 
\begin{equation*}
\E|w(x)|^2 = \operatorname{Var}(\Rea w(x))+ \operatorname{Var}(\Ima w(x))= \operatorname{tr} \Gamma_{\delta}(x,x) \le C\delta
\end{equation*}
uniformly in $x$. Therefore, using $\int\bar q_\delta^4\le C\delta^{-1}$ and hypercontractivity,
\begin{equation*}
\begin{aligned}
\E\int\bar q_\delta^4|w|^2 &=\int\bar q_\delta^4(x)\E|w(x)|^2\,dx \le C\delta\cdot\delta^{-1}\le C,\\
\E\|w\|_6^6 &=\int\E|w(x)|^6\,dx \le C\int(\E|w(x)|^2)^3\,dx \le C\delta^3.
\end{aligned}
\end{equation*}

We now estimate the probability of \eqref{eq:window-event}. Since $\delta\ip{\bar q_\delta^5}{w_1}$ is centered Gaussian with variance at most $C$ by \eqref{linear-covariance}, the standard gaussian density gives, when this variance is positive,
\begin{equation*}
\gamma_{\delta,1}\bigl( |\delta\ip{\bar q_\delta^5}{w_1}|\le\delta^\vartheta \bigr)
\ge\frac2{\sqrt{2\pi}} \int_0^{\delta^\vartheta/\sqrt C}e^{-t^2/2}\,dt
\ge c\delta^\vartheta.
\end{equation*}
If $\delta\ip{\bar q_\delta^5}{w_1}$ is degenerate, the probability is 1, so the same lower bound holds. Since $|\E\|w\|_2^2-\delta/\sqrt2|\le C\delta^2 \le\frac12\delta^{5/4}$ for small $\delta$, Chebyshev's inequality gives
\begin{equation*}
\gamma_{\delta,1}\left( \left|\|w\|_2^2-\frac{\delta}{\sqrt2}\right|> \delta^{5/4}\right)
\le \gamma_{\delta,1}\left( \left|\|w\|_2^2-\E\|w\|_2^2\right|> \tfrac12\delta^{5/4}\right)
\le\frac{4\operatorname{Var}(\|w\|_2^2)}{\delta^{5/2}}
\le C\delta^{1/2}.
\end{equation*}
Markov's inequality and the preceding moment bounds give
\begin{equation*}
\begin{aligned}
\gamma_{\delta,1}\left( \int\bar q_\delta^4|w|^2>\delta^{-1+\vartheta}\right) &\le\delta^{1-\vartheta}\E\int\bar q_\delta^4|w|^2 \le C\delta^{1-\vartheta},\\
\gamma_{\delta,1}\left(\|w\|_6^6>\delta^{-1+\vartheta}\right) &\le\delta^{1-\vartheta}\E\|w\|_6^6 \le C\delta^{4-\vartheta}.
\end{aligned}
\end{equation*}
Subtracting these three failure probabilities from the first small ball probability yields
\begin{equation*}
\gamma_{\delta,1}(B_\delta)
\ge c\delta^\vartheta -C\bigl(\delta^{1/2}+\delta^{1-\vartheta} +\delta^{4-\vartheta}\bigr)
=\delta^\vartheta\bigl[c -C\bigl(\delta^{1/2-\vartheta} +\delta^{1-2\vartheta}+\delta^{4-2\vartheta}\bigr)\bigr]
\ge\tfrac c2\delta^\vartheta,
\end{equation*}
where the last inequality holds for sufficiently small $\delta$ because $0<\vartheta<1/4$. Finally, on $B_\delta$,
\begin{equation*}
\|w\|_2^2\le\frac{\delta}{\sqrt2}+\delta^{5/4},
\end{equation*}
so $\|w\|_2=O(\delta^{1/2})<r$ for any fixed $r>0$ once $\delta$ is sufficiently small.
\end{proof}

Now we are ready to prove the sharp lower bound on a shin potential window. 

\begin{proposition}\label{prop:thin-window}
For every fixed $m>0$ and $0<\vartheta<1/4$, there are $\Lambda_{\mathrm{w}},C,R_0>0$ such that for $R\ge R_0$,
\begin{equation}\label{eq:thin-window}
\int_{\{M\le m,\ R<\V<R+\Lambda_{\mathrm{w}}R^{(1-\vartheta)/2}\}} e^{\beta_{\mathrm c}(m)\V/6}\,d\mu
\ge R^{-C} \exp\left(-\sqrt{\frac23}\frac{\mc}{m^{3/2}}\sqrt R -o_m(\sqrt R)\right).
\end{equation}
\end{proposition}
\begin{proof}
Fix $0<\vartheta<1/4$. We first specify the set whose weighted measure will give the lower bound. For small $\delta$, let
\begin{equation*}
f_\delta=\sqrt{\frac{m-\delta/\sqrt2}{\mc}}\,\bar q_\delta.
\end{equation*}
Then a direct calculation shows explicitly,
\begin{equation}\label{Vf-derivative-bound}
\begin{aligned}
\V(f_\delta) &=\frac{3}{\mc^2}\left(m-\frac{\delta}{\sqrt2}\right)^3 \delta^{-2}+O_m(e^{-c/\delta}) =\frac{3m^3}{\mc^2}\delta^{-2}+O_m(\delta^{-1}),\\
\frac{d}{d\delta}\V(f_\delta) &=\frac{3}{\mc^2}\left[-\frac{3}{\sqrt2} \left(m-\frac{\delta}{\sqrt2}\right)^2\delta^{-2} -2\left(m-\frac{\delta}{\sqrt2}\right)^3\delta^{-3}\right] +O_m(e^{-c/\delta})\\
&=-\frac{6m^3}{\mc^2}\delta^{-3}+O_m(\delta^{-2}),
\end{aligned}
\end{equation}
where the second formula is justified by the profile identities \eqref{eq:E-profile} together with the scale-derivative estimate \eqref{profile-scale-derivative}. Consequently $\V(f_\delta)$ is strictly decreasing for sufficiently small $\delta$. 

Choose a sufficiently large fixed $H>0$, and for large $R$, let $\delta_R$ be the unique small solution of
\begin{equation*}
\V(f_{\delta_R})=R+H R^{(1-\vartheta)/2}.
\end{equation*}
Then
\begin{equation}\label{sharp-window-delta}
\delta_R^{-1}= \sqrt{\frac{\mc^2R}{3m^3}}\,(1+o_m(1)), \qquad \delta_R\sim_m R^{-1/2}.
\end{equation}
For a fixed small $c_*>0$, define
\begin{equation*}
I_R=[\delta_R,\,\delta_R+c_*\delta_R^{2+\vartheta}].
\end{equation*}
Using the event $B_\delta$ from Lemma~\ref{lem:sharp-gaussian}, we now define the subset of the function space
\begin{equation}\label{sharp-window-set}
\begin{aligned}
\mathcal E_R=\biggl\{\mathcal R_{x,\theta} (a\bar q_\delta+w):\;&\delta\in I_R,\quad x\in\T, \quad 0\le\theta<2\pi,\\ &0<D<\delta^2,\quad w\in B_\delta,\quad a=\sqrt{\frac{m-D-\|w\|_2^2}{\mc}}\biggr\}.
\end{aligned}
\end{equation}

For all sufficiently large $R$ this is a subset of the soliton tube charts. Indeed, on $B_\delta$,
\begin{equation*}
\|w\|_2^2\le\frac{\delta}{\sqrt2}+\delta^{5/4}, \qquad m-D-\|w\|_2^2=m-O(\delta)>0,
\end{equation*}
so the amplitude lies in a fixed compact positive interval and $\|w\|_2<r$. The rotated remainder $\mathcal R_{x,\theta}w$ belongs to $N_{\delta,x,\theta}$. And by the exact normal mass identity \eqref{eq:tube-mass}, every $u\in\mathcal E_R$ satisfies
\begin{equation}
M(u)=a^2\mc+\|w\|_2^2=m-D<m.
\end{equation}

We next prove that $\mathcal E_R$ lies in the desired potential window. On $B_\delta$ and $0<D<\delta^2$, together with $\|\bar q_\delta\|_6^6\le C\delta^{-2}$, gives
\begin{equation*}
\begin{aligned}
|\V(a\bar q_\delta)-\V(f_\delta)| &= \frac{\|\bar q_\delta\|_6^6}{m_{\rm c}^3}\left( (m-D-\|w\|_2^2)^3-\left(m-\frac{\delta}{\sqrt{2}}\right)^3\right)\\
&\le C_m\delta^{-2}\left( D+\left|\|w\|_2^2-\frac{\delta}{\sqrt2}\right|\right)\le C_m\delta^{-2}(\delta^2+\delta^{5/4}) \le C_m\delta^{-3/4}.
\end{aligned}
\end{equation*}
On the other hand, expanding the sixth power, with $a$ uniformly bounded, yields
\begin{equation*}
|\V(a\bar q_\delta+w)-\V(a\bar q_\delta)| \le C_m\biggl(|\ip{\bar q_\delta^5}{w_1}| +\int\bar q_\delta^4|w|^2 +\sum_{j=3}^5\int\bar q_\delta^{6-j}|w|^j +\|w\|_6^6\biggr).
\end{equation*}
Here the first two terms are bounded by $\delta^{-1+\vartheta}$ on $B_\delta$, as is $\|w\|_6^6$. For $j=3,4,5$, H\"older's inequality gives
\begin{equation*}
\int\bar q_\delta^{6-j}|w|^j \le\left(\int\bar q_\delta^4|w|^2\right)^{(6-j)/4} \left(\int|w|^6\right)^{(j-2)/4} \le\bigl(\delta^{-1+\vartheta}\bigr)^{(6-j)/4} \bigl(\delta^{-1+\vartheta}\bigr)^{(j-2)/4} =\delta^{-1+\vartheta}.
\end{equation*}
Since $\vartheta<1/4$, we have $\delta^{-3/4}\le\delta^{-1+\vartheta}$ for $0<\delta<1$. Thus
\begin{equation}\label{sharp-window-potential}
|\V(a\bar q_\delta+w)-\V(f_\delta)|
\le |\V(a\bar q_\delta+w)-\V(a\bar q_\delta)|+|\V(a\bar q_\delta)-\V(f_\delta)|
\le C_m\delta^{-1+\vartheta}.
\end{equation}

Uniformly for $\delta\in I_R$, the derivative bound \eqref{Vf-derivative-bound} and the mean value theorem imply
\begin{equation*}
|\V(f_\delta)-\V(f_{\delta_R})| \le C_m\delta_R^{-3}|\delta-\delta_R|\le C_mc_*\delta_R^{-1+\vartheta} \le C_mc_*R^{(1-\vartheta)/2}.
\end{equation*}
Moreover, $\delta\sim_m\delta_R$ throughout $I_R$, so \eqref{sharp-window-potential} and $\V(f_{\delta_R})=R+HR^{(1-\vartheta)/2}$ give, for every $u\in\mathcal E_R$,
\begin{equation*}
R+\bigl(H-C_m(1+c_*)\bigr)R^{(1-\vartheta)/2} \le\V(u) \le R+\bigl(H+C_m(1+c_*)\bigr)R^{(1-\vartheta)/2}.
\end{equation*}
Taking $H>C_m(1+c_*)$ and then $\Lambda_{\mathrm{w}}>H+C_m(1+c_*)$, we obtain the inclusion
\begin{equation}\label{window-set-inclusion}
\mathcal E_R\subset \{M\le m,\ R<\V<R+\Lambda_{\mathrm{w}}R^{(1-\vartheta)/2}\}.
\end{equation}

\medskip

It remains to estimate the weighted measure of $\mathcal E_R$. For $w\in B_\delta$ and $0<D<\delta^2$, the convexity inequality
\begin{equation*}
\frac16\V(a\bar q_\delta+w) \ge\frac{a^6}{6}\|\bar q_\delta\|_6^6 +a^5\ip{\bar q_\delta^5}{w_1}
\end{equation*}
combined with the profile equation, the first normal condition, and \eqref{eq:deficit-identity} gives
\begin{equation*}
\begin{aligned}
\Phi(m,D,w)\ge{}&-\frac{D+\|w\|_2^2}{\delta^2} +\frac{(D+\|w\|_2^2)^2}{2m\delta^2} \left(3-\frac{D+\|w\|_2^2}{m}\right)\\
&-\frac{m-D-\|w\|_2^2}{2} +a(t^2-1)\ip{\bar q_\delta^5}{w_1} -Ce^{-c/\delta}.
\end{aligned}
\end{equation*}
Indeed, $0\le D+\|w\|_2^2\le C\delta$, hence the quadratic correction is nonnegative for small $\delta$. Also, using $t=1-(D+\|w\|_2^2)/m$ and the defining condition on $B_\delta$,
\begin{equation*}
\begin{aligned}
&|t^2-1|=\left|-\frac{2(D+\|w\|_2^2)}m+\frac{(D+\|w\|_2^2)^2}{m^2}\right|\le C_m\delta,\\
&|a(t^2-1)\ip{\bar q_\delta^5}{w_1}|\le C_m\delta\cdot\delta^{-1+\vartheta}\le C_m\delta^\vartheta.
\end{aligned}
\end{equation*}
Since $0<D<\delta^2$ and $0<a^2\mc<m$, this proves
\begin{equation}\label{sharp-window-exponent}
\Phi(m,D,w)\ge-\delta^{-2}\|w\|_2^2-C_m.
\end{equation}

By uniqueness of tube coordinates and the exact mass layer formula \eqref{real-change-formula}, rotation invariance yields
\begin{equation*}
\begin{aligned}
\int_{\mathcal E_R}e^{\beta_{\mathrm c}(m)\V(u)/6}\,d\mu(u)
&=\int_{I_R}\int_\T\int_0^{2\pi}\int_0^{\delta^2}\int_{B_\delta}\mathcal J_D(m,D,\delta,x,\theta,\mathcal R_{x,\theta}w)e^{\Phi(m,D,w)}\,d\mu_\delta^{\mathrm n}(w)\\
&\qquad dD\,d\theta\,dx\,d\delta.
\end{aligned}
\end{equation*}
The real Jacobian bound $\mathcal J_D\ge c\delta^{-11/2}$ and \eqref{sharp-window-exponent} imply
\begin{equation*}
\begin{aligned}
\int_{\mathcal E_R}e^{\beta_{\mathrm c}(m)\V/6}\,d\mu &\ge c\int_{I_R}\delta^{-11/2} \int_0^{\delta^2}\!dD \int_{B_\delta}e^{-\delta^{-2}\|w\|_2^2} \,d\mu_\delta^{\mathrm n}(w)\,d\delta\\
&=c\int_{I_R}\delta^{-7/2} \mathcal I_\delta^{\mathrm n}(1)\, \gamma_{\delta,1}(B_\delta)\,d\delta\\
&\ge c\int_{I_R}\delta^{-7/2+\vartheta} \mathcal I_\delta^{\mathrm n}(1)\,d\delta\ge c\int_{I_R}\delta^{-7/2+\vartheta} e^{-\sqrt2/\delta-C_m}\,d\delta,
\end{aligned}
\end{equation*}
where we used the exact tilt identity
\begin{equation*}
\int_{B_\delta}e^{-\delta^{-2}\|w\|_2^2} \,d\mu_\delta^{\mathrm n}(w) =\mathcal I_\delta^{\mathrm n}(1)\,\gamma_{\delta,1}(B_\delta),
\end{equation*}
Lemma~\ref{lem:sharp-gaussian}, and $\mathcal I_\delta^{\mathrm n}(1)\ge \mathcal I_\delta(1) \ge c e^{-\sqrt2/\delta}$ from Lemma~\ref{lem:gaussian-cost}. Finally, for $\delta\in I_R$,
\begin{equation*}
\left|\frac1\delta-\frac1{\delta_R}\right|
\le\frac{c_*\delta_R^{2+\vartheta}} {\delta_R^2}
\le c_*\delta_R^\vartheta, \qquad |I_R|
=c_*\delta_R^{2+\vartheta}.
\end{equation*}
Thus the last integral is bounded below by
\begin{equation*}
c\,\delta_R^{-7/2+\vartheta}|I_R| e^{-\sqrt2/\delta_R-C_m} =c\delta_R^{-3/2+2\vartheta} e^{-\sqrt2/\delta_R-C_m} \ge R^{-C}\exp\!\left( -\sqrt{\frac23}\frac{\mc}{m^{3/2}}\sqrt R -o_m(\sqrt R)\right),
\end{equation*}
where the last step follows from \eqref{sharp-window-delta}. Together with \eqref{window-set-inclusion}, this proves \eqref{eq:thin-window}.
\end{proof}

\section{Sharp tails and conditional soliton condensation}\label{sec:tails}

\subsection{The modulation scale and enhanced endpoint integrability}\label{sec:scale}

First, we define a global Borel scale coordinate to describe the condensation behavior of fields under large nonlinear potential. For fixed $m>0$, choose a tube $\mathcal U$ with coordinates. Fix a smaller soliton scale $d_m>0$. The unique scale coordinate from Lemma~\ref{lem:E-tube} defines the Borel function
\begin{equation}\label{eq:defscale}
 \widehat\delta_m(u)=
 \begin{cases}
   \delta(u),&u\in\mathcal U,\\
   \delta_0,&u\notin\mathcal U .
 \end{cases}
\end{equation}

It is locally smooth on the tube. The tube-neighborhood property permits $d_m$ and the normal radius to be chosen, so that any field $u$ sufficiently close to a profile $e^{i\theta}\bar q_{\delta,x}$ in $\Sg_m(d_m)$, belongs to $\mathcal U$. Moreover, Lemma~\ref{lem:profile-separation} implies that its modulation scale $\delta(u)$ is comparable to that profile's scale.

\medskip

On the other hand, Höfer and Nikov \cite[Proposition 6 and Section 5]{HN} established an integrability estimate for the focusing quintic Gibbs density at the critical mass: for every \(q>0\) and \(0<\alpha<1/2\), and for \(\alpha=1/2\) provided \(q>0\) is sufficiently small,
\begin{equation*}
\int_{\{M\leq m_{\rm c}\}} e^{\V/6+q\V^\alpha}\,d\mu<\infty.
\end{equation*}
This estimate was used to obtain the Orlicz integrability needed for almost sure Sobolev growth bounds under the critical NLS and gKdV Gibbs dynamics. Their argument builds on the original soliton-neighborhood decomposition developed by Oh, Sosoe, and Tolomeo \cite[Section 6]{OST}. 

Here we establish an enhanced locally uniform version along the entire critical mass–coupling curve \(\beta=\beta_{\mathrm c}(m)\), with \(m\) ranging over compact subsets of \((0,\infty)\). Moreover, our thin-window lower bound yields the complementary divergence for every stronger power \(\alpha>1/2\). These conclusions are useful for the derivation of sharp tails. We formulate them in the following lemma.

\begin{lemma}\label{lem:critical-exponential}
For every compact interval $I\Subset(0,\infty)$, there are $\tau_I>0$ and $C_I<\infty$ such that
\begin{equation}\label{eq:endpoint-orlicz}
\sup_{m\in I}\int_{\{M\le m\}} e^{\beta_{\mathrm c}(m)\V/6+\tau_I\sqrt{\V}}\,d\mu \le C_I .
\end{equation}
For each fixed $m>0$, $\alpha>1/2$, and $\lambda>0$,
\begin{equation*}
\int_{\{M\le m\}} e^{\beta_{\mathrm c}(m)\V/6+\lambda\V^\alpha}\,d\mu=\infty .
\end{equation*}
\end{lemma}
\begin{proof}
We first work in a neighborhood of a fixed $m_0>0$. Set $\varepsilon_0=\sqrt2/2$ and apply Proposition~\ref{thm:joint} with $\zeta=1$ and $\varepsilon=\varepsilon_0$. Let $r_J,d_J,\delta_J>0$ denote the resulting parameters, and choose the corresponding common tube
\[
 \mathcal U=\mathcal U(\delta_J,r_J).
\]
We then apply Proposition~\ref{prop:inputs} to this fixed tube. After possibly shrinking the resulting mass interval, we obtain an interval $I_0$ about $m_0$ and
$\beta_+>\beta_{\mathrm c}(m_0)$ such that
\[
 \int_{\mathcal U^c\cap\{M\in I_0\}}e^{\beta_+\V/6}\,d\mu<\infty.
\]
Choose $d\in(0,d_J)$ sufficiently small, and then choose $m_-<m_0<m_+$ sufficiently close to $m_0$ and $\sigma>0$ so that
\[
 [m_--d,m_+]\subset I_0,\quad (\beta_{\mathrm c}(m_-)+\sigma)(m_+-d)^2<\mc^2, \quad \sup_{m\in[m_-,m_+]}\beta_{\mathrm c}(m)<\beta_+.
\]

Split
\begin{equation*}
\{M\le m\}=\{M\le m-d\} \cup\bigl(\mathcal U\cap\{m-d<M\le m\}\bigr) \cup\bigl(\mathcal U^c\cap\{m-d<M\le m\}\bigr).
\end{equation*}
For $m\in[m_-,m_+]$ and $M\le m-d$, we have $M\le m_+-d$ and $\beta_{\mathrm c}(m)\le\beta_{\mathrm c}(m_-)$. Since $\tau\sqrt v\le\frac{\sigma}{6}v+C_{\tau,\sigma},\ v\ge0$, the lower mass contribution is bounded by
\begin{equation*}
 e^{C_{\tau,\sigma}}
 \int_{\{M\le m_+-d\}}
 e^{(\beta_{\mathrm c}(m_-)+\sigma)\V/6}\,d\mu,
\end{equation*}
which is finite by the strict subcritical normalizability and is independent of $m$.

By the choice of $\mathcal U$ and Proposition~\ref{prop:inputs}, the off-tube contribution satisfies
\[
\int_{\mathcal U^c\cap\{m-d<M\le m\}}e^{\beta_{\mathrm c}(m)\V/6+\tau\sqrt\V}\,d\mu
\le C_\tau\int_{\mathcal U^c\cap\{M\in I_0\}}e^{\beta_+\V/6}\,d\mu
 \le C_\tau',
\]
uniformly for $m\in[m_-,m_+]$. Here we have chosen $\tau>0$ sufficiently small and used $\tau\sqrt v\le \frac{\beta_+-\sup_{m\in[m_-,m_+]}\beta_{\mathrm c}(m)}{6}v+C_\tau,\ v\ge0$.

It remains to estimate the contribution inside the tube. By the triangle inequality in $L^6$ and the profile bound $\|\bar q_\delta\|_6\le C\delta^{-1/3}$,
\begin{equation*}
\sqrt{\V(a\mathcal R_{x,\theta}\bar q_\delta+w)} =\|a\mathcal R_{x,\theta}\bar q_\delta+w\|_6^3 \le C\delta^{-1}+C\|w\|_6^3,
\end{equation*}
uniformly for the amplitudes in the tube. Hence
\begin{equation*}
e^{\tau\sqrt{\V(a\mathcal R_{x,\theta}\bar q_\delta+w)}}
\le e^{C\tau/\delta+C\tau\|w\|_6^3}
\le C_\tau e^{C\tau/\delta+\frac12\|w\|_6^6},
\end{equation*}
where the last inequality is Young's inequality. Then the real layer identity \eqref{real-change-formula} and Proposition~\ref{thm:joint} with $\zeta=1$ and $\varepsilon=\sqrt2/2$ bound this contribution by
\begin{equation*}
 C\int_0^{\delta_0}\delta^{-8}
       e^{-(\sqrt2/2-C\tau)/\delta}\,d\delta.
\end{equation*}
Choose $\tau>0$ so small that $C\tau<\sqrt2/2$. The last integral is finite, uniformly for $m$ in the chosen neighborhood. A finite cover of any compact $I\Subset(0,\infty)$, taking the minimum of the local $\tau$'s and enlarging the constants, proves \eqref{eq:endpoint-orlicz}.

For the divergence when $\alpha>1/2$, Proposition~\ref{prop:thin-window} gives
\begin{equation*}
\begin{aligned}
\int_{\{M\le m\}} e^{\beta_{\mathrm c}(m)\V/6+\lambda\V^\alpha}\,d\mu &\ge e^{\lambda R^\alpha} \int_{\{M\le m,\ R<\V<R+\Lambda_{\mathrm{sh}}R^{(1-\vartheta)/2}\}} e^{\beta_{\mathrm c}(m)\V/6}\,d\mu\\
&\ge R^{-C} \exp\left(\lambda R^\alpha -\sqrt{\frac23}\frac{\mc}{m^{3/2}}\sqrt R-o_m(\sqrt R)\right).
\end{aligned}
\end{equation*}
Because $\alpha>1/2$, the right-hand side tends to $+\infty$ as $R\to\infty$. Thus the integral is infinite.
\end{proof}

\begin{corollary}\label{lem:curve-moments}
For every compact $I\Subset(0,\infty)$ there is $C_I\ge1$ such that, for all integers $k\ge0$,
\begin{equation*}
\sup_{m\in I}\int_{\{M\le m\}}(\V/6)^k e^{\beta_{\mathrm c}(m)\V/6}\,d\mu \le C_I^{k+1}(k!)^2 .
\end{equation*}
The same estimate holds with the additional factor $e^{M/2}$.
\end{corollary}
\begin{proof}
Write $v=\V(u)$. For $k\ge1$, the function $v\mapsto (v/6)^k e^{-\tau_I\sqrt v}$ has its maximum at $\sqrt v=2k/\tau_I$. Consequently,
\begin{equation*}
\sup_{v\ge0}(v/6)^k e^{-\tau_I\sqrt v}
=\left(\frac{2k}{\tau_I\sqrt6}\right)^{2k}e^{-2k}
=\left(\frac{2}{3\tau_I^2}\right)^k k^{2k}e^{-2k}
\le\left(\frac{2}{3\tau_I^2}\right)^k(k!)^2,
\end{equation*}
where the last inequality follows from $k!\ge(k/e)^k$. For $k=0$ the same bound holds with the supremum equal to $1$. Thus pointwise,
\begin{equation*}
(\V/6)^k e^{\beta_{\mathrm c}(m)\V/6} \le \left(\frac{2}{3\tau_I^2}\right)^k(k!)^2 e^{\beta_{\mathrm c}(m)\V/6+\tau_I\sqrt\V}.
\end{equation*}
Integrating and applying \eqref{eq:endpoint-orlicz} gives
\begin{equation*}
\sup_{m\in I}\int_{\{M\le m\}}(\V/6)^k e^{\beta_{\mathrm c}(m)\V/6}\,d\mu
\le C_I\left(\frac{2}{3\tau_I^2}\right)^k(k!)^2
\le C_I^{k+1}(k!)^2
\end{equation*}
after enlarging $C_I\ge1$ if necessary. Finally, if $m_+=\sup I$, then $e^{M/2}\le e^{m_+/2}$ on $\{M\le m\}$, so the same estimate with the extra factor follows after enlarging $C_I$ once more.
\end{proof}

\subsection{Sharp tails}\label{sec:upper}
\begin{proof}[Proof of Theorem~\ref{thm:tail}]
At $\beta=\beta_{\mathrm c}(m)$, the thin-window lower bound gives
\begin{equation*}
\limsup_{R\to\infty} -R^{-1/2}\log\rho_{m,\beta_{\mathrm c}(m)}(\mathcal A_R) \le \sqrt{\frac23}\frac{\mc}{m^{3/2}} .
\end{equation*}

For the reverse inequality, fix $\varepsilon,\eta>0$. Apply Proposition~\ref{thm:joint} with $\zeta=1$ and this $\varepsilon$, and let $\mathcal U_\varepsilon$ be the corresponding tube. Apply Proposition~\ref{prop:inputs} to this same fixed tube. After shrinking the resulting mass interval, choose $d>0$ so small that
\[
 [m-d,m]\subset I,\qquad 0<d<d_J,
\]
where $I$ is the mass interval supplied by Proposition~\ref{prop:inputs}, and $d_J$ is the mass deficit range in Proposition~\ref{thm:joint}. By strict subcriticality on the lower mass ball and the enhanced off-tube integrability, we have
\[
 \rho_{m,\beta_{\mathrm c}(m)}\bigl(\{\V>R\}\cap(\{M\le m-d\}\cup\mathcal U_\varepsilon^c)\bigr)
 \le C_{\varepsilon,\eta}e^{-c_{\varepsilon,\eta}R}.
\]
It therefore suffices to work on $\mathcal U_\varepsilon\cap\{m-d<M<m\}$, where the exact layer formula \eqref{real-change-formula} applies,
$D=m-M(u)\in(0,d)$, and $\widehat\delta_m(u)=\delta$.

On the mass layer, $a\le\sqrt{m/\mc}$. The profile estimates then give
\begin{equation*}
\V(a\bar q_\delta) = a^6\|\bar q_\delta\|^6_6 \le\frac{3m^3}{\mc^2}\delta^{-2}+O_m(e^{-c/\delta}).
\end{equation*}
Fix $\eta>0$. If $\delta>(1+\eta)\sqrt{\frac{3m^3}{\mc^2 R}}$ and $\V(a\mathcal R_{x,\theta}\bar q_\delta+w)>R$, the triangle inequality in $L^6$ forces 
\begin{equation*}
\|w\|_6^6\gtrsim (\V(a\mathcal R_{x,\theta}\bar q_\delta+w)^{1/6}-\V(a\bar q_\delta)^{1/6})^6 \gtrsim c_{m,\eta}R
\end{equation*}
for all large $R$. By \eqref{real-change-formula} with $F = \ind_{\mathcal A_R\cap\left\{\delta>(1+\eta)\sqrt{\frac{3m^3}{\mc^2 R}}\right\}}$, \eqref{eq:restrictions} with $d_0=0$ and $s_0=c_{m,\eta}R$, then integrating in $\delta$, we obtain
\begin{equation*}
\begin{aligned}
& \ \rho_{m,\beta_{\mathrm c}(m)}\left(\mathcal A_R\cap\mathcal U_{\varepsilon}\cap\{m-d<M<m\}\cap\left\{\delta>(1+\eta)\sqrt{\frac{3m^3}{\mc^2 R}}\right\}\right)\\
\lesssim&\int_{(1+\eta)\sqrt{\frac{3m^3}{\mc^2 R}}}^{\delta_0} \int_{\mathbb T}\int_0^{2\pi}\int_0^d \int_{\substack{w\in N_{\delta,x,\theta},\ \|w\|_2<r\\\|w\|_6^6\geq c_{m,\eta}R}}\mathcal K(m,D,\delta,x,\theta,w)\, d\mu_{\delta,x,\theta}^{\mathrm n}(w) \,dD\,d\theta\,dx\,d\delta\\
\lesssim&\ e^{-\zeta c_{m,\eta}R}\int_0^{\delta_0}\delta^{-8}e^{-(\sqrt2-\varepsilon)/\delta}\,d\delta\leq C e^{-\zeta c_{m,\eta}R}.
\end{aligned}
\end{equation*}
Thus this contribution is $O(e^{-c_{m,\eta,\zeta}R})$.

For the remaining scales, \eqref{real-change-formula} and \eqref{eq:joint} yield
\begin{equation*}
\begin{aligned}
&\ \rho_{m,\beta_{\mathrm c}(m)}\left(\mathcal A_R\cap\mathcal U_{\varepsilon}\cap\{m-d<M<m\}\cap\left\{\delta\leq(1+\eta)\sqrt{\frac{3m^3}{\mc^2 R}}\right\}\right)\\
\lesssim& \int_0^{(1+\eta)\sqrt{\frac{3m^3}{\mc^2 R}}} \delta^{-8}e^{-(\sqrt2-\varepsilon)/\delta}\,d\delta.
\end{aligned}
\end{equation*}
The logarithm of the integral is at most $-\frac{\sqrt2-\varepsilon}{1+\eta}\sqrt{\frac{\mc^2R}{3m^3}}+O(\log R)$. Let $R\to\infty$ and then $\varepsilon,\eta\downarrow0$, this proves
\begin{equation}\label{eq:endpoint-tail}
-\log\rho_{m,\beta_{\mathrm c}(m)}(\mathcal A_R) =\sqrt{\frac23}\frac{\mc}{m^{3/2}}\sqrt R+o_m(\sqrt R).
\end{equation}

For $\beta\in[\beta_-,\beta_{\mathrm c}(m)]$, put $\Delta=\beta_{\mathrm c}(m)-\beta$. The exact density is
\begin{equation}\label{eq:gibbs-tilt}
d\rho_{m,\beta} =\frac{Z(m,\beta_{\mathrm c}(m))}{Z(m,\beta)}e^{-\Delta\V/6}\,d\rho_{m,\beta_{\mathrm c}(m)} .
\end{equation}
The normalizing ratio lies between 1 and $Z(m,\beta_{\mathrm c}(m))/Z(m,\beta_-)$, hence makes no essential contribution. 

For the upper bound of the probability, $\V>R$ gives
\begin{equation*}
\rho_{m,\beta}(\mathcal A_R)
\leq \frac{Z(m,\beta_{\mathrm c}(m))}{Z(m,\beta_-)}e^{-\Delta R/6}\rho_{m,\beta_{\mathrm c}(m)}(\mathcal A_R).
\end{equation*}
Consequently, by \eqref{eq:endpoint-tail},
\begin{equation*}
-\log\rho_{m,\beta}(\mathcal A_R)\geq\frac{\Delta R}{6}+\sqrt{\frac23}\frac{m_{\rm c}}{m^{3/2}}\sqrt R +o_m(\sqrt R),
\end{equation*}
uniformly in $\beta$.

For the reverse bound, recall
\begin{equation*}
\mathcal W_R = \left\{M\leq m,\quad R<\V<R+\Lambda_{\rm w}R^{(1-\vartheta)/2}\right\},
\end{equation*}
the potential window from Proposition~\ref{prop:thin-window}. Since $\mathcal W_R\subset\{\V>R\}$, we have
\begin{equation*}
\begin{aligned}
\rho_{m,\beta}(\mathcal A_R) &\geq \frac{Z(m,\beta_{\mathrm c}(m))}{Z(m,\beta)} \int_{\mathcal W_R}e^{-\Delta \V/6}\,d\rho_{m,\beta_{\mathrm c}(m)}\\
&\geq e^{-\Delta R/6-\frac{\Delta\Lambda_{\rm w}}6R^{(1-\vartheta)/2}}\rho_{m,\beta_{\mathrm c}(m)}(\mathcal W_R).
\end{aligned}
\end{equation*}
Proposition~\ref{prop:thin-window} estimate the probability and we conclude that
\begin{equation*}
-\log\rho_{m,\beta}(\mathcal A_R)\leq\frac{\Delta R}{6}+\sqrt{\frac23}\frac{m_{\rm c}}{m^{3/2}}\sqrt R+o_m(\sqrt R),
\end{equation*}
uniformly in $\beta\in[\beta_-,\beta_{\mathrm c}(m)]$. Combining the two bounds proves \eqref{tail-precise} and hence Theorem~\ref{thm:tail}.
\end{proof}

\begin{corollary}[Overshoot]\label{cor:overshoot}
For every fixed $m>0$ and $\Lambda_{\mathrm{w}}>1$,
\begin{equation*}
\sup_{0\le\beta\le\beta_{\mathrm c}(m)} \rho_{m,\beta}(\V>\Lambda_{\mathrm{w}}R\mid \mathcal A_R)\longrightarrow0 .
\end{equation*}
\end{corollary}
\begin{proof}
Subtract \eqref{tail-precise} at $\Lambda_{\mathrm{w}}R$ and at $R$. Then uniformly in $\beta$,
\begin{equation*}
\log\rho_{m,\beta}(\V>\Lambda_{\mathrm{w}}R\mid \mathcal A_R)
=-\frac{(\beta_{\mathrm c}(m)-\beta)(\Lambda_{\mathrm{w}}-1)}6R -\sqrt{\frac23}\frac{\mc}{m^{3/2}}(\sqrt{\Lambda_{\mathrm{w}}}-1)\sqrt R+o_{m,\Lambda_{\mathrm{w}}}(\sqrt R).
\end{equation*}
\end{proof}

\subsection{Conditional condensation of the profiles}

\begin{proposition}\label{prop:scale-deficit}
There are $B_0,c,C,R_0>0$ such that for $R\ge R_0$, $B\ge B_0$, and $0<a\le1$,
\begin{align}
\rho_{m,\beta_{\mathrm c}(m)}(\mathcal A_R\cap\{\widehat\delta_m\ge B/\sqrt R\}) &\le Ce^{-cR},\label{eq:wide}\\
\rho_{m,\beta_{\mathrm c}(m)}(\mathcal A_R\cap\{\widehat\delta_m\le a/\sqrt R\}) &\le Ce^{-cR}+Ce^{-c\sqrt R/a}.\label{eq:narrow}
\end{align}
For some $b_2>0$, there is also
\begin{equation}\label{eq:massweight}
\rho_{m,\beta_{\mathrm c}(m)}(\mathcal A_R\cap\{m-M(u)\ge A_0/\sqrt R\}) \le Ce^{-cR}+Ce^{-b_2A_0\sqrt R/B^2}, \qquad A_0\ge0 .
\end{equation}
\end{proposition}
\begin{proof}
As the arguments before,  the off-tube part and the lower mass ball both have exponential tails $O(e^{-cR})$ under critical measure, by Proposition~\ref{prop:inputs} and strict subcriticality. It suffices to work on $\mathcal U\cap\{m-d<M<m\}$, where \eqref{real-change-formula} applies, $D=m-M(u)\in(0,d)$, $\widehat\delta_m(u)=\delta$ and the amplitude $a\leq \sqrt{m/m_{\rm c}}$ on this layer.

For the wide scale bound, the profile estimate gives
\begin{equation*}
\|a\mathcal R_{x,\theta}\bar q_\delta\|_6 \le C_m\delta^{-1/3} \le C_m B^{-1/3}R^{1/6} \qquad\text{if }\delta\ge B/\sqrt R.
\end{equation*}
Choose $B_0$ large enough that $C_mB_0^{-1/3}\le1/2$. On $\mathcal A_R=\{\V>R\}$, the triangle inequality then yields
\begin{equation*}
\|w\|_6\ge\|u\|_6 -\|a\mathcal R_{x,\theta}\bar q_\delta\|_6 >R^{1/6}-\tfrac12R^{1/6}=\tfrac12R^{1/6}, \qquad \|w\|_6^6\ge R/64.
\end{equation*}
Apply \eqref{eq:restrictions} with $d_0=0$, $s_0=R/64$ and the fixed choice $\zeta=1$. Integrating the resulting bound over $B/\sqrt R\le\delta<\delta_0$ gives
\begin{equation*}
\begin{aligned}
&\rho_{m,\beta_{\mathrm c}(m)}\bigl(\mathcal A_R\cap\mathcal U \cap\{m-d<M<m\}\cap\{\delta\ge B/\sqrt R\}\bigr)\\
\leq& \ Ce^{-R/64} \int_{B/\sqrt R}^{\delta_0} \delta^{-8}e^{-(\sqrt2-\varepsilon)/\delta}\,d\delta\leq Ce^{-R/64},
\end{aligned}
\end{equation*}
Combining this with the complementary region bound proves \eqref{eq:wide}, uniformly for $B\ge B_0$.

\smallskip

For the narrow scale bound, drop the restriction $\mathcal A_R$ on the mass layer and use \eqref{eq:restrictions} with $d_0=s_0=0$. Writing $\alpha=\sqrt2-\varepsilon>0$, we obtain
\begin{equation*}
\begin{aligned}
&\rho_{m,\beta_{\mathrm c}(m)}\bigl(\mathcal A_R\cap\mathcal U \cap\{m-d<M<m\}\cap\{\delta\le a/\sqrt R\}\bigr)\\
\leq & \ C\int_0^{\min\{a/\sqrt R,\delta_0\}} \delta^{-8}e^{-\alpha/\delta}\,d\delta\leq C\int_{\sqrt R/a}^\infty y^6e^{-\alpha y}\,dy\\
\leq & \ Ce^{-\alpha\sqrt R/(2a)} \int_0^\infty y^6e^{-\alpha y/2}\,dy\leq Ce^{-\alpha\sqrt R/(2a)}.
\end{aligned}
\end{equation*}
Here we used $y=1/\delta$ and split $e^{-\alpha y}=e^{-\alpha y/2}e^{-\alpha y/2}$, with the second factor bounded by $e^{-\alpha\sqrt R/(2a)}$ on $y\ge\sqrt R/a$. Adding the complementary region contribution proves \eqref{eq:narrow}.

\smallskip

Finally, fix $B\ge B_0$. The region $\delta\ge B/\sqrt R$ already contributes $Ce^{-cR}$ by \eqref{eq:wide}. On the remaining scales $\delta<B/\sqrt R$, we use the restriction $D=m-M(u)\ge A_0/\sqrt R$. If $A_0/\sqrt R>d$, the restricted layer is empty. Otherwise, apply \eqref{eq:restrictions} with $d_0=A_0/\sqrt R$ and $s_0=0$ and integrate in $\delta$:
\begin{equation*}
\begin{aligned}
&\rho_{m,\beta_{\mathrm c}(m)}\bigl(\mathcal A_R\cap\mathcal U \cap\{m-d<M<m\}\cap\{D\ge A_0/\sqrt R\} \cap\{\delta<B/\sqrt R\}\bigr)\\
\leq & \ C\int_0^{\min\{B/\sqrt R,\delta_0\}} \delta^{-8}\exp\left(-\frac{\alpha}{\delta} -\frac{b_1A_0}{\sqrt R\,\delta^2}\right)\,d\delta\\
\leq & \ C e^{-b_2A_0\sqrt R/B^2} \int_0^{\delta_0}\delta^{-8}e^{-\alpha/\delta}\,d\delta\leq C e^{-b_2A_0\sqrt R/B^2}.
\end{aligned}
\end{equation*}
Together with the wide scale and complementary region estimates, this proves \eqref{eq:massweight}.
\end{proof}

Now we can show the soliton condensation conditioned on $\mathcal{A}_R$.

\begin{proof}[Proof of Theorem~\ref{thm:uniform-geometry}]
The thin-window lower bound and \eqref{eq:gibbs-tilt} imply, for every Borel event $E$ and all large $R$,
\begin{equation}\label{eq:conditional-transfer}
\sup_{0\le\beta\le\beta_{\mathrm c}(m)} \rho_{m,\beta}(E\mid \mathcal A_R)
\le e^{C_m\sqrt R}\rho_{m,\beta_{\mathrm c}(m)}(E\cap \mathcal A_R).
\end{equation}

Fix $\varepsilon>0$. Proposition~\ref{prop:inputs} gives that there exist $\sigma_\varepsilon>0$ and $C_\varepsilon<\infty$ such that
\begin{equation*}
\int_{\{M\leq m\}\cap \{\dist_{L^2}(u,\Sg_m(d_m))>\varepsilon\}} e^{(\beta_{\mathrm c}(m)+\sigma_\varepsilon)\V(u)/6}\,d\mu(u)
\leq C_\varepsilon.
\end{equation*}
Consequently, by \eqref{eq:conditional-transfer}, we obtain
\begin{equation*}
\begin{aligned}
&\sup_{0\le\beta\le\beta_{\mathrm c}(m)}\rho_{m,\beta}(\{\dist_{L^2}(u,\Sg_m(d_m))>\varepsilon\}\mid\mathcal A_R)\\
\leq&\ e^{C_m\sqrt R}\rho_{m,\beta_{\mathrm c}(m)}(\{\dist_{L^2}(u,\Sg_m(d_m))>\varepsilon\}\cap\mathcal A_R)\\
\leq&\ C_\varepsilon'\exp\left(-c_\varepsilon R+C_m\sqrt R\right).
\end{aligned}
\end{equation*}
which proves \eqref{eq:profile-main} by letting $R\to \infty$.

The three bounds in Proposition~\ref{prop:scale-deficit} give \eqref{eq:scale-main} and \eqref{eq:mass-main}. Indeed, we can take $B$ large, then $a>0$ small enough that $c/a>C_m$, and finally $A_0$ large enough that $b_2A_0/B^2>C_m$. Then \eqref{eq:conditional-transfer} implies the desired convergence.

On the other hand, Corollary~\ref{cor:overshoot} gives $\V/R\to1$ in conditional probability, uniformly in $\beta$, and mass saturation gives $M\to m$. So the identity $\sqrt R\,\ell_3=M^{3/2}/\sqrt{\V/R}$ proves the participation length limit.

Finally, we focus on the spatial mass condensation of measures. Let
\begin{equation*}
\nu_u=|u(x)|^2\,dx,\qquad \mathcal O_m=\{m\delta_x:x\in\T\},
\end{equation*}
They live on the compact metrizable space $\mathcal M_{\le m}(\T)$ of nonnegative measures of mass at most $m$. For $\nu_1,\nu_2\in\mathcal M_+(\mathbb T)$, define the bounded--Lipschitz metric
\begin{equation*}
d_{\mathrm{BL}}(\nu_1,\nu_2)
:=\sup_{\varphi\in\mathrm{BL}_1(\mathbb T)}\left|\int_{\mathbb T}\varphi\,d\nu_1-\int_{\mathbb T}\varphi\,d\nu_2\right|.
\end{equation*}
where the test functions belong to
\begin{equation*}
\mathrm{BL}_1(\mathbb T)
:=\left\{\varphi\in\operatorname{Lip}(\mathbb T;\mathbb R):\|\varphi\|_{L^\infty(\mathbb T)}\leq 1,\operatorname{Lip}(\varphi)\leq 1\right\}, \quad \operatorname{Lip}(\varphi)
:=\sup_{\substack{x,y\in\mathbb T\\x\neq y}}\frac{|\varphi(x)-\varphi(y)|}{\operatorname{dist}_{\mathbb T}(x,y)}.
\end{equation*}
Then for every $x\in\T$ and every cutoff profile $q^{(m)}_{\sigma,x}$, we claim that
\begin{equation}\label{eq:BL-bound}
d_{\mathrm{BL}}(\nu_u,m\delta_x) \le C_m\|u-e^{i\theta}q^{(m)}_{\sigma,x}\|_2 +C_m\sigma+C_me^{-c/\sigma}, \qquad M(u)\le m.
\end{equation}
Indeed, for each admissible $\varphi\in\mathrm{BL}_1$,
\begin{equation*}
\left|\int_\T\varphi(y)(|u(y)|^2-|e^{i\theta}q^{(m)}_{\sigma,x}(y)|^2)\,dy\right|
\le \|u-e^{i\theta}q^{(m)}_{\sigma,x}\|_2(\|u\|_2+\|e^{i\theta}q^{(m)}_{\sigma,x}\|_2)
\le C_m\|u-e^{i\theta}q^{(m)}_{\sigma,x}\|_2.
\end{equation*}
For the profile itself, using $|\varphi(y)-\varphi(x)|\le \operatorname{dist}_\T(y,x)$ gives
\begin{equation*}
\left|\int_\T\varphi(y)|q^{(m)}_{\sigma,x}(y)|^2\,dy-m\varphi(x)\right|
\le \int_\T\operatorname{dist}_\T(y,x)|q^{(m)}_{\sigma,x}(y)|^2\,dy+|M(q^{(m)}_{\sigma,x})-m|
\le C_m\sigma+C_me^{-c/\sigma}.
\end{equation*}
The last inequality follows by the change of variables $y=x+\sigma z$ in the cutoff profile. Taking the supremum over $\varphi$ proves \eqref{eq:BL-bound}.

Next, we relate the scale $\sigma$ above to the tube coordinate $\widehat\delta_m(u)$. Write the tube representation as
\begin{equation*}
u=a e^{i\theta_0}\bar q_{\widehat\delta_m(u),x_0}+w, \qquad \|w\|_2<r.
\end{equation*}
The exactly mass-normalized version of $q^{(m)}_{\sigma,x}$ is $a_m e^{i\theta}\bar q_{\sigma,x}$, where $a_m=\sqrt{m/m_{\rm c}}$, and its $L^2$ distance from $e^{i\theta}q^{(m)}_{\sigma,x}$ is at most $C_me^{-c/\sigma}$. Thus, if $\|u-e^{i\theta}q^{(m)}_{\sigma,x}\|_2<\varepsilon$, then
\begin{equation*}
\left\|a e^{i\theta_0}\bar q_{\widehat\delta_m(u),x_0} -a_m e^{i\theta}\bar q_{\sigma,x}\right\|_2 \le r+\varepsilon+C_me^{-c/d_m}.
\end{equation*}
Choose the fixed tube radius $r$ and $d_m$ small enough, and then choose the profile tolerance $\varepsilon$ small enough, that the right side is below the threshold $d_\eta$ in Lemma~\ref{lem:profile-separation}, with some $\eta<\log 2$. Then
\begin{equation}\label{preceding-scale-comparison}
\left|\log\frac{\sigma}{\widehat\delta_m(u)}\right|<\eta<\log2, \qquad\text{and hence}\qquad \sigma\le2\widehat\delta_m(u).
\end{equation}

\smallskip

Now we aim to show that $d_{\mathrm{BL}}(\nu_u,\mathcal O_m)\longrightarrow0$ under the conditional law. Fix $\eta_0>0$. Choose the profile tolerance $\varepsilon>0$ so small that $C_m\varepsilon<\eta_0/3$ and that the preceding scale comparison applies. By profile rigidity with tolerance $\varepsilon/2$,
\begin{equation*}
\sup_{0\leq\beta\leq\beta_{\mathrm c}(m)} \rho_{m,\beta}\left( \dist_{L^2}(u,\Sg_m(d_m))>\frac{\varepsilon}{2} \,\middle|\,\mathcal A_R \right)
\longrightarrow0.
\end{equation*}
On its complementary event,
\begin{equation*}
\inf_{e^{i\theta}q_{\sigma,x}^{(m)}\in\Sg_m(d_m)} \|u-e^{i\theta}q_{\sigma,x}^{(m)}\|_2 \leq\frac{\varepsilon}{2}<\varepsilon.
\end{equation*}
In particular, there exists $e^{i\theta}q_{\sigma,x}^{(m)}\in\Sg_m(d_m)$ such that
\begin{equation*}
\|u-e^{i\theta}q_{\sigma,x}^{(m)}\|_2<\varepsilon.
\end{equation*}
Consequently, the conditional probability that no such profile lies within $\varepsilon$ tends to zero uniformly in $\beta$. Moreover, by \eqref{eq:scale-main} that we have shown, both a profile within $\varepsilon$ exists and
\begin{equation*}
\widehat\delta_m(u)\leq\frac{B_m}{\sqrt R},
\end{equation*}
with conditional probability tending to 1 uniformly in $\beta$.

On the intersection of these two events, \eqref{preceding-scale-comparison} gives $\sigma\leq2\widehat\delta_m(u)\leq\frac{2B_m}{\sqrt R}$. It follows from \eqref{eq:BL-bound} that
\begin{equation*}
\begin{aligned}
d_{\mathrm{BL}}(\nu_u,\mathcal O_m) &\leq d_{\mathrm{BL}}(\nu_u,m\delta_x)\leq C_m\varepsilon+C_m\sigma+C_me^{-c/\sigma}\\
&\leq C_m\varepsilon+\frac{2C_mB_m}{\sqrt R} +C_me^{-c\sqrt R/(2B)}.
\end{aligned}
\end{equation*}
For sufficiently large $R$, the last two terms are less than $2\eta_0/3$. Therefore, by the union bound,
\begin{equation*}
\begin{aligned}
\sup_{0\leq\beta\leq\beta_{\mathrm c}(m)} \rho_{m,\beta}\left( d_{\mathrm{BL}}(\nu_u,\mathcal O_m)>\eta_0 \,\middle|\,\mathcal A_R \right)&\leq \sup_\beta\rho_{m,\beta}\left( \dist_{L^2}(u,\Sg_m(d_m))>\frac{\varepsilon}{2} \,\middle|\,\mathcal A_R \right)\\
&\qquad+ \sup_\beta\rho_{m,\beta}\left( \widehat\delta_m(u)>\frac{B_m}{\sqrt R} \,\middle|\,\mathcal A_R \right) \longrightarrow0.
\end{aligned}
\end{equation*}
Since $\eta_0>0$ is arbitrary, this proves the desired convergence in conditional probability, uniformly for $0\leq\beta\leq\beta_{\mathrm c}(m)$.

\smallskip

It remains to identify the limiting law of $\nu_u$. Let $\mathbb P_R=(\nu_\cdot)_\#\rho_{m,\beta_R}(\cdot\mid\mathcal A_R)\in\mathcal P(\mathcal M_{\leq m}(\mathbb T))$ be its law under $\rho_{m,\beta_R}(\cdot\mid\mathcal A_R)$ for any sequence $\beta_R\in[0,\beta_{\mathrm c}(m)]$.

Since $\nu_u$ lives on $\mathcal M_{\le m}(\T)$, which is compact metrizable in the weak topology, every sequence $R_j\to\infty$ has a subsequence such that $\mathbb P_{R_j}$ converges weakly to some law $\mathbb P_0$. The invariance above also passes to the weak limit $\mathbb P_0$. 

On the other hand, write $d_{\mathrm{BL}}(\nu,\mathcal O_m):= \inf_{\nu'\in\mathcal O_m}d_{\mathrm{BL}}(\nu,\nu')$. By the conditional bounded--Lipschitz convergence proved above, for every $\eta>0$,
\begin{equation*}
\mathbb P_R\bigl(\{\nu:d_{\mathrm{BL}}(\nu,\mathcal O_m)>\eta\}\bigr)\longrightarrow0.
\end{equation*}
Since $\nu\mapsto d_{\mathrm{BL}}(\nu,\mathcal O_m)$ is continuous, the Portmanteau theorem \cite[Theorem~2.1]{Billingsley1999} gives $\mathbb P_0\bigl(\{\nu:d_{\mathrm{BL}}(\nu,\mathcal O_m)>\eta\}\bigr)=0$. Taking a countable union over $\eta=1/n$, and using that $\mathcal O_m$ is compact, we obtain
\begin{equation*}
\mathbb P_0(\mathcal O_m)=\mathbb P_0\bigl(\{\nu:d_{\mathrm{BL}}(\nu,\mathcal O_m)=0\}\bigr)=1.
\end{equation*}

Then we aim to show that $\mathbb P_0$ is translation invariant. For $y\in\mathbb T$, let $\tau_y(x)=x+y$ and define the pushforward of translation $\Theta_y\nu=(\tau_y)_\#\nu$. The Gaussian reference measure, $M(u)$, $V(u)$, and $\mathcal A_R$ are all translation invariant. Moreover, $\nu_{u(\cdot-y)}=\Theta_y\nu_u$. Consequently,
\begin{equation*}
(\Theta_y)_\#\mathbb P_R = (\nu_{u(\cdot-y)})_\# \rho_{m,\beta_R}(\cdot \mid \mathcal A_R)=\mathbb P_R.
\end{equation*}
Since $\Theta_y$ is continuous, this invariance passes to the weak limit:
\begin{equation*}
(\Theta_y)_\#\mathbb P_0=\mathbb P_0,\qquad y\in\mathbb T.
\end{equation*}

Now a key observation is that the map
\begin{equation*}
\iota_m:\mathbb T\longrightarrow\mathcal O_m, \qquad \iota_m(x)=m\delta_x,
\end{equation*}
is a continuous translation-equivariant bijection, hence a homeomorphism. Since $\mathbb P_0(\mathcal O_m)=1$, the probability measure $(\iota_m^{-1})_\#\mathbb P_0$ is well defined on $\mathbb T$. The translation invariance of $\mathbb P_0$ and the identity
\begin{equation*}
\Theta_y\iota_m(x)=\iota_m(x+y)
\end{equation*}
imply that $(\iota_m^{-1})_\#\mathbb P_0$ is translation invariant.

By Folland \cite[Theorems~2.10 and~2.20]{Folland2015}, or Kallenberg \cite[Theorem~3.8]{Kallenberg2021}, there is a nonzero translation invariant Radon measure $h$ on $\mathbb T$ (known as the Haar measure), and it is unique up to a positive multiplicative constant. In fact, the normalized Lebesgue measure $dx$ on $\mathbb T=\mathbb R/\mathbb Z$ is translation invariant and has total mass 1, so it is precisely the unique normalized Haar measure. 

Meanwhile, we have shown that $(\iota_m^{-1})_\#\mathbb P_0$ is a translation invariant Radon probability measure on $\mathbb T$. The uniqueness theorem therefore implies that it equals the normalized Haar measure.  Hence $(\iota_m^{-1})_\#\mathbb P_0=dx$. In particular,
\begin{equation*}
\mathbb P_0=(\iota_m)_\#dx=\operatorname{Law}(m\delta_U),\qquad U\sim\operatorname{Unif}(\mathbb T).
\end{equation*}
Since every subsequential limit is identical, the full sequence satisfies
\begin{equation*}
\nu_u\Longrightarrow m\delta_U, \qquad U\sim\operatorname{Unif}(\mathbb T),
\end{equation*}
under $\rho_{m,\beta_R}(\,\cdot\mid\mathcal A_R)$.
\end{proof}

\begin{corollary}
\label{cor:sobolev-growth}
Fix $m>0$. Under $\rho_{m,\beta}(\,\cdot\mid\mathcal A_R)$, uniformly for $0\le\beta\le\beta_{\mathrm c}(m)$, the following hold as $R\to\infty$:
\begin{enumerate}[label=(\roman*),leftmargin=*]
\item For every $s>0$ and $\eta>0$,
\begin{equation}\label{eq:sobolev-negative}
\sup_{0\le\beta\le\beta_{\mathrm c}(m)} \rho_{m,\beta}\bigl(\|u\|_{H^{-s}}>\eta\mid\mathcal A_R\bigr) \longrightarrow0.
\end{equation}
\item The fields converge weakly to zero in $L^2(\T)$ in conditional probability: for every $\varphi\in L^2(\T)$ and $\eta>0$,
\begin{equation}\label{eq:weak-l2}
\sup_{0\le\beta\le\beta_{\mathrm c}(m)} \rho_{m,\beta}\bigl( |\langle u,\varphi\rangle_{L^2}|>\eta\mid\mathcal A_R\bigr)
\longrightarrow0,
\end{equation}
whereas $\|u\|_2^2\to m$ in conditional probability.
\item For every $0<s<\frac12$, there exists $c_{m,s}>0$ such that
\begin{equation}\label{eq:sobolev-growth}
\inf_{0\le\beta\le\beta_{\mathrm c}(m)} \rho_{m,\beta}\bigl( \|u\|_{H^s}\ge c_{m,s}R^{s/2}\mid\mathcal A_R\bigr) \longrightarrow1.
\end{equation}
In particular, $\|u\|_{H^s}\to\infty$ in conditional probability for every $0<s<\frac12$.
\end{enumerate}

\end{corollary}

\begin{proof}[Proof of Corollary \ref{cor:sobolev-growth}]
We first establish the Fourier estimate for the cutoff profiles $q^{(m)}_{\sigma,x}$. Since $Q\in L^1(\R)$, for every $k\in\Z$, uniformly in $x\in\T$,
\begin{equation*}
|\widehat q^{(m)}_{\sigma,x}(k)|
\le\|q^{(m)}_{\sigma,x}\|_{L^1(\T)}
\le\left(\frac{m}{\mc}\right)^{1/2}\sigma^{1/2}\|Q\|_{L^1(\R)}
\le C_m\sqrt\sigma.
\end{equation*}
For every $s>0$ and integer $N\ge1$, splitting the Fourier series at frequency $N$ and applying Parseval gives
\begin{equation}\label{eq:profile-negative}
\|q^{(m)}_{\sigma,x}\|_{H^{-s}}^2\le C_m(2N+1)\sigma + C_sN^{-2s}\|q^{(m)}_{\sigma,x}\|_2^2\le C_{m,s}\bigl(N\sigma+N^{-2s}\bigr).
\end{equation}
In particular, choosing $N$ large and then $\sigma$ small shows that $\sup_x\|q^{(m)}_{\sigma,x}\|_{H^{-s}}\to0$ as $\sigma\downarrow0$.

Fix $s,\eta>0$. As in the proof of Theorem~\ref{thm:uniform-geometry}, we can choose $\varepsilon>0$ so small that $\varepsilon<\eta/3$ and that \eqref{preceding-scale-comparison} applies. Moreover, with conditional probability tending to 1 uniformly in $\beta$, there exists some $e^{i\theta}q^{(m)}_{\sigma,x}\in\Sg_m(d_m)$
\begin{equation*}
\|u-e^{i\theta}q^{(m)}_{\sigma,x}\|_2<\varepsilon, \qquad \sigma\le2B_m/\sqrt R.
\end{equation*}
Consequently,
\begin{equation}
\|u\|_{H^{-s}}
\le\|u-e^{i\theta}q^{(m)}_{\sigma,x}\|_2+\|q^{(m)}_{\sigma,x}\|_{H^{-s}}
\le\varepsilon+C_{m,s} \left(\frac{2B_mN}{\sqrt R}+N^{-2s}\right)^{1/2}.
\end{equation}
Choose $N$ sufficiently large and then $R$ sufficiently large so that the right-hand side is less than $\eta$. Therefore
\begin{equation*}
\sup_{0\le\beta\le\beta_{\mathrm c}(m)}\rho_{m,\beta}\bigl(\|u\|_{H^{-s}}>\eta\mid\mathcal A_R\bigr)\longrightarrow0,
\end{equation*}
which proves \eqref{eq:sobolev-negative}.

For \eqref{eq:weak-l2}, let $\varphi\in L^2(\T)$, fix $t>0$, and write $\varphi=P_{\le N}\varphi+P_{>N}\varphi$. Since $\|u\|_2\le\sqrt m$ on the mass cutoff,
\begin{equation*}
|\langle u,\varphi\rangle_{L^2}| \le\|u\|_{H^{-s}}\|P_{\le N}\varphi\|_{H^s} +\sqrt m\,\|P_{>N}\varphi\|_2.
\end{equation*}
First choose $N$ large enough to make the second term less than $\eta/2$, then use \eqref{eq:sobolev-negative} for the fixed $H^{s}$-norm of $P_{\le N}\varphi$. This proves the uniform convergence in \eqref{eq:weak-l2}. While $\|u\|_2^2=M(u)\to m$ follows directly from \eqref{eq:mass-main}.

Finally fix $0<s<1/2$. The Gaussian Fourier law yields $\mathbb E_\mu\|u\|_{H^s}^2<\infty$, hence $u\in H^s$ almost surely under every conditional Gibbs law considered here. Choose $\kappa>0$ sufficiently small, depending on $m$ and $B_m$, and set $N_R=\lfloor\kappa\sqrt R\rfloor$. From a similar estimate in \eqref{eq:profile-negative}, whenever $\sigma\le2B_m/\sqrt R$,
\begin{equation*}
\|P_{\le N_R}q^{(m)}_{\sigma,x}\|_2^2 \le C_m(2N_R+1)\sigma \le C_m\bigl(4\kappa B_m+o(1)\bigr) \le\frac{m}{16}
\end{equation*}
for all sufficiently large $R$, uniformly in $x$. Choose the profile tolerance $\varepsilon\le\sqrt m/4$ small enough for \eqref{preceding-scale-comparison} above. On the same event with conditional probability tending to 1,
\begin{equation*}
\|P_{\le N_R}u\|_2
\le\|u-e^{i\theta}q^{(m)}_{\sigma,x}\|_2 +\|P_{\le N_R}q^{(m)}_{\sigma,x}\|_2
\le\varepsilon+\frac{\sqrt m}{4}
\le\frac{\sqrt m}{2}.
\end{equation*}
By \eqref{eq:mass-main}, the event $M(u)\ge3m/4$ also has conditional probability tending to 1, uniformly in $\beta$. On the intersection of these events,
\begin{equation*}
\|P_{>N_R}u\|_2^2=M(u)-\|P_{\le N_R}u\|_2^2\ge\frac m2.
\end{equation*}
It follows that
\begin{equation*}
\|u\|_{H^s}^2\ge(1+4\pi^2N_R^2)^s\|P_{>N_R}u\|_2^2\ge\frac m2(1+4\pi^2N_R^2)^s\ge c_{m,s}^2R^s
\end{equation*}
for some $c_{m,s}>0$ and all sufficiently large $R$. This proves \eqref{eq:sobolev-growth}, and the claimed divergence follows.
\end{proof}

\section{Joint analyticity strictly below the critical curve}
\label{sec:joint-analyticity}

In this section, we prove Theorem~\ref{thm:joint-analyticity} by expressing the partition function as a convolution of the free Gaussian mass distribution with a superposition of Gamma distributions. The Gaussian mass shift formula established in Section~\ref{sec:common-tube} serves as an important tool. We then holomorphically extend the free mass law and the Gamma kernels, and use their uniform bounds to obtain joint analyticity in the mass and coupling variables.

\subsection{The partition function as a convolution}
\label{subsec:joint-convolution}

Write
\begin{equation*}
F_0(s)=\mu(M(X)\le s),\qquad s>0, \quad\text{and set}\quad F_0(s)=0,\qquad s\le0.
\end{equation*}
For $\beta\ge0$, define the positive measure
\begin{equation}\label{eq:nu-def}
\nu_\beta=\delta_0+ \sum_{\ell\ge1}\frac{(\beta/6)^\ell}{\ell!} \sum_{|\alpha|=3\ell}w_{\ell,\alpha}\,\mathcal L(T_\alpha),
\end{equation}
where the coefficient $w_{\ell,\alpha}$ and random variable $T_\alpha$ are introduced in Subsection~\ref{Gaussian-size-biasing}, and  $\mathcal L(T_\alpha)$ is its law. The sums are understood as sums of positive measures. Then we have the convolution representation of the partition function.

\begin{proposition}
\label{prop:joint-convolution}
For every $m>0$ and $\beta\ge0$, as an identity of extended nonnegative quantities,
\begin{equation}\label{eq:convolution-Z}
Z(m,\beta)=\int_{[0,m]}F_0(m-t)\,\nu_\beta(dt) =(F_0*\nu_\beta)(m).
\end{equation}
Moreover, if $m_1,\beta_1,\varepsilon>0$ satisfy $\beta_1(m_1+\varepsilon)^2<\mc^2$, then
\begin{equation}
\nu_{\beta_1}([0,m_1]) \le \frac{Z(m_1+\varepsilon,\beta_1)}{F_0(\varepsilon)} <\infty.
\end{equation}
\end{proposition}

\begin{proof}
Expanding the exponential and applying Tonelli's theorem, we obtain
\begin{equation*}
Z(m,\beta) =\sum_{\ell\ge0}\frac{(\beta/6)^\ell}{\ell!} \E\!\left[\V(X)^\ell\ind_{\{M(X)\le m\}}\right].
\end{equation*}
The term $\ell=0$ is $F_0(m)$. For every $\ell\ge1$, apply Lemma~\ref{lem:mass-shift} with $\Phi(s)=\ind_{[0,m]}(s)$. Since $T_\alpha$ is independent of $X$, this gives
\begin{equation*}
\begin{aligned}
\E\!\left[\V(X)^\ell\ind_{\{M(X)\le m\}}\right] &=\sum_{|\alpha|=3\ell}w_{\ell,\alpha} \E\!\left[\ind_{\{M(X)+T_\alpha\le m\}}\right]=\sum_{|\alpha|=3\ell}w_{\ell,\alpha} \E\!\left[ \ \mathbb P (M(X)\le m-T_\alpha\mid T_\alpha) \ \right]\\
&=\sum_{|\alpha|=3\ell}w_{\ell,\alpha} \E\bigl[F_0(m-T_\alpha)\bigr]=\sum_{|\alpha|=3\ell}w_{\ell,\alpha} \int_{[0,m]}F_0(m-t)\,\mathcal L(T_\alpha)(dt).
\end{aligned}
\end{equation*}
Substituting this identity into the expansion and using the definition of $\nu_\beta$ proves \eqref{eq:convolution-Z}.

For the local finiteness, monotonicity of $F_0$ gives $F_0(m_1+\varepsilon-t)\ge F_0(\varepsilon)>0$ for $0\le t\le m_1$. Hence, by \eqref{eq:convolution-Z},
\begin{equation*}
F_0(\varepsilon)\nu_{\beta_1}([0,m_1]) \le \int_{[0,m_1]}F_0(m_1+\varepsilon-t)\,\nu_{\beta_1}(dt) \le Z(m_1+\varepsilon,\beta_1).
\end{equation*}
The last quantity is finite by the strict subcritical normalizability criterion. The strict positivity of $F_0(\varepsilon)$ follows from Lemma~\ref{lem:free-mass} below.
\end{proof}

\subsection{Holomorphic extension}

The convolution formula reduces the analyticity problem to the free mass distribution and the Gamma kernels associated with the shifts $T_\alpha$.

On the one hand, the law of $M(X)$ has the density
\begin{equation}\label{eq:free-density}
p_0(s)=\frac{4\sinh^2(1/2)}{\sqrt{2\pi}}s^{-3/2}e^{-s/2} \sum_{j=1}^\infty j^2e^{-j^2/(2s)},\qquad s>0.
\end{equation}
The density formula follows by computing the Laplace transform of the mass and inverting it, which are recorded in Appendix~\ref{app:analytic-kernels}, Subsection~\ref{app:kernels-free}. Moreover, we have

\begin{lemma}
\label{lem:free-mass}
The density $p_0$ is strictly positive and real analytic on $(0,\infty)$. In fact, for every $R>0$ and every $0<\vartheta<\pi/2$, the functions $p_0$ and $F_0$ admit holomorphic extensions to
\begin{equation*}
\Sigma_{R,\vartheta}= \{z\in\C:0<|z|<R,\ |\arg z|<\vartheta\}.
\end{equation*}
Furthermore, for every $N>0$, there is a constant $C_{N,R,\vartheta}$ such that
\begin{equation*}
|p_0(z)|+|F_0(z)|\le C_{N,R,\vartheta}|z|^N, \qquad z\in\Sigma_{R,\vartheta}.
\end{equation*}
In particular, both functions are bounded on this sector and tend to zero as $z\to0$ within it, so both have continuous extensions to the vertex with value 0.
\end{lemma}

The proof is also given in Appendix~\ref{app:analytic-kernels}, Subsection~\ref{app:kernels-free}.

\medskip

On the other hand, for $\alpha\ne0$ with $|\alpha|=3\ell$, the random variable $T_\alpha$ from Subsection~\ref{Gaussian-size-biasing} is a sum of exactly $3\ell$ independent exponential random variables. Write $k_\alpha(t)$ for its density.

\begin{lemma}
\label{lem:gamma-complex}
The function $k_\alpha$ extends to an entire function of its argument. If $\Rea z=x>0$, then
\begin{equation}\label{eq:gamma-bound}
|k_\alpha(z)|\le \left(\frac{|z|}{x}\right)^{3\ell-1}k_\alpha(x).
\end{equation}
For $z$ in a sufficiently small complex neighborhood of any $m_0>0$, set
\begin{equation}\label{eq:Q-def}
\mathcal Q_\alpha(z)=z\int_0^1F_0(z(1-s))k_\alpha(zs)\,ds.
\end{equation}
Then $\mathcal Q_\alpha$ is holomorphic and agrees for real $m>0$ with $\E[F_0(m-T_\alpha)]$. Moreover, there is a constant $B$ independent of $\alpha$ such that
\begin{equation}\label{eq:Q-bound}
|\mathcal Q_\alpha(z)|\le B \left(\frac{|z|}{\Rea z}\right)^{3\ell}\mathbb P(T_\alpha\le\Rea z).
\end{equation}
\end{lemma}

The proof is given in Appendix~\ref{app:analytic-kernels}, Subsection~\ref{app:kernels-gamma}. 

\medskip

Now we are ready to show Theorem~\ref{thm:joint-analyticity}.

\begin{proof}[Proof of Theorem~\ref{thm:joint-analyticity}]
Fix $(m_0,\beta_0)\in\mathcal D$. Choose $m_+>m_0$, $\beta_1>\beta_0$ and $\varepsilon>0$ so small that
\begin{equation}\label{eq:joint-buffer}
\beta_1(m_++\varepsilon)^2<\mc^2.
\end{equation}
For $z,\zeta$ in a sufficiently small complex polydisc about $(m_0,\beta_0)$, one has
\begin{equation*}
0<\Rea z<m_+, \qquad |\zeta|\left(\frac{|z|}{\Rea z}\right)^3<\beta_1.
\end{equation*}
Define in this polydisc
\begin{equation}
\mathfrak Z(z,\zeta)=F_0(z)+ \sum_{\ell\ge1}\frac{(\zeta/6)^\ell}{\ell!} \sum_{|\alpha|=3\ell}w_{\ell,\alpha}\mathcal Q_\alpha(z).
\end{equation}
Each summand is holomorphic in $(z,\zeta)$.  Lemma~\ref{lem:gamma-complex} gives
\begin{equation*}
\begin{aligned}
\sum_{\ell\ge1}\frac{|\zeta|^\ell}{6^\ell\ell!} \sum_{|\alpha|=3\ell}w_{\ell,\alpha}|\mathcal Q_\alpha(z)| &\le B\sum_{\ell\ge1} \frac{1}{\ell!}\left(\frac{|\zeta||z|^{3}}{6|\Rea z|^{3}}\right)^\ell \sum_{|\alpha|=3\ell}w_{\ell,\alpha} \mathbb P(T_\alpha\le\Rea z)\\
&\le B\nu_{\beta_1}([0,m_+])<\infty.
\end{aligned}
\end{equation*}
The last quantity is finite by Proposition~\ref{prop:joint-convolution} and \eqref{eq:joint-buffer}.

Choose a slightly smaller polydisc $P$ whose closure is contained in the polydisc above, so that all the preceding bounds hold uniformly on $\bar P$. For each fixed \((\ell,\alpha)\), the function
\begin{equation*}
(z,\zeta)\longmapsto\frac{(\zeta/6)^\ell}{\ell!}w_{\ell,\alpha}\mathcal Q_\alpha(z)
\end{equation*}
is jointly holomorphic. Moreover, the series defining \(\mathfrak Z\) converges absolutely and uniformly on $\bar P$. Applying the Weierstrass theorem, we conclude that \(\mathfrak Z\) is jointly holomorphic on \(P\). In addition, since \(F_0\) is bounded on \(\overline P\), we have $\sup_{(z,\zeta)\in\overline P}|\mathfrak Z(z,\zeta)|<\infty$.

For positive real \((m,\beta)\in P\), the convolution formula \eqref{eq:convolution-Z} and the definition of $\mathcal Q_\alpha$ show that $\mathfrak Z(m,\beta)=Z(m,\beta)$. Hence \(\mathfrak Z\) is a jointly holomorphic extension of \(Z\) near \((m_0,\beta_0)\). Since \((m_0,\beta_0)\in\mathcal D\) was arbitrary, this proves $Z\in C^\omega(\mathcal D)$.

\smallskip

Finally, let \(K_0\Subset\mathcal D\). For every \(p=(m_p,\beta_p)\in K_0\), choose concentric polydiscs $P'_p\Subset P_p$ such that \(p\in P'_p\) and \(Z\) admits a jointly holomorphic extension \(\mathfrak Z_p\) to a neighborhood of \(\overline{P_p}\). By compactness, finitely many smaller polydiscs \(P'_1,\ldots,P'_N\) cover \(K_0\).

Write
\begin{equation*}
P_i=D(m_i,R_i)\times D(\beta_i,S_i), \qquad P'_i=D(m_i,r_i)\times D(\beta_i,s_i),
\end{equation*}
where \(r_i<R_i\) and \(s_i<S_i\), and set $M_i=\sup_{\overline{P_i}}|\mathfrak Z_i|<\infty$. For every \((m,\beta)\in P'_i\cap\mathbb R^2\), the iterated Cauchy integral formula yields
\begin{equation*}
|\partial_m^j\partial_\beta^k Z(m,\beta)|\le M_i j!k!(R_i-r_i)^{-j}(S_i-s_i)^{-k}.
\end{equation*}
Since the covering is finite, we obtain
\begin{equation*}
\sup_{(m,\beta)\in K_0}|\partial_m^j\partial_\beta^k Z(m,\beta)|\le C_{K_0}^{j+k+1}j!k!,
\end{equation*}
as claimed.
\end{proof}

\bigskip

To treat the original temperature-mass formulation, we keep track of the additional mass weight in the Gaussian reference. Define
\begin{equation}\label{eq:massless-weight}
\widetilde Z(m,\beta)= \int_{\{M(u)\le m\}}e^{M(u)/2+\beta\V(u)/6}\,d\mu(u).
\end{equation}

\begin{proposition}
\label{prop:joint-massless}
The function $\widetilde Z$ belongs to $C^\omega(\mathcal D)$. More generally, the weighted mass density
\begin{equation}\label{eq:mass-density}
p_Z(m,\beta)=\partial_mZ(m,\beta)=\int_{[0,m]}p_0(m-t)\,\nu_\beta(dt)
\end{equation}
is jointly real analytic on $\mathcal D$, and
\begin{equation}\label{eq:weighted-derivative}
\partial_m\widetilde Z(m,\beta)=e^{m/2}p_Z(m,\beta).
\end{equation}
\end{proposition}

\begin{proof}
Recall \eqref{eq:convolution-Z}. To justify \eqref{eq:mass-density} pointwise, extend $p_0$ by zero to the negative half line. Lemma \ref{lem:free-mass} makes this extension continuous. For fixed $m>0$ and small real $h$,
\begin{equation*}
\frac{F_0(m+h-t)-F_0(m-t)}{h} =\int_0^1 p_0(m+\theta h-t)\,d\theta.
\end{equation*}
Choose $m_+>m$ and $\varepsilon>0$ with $\beta(m_++\varepsilon)^2<\mc^2$. Then $p_0(m+\theta h-t)$ vanishes for $t>m_+$ when $|h|$ is sufficiently small, and its absolute value is bounded by $\sup_{0\le s\le m_+}p_0(s)$. Since $\nu_\beta([0,m_+])<\infty$ by Proposition~\ref{prop:joint-convolution}, dominated convergence gives \eqref{eq:mass-density}.

\smallskip

For its real analyticity, we still show that it admits a holomorphic extension. Fix $(m_0,\beta_0)\in\mathcal D$. Choose $m_+>m_0$, $\beta_1>\beta_0$ and $\varepsilon>0$ so that $\beta_1(m_++\varepsilon)^2<\mc^2$. On a sufficiently small complex polydisc about $(m_0,\beta_0)$, we have $0<\Rea z<m_+$ and $|\zeta|(|z|/\Rea z)^3<\beta_1$. As in the proof of Theorem~\ref{thm:joint-analyticity}, the series
\begin{equation*}
p_{\mathfrak Z}(z,\zeta)
=p_0(z)+\sum_{\ell\ge1}\frac{(\zeta/6)^\ell}{\ell!}\sum_{|\alpha|=3\ell}w_{\ell,\alpha}z\int_0^1p_0(z(1-s))k_\alpha(zs)\,ds
\end{equation*}
then defines a jointly holomorphic function, by the Weierstrass theorem, Proposition~\ref{prop:joint-convolution}, Lemma~\ref{lem:free-mass} together with the kernel bound. On the positive real domain, this series agrees with $p_Z$, so the latter is jointly analytic.

On the other hand, since $\partial_m Z(m,\beta)=p_Z(m,\beta)$ and $p_Z$ is continuous, for $0<a<b$ in the strict subcritical region,
\begin{equation*}
\int_{\{a<M(u)\le b\}} e^{\beta\V(u)/6}\,d\mu(u)=Z(b,\beta)-Z(a,\beta)=\int_a^b p_Z(s,\beta)\,ds.
\end{equation*}
Thus the two finite Borel measures
\begin{equation*}
\nu_1(A)=\int_{\{M(u)\in A\}}e^{\beta\V(u)/6}\,d\mu(u) = \int \ind_{A}(M(u)) e^{\beta \V/6} d\mu(u), \qquad \nu_2 (A)=\int_Ap_Z(s,\beta)\,ds
\end{equation*}
agree on all intervals $(a,b]$, $0\le a\le b< \frac{m_{\rm c}}{\sqrt{\beta}}$, and hence on all Borel subsets on $(0,\frac{m_{\rm c}}{\sqrt{\beta}})$. In particular, for any test functions $\varphi(s)$, 
\begin{equation*}
\int \varphi(M(u)) e^{\beta \V/6} d\mu(u) = \int \varphi(s) \nu_1(ds) = \int \varphi(s) \nu_2(ds) = \int \varphi(s) p_Z(s,\beta) ds.
\end{equation*}
Taking $\varphi(s) = e^{s/2}\ind_{[0,m]}$ and differentiating yields \eqref{eq:weighted-derivative}.

It remains to prove the joint analyticity of $\widetilde Z$. Fix $(m_0,\beta_0)\in\mathcal D$, and choose $\beta_1>\beta_0$ such that $\beta_1m_0^2<\mc^2$. For $\zeta$ in a sufficiently small complex neighborhood of $\beta_0$, define
\begin{equation*}
G_0(\zeta) =\int_{\{M\le m_0\}}e^{M/2+\zeta\V/6}\,d\mu.
\end{equation*}
The parameter integral theorem shows that $G_0$ is holomorphic. In a sufficiently small polydisc about $(m_0,\beta_0)$, define
\begin{equation*}
\widetilde{\mathfrak Z}(z,\zeta)=G_0(\zeta)+\int_{m_0}^z e^{w/2}p_{\mathfrak Z}(w,\zeta)\,dw.
\end{equation*}
The integral is taken along the straight segment from $m_0$ to $z$. Since its integrand is jointly holomorphic, the parameter-integral theorem shows that $\widetilde{\mathfrak Z}$ is jointly holomorphic. For positive real $(m,\beta)$ in this polydisc, \eqref{eq:weighted-derivative} gives
\begin{equation*}
\widetilde{\mathfrak Z}(m,\beta)=\widetilde Z(m_0,\beta)+\int_{m_0}^m e^{s/2}p_Z(s,\beta)\,ds=\widetilde Z(m,\beta).
\end{equation*}
Thus $\widetilde{\mathfrak Z}$ is a jointly holomorphic extension of $\widetilde Z$ near $(m_0,\beta_0)$. Since the point was arbitrary, we conclude that $\widetilde Z\in C^\omega(\mathcal D)$.
\end{proof}

Now we can prove the joint analyticity result in Theorem~\ref{thm:lrs-interior}. Recall that the change of variables $u=\sqrt b\,\phi$ yields $m=bN$ and $\beta=b^{-2}$, with analytic inverse $b=\beta^{-1/2}$, $N=m\sqrt\beta$ in the positive quadrant. The condition $\beta m^2<\mc^2$ becomes $N<\mc$. 

By \eqref{rigorous-relation}, the factor $c_0b^{-1}$ is nonzero and analytic for $b>0$. Proposition~\ref{prop:joint-massless} therefore proves joint analyticity of $Z^{\mathrm{LRS}}$.  The partition function is strictly positive, so its logarithm is jointly real analytic as well.

\section{Analyticity along the critical curve}\label{sec:critical-analyticity}

Fix $m_0>0$, $\beta_0=\mc^2/m_0^2$, then we have the tube neighborhood $\mathcal U$ with coordinates in Section~\ref{sec:common-tube}. Choose a sufficiently small fixed $d>0$. For real $m$ near $m_0$, we split the mass constraint into the strictly subcritical part $\{M\le m-d\}$ and the boundary layer $\{m-d<M\le m\}$. This gives
\begin{equation*}
\mathcal T(m)
=Z(m-d,\beta_{\mathrm c}(m))+\int_{\mathcal U\cap\{m-d<M\le m\}}e^{\beta_{\mathrm c}(m)\V/6}\,d\mu+\int_{\mathcal U^c\cap\{m-d<M\le m\}}e^{\beta_{\mathrm c}(m)\V/6}\,d\mu.
\end{equation*}
The first term is strictly subcritical, since $\beta_{\mathrm c}(m)(m-d)^2<\mc^2$, and is therefore analytic in $m$ by Theorem~\ref{thm:joint-analyticity}. It remains to treat the two contributions from the boundary layer.

Inside the tube, we use the coordinates
\begin{equation*}
u=a\mathcal R_{x,\theta}\bar q_\delta+w, \qquad M(u)=a^2\mc+\|w\|_2^2.
\end{equation*}
Introducing the mass deficit $D=m-M(u)$, we have
\begin{equation*}
a=\sqrt{\frac{m-D-\|w\|_2^2}{\mc}}, \qquad da=-\frac{dD}{2\mc a}.
\end{equation*}
Thus the moving condition $m-d<M(u)\le m$ becomes the fixed interval $0\le D< d$. After this change of variables, the integration takes place over the fixed domain
\begin{equation*}
0<\delta<\delta_0,\quad x\in\mathbb T,\quad0\le\theta<2\pi,\quad 0\le D<d,\quad \|w\|_2<r,
\end{equation*}
and the mass parameter enters only through the integrand $\mathcal K(m,D,\delta,x,\theta,w)$. See \eqref{real-change-formula} and \eqref{eq:frame-exponent}. Then the rigidity of holomorphic functions under parameter integral turns this problem into a uniform control of the integral, as established in Proposition~\ref{prop:E-core} below.

Outside the tube, Proposition~\ref{prop:inputs} gives an enhanced integrability in $\beta$. But we no longer have an amplitude to absorb the moving mass level set. To overcome this, we construct an exact mass shift map \eqref{eq:mass-shift}. Moreover, its derivative is locally of finite rank, which allows us to use the finite rank Gaussian substitution formula. We can therefore construct the jointly holomorphic extension of this part. The details are presented below.

\subsection{Inside the tube.}
\begin{proposition}\label{prop:E-core}
For sufficiently small fixed $d>0$, the function
\begin{equation*}
C_{\mathrm{in}}(m)= \int_{\mathcal U\cap\{m-d<M<m\}} e^{\beta_{\mathrm c}(m)\V/6}\,d\mu
\end{equation*}
has a holomorphic extension to a disk about $m_0$ whose radius is independent of the scale.
\end{proposition}

\begin{proof}
Fix $d,r,\delta_0,\varrho$. By \eqref{eq:frame-exponent}, both $\mathcal J_D$ and $e^{\Phi_{\delta,x,\theta}}$, and hence $\mathcal K(z,D,\delta,x,\theta,w)$, are holomorphic in $z$ on the disk $D(m_0,\varrho)$ for every fixed $(D,\delta,x,\theta,w)$.

With the fixed tube coordinates and mass deficit interval, define
\begin{equation}\label{eq:core-extension}
\mathcal C_{\mathrm{in}}(z)
= \int_0^{\delta_0}\int_\T\int_0^{2\pi}\int_0^d \int_{\|w\|_2<r} \mathcal K(z,D,\delta,x,\theta,w)\, d\mu_{\delta,x,\theta}^{\mathrm n}(w)\, dD\,d\theta\,dx\,d\delta .
\end{equation}
The normal laws form a Borel probability kernel, independent of $z$. Moreover, applying Theorem~\ref{thm:joint} with $\zeta=0$ and $\varepsilon=\sqrt2/2$ in \eqref{eq:joint}, and using the finiteness of the $x$ and $\theta$ integration domains, we obtain
\begin{equation}
\begin{aligned}
&\int_0^{\delta_0}\int_\T\int_0^{2\pi}\int_0^d \int_{\|w\|_2<r} \sup_{|z-m_0|<\varrho} |\mathcal K(z,D,\delta,x,\theta,w)|d\mu_{\delta,x,\theta}^{\mathrm n}(w)\, dD\,d\theta\,dx\,d\delta\\
\le& C\int_0^{\delta_0} \delta^{-8}e^{-\sqrt2/(2\delta)}\,d\delta <\infty.
\end{aligned}
\end{equation}
Lemma~\ref{lem:parameter-integral} therefore shows that $\mathcal C_{\mathrm{in}}(z)$ is holomorphic on $D(m_0,\varrho)$.

Finally, for real $m$, the identification of $\mathcal C_{\mathrm{in}}(m)$ with $C_{\rm in}(m)$ follows from \eqref{real-change-formula} with $F\equiv1$. This completes the proof.
\end{proof}

\subsection{Outside the tube.}

For the remaining part, we work on $\mathcal U^c$. Proposition~\ref{prop:inputs} supplies a fixed mass interval $I$ about $m_0$ and a larger integrable bound $\beta_+>\beta_0$ outside the tube. However, this enhanced integrability in $\beta$ is valid when the symmetry and random structure of $X$ are restricted. The moving level set of mass also rises as an obstacle.

Despite the difficulty, our goal on $\mathcal U^c$ is to prove that the weighted push forward of the Gaussian measure under the mass map has a jointly analytic density near $(m_0,\beta_0)$. More precisely, for Borel sets $B$ in a neighborhood of $m_0$, consider
\begin{equation*}
\nu^{\rm out}_\beta(B)=\int_{\mathcal U^c}\ind_{\{M(u)\in B\}} e^{\beta\V(u)/6}\,d\mu(u).
\end{equation*}
We seek a jointly analytic function $g_{\rm out}(s,\beta)$ such that $d\nu^{\rm out}_\beta(s)=g_{\rm out}(s,\beta)\,ds$.

The guiding idea is to transport mass levels by a family of changes of variables $S_t$ satisfying the exact identity
\begin{equation*}
M(S_tu)=M(u)+t.
\end{equation*}
To construct such a map, we first need a direction $h(u)$ transverse to the mass levels, with $DM(u)[h(u)]=2\ip{u}{h(u)}>0$, and then move along this direction:
\begin{equation*}
S_t(u)=u+c_t(u)h(u).
\end{equation*}
The scalar $c_t(u)$ is chosen so that the quadratic mass identity holds exactly. In particular, a field $u$ of mass $M(u)$ is transported to mass $s$ by taking $t=s-M(u)$.

This is a nonlinear Gaussian change of variables of Ramer type \cite{Ramer,OhTzvetkovRamer}. However, a direct use of its usual quasi-invariance conclusion would not by itself give the parameter holomorphy and uniform integrable bound required here. We therefore construct $h$ explicitly so that its derivative is locally finite rank. Then $D_E(c_th)(u)$ is also locally finite rank, and the Jacobian determinant is an ordinary finite rank Fredholm determinant that can be studied directly as a holomorphic function of $t$.

\subsubsection{A controlled direction for changing mass}

We begin by constructing the non-degenerate direction. Choosing a direction with $DM(u)[h(u)]\ne0$ is an essential idea from Malliavin calculus, where such directions are used to study the regularity of laws of Gaussian functionals \cite{BogachevMalliavin}.

Let $I_0=[m_-,m_+]\Subset(0,\infty)$ be a slightly larger interval about $m_0$. Choose $a_*>0$ with $2a_*<m_-/2$, and a smooth nondecreasing function $\psi$ that is zero on $[0,a_*]$ and one on $[2a_*,\infty)$. Define
\begin{equation*}
\begin{aligned}
w_0(u)&=\psi(M(u))-\psi(\|P_{>1}u\|_2^2),\\
w_j(u)&=\psi(\|P_{>2^{j-1}}u\|_2^2)-\psi(\|P_{>2^j}u\|_2^2),\qquad j\ge1,
\end{aligned}
\end{equation*}
and set
\begin{equation*}
h_{\rm ad}(u)=\sum_{j\ge0}w_j(u)\mathsf F_{2^{j+1}}u.
\end{equation*}
Here $\mathsf F_N$ is the Fej\'er multiplier $(1-|n|/(N+1))_+$. It is positive and contractive on every $L^p$, $1\le p\le\infty$. The weights are nonnegative and, since $\|P_{>2^j}u\|_2^2\downarrow0$,
\begin{equation*}
\sum_{j=0}^N w_j(u) =\psi(M(u))-\psi(\|P_{>2^N}u\|_2^2)\longrightarrow1 \qquad(M(u)\in I_0).
\end{equation*}
The sum is locally finite in $E$: once $\|P_{>2^N}u\|_2^2<a_*$, this inequality persists in an $L^2$ neighborhood, and $w_j=0$ there for $j>N$. Then the following properties hold

\begin{lemma}
\label{lem:E-adaptive}
On $M\in I_0$,
\begin{equation}\label{eq:adaptive-bounds}
\|h_{\rm ad}\|_2+\|D_Eh_{\rm ad}\|\le C,\qquad \|h_{\rm ad}\|_6\le\|u\|_6,\qquad \ip{u}{h_{\rm ad}}\ge(m_--2a_*)/2.
\end{equation}
Define $j_{\mathrm{ad}}(u)=\min\{j\ge0:\|P_{>2^j}u\|_2^2\le a_*\}$, $N_{\mathrm{ad}}(u)=2^{j_{\mathrm{ad}}(u)+1}$, and $E_{\mathrm{ad}}(u)=\|P_{\le N_{\mathrm{ad}}(u)}u\|_H^2$. Both the range of $h_{\rm ad}(u)$ and $D_Eh_{\rm ad}(u)$ lie in $P_{\le N_{\mathrm{ad}}(u)}E$, and
\begin{equation}\label{eq:random-energy}
\operatorname{rank}D_Eh_{\rm ad}(u)\leq C(N_{\rm ad}+1), \quad \int e^{\eta_0(E_{\mathrm{ad}}(u)+N_{\mathrm{ad}}(u))}\,d\mu(u)<\infty
\end{equation}
for some $\eta_0>0$.
\end{lemma}

\begin{proof}
Write $\mathcal P_j(u) = \|P_{>2^j}u\|_2^2$ for simplicity. If $w_j>0$, then $\mathcal P_j<2a_*$ and the multiplier $\mathsf F_{2^{j+1}}$ is at least $1/2$ on $|n|\le 2^j$. Hence,
\[
\ip{u}{\mathsf F_{2^{j+1}}u}\ge \frac12\sum_{|n|\le 2^j}|\hat{u}(n)|^2 = \frac{1}{2}(M(u)-\mathcal P_j(u))\ge \frac{m_- - 2a_*}{2}
\]
Summing over $j$ proves the lower bound of $\ip{u}{h_{\rm ad}}$. 

Since $w_j\ge0$, $\sum_jw_j=1$, and each Fej\'er multiplier is $L^p$-contractive, we have $\|h_{\rm ad}(u)\|_p\le\|u\|_p$ for $p=2,6$. For its derivative, note that for real $t$,
\[
 \mathcal P_j(u+tv)=\mathcal P_j(u)+2t\ip{P_{>2^j}u}{P_{>2^j}v}+t^2\|P_{>2^j}v\|_2^2,
\]
so the chain and product rules give
\[
 \begin{aligned}
 D\mathcal P_j(u)[v]&=2\ip{P_{>2^j}u}{P_{>2^j}v},\\
 D_E[\psi(\mathcal P_j(u))\Delta_j u][v]
 &=\psi(\mathcal P_j(u))\Delta_jv+\psi'(\mathcal P_j(u))D\mathcal P_j(u)[v]\,\Delta_j u,
 \end{aligned}
\]
where we write $\Delta_j=\mathsf F_{2^{j+2}}-\mathsf F_{2^{j+1}}$. Since the Fej\'er symbols increase with their cutoff frequency, $\Delta_j$ are positive Fourier multipliers. Then use
\[
 h_{\rm ad}=F_{2}u+\sum_{j\ge0}\psi(\mathcal P_j)(\mathsf F_{2^{j+2}}-\mathsf F_{2^{j+1}})u.
\]
Consequently,
\[
 D_Eh_{\rm ad}(u)[v]
 =\left(F_{2}+\sum_j\psi(\mathcal P_j(u))\Delta_j\right)v
   +\sum_j\psi'(\mathcal P_j(u))D\mathcal P_j(u)[v]\,\Delta_j u.
\]
The sums may be differentiated termwise because they are locally finite in $E$. 

For the first term, since $0\le\psi\le1$ and $\mathsf F_2+\sum_{j\ge0}\Delta_j\le I$ as quadratic forms, the symbol of the multiplier $\mathsf F_2+\sum_j\psi(\mathcal P_j(u))\Delta_j$ lies in $[0,1]$. Hence $\left\|\left(\mathsf F_2+\sum_j\psi(\mathcal P_j(u))\Delta_j\right)v\right\|_2\le\|v\|_2$.

For the second term, positivity of $\Delta_j$ gives, for every
$z\in E$,
\[
\begin{aligned}
\sum_j|\ip{z}{\Delta_j u}|
&\le \sum_j\ip{z}{\Delta_jz}^{1/2}\ip{u}{\Delta_ju}^{1/2}\\
&\le\left(\sum_j\ip{z}{\Delta_jz}\right)^{1/2}\left(\sum_j\ip{u}{\Delta_ju}\right)^{1/2}\le\|z\|_2\|u\|_2.
\end{aligned}
\]
Moreover, $|D\mathcal P_j(u)[v]|=2|\ip{P_{>2^j}u}{P_{>2^j}v}|\le2\|u\|_2\|v\|_2$. Consequently, by the $L^2$ duality,
\[
\begin{aligned}
\left\|\sum_j\psi'(\mathcal P_j(u))D\mathcal P_j(u)[v]\,\Delta_j u\right\|_2
&=\sup_{\|z\|_2=1}\left|\sum_j\psi'(\mathcal P_j(u))D\mathcal P_j(u)[v]\,
\ip{z}{\Delta_j u}\right|\\
&\le\sup_j|\psi'(\mathcal P_j(u))D\mathcal P_j(u)[v]|\sup_{\|z\|_2=1}\sum_j|\ip{z}{\Delta_j u}|\\
&\le2\|\psi'\|_\infty\|u\|_2^2\|v\|_2.
\end{aligned}
\]
Combining the two estimates, we obtain
\[
\|D_Eh_{\rm ad}(u)[v]\|_2\le\bigl(1+2\|\psi'\|_\infty M(u)\bigr)\|v\|_2
\]
uniformly bounded on the mass interval.

By definition, $\mathcal P_j\le a_*$ for $j\ge j_{\mathrm{ad}}(u)$ and $\psi=\psi'=0$ on $[0,a_*]$, so the sums above involving these indices vanish with their derivatives. The remaining multipliers are supported in $|n|\le2^{j_{\mathrm{ad}}(u)+1}=N_{\mathrm{ad}}(u)$. Hence
\[
\operatorname{rank} D_Eh_{\rm ad}(u)\le C(N_{\rm ad}+1).
\]
The same holds for $h_{\rm ad}(u)$.

On the other hand, for a dyadic $N>2$, the event $\{u:N_{\mathrm{ad}}(u)=N\}$ implies 
$$\|P_{>N/4}u\|_2^2 = \mathcal P_{j_{\rm ad}-1}(u)>a_*.$$
On this event, $E_{\mathrm{ad}}(u)=\|P_{\le N}u\|_H^2$, with $N$ now fixed. For fixed sufficiently small $\eta,c>0$, 
\[
 \int_{N_{\mathrm{ad}}(u)=N}e^{\eta E_{\mathrm{ad}}(u)}\,d\mu(u)
 \le \int e^{\eta\|P_{\le N}u\|_H^2+cN^2(\|P_{>N/4}u\|_2^2-a_*)}\,d\mu(u).
\]
To estimate this joint Gaussian moment, use the normalization $\widehat u(n)=\sqrt{2/(1+4\pi^2n^2)}\,g_n$ from \eqref{eq:gaussian}, where the $g_n$ are independent standard complex Gaussians and $\mathbb E e^{s|g_n|^2}=(1-s)^{-1}$ for $s<1$. A direct computation gives
\[
 \int e^{\eta\|P_{\le N}u\|_H^2+cN^2\|P_{>N/4}u\|_2^2}\,d\mu(u)=\prod_{n\in\Z}\left(1-2\eta\mathbf1_{\{|n|\le N\}}-\frac{2cN^2}{1+4\pi^2n^2}\mathbf1_{\{|n|>N/4\}}\right)^{-1}
\]
for $2\eta+8c/\pi^2\le1/2$. Using $-\log(1-s)\le2s$ for $0\le s\le1/2$, we obtain
\[
\log \int e^{\eta\|P_{\le N}u\|_H^2+cN^2\|P_{>N/4}u\|_2^2}\,d\mu(u)\leq 4\eta(2N+1) +4cN^2\sum_{|n|>N/4}\frac1{1+4\pi^2n^2}\leq CN,
\]
where $\sum_{|n|>N/4}(1+4\pi^2n^2)^{-1}\le C/N$. Therefore
\[
 \int_{N_{\mathrm{ad}}(u)=N}e^{\eta E_{\mathrm{ad}}(u)}\,d\mu(u)\le e^{-ca_*N^2+CN}.
\]
Moreover, for $0<\eta_0\leq \eta$,
\[
\int_{N_{\mathrm{ad}}(u)=N}e^{\eta_0 (E_{\mathrm{ad}}(u)+N_{\rm ad})}\,d\mu(u)\le e^{-ca_*N^2+C'N}.
\]
Summing over dyadic N proves \eqref{eq:random-energy}. 
\end{proof}

\medskip

Choose smooth scalar cutoffs $0\le\chi_{\rm sc},\chi_{\rm rem}\le1$, each equal to 1 on $[0,1]$, vanishing respectively on $[3/2,\infty)$ and $[9/4,\infty)$. Choose also a smooth amplitude cutoff $0\le\chi_{\rm amp}\le1$,  equal to 1 on the amplitudes arising from the relevant mass interval and supported strictly inside the enlarged amplitude interval. On the enlarged tube $\mathcal U(2\delta_0,2r)$, define
\begin{equation*}
\chi_{\mathcal U}(u)= \chi_{\rm sc}(\delta(u)/\delta_0)\, \chi_{\rm rem}(\|w(u)\|_2^2/r^2)\, \chi_{\rm amp}(a(u)),
\end{equation*}
and extend it by 0 outside the enlarged tube. We first verify that this
extension is $C^1$ on $E$. By Lemma~\ref{lem:E-tube},
\begin{equation*}
 \|D_E\delta(u)\|\le C\delta(u),\qquad\|D_Ea(u)\|\le C,\qquad\|D_Ew(u)\|\le 1+\|D_E(c\circ p)(u)\|\le C.
\end{equation*}
Consequently,
\begin{equation*}
 \bigl\|D_E[\chi_{\rm sc}(\delta(u)/\delta_0)]\bigr\|
 \le \|\chi_{\rm sc}'\|_\infty\frac{C\delta(u)}{\delta_0}\le C
\end{equation*}
on the support of $\chi_{\rm sc}'$. The remainder and amplitude factors are treated using
\[
 |D_E\|w\|_2^2|\le 2\|w\|_2\|D_Ew\|,
 \qquad \|D_Ea\|\le C.
\]
Hence $\|D_E\chi_{\mathcal U}\|\le C$ wherever the coordinates are defined. It remains to justify the extension across the zero-scale boundary. Suppose that $u_n\to u$ strongly in $E$, where
\[
 u_n=c(p_n)+w_n,\qquad\delta_n\to0,\qquad\|w_n\|_2\le \frac32r.
\]
After passing to a subsequence, the amplitudes converge to some $a\in\overline{\mathcal A}$, and
\[
 c(p_n)\rightharpoonup0\quad\text{in }E,\qquad
 \|c(p_n)\|_2^2=a_n^2\mc\longrightarrow a^2\mc.
\]
Since $u_n\to u$ strongly in $E$, it follows that
\[
\|w_n\|_2^2=\|u_n\|_2^2+\|c(p_n)\|_2^2-2\operatorname{Re}\langle u_n,c(p_n)\rangle\longrightarrow \|u\|_2^2+a^2\mc\ge a_{\min}^2\mc,
\]
where $a_{\min}=\inf\mathcal A>0$. Choose the tube radius $r$ so small that
\[
 \left(\frac32r\right)^2<a_{\min}^2\mc.
\]
This contradicts $\|w_n\|_2\le 3r/2$. Thus no sequence in the nonzero support of $\chi_{\mathcal U}$ with $\delta_n\to0$ can converge strongly in $E$.

Consequently, the scale is locally bounded away from zero wherever
the extension needs to be checked. At all other coordinate boundaries,
the scalar cutoffs vanish in a neighborhood of the boundary.
Together with the preceding derivative bounds, this proves that
the zero extension of $\chi_{\mathcal U}$ is $C^1$ on $E$.

Moreover, $\chi_{\mathcal U}c(p)$ is locally $C^1$ as a map
from $E$ into $H^2$, and its derivative has rank at most five,
since it depends on the four modulation parameters and one scalar
cutoff. Extend $\chi_{\mathcal U}c(p)$ by zero outside the enlarged
tube and put
\begin{equation}\label{eq:blended-direction}
 h(u)=\chi_{\mathcal U}(u)c(p(u))+(1-\chi_{\mathcal U}(u))h_{\rm ad}(u).
\end{equation}
This extension is locally $C^1$ from $E$ into $H^2$.

\begin{lemma}
\label{lem:E-direction}
On $M\in I_0$, with $L(u)=\ip{u}{h(u)}$,
\begin{align}
&L(u)\ge c_0>0,\qquad \|h(u)\|_2+\|D_Eh(u)\|\le C,\notag\\
&\|h(u)\|_6\le C\|u\|_6,\qquad \operatorname{rank}D_Eh(u)\le C(N_{\mathrm{ad}}(u)+1), \label{eq:direction-L2}\\
&\|h(u)\|_H^2+|\ip{u}{\mathsf Ah(u)}| \le C\bigl(1+\V(u)/6+E_{\mathrm{ad}}(u)\bigr). \label{eq:direction-energy}
\end{align}
Here the pairing in \eqref{eq:direction-energy} is the classical $L^2$ inner product, with $h(u)\in H^2$ locally.
\end{lemma}
\begin{proof}
Since $c(p(u))=a e^{i\theta}\bar q_{\delta,x}$, the orthogonal condition gives
\begin{equation*}
\ip{u}{c(p(u))}=\ip{c(p(u))+w}{c(p(u))}=\|c(p(u))\|_2^2=a^2\mc.
\end{equation*}
Since $0\le\chi_{\mathcal U}\le1$, the lower bound in \eqref{eq:adaptive-bounds} implies
\begin{equation*}
L(u)=\chi_{\mathcal U}(u)\|c(p(u))\|_2^2 +(1-\chi_{\mathcal U}(u))\ip{u}{h_{\rm ad}(u)} \ge\min\{a_{\min}^2\mc,(m_--2a_*)/2\}>0.
\end{equation*}
Similarly, the convexity gives $\|h\|_2\le C$ and $\|h\|_6\le C\|u\|_6$, once the corresponding bounds for $c(p(u))$ are established. In addition,
\begin{equation*}
D_Eh(u)[v]
=\chi_{\mathcal U}(u)D_E(c\circ p)(u)[v] +(1-\chi_{\mathcal U}(u))D_Eh_{\rm ad}(u)[v] + D_E\chi_{\mathcal U}(u)[v](c(p(u))-h_{\rm ad}(u)),
\end{equation*}
so its uniform $L^2$ bounds and the rank bound follow from \eqref{eq:adaptive-bounds}, Lemma~\ref{lem:E-tube}, and $\operatorname{rank}D_E(c\circ p)(u)\le4$. In fact,
\begin{equation*}
\|D_Eh\|\le C,\qquad \operatorname{rank}D_Eh\le \operatorname{rank}D_Eh_{\rm ad}+4+1\le C(N_{\mathrm{ad}}(u)+1).
\end{equation*}

On the enlarged tube, choose an interval $I_{\delta,x}$ centered at $x$ with $|I_{\delta,x}|=C\delta$, so that $\|c(p(u))\|_{L^2(I_{\delta,x})}\ge c>0$ uniformly in the admissible amplitudes. By taking $r$ sufficiently small, we have
\begin{equation*}
\int_{I_{\delta,x}}|u|^2
\ge\bigl(\|c(p(u))\|_{L^2(I_{\delta,x})}-\|w\|_2\bigr)^2
\ge c, \qquad \V(u)
\ge\frac{\bigl(\int_{I_{\delta,x}}|u|^2\bigr)^3} {|I_{\delta,x}|^2}
\ge c\delta^{-2}.
\end{equation*}
The profile bounds $\|c(p(u))\|_6\le C\delta^{-1/3}$, $\|c(p(u))\|_H^2\le C\delta^{-2}$, and $\|\mathsf A c(p(u))\|_2\le C\delta^{-2}$ therefore imply
\begin{equation*}
\begin{aligned}
\|c(p(u))\|_6
&\le C\|u\|_6,\\
\|c(p(u))\|_H^2+|\ip{u}{\mathsf A c(p(u))}|
&\le\|c(p(u))\|_H^2+|\ip{w}{\mathsf A c(p(u))}|+\|c(p(u))\|_H^2\\
&\le C\delta^{-2}\le C\V(u)/6.
\end{aligned}
\end{equation*}
For the adaptive direction, its multiplier is nonnegative, bounded by 1, and supported in $|n|\le N_{\mathrm{ad}}(u)$. Consequently
\begin{equation*}
\|h_{\rm ad}\|_H^2\le E_{\mathrm{ad}}(u),\qquad 0\le\ip{u}{\mathsf Ah_{\rm ad}}\le E_{\mathrm{ad}}(u).
\end{equation*}
Finally, the convex combination yields
\begin{equation*}
\begin{aligned}
\|h\|_H^2&\le2\|c(p(u))\|_H^2+2\|h_{\rm ad}\|_H^2,\\
|\ip{u}{\mathsf Ah}|&\le |\ip{u}{\mathsf A c(p(u))}|+|\ip{u}{\mathsf Ah_{\rm ad}}|.
\end{aligned}
\end{equation*}
Together with the preceding bounds this proves \eqref{eq:direction-energy}.
\end{proof}

\subsubsection{Exact mass shifts and the Jacobians}

We aim to apply the following exact substitution for locally finite rank shifts.

\begin{lemma}
\label{lem:rank-substitution}
Let $g:E\to H^2$ be continuously differentiable, suppose that $\sup_u\|D_Eg(u)\|\le q<1$, and suppose that $\operatorname{rank}D_Eg$ is bounded on a neighborhood of each point of $E$. Then $T=I+g$ is a global $C^1$ diffeomorphism of $E$. The finite rank determinant $\det(I+D_Eg(u))$ is positive, and
\begin{equation}\label{eq:general-Jacobian}
\mathcal J_g(u)=\det(I+D_Eg(u)) \exp\left[-\ip{u}{\mathsf Ag(u)}-\tfrac12\|g(u)\|_H^2\right]
\end{equation}
 satisfies for every Borel $B\subset E$ and nonnegative Borel $f$,
\begin{equation}\label{eq:general-substitution}
\int_B f(Tu)\mathcal J_g(u)\,d\mu(u)=\int_{T(B)}f(v)\,d\mu(v).
\end{equation}
\end{lemma}

\begin{proof}
The uniform bound $\|D_Eg\|\le q<1$ implies that $g$ is globally $q$-Lipschitz. For each $v$, the equation $u=v-g(u)$ has a unique solution $u$ by contraction, so $T=I+g$ is globally invertible. Moreover,
\begin{equation*}
\|T(u_1)-T(u_2)\|_2\ge(1-q)\|u_1-u_2\|_2 \ \Rightarrow \ \|T^{-1}(v_1)-T^{-1}(v_2)\|_2\le (1-q)^{-1}\|v_1-v_2\|_2.
\end{equation*}
On the other hand,
\begin{equation*}
(D_E T)^{-1} = (I+D_Eg)^{-1} = \sum_{k=0}^\infty (-D_Eg)^k,
\end{equation*}
the inverse function theorem gives a local $C^1$ inverse of $T=I+g$, which coincides with the global inverse near every $u\in E$. Therefore, $T$ is a global $C^1$ diffeomorphism.

Before proving \eqref{eq:general-substitution}, also note that the determinant $\det(I+D_Eg)$ in \eqref{eq:general-Jacobian} is positive. Indeed, the finite rank operators $I+sD_Eg$, $0\le s\le1$, are invertible, so their real determinants cannot change sign from the value 1 at $s=0$.

\smallskip
\noindent\emph{Step 1: Finite-dimensional substitutions.} Define
\begin{equation*}
T_N(u)=u+P_Ng(u).
\end{equation*}
The maps $T_N$ are global diffeomorphisms and their inverses have Lipschitz constants at most $(1-q)^{-1}$. 

Write $u=y+z$, where $y=P_Nu$ and $z=(I-P_N)u$. The low and high Gaussian parts are independent. Hence
\begin{equation*}
d\mu(u) = d\mu_{\le N}(y) d\mu_{>N}(z),
\end{equation*}
where the low frequency Gaussian density is proportional to $e^{-\langle\mathsf Ay,y\rangle/2}$ and $P_N$ commutes with $\mathsf A$. For each fixed $z$, the map
\begin{equation*}
G_{N,z}(y)=y+P_Ng(y+z)
\end{equation*}
is a diffeomorphism on $P_NE$ with Jacobian $\det_{P_NE}(I+P_ND_Eg(u)|_{P_NE})>0$. Meanwhile, 
\begin{equation*}
T_N(u)=T_N(y+z) = G_{N,z}(y) + z \ \Rightarrow \ T_N^{-1}(u) = G_{N,z}^{-1}(y)+z
\end{equation*}
Write
\begin{equation}\label{finite-frequency-Jacobian}
\mathcal J_N(u)
=\det_{P_NE}\bigl(I+P_ND_Eg(u)|_{P_NE}\bigr)\exp\left[ -\langle u,\mathsf AP_Ng(u)\rangle-\frac12\|P_Ng(u)\|_H^2 \right]
>0.
\end{equation}
Now the finite dimensional Gaussian change of variables $y'=G_{N,z}(y)$ gives, for bounded nonnegative continuous $f,\psi$,
\begin{equation*}
\begin{aligned}
&\int_{P_NE} f(G_{N,z}(y)+z)\psi(y+z)\mathcal J_N(y+z)\,d\mu_{\le N}(y)\\
=&C_N\int_{P_NE}f(G_{N,z}(y)+z)\psi(y+z)\det DG_{N,z}(y)e^{-\frac12\langle\mathsf Ay,y\rangle-\langle\mathsf Ay,P_Ng(y+z)\rangle-\frac12\|P_Ng(y+z)\|_H^2}\,dy\\
=&C_N\int_{P_NE}f(G_{N,z}(y)+z)\psi(y+z)\det DG_{N,z}(y)e^{-\frac12\langle\mathsf A G_{N,z}(y),G_{N,z}(y)\rangle}\,dy\\
=&C_N\int_{P_NE}f(y'+z)\psi(G_{N,z}^{-1}(y')+z)e^{-\frac12\langle\mathsf Ay',y'\rangle}\,dy'\\
=&\int_{P_NE}f(y'+z)\psi(G_{N,z}^{-1}(y')+z)\,d\mu_{\le N}(y').
\end{aligned}
\end{equation*}
Integrating over $d\mu_{>N}(z)$ gives
\begin{equation}\label{localized-finite-substitution}
\int f(T_Nu)\psi(u)\mathcal J_N(u)\,d\mu(u) =\int f(v)\psi(T_N^{-1}v)\,d\mu(v).
\end{equation}

\smallskip
\noindent\emph{Step 2: Local formula.} We aim to let $N\to \infty$ to get a local version of the desired change of variables formula. Then a uniform control of the Jacobian \eqref{finite-frequency-Jacobian} is required.

For each point $u_0\in E$, there is a bounded open neighborhood $V$ on which, for fixed $M,k<\infty$ and $u\in V$,
\begin{equation*}
\|u\|_2+\|\mathsf Ag(u)\|_2\le M,\qquad \operatorname{rank}D_Eg(u)\le k.
\end{equation*}
Note that $\det_{P_NE}\bigl(I+P_ND_Eg(u)|_{P_NE}\bigr) = \det_{E}\bigl(I+P_ND_Eg(u)P_N\bigr)$, while the operator $P_ND_Eg(u)P_N$ has rank at most $k$ and operator norm at most $q$ on $V$. Its nonzero complex eigenvalues therefore have modulus at most $q$, giving 
\begin{equation*}
\det_{P_NE}\bigl(I+P_ND_Eg(u)|_{P_NE}\bigr)\leq (1+q)^k.
\end{equation*}
Moreover, $\big|\ip{u}{\mathsf AP_Ng(u)}\big| \le\|u\|_2\|\mathsf Ag(u)\|_2$, while $\|P_Ng(u)\|_H^2\le\|g(u)\|_H^2\le\|\mathsf Ag(u)\|_2^2$. Consequently,
\begin{equation}
0<\mathcal J_N(u)\le(1+q)^k e^{M^2},
\end{equation}
for $u\in V$ and uniformly in $N$. 

On the other hand, at a fixed $u$, we can write $D_Eg(u)=\sum_{j=1}^{k_u}v_j\otimes\ell_j$, where $k_u = \operatorname{rank}D_Eg(u)$, the $\ell_j$ are bounded real linear functionals on $E$ and $v_j\in E$. By the Riesz representation, each $\ell_j\in E^*$ has a unique representative $\ell_j^\sharp\in E$ such that $\ell_j(h)=\langle h,\ell_j^\sharp\rangle_E$. Thus we have
\begin{equation*}
(v\otimes \ell^\sharp)[h]
=\langle h,\ell^\sharp\rangle_E \ v
= \ell(h)v
= v\otimes\ell[h], \qquad \|v\otimes \ell\|_{\mathfrak S_1}
= \|v\otimes \ell^\sharp\|_{\mathfrak S_1}
=\|v\|_2\|\ell^\sharp\|_2.
\end{equation*}
where $\|\cdot\|_{\mathfrak S_1}$ is the trace norm on $E$. Then
\begin{equation*}
\begin{aligned}
\|P_ND_Eg(u)P_N-D_Eg(u)\|_{\mathfrak S_1} =&\left\| \sum_{j=1}^{k_u} \left(P_Nv_j\otimes P_N\ell_j^\sharp -v_j\otimes\ell_j^\sharp\right) \right\|_{\mathfrak S_1}\\
=&\left\| \sum_{j=1}^{k_u} \left((P_N-I)v_j\otimes\ell_j^\sharp +P_Nv_j\otimes(P_N-I)\ell_j^\sharp\right) \right\|_{\mathfrak S_1}\\
\le&\sum_{j=1}^{k_u} \left( \|(I-P_N)v_j\|_2\|\ell_j^\sharp\|_2 +\|P_Nv_j\|_2\|(I-P_N)\ell_j^\sharp\|_2 \right)\longrightarrow0,
\end{aligned}
\end{equation*}
since $P_N\to I$ strongly on $E$ and the sum is finite. Consequently, by continuity of the Fredholm determinant in the trace norm,
\begin{equation*}
\det(I+P_ND_Eg(u)P_N)\longrightarrow \det(I+D_Eg(u)).
\end{equation*}
In particular, $\mathcal J_N(u)$ in \eqref{finite-frequency-Jacobian} converges to $\mathcal J_g(u)$ in \eqref{eq:general-Jacobian}. Also $T_Nu\to Tu$, and
\begin{equation}\label{eq:inverse-convergence}
\begin{aligned}
\|T_N^{-1}v-T^{-1}v\|_2&\le \frac{\|v-T_N(T^{-1}v)\|_2}{1-q} = \frac{\|(T-T_N)(T^{-1}v)\|_2}{1-q}\\
&\le\frac{\|(I-P_N)g(T^{-1}v)\|_2}{1-q}\longrightarrow0.
\end{aligned}
\end{equation}

Fix the neighborhood $V$ and constants $M,k$ as above, and choose a bounded nonnegative continuous function $\psi$ with $\operatorname{supp}\psi\subset V$. For bounded continuous $f$, the integrands in \eqref{localized-finite-substitution} are bounded by
\begin{equation*}
\begin{aligned}
|f(T_Nu)\psi(u)\mathcal J_N(u)| &\le\|f\|_\infty\|\psi\|_\infty(1+q)^k e^{M^2},\\
|f(v)\psi(T_N^{-1}v)| &\le\|f\|_\infty\|\psi\|_\infty.
\end{aligned}
\end{equation*}
respectively, uniformly in $N$. Since $\mu$ is a probability measure, these bounds are integrable. Together with the pointwise convergences established above, dominated convergence in \eqref{localized-finite-substitution} yields
\begin{equation}\label{localized-limit-substitution}
\int f(Tu)\psi(u)\mathcal J_g(u)\,d\mu(u) =\int f(v)\psi(T^{-1}v)\,d\mu(v).
\end{equation}

\smallskip
\noindent\emph{Step 3: Globalization.} To remove the localization, choose a countable locally finite continuous partition of unity $\{\psi_j\}_{j\ge1}$ subordinate to the neighborhoods constructed above. Such a partition exists since $E$ is a separable metric space and hence paracompact. Applying \eqref{localized-limit-substitution} to each $\psi_j$ and summing by Tonelli gives
\begin{equation*}
\int f(Tu)\mathcal J_g(u)\,d\mu(u)=\int f(v)\,d\mu(v).
\end{equation*}

As in the proof of Lemma~\ref{lem:exact-tube}, the identity extends to all nonnegative Borel $f$ by uniqueness of finite Borel measures.
\end{proof}

\smallskip

To construct a $g(u)$ that satisfies the above condition, write $H_0(u)=\|h(u)\|_2^2$. For a complex $t$ in a fixed small disk, define
\begin{equation}\label{eq:mass-shift}
c_t(u)=\frac{t}{L(u)+\sqrt{L(u)^2+tH_0(u)}},\qquad S_t(u)=u+g_t(u),\qquad g_t(u)=c_t(u)h(u),
\end{equation}
where the square root equals $L(u)>0$ at $t=0$. Then
\begin{equation}\label{mass-shift-map}
M_{\C}(u+c_th)=M(u)+2c_tL+c_t^2H_0=M(u)+t.
\end{equation}
Differentiating at fixed $t$ in a direction $v\in E$ gives
\begin{equation*}
\begin{aligned}
D_EL(u)[v]&=\ip{v}{h(u)}+\ip{u}{D_Eh(u)[v]},\\
D_EH_0(u)[v]&=2\ip{h(u)}{D_Eh(u)[v]},\\
D_Ec_t(u)[v]&=-\frac{c_tD_EL(u)[v]+\frac12c_t^2D_EH_0(u)[v]}{L(u)+c_t(u)H_0(u)}.
\end{aligned}
\end{equation*}
On the mass interval, $\|u\|_2$, $\|h\|_2$, and $\|D_Eh\|$ are uniformly bounded, while $L\ge c_0>0$. After shrinking the disk in $t$, the chosen square root branch gives $|L+c_tH_0|\ge c_0/2$ and $|c_t|\le C|t|$. It follows that
\begin{equation*}
\|D_Ec_t\|\le C|t|,\qquad\|D_Eg_t\|\le|c_t|\|D_Eh\|+\|h\|_2\|D_Ec_t\| \le C|t|,
\end{equation*}
and $\operatorname{range}D_Eg_t\subset \operatorname{span}\{h(u)\}+\operatorname{range}D_Eh(u)$, which proves 
\begin{equation}\label{eq:shift-bounds}
\operatorname{rank}D_Eg_t\le C(N_{\mathrm{ad}}(u)+1).
\end{equation}

Now we have a local version for $M(u)\in I_0$. To apply Lemma~\ref{lem:rank-substitution} globally for real $t$, choose compact mass intervals $I_{\rm in}\Subset\operatorname{int}I_{\rm mid} \Subset\operatorname{int}I_0$. Let $0\le \chi_M\le 1$, $\chi_M\in C_c^\infty(\operatorname{int}I_0)$ be 1 on $I_{\rm mid}$ and 0 outside $ I_0$, and set $\widetilde g_t(u)=\chi_M(M(u))c_t(u)h(u)$. This defines a global $C^1$ map $\widetilde g_t:E\to H^2$. More explicitly, for $v\in E$,
\begin{equation*}
D_E\widetilde g_t(u)[v]=\chi_M(M(u))\bigl(D_Ec_t(u)[v]h(u)+c_t(u)D_Eh(u)[v]\bigr)+2\chi_M'(M(u))\ip{u}{v}\,c_t(u)h(u).
\end{equation*}
Since $M(u)\in I_0$ on the support of $\chi_M$, the preceding estimates give $\sup_E\|D_E\widetilde g_t\|\le C|t|$. Its derivative has locally bounded finite rank. Therefore, $\widetilde S_t=I+\widetilde g_t$ is a global $C^1$ diffeomorphism for $|t|$ sufficiently small. For $M(u)\in I_{\rm in}$, the cutoff equals 1 and $\widetilde S_t=S_t$, so \eqref{mass-shift-map} identity remains. 

\begin{remark}\label{preserve-ngbd}
For small real $t$, the smaller tube neighborhood is preserved under the mass shift map. More precisely, we can choose a compact interval $I_1$ about $m_0$ with $I_1\Subset\operatorname{int}I_{\rm in}$, and then $t_0>0$ so small that
\begin{equation*}
 (I_1+[-t_0,t_0])\Subset\operatorname{int}I_{\rm mid}.
\end{equation*}
Shrinking $I_1$ and $t_0$ if necessary, all amplitudes corresponding to these masses and normal remainders $\|w\|_2<r$ stay strictly inside the original fixed interval. For $|t|<t_0$ and $u\in\mathcal U$ with $M(u),M(u)+t\in I_1$, the mass cutoff equals 1, $h(u)=c(p(u))$, $\ip{u}{c(p(u))}=\|c(p(u))\|_2^2=a^2\mc$, and hence
\begin{equation*}
t=a^2\mc(2c_t+c_t^2),\qquad a(1+c_t)=\sqrt{a^2+\frac{t}{\mc}},
\end{equation*}
which gives
\begin{equation}\label{eq:band-shift}
S_t(a e^{i\theta}\bar q_{\delta,x}+w) =\sqrt{a^2+t/\mc}\,e^{i\theta}\bar q_{\delta,x}+w.
\end{equation}
It keeps $\delta,x,\theta,w$ fixed and changes only the amplitude. Hence it sends $\mathcal U$ into $\mathcal U$ whenever the source and target masses lie in $I_1$.

Conversely, let
\[
 v=a'e^{i\theta}\bar q_{\delta,x}+w\in\mathcal U
\]
with both $M(v)$ and $M(v)-t$ in $I_1$. Define
\[
 u=\sqrt{(a')^2-\frac{t}{\mc}}\, e^{i\theta}\bar q_{\delta,x}+w.
\]
By shrinking $I_1$ and $t_0$ if necessary, the square root is positive and the resulting amplitude remains strictly inside $\mathcal A$. Thus $u\in\mathcal U$, and the explicit tube formula \eqref{eq:band-shift} gives $S_tu=v$. On the relevant mass intervals, $S_t$ agrees with the global diffeomorphism $\widetilde S_t$. Its global injectivity therefore shows that this is the unique preimage of $v$.

It follows that, whenever both $M(u)$ and $M(S_tu)$ lie in $I_1$,
\begin{equation}\label{eq:band-invariance}
 \mathbf1_{\mathcal U}(S_tu)=\mathbf1_{\mathcal U}(u),\qquad
 \mathbf1_{\mathcal U^c}(S_tu)=\mathbf1_{\mathcal U^c}(u).
\end{equation}
\end{remark}

Now we can apply Lemma \ref{lem:rank-substitution} for this $S_t$, which gives

\begin{lemma}
\label{lem:E-Ramer}
For real small $t$, write
\begin{equation}\label{eq:E-Jacobian}
\mathcal J_t(u)=\det(I+D_Eg_t(u))\exp\left[-c_t(u)\ip{u}{\mathsf Ah(u)}-\tfrac12c_t(u)^2\|h(u)\|_H^2\right]
\end{equation}
Then every Borel set $B\subseteq\{u\in E:M(u)\in I_{\rm in}\}$ and a nonnegative Borel function $f$,
\begin{equation}\label{eq:ramer-change}
\int_B f(S_tu)\mathcal J_t(u)\,d\mu(u) =\int_{S_t(B)}f(v)\,d\mu(v).
\end{equation}
Moreover, for each such $u$, $\mathcal J_t(u)$ extends holomorphically in $t$ to a fixed disk. For some fixed $\varrho>0$, it satisfies
\begin{equation}\label{eq:Jacobian-bound}
\sup_{|t|\le\varrho}|\mathcal J_t(u)| \le C\exp\{C\varrho(\V(u)/6+E_{\mathrm{ad}}(u)+N_{\mathrm{ad}}(u))\}.
\end{equation}
\end{lemma}

\begin{proof}
For real sufficiently small $t$, apply Lemma~\ref{lem:rank-substitution} to the global extension $\widetilde g_t$. For $M(u)\in I_{\rm in}$, we have
\begin{equation*}
\begin{gathered}
\chi_M(M(u))=1,\qquad \chi_M'(M(u))=0,\\
\widetilde g_t(u)=g_t(u)=c_t(u)h(u),\qquad D_E\widetilde g_t(u)=D_Eg_t(u).
\end{gathered}
\end{equation*}
Consequently,
\begin{equation*}
\begin{aligned}
\mathcal J_{\widetilde g_t}(u) &=\det(I+D_E\widetilde g_t(u)) \exp\left[ -\langle u,\mathsf A\widetilde g_t(u)\rangle -\frac12\|\widetilde g_t(u)\|_H^2 \right]\\
&=\det(I+D_Eg_t(u)) \exp\left[ -c_t(u)\langle u,\mathsf Ah(u)\rangle -\frac12c_t(u)^2\|h(u)\|_H^2 \right]=\mathcal J_t(u).
\end{aligned}
\end{equation*}
Thus \eqref{eq:ramer-change} follows from \eqref{eq:general-substitution}.

For complex $t$, the chosen square root branch makes $c_t(u)$ and $D_Ec_t(u)$ holomorphic in $t$ on a fixed disk. Moreover,
\begin{equation*}
\begin{aligned}
D_Eg_t(u)[v] &=c_t(u)D_Eh(u)[v] +D_Ec_t(u)[v]h(u),\\
\operatorname{Ran}D_Eg_t(u) &\subseteq \operatorname{span}\{h(u)\} +\operatorname{Ran}D_Eh(u).
\end{aligned}
\end{equation*}
The latter space is finite dimensional and independent of $t$. Hence $\det(I+D_Eg_t(u))$ is holomorphic in $t$, as is \eqref{eq:E-Jacobian}.

By \eqref{eq:shift-bounds} and Lemma~\ref{lem:E-direction},
\begin{equation*}
|\det(I+D_Eg_t(u))|
\le(1+\|D_Eg_t(u)\|)^{\operatorname{rank}D_Eg_t(u)}
\le(1+C|t|)^{C(N_{\mathrm{ad}}(u)+1)}
\le e^{C|t|(N_{\mathrm{ad}}(u)+1)},
\end{equation*}
and for $|t|\le\varrho\le1$,
\begin{equation*}
\left|c_t(u)\langle u,\mathsf Ah(u)\rangle+\frac{c_t(u)^2}{2}\|h(u)\|_H^2 \right|\lesssim |t|\left( |\langle u,\mathsf Ah(u)\rangle| +|t|\|h(u)\|_H^2 \right)\lesssim \varrho\left(1+\frac{\mathcal V(u)}6+E_{\mathrm{ad}}(u)\right).
\end{equation*}
Therefore,
\begin{equation*}
\begin{aligned}
|\mathcal J_t(u)| &\le \exp\left\{ C\varrho\left( 1+\frac{\mathcal V(u)}6 +E_{\mathrm{ad}}(u)+N_{\mathrm{ad}}(u) \right)\right\}\\
&\le C\exp\left\{ C\varrho\left( \frac{\mathcal V(u)}6 +E_{\mathrm{ad}}(u)+N_{\mathrm{ad}}(u) \right)\right\},
\end{aligned}
\end{equation*}
which proves \eqref{eq:Jacobian-bound}.
\end{proof}

\subsubsection{Joint holomorphic mass density outside the tube}
\begin{proposition}
\label{prop:out-density}
There is a complex polydisk about $(m_0,\beta_0)$ and a bounded jointly holomorphic function $g_{\mathrm{out}}(z,\zeta)$ such that, for real $(s,\beta)$ in that polydisk,
\begin{equation}\label{eq:density-measure}
\int\ind_{\mathcal U^c}(u)e^{\beta \V(u)/6}\ind_{\{M(u)\in ds\}}\,d\mu(u) =g_{\mathrm{out}}(s,\beta)\,ds.
\end{equation}
The identity holds in the sense of measures.
\end{proposition}
\begin{proof}
Fix $p>1$ so close to 1 that $p\beta_0<\beta_+$, with $\beta_+$ as in Proposition~\ref{prop:inputs}. Choose the shift radius $\varrho$ and a coupling radius $r_\beta$ sufficiently small that
\begin{equation*}
p\bigl((\beta_0+r_\beta)(1+C\varrho)^6+C\varrho\bigr)<\beta_+, \qquad p'C\varrho<\eta_0,\qquad p'=p/(p-1).
\end{equation*}
By \eqref{eq:direction-L2} and $|c_t(u)|\le C|t|$,
\begin{equation*}
|\V_{\C}(S_tu)|\le \int_\T|S_tu|^6\,dx\le \bigl(\|u\|_6+|c_t(u)|\|h(u)\|_6\bigr)^6\le (1+C\varrho)^6\V(u).
\end{equation*}
Consequently, for complex $|t|<\varrho$ and $|\zeta-\beta_0|<r_\beta$,
\begin{equation*}
\left|e^{\zeta\V_{\C}(S_tu)/6}\right|
=e^{\operatorname{Re}(\zeta\V_{\C}(S_tu))/6}
\le e^{|\zeta|\,|\V_{\C}(S_tu)|/6}
\le e^{(\beta_0+r_\beta)(1+C\varrho)^6\V(u)/6}.
\end{equation*}
Combining this with \eqref{eq:Jacobian-bound}, we obtain for the fixed mass interval $I$ in \eqref{eq:off-margin},
\begin{equation}\label{eq:off-envelope}
\begin{aligned}
&\left|\ind_{\mathcal U^c}\ind_{\{M\in I\}}e^{\zeta\V_{\C}(S_tu)/6}\mathcal J_t(u)\right|\\
\le& C\ind_{\mathcal U^c}\ind_{\{M\in I\}}\exp\left\{A_\varrho\frac{\V(u)}6+C\varrho(E_{\mathrm{ad}}(u)+N_{\mathrm{ad}}(u))\right\} =:\Psi(u),
\end{aligned}
\end{equation}
where we write $A_\varrho=(\beta_0+r_\beta)(1+C\varrho)^6+C\varrho$. By H\"older inequality,
\begin{equation*}
\begin{aligned}
\int\Psi\,d\mu&\le C \left(\int_{\mathcal U^c\cap\{M\in I\}}e^{pA_\varrho\V/6}\,d\mu \right)^{1/p}\left(\int e^{p'C\varrho(E_{\mathrm{ad}}+N_{\mathrm{ad}})}\,d\mu \right)^{1/p'}\\
&\le C\left(\int_{\mathcal U^c\cap\{M\in I\}}e^{\beta_+\V/6}\,d\mu \right)^{1/p}\left(\int e^{\eta_0(E_{\mathrm{ad}}+N_{\mathrm{ad}})}\,d\mu\right)^{1/p'}<\infty,
\end{aligned}
\end{equation*}
by \eqref{eq:off-margin} and \eqref{eq:random-energy}. Thus $\Psi\in L^1(\mu)$, which uniformly dominates the family in \eqref{eq:off-envelope}.

\smallskip

Choose a compact interval $I_1$ as in Remark \ref{preserve-ngbd}, and shrink it if necessary, so that $I_1\Subset\operatorname{int}(I_{\rm in}\cap I)$. Then choose $\varepsilon>0$ such that $[m_0-\varepsilon,m_0+\varepsilon]\subset\operatorname{int}I_1$, $2\varepsilon<\min\{\varrho,t_0\}$, and take a nonnegative function
\begin{equation*}
\vartheta\in C_c^\infty((m_0-\varepsilon,m_0+\varepsilon)), \qquad \int_\R\vartheta(s)\,ds=1.
\end{equation*}
For $|z-m_0|<\varepsilon$ and $M(u)\in\operatorname{supp}\vartheta$,
\begin{equation*}
|z-M(u)| \le |z-m_0|+|M(u)-m_0| <2\varepsilon<\varrho.
\end{equation*}
We therefore define, for $|z-m_0|<\varepsilon$ and $|\zeta-\beta_0|<r_\beta$,
\begin{equation}
g_{\mathrm{out}}(z,\zeta)=\int_E \vartheta(M(u))\ind_{\mathcal U^c}(u)e^{\zeta\V_{\C}(S_{z-M(u)}u)/6}\mathcal J_{z-M(u)}(u)\,d\mu(u).
\end{equation}
For each fixed $u\in E\cap L^6$ and $M(u)\in\operatorname{supp}\vartheta$, the integrand is jointly holomorphic in $(z,\zeta)$. Moreover, by \eqref{eq:off-envelope},
\begin{equation*}
\left| \vartheta(M(u))\ind_{\mathcal U^c}(u) e^{\zeta\V_{\C}(S_{z-M(u)}u)/6} \mathcal J_{z-M(u)}(u) \right|\le \|\vartheta\|_\infty\Psi(u),
\end{equation*}
Consequently, Lemma \ref{lem:parameter-integral} gives $ g_{\mathrm{out}}$ is jointly holomorphic on $\{|z-m_0|<\varepsilon\}
 \times\{|\zeta-\beta_0|<r_\beta\}$.

\medskip
 
We then verify that, for real \(s\) and \(\beta\), the function \(g_{\mathrm{out}}(s,\beta)\) represents the weighted mass distribution in \(\eqref{eq:density-measure}\). First, for real $|t|<2\varepsilon$, the global extension satisfies
\begin{equation*}
\left| M(\widetilde S_tu)-M(u) \right|\le |t|.
\end{equation*}
Indeed, if $M(u)\notin\operatorname{supp}\chi_M$, the
difference vanishes. Otherwise,
\[
M(\widetilde S_tu)-M(u)=2\chi_M(M(u))c_tL+\chi_M(M(u))^2c_t^2H_0.
\]
As a function of $\chi_M(M(u))\in[0,1]$, the right-hand side is monotone, since its derivative is $2c_t\bigl(L+\chi_M(M(u))c_tH_0\bigr)$, and $L+s c_tH_0\ge c_0/2$ for $0\le s\le1$ when $|t|$ is sufficiently small. For $\chi_M=0$ and $\chi_M=1$, the endpoint values are $0$ and $t$ respectively. This proves the claimed estimates.

In particular, if $M(\widetilde S_tu)\in I_1$, and $|t|<2\varepsilon$, then
\begin{equation*}
M(u)\in M(\widetilde S_tu)+[-|t|,|t|]\subset I_1+[-t_0,t_0] \subset\operatorname{int}I_{\rm mid}.
\end{equation*}
Hence $\chi_M(M(u))=1$ and
\begin{equation*}
\widetilde S_tu=S_tu, \qquad M(u)=M(\widetilde S_tu)-t.
\end{equation*}

Now fix real $|\beta-\beta_0|<r_\beta$ and take any $0\le\varphi\in C_c^\infty((m_0-\varepsilon,m_0+\varepsilon))$. For each $|t|<2\varepsilon$, set
\begin{equation*}
B_t=\left\{u\in E: M(u)\in\operatorname{supp}\vartheta,\ M(u)+t\in\operatorname{supp}\varphi \right\}.
\end{equation*}
Since both masses belong to $I_1$, \eqref{eq:band-invariance} gives
\begin{equation*}
\ind_{\mathcal U^c}(S_tu) =\ind_{\mathcal U^c}(u), \qquad u\in B_t.
\end{equation*}
The preceding estimate and the global bijectivity of $\widetilde S_t$ also give
\begin{equation*}
\widetilde S_t(B_t) =\left\{v\in E:M(v)\in\operatorname{supp}\varphi,\ M(v)-t\in\operatorname{supp}\vartheta \right\}.
\end{equation*}
Then we obtain
\begin{equation*}
\begin{aligned}
\int_\R\varphi(s)g_{\mathrm{out}}(s,\beta)\,ds&=\int_E\vartheta(M(u)) \ind_{\mathcal U^c}(u) \int_\R\varphi(s) e^{\beta\V(S_{s-M(u)}u)/6} \mathcal J_{s-M(u)}(u)\,ds\,d\mu(u)\\
&\hspace{-0.6cm}\overset{t=s-M(u)}{=}\int_{-2\varepsilon}^{2\varepsilon} \int_{B_t} \varphi(M(u)+t)\vartheta(M(u)) \ind_{\mathcal U^c}(u) e^{\beta\V(S_tu)/6} \mathcal J_t(u)\,d\mu(u)\,dt\\
&\hspace{-0.6cm}\overset{\text{Lemma}~\ref{lem:E-Ramer}}{=}\int_{-2\varepsilon}^{2\varepsilon} \int_{\widetilde S_t(B_t)} \varphi(M(v))\vartheta(M(v)-t) \ind_{\mathcal U^c}(v) e^{\beta\V(v)/6}\,d\mu(v)\,dt\\
&=\int_E \varphi(M(v))\ind_{\mathcal U^c}(v) e^{\beta\V(v)/6} \left( \int_{-2\varepsilon}^{2\varepsilon} \vartheta(M(v)-t)\,dt \right)d\mu(v)\\
&=\int_E \varphi(M(v))\ind_{\mathcal U^c}(v) e^{\beta\V(v)/6}\,d\mu(v).
\end{aligned}
\end{equation*}
For the last equality, whenever $M(v)\in\operatorname{supp}\varphi$, $M(v)-\operatorname{supp}\vartheta
 \subset(-2\varepsilon,2\varepsilon)$, so
\begin{equation*}
\int_{-2\varepsilon}^{2\varepsilon}\vartheta(M(v)-t)\,dt=\int_{\R}\vartheta(M(v)-t)\,dt=\int_{\R}\vartheta(s)\,ds=1,
\end{equation*}
To sum up, for every such $\varphi$,
\begin{equation*}
\int_\R\varphi(s)g_{\mathrm{out}}(s,\beta)\,ds=\int_E\varphi(M(u)) \ind_{\mathcal U^c}(u)e^{\beta\V(u)/6}\,d\mu(u).
\end{equation*}
This proves \eqref{eq:density-measure} on $(m_0-\varepsilon,m_0+\varepsilon)$ in the sense of locally finite measures.

\end{proof}

\subsection{Completion of the analyticity along the critical curve}

\begin{proof}[Proof of Theorem~\ref{thm:critical-curve}]
Fix $m_0>0$ and set $\beta_0=\beta_{\mathrm c}(m_0)=\frac{\mc^2}{m_0^2}$, $
\beta_{\mathrm c}(z)=\frac{\mc^2}{z^2}$. Fix the tube $\mathcal U$ and the parameters in Theorem~\ref{thm:joint}, in particular choose $d>0$ sufficiently small that Proposition~\ref{prop:E-core} applies and
\begin{equation*}
0<d<\min\{m_0/2,\varepsilon/2\}.
\end{equation*}
where $\varepsilon,r_\beta>0$ are the radii of the polydisk in Proposition~\ref{prop:out-density}. Since
\begin{equation*}
\beta_0(m_0-d)^2=\mc^2\left(1-\frac{d}{m_0}\right)^2<\mc^2,
\end{equation*}
both $Z$ and $\widetilde Z$ admit jointly holomorphic extensions near $(m_0-d,\beta_0)$ by Theorem~\ref{thm:joint-analyticity} and Proposition~\ref{prop:joint-massless}. Denote these extensions by $\mathfrak Z$ and $\widetilde{\mathfrak Z}$.

Choose $\rho>0$ sufficiently small that, for $|z-m_0|<\rho$, $\rho+d<\varepsilon$, $|\beta_{\mathrm c}(z)-\beta_0|<r_\beta$, $z$ belongs to the holomorphy disk of $\mathcal C_{\mathrm{in}}$ and $(z-d,\beta_{\mathrm c}(z))$ belongs to the common holomorphy neighborhood of $\mathfrak Z,\widetilde{\mathfrak Z}$. In particular, for every $\tau\in[0,1]$,
\begin{equation*}
|z-d+\tau d-m_0|\le |z-m_0|+(1-\tau)d<\rho+d<\varepsilon.
\end{equation*}

Now for real $m$ with $|m-m_0|<\rho$, the mass decomposition and \eqref{eq:density-measure} give
\begin{equation}\label{eq:final-split}
\begin{aligned}
\mathcal T(m)&=Z(m-d,\beta_{\mathrm c}(m))+\int_{\mathcal U\cap\{m-d<M<m\}}e^{\beta_{\mathrm c}(m)\V/6}\,d\mu+\int_{\mathcal U^c\cap\{m-d<M<m\}}e^{\beta_{\mathrm c}(m)\V/6}\,d\mu\\
&=Z(m-d,\beta_{\mathrm c}(m))+C_{\mathrm{in}}(m) +\int_{m-d}^{m}g_{\mathrm{out}}(s,\beta_{\mathrm c}(m))\,ds\\
&=Z(m-d,\beta_{\mathrm c}(m))+C_{\mathrm{in}}(m)+d\int_0^1g_{\mathrm{out}}(m-d+\tau d,\beta_{\mathrm c}(m))\,d\tau.
\end{aligned}
\end{equation}
Define, for complex $|z-m_0|<\rho$,
\begin{equation*}
\mathcal T_{\mathbb C}(z)
=\mathfrak Z(z-d,\beta_{\mathrm c}(z))+\mathcal C_{\mathrm{in}}(z)+d\int_0^1g_{\mathrm{out}}(z-d+\tau d,\beta_{\mathrm c}(z))\,d\tau,
\end{equation*}
where $\mathcal C_{\mathrm{in}}$ is given by \eqref{eq:core-extension}. Then the first two terms are holomorphic. Moreover,
\begin{equation*}
\sup_{\substack{|z-m_0|<\rho\\0\le\tau\le1}}\left|g_{\mathrm{out}}(z-d+\tau d,\beta_{\mathrm c}(z))\right|
\le\sup_{\substack{|w-m_0|<\varepsilon \\ |\zeta-\beta_0|<r_\beta}}|g_{\mathrm{out}}(w,\zeta)|
<\infty.
\end{equation*}
Hence Lemma \ref{lem:parameter-integral} yields $\mathcal T_{\mathbb C}(z)$ is holomorphic on $D(m_0,\rho)$ and $\mathcal T_{\mathbb C}(m) = \mathcal T(m)$ for $ m\in D(m_0,\rho)\cap\R$.

\medskip

Now let $J\Subset(0,\infty)$ be a compact interval. Choose finitely many disks $D(m_i,r_i)$ covering $J$, such that, for each $i$, $\mathcal T$ admits a holomorphic extension $\mathcal T_{\mathbb C}^i$ to $D(m_i,3r_i)$. Set
\begin{equation*}
B_i=\sup_{|z-m_i|\le2r_i}|\mathcal T_{\mathbb C}^i(z)|<\infty.
\end{equation*}
For every real $m\in J\cap D(m_i,r_i)$, Cauchy's integral estimate gives
\begin{equation*}
|\mathcal T^{(j)}(m)|\le B_i\,j!\,r_i^{-j}\le C_J^{j+1}j!,\qquad j\ge0,
\end{equation*}
Taking the supremum over $m\in J$ proves \eqref{eq:critical-curve}.

\end{proof}

\medskip

For $\widetilde{\mathcal T}(m) = \widetilde Z(m, \beta_{\mathrm c}(m))$, define
\begin{equation*}
\widetilde{\mathcal C}_{\mathrm{in}}(z)
=\int_0^{\delta_0}\int_\T\int_0^{2\pi}\int_0^d\int_{\|w\|_2<r}e^{(z-D)/2}\mathcal K(z,D,\delta,x,\theta,w)\,d\mu_{\delta,x,\theta}^{\mathrm n}(w)\,dD\,d\theta\,dx\,d\delta.
\end{equation*}
A similar estimate to Proposition \ref{prop:E-core} shows that $\widetilde{\mathcal C}_{\mathrm{in}}$ is holomorphic on $D(m_0,\rho)$. For real $m$, the mass identity $M(u)=m-D$ in the tube coordinates and \eqref{real-change-formula} give
\begin{equation*}
\widetilde{\mathcal C}_{\mathrm{in}}(m)=\int_{\mathcal U\cap\{m-d<M<m\}}e^{M(u)/2+\beta_{\mathrm c}(m)\V(u)/6}\,d\mu(u).
\end{equation*}

Outside the tube, \eqref{eq:density-measure} gives
\begin{equation*}
\begin{aligned}
\int_{\mathcal U^c\cap\{m-d<M<m\}}e^{M(u)/2+\beta_{\mathrm c}(m)\V(u)/6}\,d\mu(u)&=\int_{m-d}^{m}e^{s/2}g_{\mathrm{out}}(s,\beta_{\mathrm c}(m))\,ds\\
&= d\int_0^1e^{(m-d+\tau d)/2}g_{\mathrm{out}}(m-d+\tau d,\beta_{\mathrm c}(m))\,d\tau.
\end{aligned}
\end{equation*}
Therefore,
\begin{equation*}
\widetilde{\mathcal T}(m)
=\widetilde Z(m-d,\beta_{\mathrm c}(m))+\widetilde{\mathcal C}_{\mathrm{in}}(m)+d\int_0^1e^{(m-d+\tau d)/2}g_{\mathrm{out}}(m-d+\tau d,\beta_{\mathrm c}(m))\,d\tau.
\end{equation*}
Define its complex extension by
\begin{equation*}
\widetilde{\mathcal T}_{\mathbb C}(z)
=\widetilde{\mathfrak Z}(z-d,\beta_{\mathrm c}(z))+\widetilde{\mathcal C}_{\mathrm{in}}(z)+d\int_0^1e^{(z-d+\tau d)/2}g_{\mathrm{out}}(z-d+\tau d,\beta_{\mathrm c}(z))\,d\tau.
\end{equation*}
Then $\widetilde{\mathcal T}_{\mathbb C}$ is holomorphic on $D(m_0,\rho)$ and $\widetilde{\mathcal T}_{\mathbb C}(m)=\widetilde{\mathcal T}(m)$ for $m\in D(m_0,\rho)\cap\R$.

Finally, by  \eqref{rigorous-relation},
\begin{equation*}
Z^{\mathrm{LRS}}(b,\mc)
=c_0b^{-1}\widetilde Z(b\mc,b^{-2})
=c_0b^{-1}\widetilde Z(b\mc,\beta_{\mathrm c}(b\mc))
=c_0b^{-1}\widetilde{\mathcal T}(b\mc), \qquad b
>0.
\end{equation*}
Since $c_0>0$ and $\widetilde{\mathcal T}(m)>0$ for $m>0$, both
\begin{equation*}
b\longmapsto Z^{\mathrm{LRS}}(b,\mc), \qquad b\longmapsto\log Z^{\mathrm{LRS}}(b,\mc)
\end{equation*}
are real analytic on $(0,\infty)$. This completes the proof of Theorem \ref{thm:lrs-interior}.

\section{Gevrey singularities and further consequences}\label{sec:high-order}
\subsection{Critical nonanalyticity}

The exact logarithmic tail from Theorem~\ref{thm:tail} gives sharp endpoint moments, which in turn determine the precise growth of the derivatives.
\begin{lemma}\label{lem:sharp-moments}
Fix $m>0$ and set $\mu_t=\E_{\rho_{m,\beta_{\mathrm c}(m)}}[(\V/6)^t]$ for $t>0$. Then, as $t\to\infty$,
\begin{equation}\label{eq:energy-moment}
\log\mu_t=\log\Gamma(2t+1) -2t\log\!\left(\frac{2\mc}{m^{3/2}}\right)+o(t),
\end{equation}
and, as $n\to\infty$,
\begin{equation}\label{eq:energy-ratio}
\frac{\mu_n}{\mu_{n-1}}\sim\frac{m^3}{\mc^2}n^2.
\end{equation}
\end{lemma}

\begin{proof}
The layer cake formula for real $t>0$ gives
\begin{equation*}
\mu_t=t\int_0^\infty r^{t-1}\rho_{m,\beta_{\mathrm c}(m)}(\V>6r)\,dr.
\end{equation*}
So it suffices to estimate the tail. By \eqref{tail-critical},
\begin{equation*}
-\log\rho_{m,\beta_{\mathrm c}(m)}(\V>6r)=\frac{2\mc}{m^{3/2}}\sqrt r+o(\sqrt r).
\end{equation*}
Then for every $0<\varepsilon<2\mc/m^{3/2}$, there exists $r_\varepsilon<\infty$ such that
\begin{equation*}
e^{-(2\mc/m^{3/2}+\varepsilon)\sqrt r}
\le\rho_{m,\beta_{\mathrm c}(m)}(\V>6r)
\le e^{-(2\mc/m^{3/2}-\varepsilon)\sqrt r}, \qquad r
\ge r_\varepsilon.
\end{equation*}
For every $b>0$, the substitution $y=b\sqrt r$ gives
\begin{equation*}
t\int_0^\infty r^{t-1}e^{-b\sqrt r}\,dr=\frac{2t}{b^{2t}}\int_0^\infty y^{2t-1}e^{-y}\,dy=\frac{\Gamma(2t+1)}{b^{2t}}.
\end{equation*}
Consequently,
\begin{equation*}
\mu_t
\ge t\int_{r_\varepsilon}^\infty r^{t-1}e^{-(2\mc/m^{3/2}+\varepsilon)\sqrt r}\,dr
\ge\frac{\Gamma(2t+1)} {(2\mc/m^{3/2}+\varepsilon)^{2t}}-r_\varepsilon^t,
\end{equation*}
and
\begin{equation*}
\mu_t
\le r_\varepsilon^t+t\int_{r_\varepsilon}^\infty r^{t-1}e^{-(2\mc/m^{3/2}-\varepsilon)\sqrt r}\,dr
\le r_\varepsilon^t+\frac{\Gamma(2t+1)}{(2\mc/m^{3/2}-\varepsilon)^{2t}}.
\end{equation*}
Then $\varepsilon\downarrow0$ yields \eqref{eq:energy-moment}.

\smallskip

We next prove \eqref{eq:energy-ratio}. By H\"older's inequality,
\begin{equation*}
\mu_{\lambda t_1+(1-\lambda)t_2}
=\E_{\rho_{m,\beta_{\mathrm c}(m)}}\left[\left(\frac{\V}{6}\right)^{\lambda t_1}\left(\frac{\V}{6}\right)^{(1-\lambda)t_2}\right]
\le\mu_{t_1}^{\lambda}\mu_{t_2}^{1-\lambda}, \qquad 0
<\lambda
<1.
\end{equation*}
Thus $t\mapsto\log\mu_t$ is convex. By \eqref{eq:energy-moment} and Stirling's formula,
\begin{equation*}
\log\mu_t =2t\left( \log\frac{tm^{3/2}}{\mc}-1 \right)+o(t).
\end{equation*}

Fix $0<\varepsilon<1$ and take $n$ sufficiently large that $\varepsilon n\ge1$. Then the convexity applied at
\begin{equation*}
n-1=\frac1{\varepsilon n}(1-\varepsilon)n +\left(1-\frac1{\varepsilon n}\right)n,
\end{equation*}
gives
\begin{equation}\label{convexity-upper}
\log\mu_{n-1}\le\frac1{\varepsilon n}\log\mu_{(1-\varepsilon)n}+\left(1-\frac1{\varepsilon n}\right)\log\mu_n.
\end{equation}
Similarly,
\begin{equation}\label{convexity-lower}
\log\mu_n\le\frac{\varepsilon n}{1+\varepsilon n}\log\mu_{n-1}+\frac1{1+\varepsilon n}\log\mu_{(1+\varepsilon)n}.
\end{equation}
Therefore, we obtain
\begin{equation*}
\frac{\log\mu_n-\log\mu_{(1-\varepsilon)n}}{\varepsilon n}
\le\log\frac{\mu_n}{\mu_{n-1}}
\le\frac{\log\mu_{(1+\varepsilon)n}-\log\mu_n}{\varepsilon n}.
\end{equation*}

Substituting the asymptotic formula for $\log\mu_t$ into the two bounds yields
\begin{equation*}
\frac{\log\mu_n-\log\mu_{(1-\varepsilon)n}}{\varepsilon n}
=2\log\frac{nm^{3/2}}{\mc}-2-\frac{2(1-\varepsilon)}{\varepsilon}\log(1-\varepsilon)+o(1),
\end{equation*}
and
\begin{equation*}
\frac{\log\mu_{(1+\varepsilon)n}-\log\mu_n}{\varepsilon n}
=2\log\frac{nm^{3/2}}{\mc}-2+\frac{2(1+\varepsilon)}{\varepsilon}\log(1+\varepsilon)+o(1).
\end{equation*}
Letting $n\to\infty$ and then $\varepsilon\downarrow0$, we conclude that
\begin{equation*}
\log\frac{\mu_n}{\mu_{n-1}} =2\log\frac{nm^{3/2}}{\mc}+o(1).
\end{equation*}
which proves \eqref{eq:energy-ratio}.
\end{proof}

\begin{proof}[Proof of Theorem~\ref{thm:critical-gevrey}]
Fix $m>0$. \eqref{tail-critical} implies that $\E_{\rho_{m,\beta_{\mathrm c}(m)}}[\V^n]<\infty$ for every integer $n\ge0$. While for $\beta<\beta_{\mathrm c}(m)$, differentiation gives
\begin{equation}\label{uniform-Gevrey-2}
\partial_\beta^n Z(m,\beta)
=6^{-n}\int_{\{M\le m\}}\V^n e^{\beta\V/6}\,d\mu
\le \frac{Z(m,\beta_{\mathrm c}(m))}{6^n}\mathbb{E}_{\rho_{m,\beta_{\mathrm c}(m)}}[\V^n]
<\infty.
\end{equation}
Dominated convergence applied to each derivative as $\beta\uparrow\beta_{\mathrm c}(m)$, proves the $C^\infty$ extension to $\beta\le \beta_{\mathrm c}(m)$ and  \eqref{eq:endpoint-derivatives}.

Recall that we denote $\mu_n=\E_{\rho_{m,\beta_{\mathrm c}(m)}}[(\V/6)^n]$. Lemma~\ref{lem:sharp-moments} gives
\begin{equation*}
\log\mu_n=\log((2n)!)-2n\log(2\mc/m^{3/2})+o(n),\qquad \frac{\mu_n}{\mu_{n-1}}\sim\frac{m^3}{\mc^2}n^2.
\end{equation*}
Since $\partial_\beta^n Z(m,\beta_{\mathrm c}(m)^-)=Z(m,\beta_{\mathrm c}(m))\mu_n$, these identities prove \eqref{partition-log} and \eqref{partition-ratio}. Stirling's formula yields
\begin{equation*}
\lim_{n\to\infty}\left( \frac{\partial_\beta^nZ(m,\beta_{\mathrm c}(m)^-)}{(n!)^2} \right)^{1/n} =\frac{m^3}{\mc^2},
\end{equation*}
which is \eqref{gevrey-constant}. Therefore, for every $0<\varepsilon<m^3/\mc^2$, \eqref{sharp-two-sided} holds for all sufficiently large $n$. Then The Cauchy--Hadamard formula gives the exact radius $\mc^2/m^3$ of \eqref{borel-radius}.

On the other hand, the ordinary endpoint Taylor series has radius zero because its coefficients are the endpoint $n-$th derivatives divided only by $n!$, leaving a divergent factor $n!$. Moreover, by \eqref{uniform-Gevrey-2}, for every $\varepsilon>0$,
\begin{equation}\label{Gevrey-2-2}
\sup_{\beta\le\beta_{\mathrm c}(m)} |\partial_\beta^n Z(m,\beta)|\le C_\varepsilon \left(\frac{m^3}{\mc^2}+\varepsilon\right)^n(n!)^2.
\end{equation}
This verifies that $Z(m,\beta)$ does belong to the one-sided Gevrey-2 class near $\beta_{\mathrm c}(m)$ by definition.

\end{proof}

\begin{proof}[Proof of Corollary~\ref{cor:free-energy}]

By $\mathcal F_m=\log Z$ and the derivative for $Z$, we have the formal power series identity
\begin{equation*}
\sum_{n\ge1}\frac{\mathcal F_m^{(n)}(\beta)}{n!}z^n =\log\left(\sum_{j\ge0}\frac{\partial_\beta^j Z(m,\beta)}{j!\,Z(m,\beta)}z^j\right)
=\log\left(\sum_{j\ge0}\frac{\E_{\rho_{m,\beta}}[(\V/6)^j]}{j!}z^j\right) =\sum_{n\ge1}\frac{\kappa_n^{\rho_{m,\beta}}(\V/6)}{n!}z^n.
\end{equation*}
Here the identity at $\beta=\beta_{\mathrm c}(m)$ is understood in terms of one-sided Taylor coefficients by \eqref{eq:endpoint-derivatives}. Comparing coefficients gives
\begin{equation*}
\mathcal F_m^{(n)}(\beta)=\kappa_n^{\rho_{m,\beta}}(\V/6),\qquad n\ge1.
\end{equation*}

Now we aim to show that the $n-$th cumulant $\kappa_n$ is dominated by the $n-$th moment $\mu_n$. More precisely,
\begin{equation}\label{eq:energy-cumulant}
|\kappa_n|\le C\mu_n,\qquad n\ge1.
\end{equation}
First note that the standard moment--cumulant recurrence (see, for example, \cite[Section~2.13.1, (2.284)]{Pruneau2017}) reads
\begin{equation*}
\kappa_n
=\mu_n-\sum_{j=1}^{n-1}\binom{n-1}{j-1}\kappa_j\mu_{n-j}
=\mu_n \left(1-\sum_{j=1}^{n-1}\binom{n-1}{j-1}\frac{\mu_j\mu_{n-j}}{\mu_n}\frac{\kappa_j}{\mu_j}\right).
\end{equation*}
So we need to estimate the mixed moments. Fix $0<\eta<1/3$. By \eqref{eq:energy-ratio}, for all sufficiently large $k$,
\begin{equation*}
\frac{m^3}{\mc^2}(1-\eta)k^2\le \frac{\mu_k}{\mu_{k-1}}\le \frac{m^3}{\mc^2}(1+\eta)k^2.
\end{equation*}
And for sufficiently large $C$, we have
\begin{equation*}
\mu_j\le C\left[\frac{m^3}{\mc^2}(1+\eta)\right]^j(j!)^2,\qquad j\ge1.
\end{equation*}
For $j\le n/2$ and sufficiently large $n$,
\begin{equation*}
\frac{\mu_n}{\mu_{n-j}}
=\prod_{k=n-j+1}^{n}\frac{\mu_k}{\mu_{k-1}}
\ge \left[\frac{m^3}{\mc^2}(1-\eta)\right]^j \left(\frac{n!}{(n-j)!}\right)^2.
\end{equation*}
Combining the two estimates gives
\begin{equation}\label{eq:energy-convolution}
\frac{\mu_j\mu_{n-j}}{\mu_n} \le C\left(\frac{1+\eta}{1-\eta}\right)^j \frac{1}{\binom nj^2}, \qquad 1\le j\le n/2.
\end{equation}

We then estimate the convolution sum. By symmetry in $j$ and $n-j$, and using
\begin{equation*}
\binom{n-1}{j-1}=\frac jn\binom nj, \qquad \binom{n-1}{n-j-1}=\frac{n-j}{n}\binom nj\le\binom nj,
\end{equation*}
\eqref{eq:energy-convolution} gives
\begin{equation*}
\begin{aligned}
\sum_{j=1}^{n-1}\binom{n-1}{j-1}\frac{\mu_j\mu_{n-j}}{\mu_n}
&\leq\sum_{j=1}^{\lfloor n/2\rfloor}\frac jn\binom nj\frac{\mu_j\mu_{n-j}}{\mu_n}+\sum_{j=1}^{\lfloor n/2\rfloor}\binom{n-1}{n-j-1}\frac{\mu_j\mu_{n-j}}{\mu_n}\\
&\lesssim\sum_{j=1}^{\lfloor n/2\rfloor}\frac{((1+\eta)/(1-\eta))^j}{\binom nj}.
\end{aligned}
\end{equation*}
Here the terms $j=1,2,3$ is bounded by $O(n^{-1})$, $O(n^{-2})$ and $O(n^{-3})$ respectively. For the remaining terms, when $4\le j\le\sqrt n$, using $\binom nj\ge\left(\frac nj\right)^j\ge n^{j/2}$, we obtain
\begin{equation*}
\sum_{j=4}^{\lfloor\sqrt n\rfloor}\frac{((1+\eta)/(1-\eta))^j}{\binom nj}
\le \sum_{j=4}^{\lfloor\sqrt n\rfloor}\left(\frac{1+\eta}{(1-\eta)\sqrt n}\right)^j
=O(n^{-2}).
\end{equation*}
For $\sqrt n<j\le n/2$, we use $\binom nj\ge 2^j$ and $\eta<1/3$ to get
\begin{equation*}
\sum_{\sqrt n<j\le n/2}\frac{((1+\eta)/(1-\eta))^j}{\binom nj} \le\sum_{j>\sqrt n}\left(\frac{1+\eta}{2(1-\eta)}\right)^j=o(n^{-2}).
\end{equation*}
In particular,
\begin{equation*}
\sum_{j=2}^{\lfloor n/2\rfloor}\frac{((1+\eta)/(1-\eta))^j}{\binom nj}=O(n^{-2}).
\end{equation*}
and hence
\begin{equation}\label{energy-convolution-2}
\sum_{j=1}^{n-1}\binom{n-1}{j-1}\frac{\mu_j\mu_{n-j}}{\mu_n}=O(n^{-1}).
\end{equation}

If the term $j=n-1$ is removed, the same calculation gives the stronger estimate
\begin{equation}\label{energy-convolution-3}
\sum_{j=1}^{n-2}\binom{n-1}{j-1}\frac{\mu_j\mu_{n-j}}{\mu_n}
\lesssim \sum_{j=1}^{\lfloor n/2\rfloor}\frac jn\frac{((1+\eta)/(1-\eta))^j}{\binom nj}+\sum_{j=2}^{\lfloor n/2\rfloor}\frac{((1+\eta)/(1-\eta))^j}{\binom nj}
=O(n^{-2}).
\end{equation}

We can prove \eqref{eq:energy-cumulant} by induction now. By  \eqref{energy-convolution-2}, there exists $n_0$ such that, for all $n\ge n_0$,
\begin{equation*}
\sum_{j=1}^{n-1}\binom{n-1}{j-1}\mu_j\mu_{n-j}\le\frac12\mu_n.
\end{equation*}
Choose $C\ge2$ sufficiently large that $|\kappa_n|\le C\mu_n$ for $1\le n<n_0$. Assume that $|\kappa_j|\le C\mu_j$ holds for all $j<n$. Then we have
\begin{equation*}
|\kappa_n|
\le\mu_n+\sum_{j=1}^{n-1}\binom{n-1}{j-1}|\kappa_j|\mu_{n-j}
\le\mu_n+C\sum_{j=1}^{n-1}\binom{n-1}{j-1}\mu_j\mu_{n-j}
\le(1+C/2)\mu_n
\le C\mu_n.
\end{equation*}
This proves \eqref{eq:energy-cumulant}.

\smallskip

Consequently, applying the same estimate once more,
\begin{equation*}
\left|\frac{\kappa_n}{\mu_n}-1\right|\le\frac C{\mu_n}\sum_{j=1}^{n-1}\binom{n-1}{j-1}\mu_j\mu_{n-j}=O(n^{-1}).
\end{equation*}
So $\frac{\kappa_n}{\mu_n}=1+O(n^{-1})$. Separating the term $j=n-1$ in the cumulant recurrence and using \eqref{energy-convolution-3}, we obtain
\begin{equation*}
\begin{aligned}
\frac{\kappa_n}{\mu_n} &=1-\frac{(n-1)\kappa_{n-1}\mu_1}{\mu_n} -\frac1{\mu_n}\sum_{j=1}^{n-2} \binom{n-1}{j-1}\kappa_j\mu_{n-j}\\
&=1-(n-1)\mu_1\frac{\mu_{n-1}}{\mu_n} \bigl(1+O(n^{-1})\bigr)+O(n^{-2}).
\end{aligned}
\end{equation*}
By \eqref{eq:energy-ratio},
\begin{equation*}
(n-1)\frac{\mu_{n-1}}{\mu_n}=\frac{\mc^2}{m^3n}(1+o(1))=\frac{\beta_{\mathrm c}(m)}{mn}(1+o(1)).
\end{equation*}
Therefore
\begin{equation*}
\frac{\kappa_n}{\mu_n}=1-\frac{\beta_{\mathrm c}(m)\mu_1}{mn}+o(n^{-1}).
\end{equation*}
Since $\mu_1=\E_{\rho_{m,\beta_{\mathrm c}(m)}}[\V]/6$, this proves \eqref{free-energy-leading}. In particular, $\kappa_n>0$ for all sufficiently large $n$.

Furthermore, since $\kappa_n/\mu_n\to1$,
\begin{equation*}
\log\kappa_n=\log\mu_n+o(1), \qquad \frac{\kappa_n}{\kappa_{n-1}} \sim\frac{\mu_n}{\mu_{n-1}}.
\end{equation*}
Together with \eqref{eq:energy-moment} and \eqref{eq:energy-ratio}, these give \eqref{free-energy-growth}. Moreover, the asymptotics and Stirling's formula give
\begin{equation*}
\lim_{n\to\infty}\left(\frac{\kappa_n}{(n!)^2}\right)^{1/n}=\frac{m^3}{\mc^2}.
\end{equation*}
Consequently, no Gevrey order smaller than 2 is possible, and the ordinary endpoint Taylor series has radius zero. By the Cauchy--Hadamard formula, the Borel transform series has exact convergence radius $\mc^2/m^3$.

\medskip

It remains to verify the Gevrey-2 upper bound uniformly on a small one-sided neighborhood of $\beta_{\mathrm c}(m)$. By the cumulant identity established above, we have
\begin{equation*}
\begin{aligned}
\sum_{n=1}^{\infty} \frac{\mathcal F_m^{(n)}(\beta)}{n!}z^n &=\log\left(\sum_{j=0}^{\infty}\frac{\mathbb E_{\rho_{m,\beta}}[(\mathcal V/6)^j]}{j!}z^j\right) =\log\left(1+\sum_{j=1}^{\infty}\frac{\mathbb E_{\rho_{m,\beta}}[(\mathcal V/6)^j]}{j!}z^j\right)\\
&=\sum_{k=1}^{\infty}\frac{(-1)^{k-1}}{k}\left(\sum_{j=1}^{\infty} \frac{\mathbb E_{\rho_{m,\beta}}[(\mathcal V/6)^j]}{j!}z^j\right)^k\\
&=\sum_{k=1}^{\infty}\frac{(-1)^{k-1}}{k}\sum_{j_1=1}^{\infty}\cdots\sum_{j_k=1}^{\infty}\left(\prod_{i=1}^k\frac{\mathbb E_{\rho_{m,\beta}}[(\mathcal V/6)^{j_i}]}{j_i!}\right)z^{j_1+\cdots+j_k}\\
&=\sum_{n=1}^{\infty}\left[\sum_{k=1}^{n}\frac{(-1)^{k-1}}{k}\sum_{\substack{j_1+\cdots+j_k=n\\j_i\ge1}}\prod_{i=1}^k\frac{\mathbb E_{\rho_{m,\beta}}[(\mathcal V/6)^{j_i}]}{j_i!}\right]z^n.
\end{aligned}
\end{equation*}
Comparing the coefficients of \(z^n\), we obtain
\begin{equation*}
\mathcal F_m^{(n)}(\beta)
=n!\sum_{k=1}^{n}\frac{(-1)^{k-1}}{k}\sum_{\substack{j_1+\cdots+j_k=n\\j_i\ge1}}\prod_{i=1}^k\frac{\mathbb E_{\rho_{m,\beta}}[(\mathcal V/6)^{j_i}]}{j_i!}.
\end{equation*}
For $\beta\in[\beta_{\mathrm c}(m)-h,
\beta_{\mathrm c}(m)]$, by \eqref{Gevrey-2-2}, we have
\begin{equation*}
\E_{\rho_{m,\beta}}\left[(\V/6)^j\right]=\frac{\partial_\beta^j Z(m,\beta)}{Z(m,\beta)}\le C^j(j!)^2,
\end{equation*}
where $C$ is independent of $\beta$ and $j$. Hence,
\begin{equation*}
\begin{aligned}
|\mathcal F_m^{(n)}(\beta)| &\le n!\sum_{k=1}^n\frac1k\sum_{\substack{j_1+\cdots+j_k=n\\j_i\ge1}}\prod_{i=1}^k\frac{\E_{\rho_{m,\beta}}[(\V/6)^{j_i}]}{j_i!}\le n!C^n\sum_{k=1}^n\frac1k\sum_{\substack{j_1+\cdots+j_k=n\\j_i\ge1}}\prod_{i=1}^k j_i!\\
&\le C^n(n!)^2\sum_{k=1}^n\frac1k\#\{(j_1,\ldots,j_k):j_i\ge1,\ j_1+\cdots+j_k=n\}\le (2C)^n(n!)^2.
\end{aligned}
\end{equation*}
Here we used $\prod_{i=1}^k j_i!\le n!$ and the fact that the total number of ordered compositions of $n$ is $2^{n-1}$. This completes the proof.
\end{proof}

We can also transfer these results to setting of temperature-mass variables and obtain a detailed version of Theorem \ref{thm:lrs-endpoint}:

\begin{corollary}
\label{cor:lrs-endpoint}
Recall that
\begin{equation*}
\mathcal Z_K(b):=Z^{\mathrm{LRS}}(b,K/b),\qquad b_*:=K/\mc.
\end{equation*}
$\mathcal Z_K$ is real analytic on $(b_*,\infty)$. It is finite and smooth from the right at $b=b_*$, but its endpoint Taylor series has zero radius of convergence. Moreover,
\begin{equation}\label{eq:sharp-constant}
\lim_{n\to\infty}\left( \frac{(-1)^n\mathcal Z_K^{(n)}(b_*^+)}{(n!)^2} \right)^{1/n}
=2\mc, \qquad \frac{-\mathcal Z_K^{(n)}(b_*^+)} {\mathcal Z_K^{(n-1)}(b_*^+)}
\sim 2\mc\,n^2,
\end{equation}
independent of $K$. For every $0<\varepsilon<2\mc$, the limit in \eqref{eq:sharp-constant} gives, for all sufficiently large $n$,
\begin{equation}\label{eq:endpoint-gevrey}
(2\mc-\varepsilon)^n(n!)^2 \le (-1)^n\mathcal Z_K^{(n)}(b_*^+) \le (2\mc+\varepsilon)^n(n!)^2.
\end{equation}
The same limit and the same sharp two sided bounds hold with $\mathcal Z_K$ replaced by $\log\mathcal Z_K$. Furthermore, both $\mathcal Z_K$ and $\log\mathcal Z_K$ have optimal Gevrey order two. Their Borel transform series have exact convergence radius $(2\mc)^{-1}$.
\end{corollary}

\begin{proof}[Proof of Corollary~\ref{cor:lrs-endpoint}]
Recall that
\begin{equation*}
\mathcal Z_K(b):=Z^{\mathrm{LRS}}(b,K/b) = b^{-1} \widetilde{Z}^{\rm LRS}(K,b^{-2})
\end{equation*}
where $K$ is fixed. So we first denote
\begin{equation}\label{eq:massive-comparison}
G_K(\lambda):=\widetilde Z^{\mathrm{LRS}}(K,\lambda) =c_0\int_{M(u)\le K}e^{M(u)/2+\lambda\V(u)/6}\,d\mu(u).
\end{equation}
Since $1\le e^{M(u)/2}\le e^{K/2}$ on the integration domain, for $n\ge0$,
\begin{equation}\label{eq:moment-comparison}
c_0\,\partial_\lambda^n Z(K,\lambda)
\le G_K^{(n)}(\lambda)
\le c_0e^{K/2}\,\partial_\lambda^n Z(K,\lambda), \qquad \lambda
\le\beta_{\mathrm c}(K).
\end{equation}
In particular $G_K$ is smooth from the left at $\beta_{\mathrm c}(K)=b_*^{-2}$, with matching derivative bounds of $O((n!)^2)$ by Theorem~\ref{thm:critical-gevrey}.

\smallskip

The identity $\mathcal Z_K(b)=b^{-1}G_K(b^{-2})$ transfers smoothness to $b=b_*^+$. Moreover, for every integer $j\ge0$,
\begin{equation*}
\frac{d^j}{db^j}b^{-1}=(-1)^jj!b^{-j-1}, \qquad \frac{d^j}{db^j}b^{-2}=(-1)^j(j+1)!b^{-j-2}.
\end{equation*}
In particular, every derivative of $b^{-1}$ and $b^{-2}$ has sign $(-1)^j$ at order $j$. Fa\`a di Bruno's formula gives, for $n\ge1$,
\begin{equation*}
\frac{d^n}{db^n}G_K(b^{-2})
= \sum_{k=1}^n G_K^{(k)}(b^{-2})\sum_{\substack{j_1,\ldots,j_n\ge0\\j_1+\cdots+j_n=k\\j_1+2j_2+\cdots+nj_n=n}}\frac{n!}{j_1!\cdots j_n!}\prod_{\ell=1}^n\left(\frac{(b^{-2})^{(\ell)}}{\ell!}\right)^{j_\ell}.
\end{equation*}
For every term in this sum, the product of derivatives of $b^{-2}$ has sign $(-1)^{j_1+2j_2+\cdots+nj_n}=(-1)^n$. Since $G_K^{(k)}\ge0$, every term in $(-1)^n\frac{d^n}{db^n}G_K(b^{-2})$ is nonnegative. The Leibniz formula and $(-1)^j\frac{d^j}{db^j}b^{-1}>0$ then show that every term in $(-1)^n\mathcal Z_K^{(n)}(b)$ is nonnegative.

In particular, taking the term in which no derivative falls on $b^{-1}$ and all $n$ derivatives fall on the inner function $b^{-2}$, we obtain
\begin{equation*}
(-1)^n\mathcal Z_K^{(n)}(b)\ge b^{-1}(2b^{-3})^nG_K^{(n)}(b^{-2}).
\end{equation*}
Letting $b\downarrow b_*$ gives
\begin{equation}\label{eq:lrs-lower}
(-1)^n\mathcal Z_K^{(n)}(b_*^+) \ge b_*^{-1}(2b_*^{-3})^nG_K^{(n)}(\beta_{\mathrm c}(K)^-), \qquad b_*^{-2}=\beta_{\mathrm c}(K).
\end{equation}
Then \eqref{eq:moment-comparison} and \eqref{gevrey-constant} yield
\begin{equation}\label{eq:weighted-root}
\lim_{n\to\infty}\left( \frac{G_K^{(n)}(\beta_{\mathrm c}(K)^-)}{(n!)^2} \right)^{1/n}=\frac{K^3}{\mc^2}.
\end{equation}
Consequently,
\begin{equation*}
\liminf_{n\to\infty} \left(\frac{(-1)^n\mathcal Z_K^{(n)}(b_*^+)}{(n!)^2}\right)^{1/n} \ge 2b_*^{-3}\frac{K^3}{\mc^2}=2\mc.
\end{equation*}

To obtain the matching upper bound, it is important to control \emph{all} terms in the derivative. Fix $\varepsilon>0$ and use \eqref{eq:weighted-root} to choose $C_\varepsilon$ such that
\begin{equation}\label{eq:G-majorant}
0
\le G_K^{(k)}(\lambda^-)
\le G_K^{(k)}(\beta_{\mathrm c}(K)^-)
\le C_\varepsilon \bigl(K^3/\mc^2+\varepsilon\bigr)^k(k!)^2, \qquad 0
\le\lambda
\le\beta_{\mathrm c}(K),\quad k
\ge0.
\end{equation}

Set $u=1-b/b_0$, with $b_0\in [b_*,b_*+\delta_0)$ and a fixed sufficiently small $\delta_0$. Recall that
\begin{equation*}
\mathcal Z_K(b_0(1-u)) =b_0^{-1}(1-u)^{-1} G_K\!\left(b_0^{-2}(1-u)^{-2}\right).
\end{equation*}
For each fixed $n$, Taylor's formula for $G_K$ at $b_0^{-2}\le \beta_{\mathrm c}(K)$ gives
\begin{equation*}
G_K\!\left(b_0^{-2}(1-u)^{-2}\right)
=\sum_{k=0}^n\frac{G_K^{(k)}((b_0^{-2})^-)}{k!}\left[b_0^{-2}\big((1-u)^{-2}-1\big)\right]^k+o(|u|^n).
\end{equation*}
Also,
\begin{equation*}
(1-u)^{-1}=\sum_{q=0}^{\infty}u^q, \qquad (1-u)^{-2}-1=\sum_{j=1}^{\infty}(j+1)u^j.
\end{equation*}
Thus, for each $k\ge1$,
\begin{equation*}
\left[b_0^{-2}\big((1-u)^{-2}-1\big)\right]^k=b_0^{-2k}\sum_{j_1,\ldots,j_k\ge1}(j_1+1)\cdots(j_k+1)u^{j_1+\cdots+j_k}.
\end{equation*}
After multiplication by $(1-u)^{-1}$, the terms contributing to $u^n$ are precisely those satisfying $q+j_1+\cdots+j_k= n$ with $q\ge 0$, or equivalently $j_1+\cdots+j_k\le n$. On the other hand, 
\begin{equation*}
b_0\mathcal Z_K(b_0(1-u)) =\sum_{n=0}^{\infty} \frac{b_0^{n+1}(-1)^n\mathcal Z_K^{(n)}(b_0)}{n!}u^n,
\end{equation*}
where the derivatives are from the right when $b_0=b_*$, and this holds as a one-sided formal Taylor expansion. Comparing the terms of order $u^n$, we obtain
\begin{equation*}
\begin{aligned}
\frac{b_0^{n+1}(-1)^n\mathcal Z_K^{(n)}(b_0)}{n!}=\sum_{k=0}^n\frac{b_0^{-2k}G_K^{(k)}((b_0^{-2}))^-)}{k!}\sum_{\substack{j_1,\ldots,j_k\ge1\\j_1+\cdots+j_k\le n}}(j_1+1)\cdots(j_k+1).
\end{aligned}
\end{equation*}
Since $j_i+1\le2j_i$ for every $j_i\ge1$,
\begin{equation*}
\sum_{\substack{j_1,\ldots,j_k\ge1\\j_1+\cdots+j_k\le n}}(j_1+1)\cdots(j_k+1)
\le2^k\sum_{\substack{j_1,\ldots,j_k\ge1\\ j_1+\cdots+j_k\le n}}j_1\cdots j_k.
\end{equation*}
Putting $r_i=j_i-1$ and $N=n-k$, the last sum becomes
\begin{equation*}
 \sum_{\substack{r_1,\ldots,r_k\ge0\\r_1+\cdots+r_k\le N}}(r_1+1)\cdots(r_k+1).
\end{equation*}
For each $i$, the factor $r_i+1$ counts the pairs $(a_i,b_i)\in\mathbb N_0^2$ satisfying $a_i+b_i=r_i$. So for each fixed $s=r_1+\cdots+r_k$, the product $(r_1+1)\cdots(r_k+1)$ counts the nonnegative integer solutions of
\begin{equation*}
a_1+b_1+\cdots+a_k+b_k=s.
\end{equation*}
The total number is $\binom{s+2k-1}{2k-1}$. Summing over $0\le s\le N$ and using the hockey-stick identity, we obtain
\begin{equation*}
\sum_{\substack{r_1,\ldots,r_k\ge0\\r_1+\cdots+r_k\le N}}(r_1+1)\cdots(r_k+1)
=\sum_{s=0}^N\binom{s+2k-1}{2k-1}
=\binom{N+2k}{2k}
=\binom{n+k}{n-k}.
\end{equation*}

Using \eqref{eq:G-majorant} and write $C^*=2\bigl(K+\varepsilon\beta_{\mathrm c}(K)\bigr)\ge 2b_0^{-2}\left(\frac{K^3}{\mc^2}+\varepsilon\right)$, we consequently get
\begin{equation*}
\frac{b_0^{n+1}(-1)^n\mathcal Z_K^{(n)}(b_0)}{n!}
\le C_\varepsilon\sum_{k=0}^nb_0^{-2k}\left(\frac{K^3}{\mc^2}+\varepsilon\right)^k k!\,2^k\binom{n+k}{n-k}
=C_\varepsilon\sum_{k=0}^n(C^*)^k k!\binom{n+k}{n-k},
\end{equation*}
To estimate this sum, set $j=n-k$. Then
\begin{equation*}
\begin{aligned}
\sum_{k=0}^n(C^*)^k k!\binom{n+k}{n-k} &=(C^*)^n n!\sum_{j=0}^n(C^*)^{-j}\frac{(n-j)!}{n!}\binom{2n-j}{j}\\
&=(C^*)^n n!\sum_{j=0}^n(C^*)^{-j} \frac1{j!} \prod_{i=0}^{j-1} \frac{2n-j-i}{n-i}\\
&\le (C^*)^n n!\sum_{j=0}^n(C^*)^{-j}\frac{2^j}{j!}\le (C^*)^n n!e^{2/C^*},
\end{aligned}
\end{equation*}
where we used $2n-j-i\le2(n-i)$ for $0\le i\le j-1$.  We conclude that
\begin{equation}\label{eq:lrs-upper}
(-1)^n\mathcal Z_K^{(n)}(b_0)
\le C_\varepsilon b_0^{-1}e^{2/C^*} \left(\frac{C^*}{b_0}\right)^n(n!)^2
\le C_\varepsilon b_*^{-1}e^{2/C^*} \left(\frac{C^*}{b_*}\right)^n(n!)^2
\end{equation}
uniformly in $b_0\in[b_*,b_*+\delta_0)$. In particular, this verifies that $\mathcal Z_K$ belongs to one-sided Gevrey-2 class near $b_*$. For $b_0=b_*$, taking $n-$th roots, letting $n\to\infty$, and then $\varepsilon\downarrow0$ yields
\begin{equation*}
\limsup_{n\to\infty} \left(\frac{(-1)^n\mathcal Z_K^{(n)}(b_*^+)}{(n!)^2}\right)^{1/n} \le\frac{2K}{b_*}=2\mc.
\end{equation*}
This proves the first limit in \eqref{eq:sharp-constant}.

\smallskip

For the second derivative ratio in \eqref{eq:sharp-constant} and the logarithmic version, we need to extend $(-1)^n\mathcal Z_K^{(n)}(b_*^+)$ for real $n$ to apply the convexity with sufficiently small gap. First write
\begin{equation*}
G_K(\lambda)
=c_0\int_{M(u)\le K} e^{M(u)/2} \sum_{j=0}^{\infty} \frac{\lambda^j}{6^jj!}\V(u)^j\,d\mu(u)
=\sum_{j=0}^{\infty}a_j\lambda^j,
\end{equation*}
where
\begin{equation*}
a_j=\frac{c_0}{6^jj!} \int_{M(u)\le K}e^{M(u)/2}\V(u)^j\,d\mu(u) \ge0.
\end{equation*}
Consequently, for $b\ge b_*$,
\begin{equation*}
\begin{aligned}
\mathcal Z_K(b)&=b^{-1}G_K(b^{-2})=\sum_{j=0}^{\infty}a_jb^{-(2j+1)}\\
&=\sum_{j=0}^{\infty}a_j\int_0^\infty e^{-br}\frac{r^{2j}}{(2j)!}\,dr =\int_0^\infty e^{-br}\left(\sum_{j=0}^{\infty}\frac{a_jr^{2j}}{(2j)!}\right)dr,
\end{aligned}
\end{equation*}
where we used the Gamma integral and Tonelli's theorem. Define
\begin{equation*}
\nu_K^{\mathrm{LRS}}(dr)
=\sum_{j=0}^{\infty}\frac{a_jr^{2j}}{(2j)!}\,dr \quad \Rightarrow \quad \mathcal Z_K(b)
=\int_0^\infty e^{-br}\nu_K^{\mathrm{LRS}}(dr).
\end{equation*}
In particular,
\begin{equation*}
\int_0^\infty e^{-b_*r}\nu_K^{\mathrm{LRS}}(dr) =\mathcal Z_K(b_*)<\infty.
\end{equation*}
Differentiating for $b>b_*$ and then letting $b\downarrow b_*$, we obtain
\begin{equation*}
(-1)^n\mathcal Z_K^{(n)}(b_*^+)=\int_0^\infty r^ne^{-b_*r}\nu_K^{\mathrm{LRS}}(dr).
\end{equation*}
For real $s\ge0$, set
\begin{equation*}
\tilde{\mu}^K_s:=\int_0^\infty r^se^{-b_*r}\nu_K^{\mathrm{LRS}}(dr).
\end{equation*}
By H\"older's inequality, for $s_1,s_2\ge0$ and $0<\theta<1$,
\begin{equation*}
\tilde{\mu}^K_{\theta s_1+(1-\theta)s_2} \le\left(\int_0^\infty r^{s_1}e^{-b_*r}\nu_K^{\mathrm{LRS}}(dr)\right)^\theta \left(\int_0^\infty r^{s_2}e^{-b_*r}\nu_K^{\mathrm{LRS}}(dr)\right)^{1-\theta}=(\tilde{\mu}^K_{s_1})^\theta(\tilde{\mu}^K_{s_2})^{1-\theta}.
\end{equation*}
Thus $s\mapsto\log\tilde{\mu}^K_s$ remains convex. The first limit in \eqref{eq:sharp-constant} gives
\begin{equation*}
\log\tilde{\mu}^K_n =2\log(n!)+n\log(2\mc)+o(n).
\end{equation*}
We extend this formula to real $s\to\infty$. For $n\le s<n+1$, splitting the integral at $r=1$ gives
\begin{equation*}
\tilde{\mu}^K_s
\le\int_0^1r^ne^{-b_*r}\nu_K^{\mathrm{LRS}}(dr)+\int_1^\infty r^{n+1}e^{-b_*r}\nu_K^{\mathrm{LRS}}(dr)
\le\tilde{\mu}^K_n+\tilde{\mu}^K_{n+1},
\end{equation*}
and
\begin{equation*}
\tilde{\mu}^K_s \ge\int_1^\infty r^ne^{-b_*r}\nu_K^{\mathrm{LRS}}(dr) \ge\tilde{\mu}^K_n-\int_0^1e^{-b_*r}\nu_K^{\mathrm{LRS}}(dr).
\end{equation*}
Since $\tilde{\mu}^K_n\to\infty$, these two bounds and the integer asymptotics imply
\begin{equation*}
\log\tilde{\mu}^K_s=2\log\Gamma(s+1)+s\log(2\mc)+o(s), \qquad s\to\infty.
\end{equation*}

We now apply the convexity as \eqref{convexity-upper} and \eqref{convexity-lower}. For sufficiently large $n$,
\begin{equation*}
\frac{\log\tilde{\mu}^K_n-\log\tilde{\mu}^K_{(1-\varepsilon)n}}{\varepsilon n}
\le \log\tilde{\mu}^K_n-\log\tilde{\mu}^K_{n-1}
\le \frac{\log\tilde{\mu}^K_{(1+\varepsilon)n}-\log\tilde{\mu}^K_{n}} {\varepsilon n},
\end{equation*}
where 
\begin{equation*}
\frac{\log\tilde{\mu}^K_n-\log\tilde{\mu}^K_{(1-\varepsilon)n}}{\varepsilon n}
=2\log n+\log(2\mc)-2-\frac{2(1-\varepsilon)}{\varepsilon}\log(1-\varepsilon)+o(1),
\end{equation*}
and
\begin{equation*}
\frac{\log\tilde{\mu}^K_{(1+\varepsilon)n}-\log\tilde{\mu}^K_{n}}{\varepsilon n}
=2\log n+\log(2\mc)-2+\frac{2(1+\varepsilon)}{\varepsilon}\log(1+\varepsilon)+o(1).
\end{equation*}
Letting $n\to\infty$ and then $\varepsilon\downarrow0$, we conclude that
\begin{equation*}
\log \frac{\tilde{\mu}^K_n}{\tilde{\mu}^K_{n-1}}=2\log n+\log(2\mc)+o(1).
\end{equation*}
This ends the proof of \eqref{eq:sharp-constant}.

For $\log \mathcal Z_K$ , normalize the finite measure $e^{-b_*r}\nu_K^{\mathrm{LRS}}(dr)$ by its total mass. The resulting probability measure is
\begin{equation*}
P_K(dr)=\frac{e^{-b_*r}\nu_K^{\mathrm{LRS}}(dr)}{\tilde{\mu}^K_0}.
\end{equation*}
Its moments are
\begin{equation*}
\mu_n^K=\int_0^\infty r^nP_K(dr)=\frac{\tilde{\mu}^K_n}{\tilde{\mu}^K_0},
\end{equation*}
and therefore
\begin{equation*}
\frac{\mu_n^K}{\mu_{n-1}^K}\sim 2\mc\,n^2.
\end{equation*}
Moreover,
\begin{equation*}
\mathcal Z_K(b_*+t)=\int_0^\infty e^{-(b_*+t)r}\nu_K^{\mathrm{LRS}}(dr)=\mathcal Z_K(b_*)\int_0^\infty e^{-tr}P_K(dr).
\end{equation*}
Thus
\begin{equation*}
\log\mathcal Z_K(b_*+t)-\log\mathcal Z_K(b_*)=\log\mathbb E_{P_K}[e^{-tr}].
\end{equation*}
By the definition of cumulants, the identity
\begin{equation*}
\log\mathbb E_{P_K}[e^{-tr}]=\sum_{n=1}^{\infty}\frac{(-1)^n\kappa_n^K}{n!}t^n
\end{equation*}
holds at the level of one-sided Taylor coefficients. Consequently,
\begin{equation*}
(-1)^n(\log\mathcal Z_K)^{(n)}(b_*^+)=\kappa_n^K.
\end{equation*}
By the moment--cumulant recurrence, if $\kappa_n^K$ denotes the $n$-th cumulant of $P_K$, then
\begin{equation*}
\kappa_n^K =\mu_n^K- \sum_{j=1}^{n-1} \binom{n-1}{j-1}\kappa_j^K\mu_{n-j}^K.
\end{equation*}
Repeat the arguments in the proof of Corollary~\ref{cor:free-energy}, we obtain
\begin{equation}
\frac{\kappa_n^K}{\mu_n^K}=1-\frac{\mu_1^K}{2\mc n}+o(n^{-1}).
\end{equation}
Since $\mu_n^K=\tilde{\mu}^K_n/\tilde{\mu}^K_0$, we have
\begin{equation*}
\lim_{n\to\infty} \left(\frac{\kappa_n^K}{(n!)^2}\right)^{1/n}
=\lim_{n\to\infty}\left(\frac{\mu_n^K}{(n!)^2}\right)^{1/n}\left(\frac{\kappa_n^K}{\mu_n^K}\right)^{1/n}
=2\mc.
\end{equation*}
Similarly,
\begin{equation*}
\frac{\kappa_n^K}{\kappa_{n-1}^K}=\frac{\mu_n^K}{\mu_{n-1}^K}\frac{\kappa_n^K/\mu_n^K}{\kappa_{n-1}^K/\mu_{n-1}^K}\sim2\mc\,n^2.
\end{equation*}
In particular, $\kappa_n^K>0$ for all sufficiently large $n$.

Furthermore, the two Borel transform series are
\begin{equation*}
 \sum_{n=0}^{\infty}\frac{\tilde{\mu}^K_n}{(n!)^2}z^n, \quad \sum_{n=1}^{\infty}\frac{\kappa_n^K}{(n!)^2}z^n.
\end{equation*}
For both series, the $n$-th root of the absolute value of the coefficient tends to $2\mc$. Thus the Cauchy--Hadamard formula gives the same exact convergence radius $(2\mc)^{-1}$.

\smallskip

Finally, since $\mathcal Z_K(b_*)>0$, the local Gevrey class of order two is preserved under composition with $\log$ and $\exp$. If $\log\mathcal Z_K$ belonged to a Gevrey class of order strictly smaller than two, then
\begin{equation*}
\mathcal Z_K=\exp(\log\mathcal Z_K)
\end{equation*}
would belong to the same smaller Gevrey class, contradicting the lower bound proved. Hence $\log\mathcal Z_K$ also has optimal Gevrey order two, and its endpoint Taylor series has zero radius of convergence.

\end{proof}

\subsection{Soliton geometry of high order derivatives}

\begin{proof}[Proof of Corollary~\ref{cor:derivative-solitons}]
Fix $m>0$ and $\beta_0\in[0,\beta_{\mathrm c}(m)]$. All moments $\E_{\rho_{m,\beta_0}}[\V^n]$ are finite and strictly positive. Moreover, the layer cake identity gives
\begin{equation*}
\E_{\rho_{m,\beta_0}}[\V^n]=n\int_0^\infty R^{n-1}\rho_{m,\beta_0}(\V>R)\,dR
\end{equation*}
If $\beta_0<\beta_{\mathrm c}(m)$, the sharp two-sided tail estimate \eqref{tail-two-sided} implies, for all sufficiently large $R$,
\begin{equation*}
e^{-\frac{\beta_{\mathrm c}(m)-\beta_0}{4}R}\le \rho_{m,\beta_0}(\V>R)\le e^{-\frac{\beta_{\mathrm c}(m)-\beta_0}{6}R},
\end{equation*}
and 
\begin{equation*}
e^{-\left(\sqrt{\frac23}\,\frac{\mc}{m^{3/2}}+\varepsilon\right)\sqrt{R}}
\le \rho_{m,\beta_{\mathrm c}(m)}(\V>R)
\le e^{-\left(\sqrt{\frac23}\,\frac{\mc}{m^{3/2}}-\varepsilon\right)\sqrt{R}}.
\end{equation*}
Thus, there are constants $0<c<C<\infty$ such that for all sufficiently large $n$,
\begin{equation}\label{eq:moment-growth}
 c^n(n!)^\varkappa
 \le \E_{\rho_{m,\beta_0}}[\V^n]\le C^n(n!)^\varkappa,
 \qquad
 \varkappa=\begin{cases}
  1,&\beta_0<\beta_{\mathrm c}(m),\\
  2,&\beta_0=\beta_{\mathrm c}(m).
 \end{cases}
\end{equation}
In particular, the exponent changes precisely at the critical curve.

\smallskip

For any Borel event $E$, applying \eqref{weighted-derivative-measure}, the layer cake formula and then Tonelli's theorem gives
\begin{equation}\label{eq:mixture-proof}
\begin{aligned}
\rho^{[n]}_{m,\beta_0}(E)&=\frac{n}{\E_{\rho_{m,\beta_0}}[\V^n]}\int_0^\infty R^{n-1}\rho_{m,\beta_0}(E\cap\{\V>R\})\,dR\\
&=\int_0^\infty\rho_{m,\beta_0}(E\mid\V>R)\,d\eta_n(R),
\end{aligned}
\end{equation}
where
\begin{equation*}
d\eta_n(R) :=\frac{nR^{n-1}\rho_{m,\beta_0}(\V>R)} {\E_{\rho_{m,\beta_0}}[\V^n]}\,dR
\end{equation*}
is a probability measure on $(0,\infty)$. By the definition $\rho_{m,\beta_0}(\V>R)\le1$, we have
\begin{equation*}
\eta_n((0,t])\le\frac{n}{\E_{\rho_{m,\beta_0}}[\V^n]}\int_0^t R^{n-1}\,dR=\frac{t^n}{\E_{\rho_{m,\beta_0}}[\V^n]}.
\end{equation*}
Similarly, since $R^{n-1}\le t^{-n}R^{2n-1}$ for $R\ge t$, the layer cake formula gives
\begin{equation*}
\eta_n([t,\infty))
\le\frac{n}{t^n\E_{\rho_{m,\beta_0}}[\V^n]}\int_0^\infty R^{2n-1}\rho_{m,\beta_0}(\V>R)\,dR
=\frac{\E_{\rho_{m,\beta_0}}[\V^{2n}]}{2t^n\E_{\rho_{m,\beta_0}}[\V^n]}.
\end{equation*}
On the other hand, by the definition of $\rho^{[n]}_{m,\beta_0}$, we obtain
\begin{equation*}
\rho^{[n]}_{m,\beta_0}(\V\le t)
=\frac{1}{\E_{\rho_{m,\beta_0}}[\V^n]} \int_{\{\V\le t\}}\V^n\,d\rho_{m,\beta_0}
\le\frac{t^n}{\E_{\rho_{m,\beta_0}}[\V^n]}\rho_{m,\beta_0}(\V\le t)
\le\frac{t^n}{\E_{\rho_{m,\beta_0}}[\V^n]},
\end{equation*}
whereas
\begin{equation*}
\rho^{[n]}_{m,\beta_0}(\V\ge t)
=\frac{1}{\E_{\rho_{m,\beta_0}}[\V^n]} \int_{\{\V\ge t\}}\V^n\,d\rho_{m,\beta_0}
\le\frac{1}{t^n\E_{\rho_{m,\beta_0}}[\V^n]}\int_{\{\V\ge t\}}\V^{2n}\,d\rho_{m,\beta_0}
\le\frac{\E_{\rho_{m,\beta_0}}[\V^{2n}]}{t^n\E_{\rho_{m,\beta_0}}[\V^n]}.
\end{equation*}

For any fixed $a_0,b_0>0$ and all sufficiently large $n$, substituting \eqref{eq:moment-growth} and using $n!\ge(n/e)^n$, $(2n)!/n!\le(2n)^n$, we have
\begin{equation*}
\begin{aligned}
\max\bigl\{\eta_n((0,a_0n^\varkappa]),\, \rho^{[n]}_{m,\beta_0}(\V\le a_0n^\varkappa)\bigr\} &\le\left(\frac{a_0e^\varkappa}{c}\right)^n,\\
\max\bigl\{\eta_n([b_0n^\varkappa,\infty)),\, \rho^{[n]}_{m,\beta_0}(\V\ge b_0n^\varkappa)\bigr\} &\le\left(\frac{2^\varkappa C^2}{b_0c}\right)^n.
\end{aligned}
\end{equation*}
Choose $0<a_0<b_0<\infty$ so that $a_0e^\varkappa<c$ and $b_0c>2^\varkappa C^2$. Both bounds then decay exponentially, and hence
\begin{equation}\label{eq:mixture-window}
\eta_n([a_0n^\varkappa,b_0n^\varkappa])
\xrightarrow[n\to\infty]{}1, \qquad \rho^{[n]}_{m,\beta_0}(a_0n^\varkappa\le\V\le b_0n^\varkappa)
\xrightarrow[n\to\infty]{}1.
\end{equation}

\smallskip

The other convergences correspond to results in Theorem~\ref{thm:uniform-geometry}, which applies to $\rho_{m,\beta_0}(\,\cdot\mid\V>R)$ as $R\to\infty$. To transfer its qualitative conclusions, fix $\varepsilon>0$. Using \eqref{eq:mixture-proof}, we split the integral at $a_0n^\varkappa$ and obtain
\begin{equation*}
\begin{aligned}
\rho^{[n]}_{m,\beta_0}\bigl(\dist_{L^2}(u,\Sg_m(d_m))>\varepsilon\bigr) &=\int_{(0,a_0n^\varkappa]}\rho_{m,\beta_0}\bigl(\dist_{L^2}(u,\Sg_m(d_m))>\varepsilon\mid\V>R\bigr)\,d\eta_n(R)\\
&\quad+\int_{(a_0n^\varkappa,\infty)}\rho_{m,\beta_0}\bigl(\dist_{L^2}(u,\Sg_m(d_m))>\varepsilon\mid\V>R\bigr)\,d\eta_n(R)\\
&\le \eta_n((0,a_0n^\varkappa])+\sup_{R> a_0n^\varkappa}\rho_{m,\beta_0}\bigl(\dist_{L^2}(u,\Sg_m(d_m))>\varepsilon\mid\V>R\bigr)\\
& \quad \ \longrightarrow0.
\end{aligned}
\end{equation*}
Indeed, the first term tends to zero by \eqref{eq:mixture-window}. The second tends to zero by \eqref{eq:profile-main}, since $a_0n^\varkappa\to\infty$.

\smallskip

For condensation of the spatial mass measures, let $F$ be any bounded continuous function on $\mathcal M_{\le m}(\T)$ equipped with its weak topology. Applying \eqref{eq:mixture-proof} first to indicator functions and then extending by bounded convergence, we obtain
\begin{equation*}
\begin{aligned}
&\E_{\rho^{[n]}_{m,\beta_0}}[F(|u|^2dx)]-\int_\T F(m\delta_x)\,dx\\
=&\int_{(0,a_0n^\varkappa)}\left(\E_{\rho_{m,\beta_0}} [F(|u|^2dx)\mid\V>R] -\int_\T F(m\delta_x)\,dx\right)d\eta_n(R)\\
&+\int_{[a_0n^\varkappa,\infty)}\left(\E_{\rho_{m,\beta_0}}[F(|u|^2dx)\mid\V>R]-\int_\T F(m\delta_x)\,dx\right)d\eta_n(R).
\end{aligned}
\end{equation*}
Taking absolute values and using
\begin{equation*}
\left|\E_{\rho_{m,\beta_0}}[F(|u|^2dx)\mid\V>R]\right|\le\|F\|_\infty,\qquad \left|\int_\T F(m\delta_x)\,dx\right|\le\|F\|_\infty,
\end{equation*}
together with $\eta_n((0,\infty))=1$, gives
\begin{equation*}
\begin{aligned}
&\left|\E_{\rho^{[n]}_{m,\beta_0}} [F(|u|^2dx)] -\int_\T F(m\delta_x)\,dx\right|\\
\leq & \ 2\|F\|_\infty\,\eta_n((0,a_0n^\varkappa))+\sup_{R\ge a_0n^\varkappa} \left|\E_{\rho_{m,\beta_0}}[F(|u|^2dx)\mid\V>R]-\int_\T F(m\delta_x)\,dx\right| \xrightarrow[n\to\infty]{}0.
\end{aligned}
\end{equation*}
The first term tends to zero by \eqref{eq:mixture-window}. The second tends to zero by the spatial mass condensation in Theorem~\ref{thm:uniform-geometry}, since $a_0n^\varkappa\to\infty$. Thus
\begin{equation*}
\E_{\rho^{[n]}_{m,\beta_0}}[F(|u|^2dx)]\longrightarrow\int_\T F(m\delta_x)\,dx = \mathbb{E}[F(m\delta_U)],
\end{equation*}
which proves the desired condensation in law.

\smallskip

It remains to check \eqref{eq:derivative-scale} and \eqref{eq:participation-moment}. For every $R\in[a_0n^\varkappa,b_0n^\varkappa]$, the bounds
\begin{equation*}
\frac{a_m}{\sqrt R}\le\widehat\delta_m(u) \le\frac{B_m}{\sqrt R},\qquad m-M(u)\le\frac{A_m}{\sqrt R}
\end{equation*}
imply
\begin{equation*}
\frac{a_m}{\sqrt{b_0}}n^{-\varkappa/2}
\le\widehat\delta_m(u)
\le\frac{B_m}{\sqrt{a_0}}n^{-\varkappa/2}, \qquad m-M(u)
\le\frac{A_m}{\sqrt{a_0}}n^{-\varkappa/2}.
\end{equation*}
Thus,
\begin{equation*}
\left\{\widehat\delta_m\notin\left[ \frac{a_m}{\sqrt{b_0}}n^{-\varkappa/2}, \frac{B_m}{\sqrt{a_0}}n^{-\varkappa/2}\right]\right\}
\subset\left\{\widehat\delta_m\notin[a_mR^{-1/2},B_mR^{-1/2}]\right\},
\end{equation*}
and
\begin{equation*}
\left\{m-M>\frac{A_m}{\sqrt{a_0}}n^{-\varkappa/2} \right\} \subset\left\{m-M>A_mR^{-1/2}\right\}.
\end{equation*}

Applying \eqref{eq:mixture-proof} and splitting the integral into $(0,\infty)\setminus[a_0n^\varkappa,b_0n^\varkappa]$ and $[a_0n^\varkappa,b_0n^\varkappa]$, we obtain
\begin{equation*}
\begin{aligned}
&\rho^{[n]}_{m,\beta_0}\Bigl(\widehat\delta_m\notin\bigl[\tfrac{a_m}{\sqrt{b_0}}n^{-\varkappa/2},\tfrac{B_m}{\sqrt{a_0}}n^{-\varkappa/2}\bigr] \ \text{or}\ m-M>\tfrac{A_m}{\sqrt{a_0}}n^{-\varkappa/2} \Bigr)\\
\le & \ \eta_n\bigl((0,\infty)\setminus[a_0n^\varkappa,b_0n^\varkappa]\bigr)+\int_{a_0n^\varkappa}^{b_0n^\varkappa}\rho_{m,\beta_0}\left(\widehat\delta_m \notin[a_mR^{-1/2},B_mR^{-1/2}]\mid\V>R\right)\eta_n(dR)\\
&+\int_{a_0n^\varkappa}^{b_0n^\varkappa}\rho_{m,\beta_0}\left(m-M>A_mR^{-1/2}\mid\V>R\right)\eta_n(dR).
\end{aligned}
\end{equation*}
The first term tends to zero by \eqref{eq:mixture-window}. For the second integral, we have
\begin{equation*}
\begin{aligned}
&\int_{a_0n^\varkappa}^{b_0n^\varkappa}\rho_{m,\beta_0}\left(\widehat\delta_m\notin[a_mR^{-1/2},B_mR^{-1/2}]\mid\V>R\right)\eta_n(dR)\\
\le & \sup_{a_0n^\varkappa\le R\le b_0n^\varkappa}\rho_{m,\beta_0}\left(\widehat\delta_m\notin[a_mR^{-1/2},B_mR^{-1/2}]\mid\V>R\right)\eta_n([a_0n^\varkappa,b_0n^\varkappa])\\
\le &\sup_{R\ge a_0n^\varkappa}\rho_{m,\beta_0}\left(\widehat\delta_m\notin[a_mR^{-1/2},B_mR^{-1/2}]\mid\V>R\right).
\end{aligned}
\end{equation*}
\eqref{eq:scale-main} implies that the conditional probability tends to zero as $n\to\infty$. Similarly,
\begin{equation*}
\begin{aligned}
&\int_{a_0n^\varkappa}^{b_0n^\varkappa}\rho_{m,\beta_0}\left(m-M>A_mR^{-1/2}\mid\V>R\right)\eta_n(dR)\\
\le &\sup_{R\ge a_0n^\varkappa}\rho_{m,\beta_0}\left(m-M>A_mR^{-1/2}\mid\V>R\right).
\end{aligned}
\end{equation*}
\eqref{eq:mass-main} implies that this term also tends to zero as $n\to\infty$. Therefore,
\begin{equation*}
\rho^{[n]}_{m,\beta_0}\Bigl(\widehat\delta_m \notin\bigl[\tfrac{a_m}{\sqrt{b_0}}n^{-\varkappa/2},\tfrac{B_m}{\sqrt{a_0}}n^{-\varkappa/2}\bigr]\ \text{or}\ m-M>\tfrac{A_m}{\sqrt{a_0}}n^{-\varkappa/2}\Bigr)
\longrightarrow0.
\end{equation*}
Combining with \eqref{eq:mixture-window} proves \eqref{eq:derivative-scale}.

\smallskip

For the final limit, recall $\mu_n=\E_{\rho_{m,\beta_{\mathrm c}(m)}}\left[\left(\frac{\V}{6}\right)^n\right]$ in Lemma~\ref{lem:sharp-moments}. By the definition of the weighted measure,
\begin{equation*}
d\rho^{[n]}_{m,\beta_{\mathrm c}(m)}(u)=\frac{(\V(u)/6)^n}{\mu_n}\,d\rho_{m,\beta_{\mathrm c}(m)}(u).
\end{equation*}
Consequently,
\begin{equation*}
\E_{\rho^{[n]}_{m,\beta_{\mathrm c}(m)}}\left[\frac{\V}{6n^2}\right]
=\frac{1}{n^2\mu_n}\E_{\rho_{m,\beta_{\mathrm c}(m)}}\left[\left(\frac{\V}{6}\right)^{n+1}\right]
=\frac{\mu_{n+1}}{n^2\mu_n}
\sim\frac{m^3}{\mc^2}\frac{(n+1)^2}{n^2}
\longrightarrow\frac{m^3}{\mc^2}.
\end{equation*}
Similarly,
\begin{equation*}
\E_{\rho^{[n]}_{m,\beta_{\mathrm c}(m)}}\left[\left(\frac{\V}{6n^2}\right)^2\right]
=\frac{1}{n^4\mu_n}\E_{\rho_{m,\beta_{\mathrm c}(m)}}\left[\left(\frac{\V}{6}\right)^{n+2}\right]
=\frac{\mu_{n+2}}{n^4\mu_n}
\sim\frac{m^6}{\mc^4}\frac{(n+2)^2(n+1)^2}{n^4}
\longrightarrow\frac{m^6}{\mc^4}.
\end{equation*}
Expanding the square, we obtain
\begin{equation*}
\begin{aligned}
\E_{\rho^{[n]}_{m,\beta_{\mathrm c}(m)}}\left[\left(\frac{\V}{6n^2}-\frac{m^3}{\mc^2}\right)^2\right] &=\E_{\rho^{[n]}_{m,\beta_{\mathrm c}(m)}}\left[\left(\frac{\V}{6n^2}\right)^2\right]-2\frac{m^3}{\mc^2}\E_{\rho^{[n]}_{m,\beta_{\mathrm c}(m)}}\left[\frac{\V}{6n^2}\right]+\frac{m^6}{\mc^4}\\
&\longrightarrow \frac{m^6}{\mc^4}-2\frac{m^6}{\mc^4}+\frac{m^6}{\mc^4}=0.
\end{aligned}
\end{equation*}
This proves
\begin{equation*}
\frac{\V}{6n^2}\longrightarrow\frac{m^3}{\mc^2} \quad\text{in }L^2\bigl(\rho^{[n]}_{m,\beta_{\mathrm c}(m)}\bigr).
\end{equation*}
Moreover, the estimate in \eqref{eq:derivative-scale}, with $\varkappa=2$, gives
\begin{equation*}
\rho^{[n]}_{m,\beta_{\mathrm c}(m)}\left(0\le m-M\le\frac{C_{m,\beta_{\mathrm c}(m)}}{n}\right)\longrightarrow1.
\end{equation*}
Together with the first limit, we obtain
\begin{equation*}
M
\longrightarrow m,\qquad\frac{\V}{n^2}
\longrightarrow\frac{6m^3}{\mc^2} \quad\text{in probability under }\rho^{[n]}_{m,\beta_{\mathrm c}(m)}.
\end{equation*}
Finally, using the exact identity $n\ell_3=M^{3/2}/\sqrt{\V/n^2}$ proves the second limit in \eqref{eq:participation-moment}.
\end{proof}

\subsection{Analyticity and further consequences}\label{sec:consequences}

Away from the critical curve, the normalizability threshold gives an exact analytic radius, while the uniform rare event bounds give the corresponding exponential tail rate. These consequences clarify the sharp distinction at unit coupling between subcritical mass cutoffs and the critical cutoff.

\begin{corollary}
\label{cor:trichotomy}
Fix any $m>0$ and any real $\beta_0<\beta_{\mathrm c}(m)$.
\begin{enumerate}[label=(\roman*),leftmargin=*]
\item The high potential tail has the exact exponential rate
\begin{equation}\label{eq:subcritical-rate}
\lim_{R\to\infty}-\frac1R\log\rho_{m,\beta_0}(\V>R) =\frac{\beta_{\mathrm c}(m)-\beta_0}{6}.
\end{equation}
\item The function $\beta\mapsto Z(m,\beta)$ is real analytic on $(-\infty,\beta_{\mathrm c}(m))$. Its Taylor series at $\beta_0$ has the exact radius
\begin{equation}\label{eq:analytic-radius}
r(m,\beta_0)=\beta_{\mathrm c}(m)-\beta_0.
\end{equation}
Moreover, for every $t\ge0$,
\begin{equation}\label{eq:exponential-moments}
\E_{\rho_{m,\beta_0}} e^{t\V/6}<\infty \quad\Longleftrightarrow\quad 0\le t\le r(m,\beta_0).
\end{equation}
In particular, the tail rate equals $r(m,\beta_0)/6$.
\end{enumerate}
\end{corollary}

At the standard coupling $\beta=1=\beta_{\mathrm c}(\mc)$, the critical mass separates analytic coupling dependence from a normalizable but optimally Gevrey-2 boundary response.

\begin{corollary}
\label{cor:unit-analyticity}
Fix the focusing coupling $\beta_0=1$ and vary the mass cutoff $m>0$.
\begin{enumerate}[label=(\roman*),leftmargin=*]
\item If $0<m<\mc$, the Gibbs measure $\rho_{m,1}$ is normalizable and $Z(m,\beta)$ is real analytic at $\beta=1$, with exact Taylor radius
\begin{equation}\label{eq:unit-radius}
r(m,1)=\left(\frac{\mc}{m}\right)^2-1>0.
\end{equation}
Moreover, for $t\ge0$,
\begin{equation*}
\E_{\rho_{m,1}}e^{t\V/6}<\infty \quad\Longleftrightarrow\quad 0\le t\le r(m,1),
\end{equation*}
and
\begin{equation*}
\lim_{R\to\infty}-\frac1R\log\rho_{m,1}(\V>R) =\frac{r(m,1)}6.
\end{equation*}
\item If $m=\mc$, then $Z(\mc,1)<\infty$ and every left derivative $\partial_\beta^nZ(\mc,1^-)$ is finite, but
\begin{equation}\label{eq:endpoint-moments}
\E_{\rho_{\mc,1}}[\V^n]<\infty\quad(n\ge0), \qquad \E_{\rho_{\mc,1}}e^{t\V/6}=\infty\quad(t>0).
\end{equation}
The derivatives have matching growth of order $(n!)^2$ as in Theorem~\ref{thm:critical-gevrey}. Thus $Z(\mc,\beta)$ is $C^\infty$ up to $\beta=1$ from the left, with optimal Gevrey order two and a Taylor series of radius zero.
\item If $m>\mc$, then $Z(m,1)=\infty$.
\end{enumerate}
\end{corollary}

\begin{remark}\label{total-variantion-convergence}
Despite the loss of analyticity above, for $0<m<\mc$,
\begin{equation}\label{eq:mass-threshold}
\rho_{m,1}=\rho_{\mc,1}(\,\cdot\mid M\le m), \qquad \rho_{m,1}\xrightarrow[m\uparrow\mc]{\mathrm{TV}}\rho_{\mc,1}.
\end{equation}
Thus total variation convergence coexists with a collapse of the exact analyticity radius $r(m,1)$ to zero. Hence, this measure-level continuity does not control increasingly high potential moments. In contrast, precisely those moments magnify the concentrated bubbles responsible for the singular coupling response. 
\end{remark}

\begin{proof}[Proof of Corollary~\ref{cor:trichotomy}]
Fix $m>0$ and $\beta_0<\beta_{\mathrm c}(m)$, and put $\Delta=\beta_{\mathrm c}(m)-\beta_0>0$. Theorem~\ref{thm:tail}, applied on $[\beta_0,\beta_{\mathrm c}(m)]$, gives
\begin{equation*}
-\frac1R\log\rho_{m,\beta_0}(\V>R) =\frac{\Delta}{6}+\frac{\sqrt{\frac23}\,\frac{\mc}{m^{3/2}}}{\sqrt R} +o_{m,\beta_0}(R^{-1/2}).
\end{equation*}
This proves \eqref{eq:subcritical-rate}.

For (ii), differentiation under the integral is justified at every $\beta_0<\beta_{\mathrm c}(m)$ by the dominated convergence, with an integrable bound $C_n e^{\beta'\V/6}$ for each fixed $n$, where $\beta_0<\beta'<\beta_{\mathrm c}(m)$. Thus, for $n\ge0$,
\begin{equation*}
\partial_\beta^n Z(m,\beta_0) =\int_{\{M\le m\}} \left(\frac{\V}{6}\right)^n e^{\beta_0\V/6}\,d\mu.
\end{equation*}
For every real $|t|<\Delta$, the series converges absolutely since, by Tonelli's theorem and positivity of the coefficients,
\begin{equation*}
\sum_{n=0}^\infty \frac{\partial_\beta^n Z(m,\beta_0)}{n!}|t|^n =Z(m,\beta_0+|t|)<\infty.
\end{equation*}
Fubini's theorem therefore yields
\begin{equation*}
\sum_{n=0}^\infty \frac{\partial_\beta^n Z(m,\beta_0)}{n!}t^n =Z(m,\beta_0+t),\qquad |t|<\Delta,
\end{equation*}
which proves real analyticity below $\beta_{\mathrm c}(m)$. Moreover, the normalizability threshold implies that the series converges absolutely exactly when $|t|\le\Delta$. Hence, its exact radius is $\Delta$, proving \eqref{eq:analytic-radius}. Finally,
\begin{equation*}
\E_{\rho_{m,\beta_0}}e^{t\V/6}=\frac{Z(m,\beta_0+t)}{Z(m,\beta_0)}
\end{equation*}
proves \eqref{eq:exponential-moments} by the normalizability threshold.
\end{proof}

Then Corollary~\ref{cor:unit-analyticity} follows straight from $\beta_0=1$. For Remark \ref{total-variantion-convergence}, fix $0<m\le m_{\mathrm c}$. Then
\begin{equation*}
d\rho_{m,1}(u)=\frac{\ind_{\{M(u)\le m\}}e^{\V(u)/6}} {Z(m,1)}\,d\mu(u), \quad d\rho_{m_{\mathrm c},1}(u)=\frac{\ind_{\{M(u)\le m_{\mathrm c}\}}e^{\V(u)/6}}{Z(m_{\mathrm c},1)}\,d\mu(u).
\end{equation*}
Since $m\le m_{\mathrm c}$, for every Borel set $A$,
\begin{equation*}
\rho_{m_{\mathrm c},1}(A\cap\{M\le m\})
=\frac1{Z(m_{\mathrm c},1)} \int_{A\cap\{M\le m\}}e^{\V(u)/6}\,d\mu(u)
=\frac{Z(m,1)}{Z(m_{\mathrm c},1)} \rho_{m,1}(A).
\end{equation*}
Taking $A$ to be the whole space also gives $\rho_{m_{\mathrm c},1}(M\le m)=\frac{Z(m,1)}{Z(m_{\mathrm c},1)}$. Consequently,
\begin{equation*}
\rho_{m_{\mathrm c},1}(A\mid M\le m)=\frac{\rho_{m_{\mathrm c},1} (A\cap\{M\le m\})}{\rho_{m_{\mathrm c},1}(M\le m)}=\rho_{m,1}(A),
\end{equation*}
which proves the conditional law identity in \eqref{eq:mass-threshold}.

\smallskip

On the other hand, $\rho_{m_{\mathrm c},1}(M=m_{\mathrm c})=0$. Indeed, $M(u)=\sum_{n\in\mathbb Z}\frac{\xi_n^2+\zeta_n^2}{1+4\pi^2n^2}$, where all $\xi_n,\zeta_n$ are independent standard real Gaussian variables. Conditioning on all Fourier coefficients except the zeroth one, we obtain for every $a\in\mathbb R$,
\begin{equation*}
\begin{aligned}
\mu(M=a)=\mathbb E_\mu\Bigg[\mathbb P\Bigg( \xi_0^2+\zeta_0^2 =a-\sum_{n\ne0}\frac{\xi_n^2+\zeta_n^2}{1+4\pi^2n^2}\Bigm|\{\xi_n,\zeta_n:n\ne0\}\Bigg)\Bigg] =0,
\end{aligned}
\end{equation*}
since $\xi_0^2+\zeta_0^2$ has the continuous density $\frac12 e^{-r/2}\ind_{\{r>0\}}\,dr$. In particular,
\begin{equation*}
\rho_{m_{\mathrm c},1}(M=m_{\mathrm c}) =\frac1{Z(m_{\mathrm c},1)}\int_{\{M=m_{\mathrm c}\}}e^{\V(u)/6}\,d\mu(u) =0.
\end{equation*}

Now, by monotone convergence,
\begin{equation*}
\lim_{m\uparrow m_{\mathrm c}}\rho_{m_{\mathrm c},1}(M\le m)=\lim_{m\uparrow m_{\mathrm c}} \int\ind_{\{M\le m\}}\,d\rho_{m_{\mathrm c},1}=\int\ind_{\{M<m_{\mathrm c}\}}\,d\rho_{m_{\mathrm c},1}=1-\rho_{m_{\mathrm c},1}(M=m_{\mathrm c})=1.
\end{equation*}

Finally, \eqref{eq:mass-threshold} gives
\begin{equation*}
\frac{d\rho_{m,1}}{d\rho_{m_{\mathrm c},1}}(u)= \frac{\ind_{\{M(u)\le m\}}}{\rho_{m_{\mathrm c},1}(M\le m)}.
\end{equation*}
Therefore, under the total variation norm $\|P-Q\|_{\mathrm{TV}}=\sup\limits_A|P(A)-Q(A)|=\frac{1}{2}\displaystyle \int \left|1-\frac{d P}{dQ}\right| dQ$,
\begin{equation*}
\begin{aligned}
\|\rho_{m,1}-\rho_{m_{\mathrm c},1}\|_{\mathrm{TV}} &=\frac12\int \left| \frac{\ind_{\{M\le m\}}} {\rho_{m_{\mathrm c},1}(M\le m)}-1 \right|d\rho_{m_{\mathrm c},1}\\
&=\frac12\left[ \rho_{m_{\mathrm c},1}(M\le m) \left(\frac1{\rho_{m_{\mathrm c},1}(M\le m)}-1\right) +\rho_{m_{\mathrm c},1}(M>m) \right]\\
&=\rho_{m_{\mathrm c},1}(M>m) \longrightarrow0.
\end{aligned}
\end{equation*}

\appendix

\section{Gaussian tube, spectral, and mass-transport estimates}
\label{app:critical-analyticity}

\subsection{Uniform tube geometry}\label{app:tube-geometry}

\begin{proof}[Proof of Lemma~\ref{lem:profile-separation}]
Choose $\delta_*>0$ sufficiently small that $\delta\mapsto\bar q_\delta(0)$ is strictly decreasing on $(0,2\delta_*+\varepsilon_*)$ for some
$\varepsilon_*>0$, with $2\delta_*+\varepsilon_*<d_0$. Suppose, for a contradiction, that no $d_\eta>0$ works for this choice of $\delta_*$. There are then sequences of parameters, with $0<\delta_n,\delta_n'<2\delta_*$, such that
\begin{equation*}
\left\|a_ne^{i\theta_n}\bar q_{\delta_n,x_n} -a_n'e^{i\theta_n'}\bar q_{\delta_n',x_n'}\right\|_2 \longrightarrow0,
\end{equation*}
while the parameter expression on the right-hand side of \eqref{eq:profile-separation} is at least $\eta$ for every $n$. Since $M(\bar q_\delta)=\mc$, the triangle inequality gives
\begin{equation*}
\sqrt{\mc}\,|a_n-a_n'|
=\left|\left\|a_ne^{i\theta_n}\bar q_{\delta_n,x_n}\right\|_2 -\left\|a_n'e^{i\theta_n'}\bar q_{\delta_n',x_n'}\right\|_2\right|
\leq \left\|a_ne^{i\theta_n}\bar q_{\delta_n,x_n} -a_n'e^{i\theta_n'}\bar q_{\delta_n',x_n'}\right\|_2,
\end{equation*}
so $|a_n-a_n'|\to0$. Because $\mathcal A\Subset(0,\infty)$, $a_n$ is bounded away from zero. Hence
\begin{equation*}
\left\|e^{i\theta_n}\bar q_{\delta_n,x_n} -e^{i\theta_n'}\bar q_{\delta_n',x_n'}\right\|_2
\leq \frac{1}{a_n} \left\|a_ne^{i\theta_n}\bar q_{\delta_n,x_n} -a_n'e^{i\theta_n'}\bar q_{\delta_n',x_n'}\right\|_2 +\frac{|a_n-a_n'|}{a_n}\sqrt{\mc}
\longrightarrow0.
\end{equation*}
Since the profiles are positive and have squared $L^2$ norm $\mc$, expanding the square yields
\begin{equation*}
\left\|e^{i\theta_n}\bar q_{\delta_n,x_n} -e^{i\theta_n'}\bar q_{\delta_n',x_n'}\right\|_2^2
=2\mc-2\cos(\theta_n-\theta_n') \int_{\mathbb T}\bar q_{\delta_n,x_n}(y) \bar q_{\delta_n',x_n'}(y)\,dy.
\end{equation*}
Moreover, Cauchy--Schwarz gives
\begin{equation*}
0\leq\int_{\mathbb T}\bar q_{\delta_n,x_n}(y) \bar q_{\delta_n',x_n'}(y)\,dy\leq\mc.
\end{equation*}
It follows that
\begin{equation}\label{eq:separation-overlap}
\int_{\mathbb T}\bar q_{\delta_n,x_n}(y) \bar q_{\delta_n',x_n'}(y)\,dy
\longrightarrow\mc, \qquad \operatorname{dist}_{\mathbb R/(2\pi\mathbb Z)} (\theta_n,\theta_n')
\longrightarrow0.
\end{equation}
We aim to show that the scales and centers must also approach one another.

\noindent\emph{Case (1).} First suppose that $\delta_n,\delta_n'\to0$. After interchanging the profiles if necessary, assume $\delta_n\leq\delta_n'$. By translation invariance, we may take $x_n=0$ and take $x_n-x_n'\in[-1/2,1/2]$ to be the shortest representative of the real difference $x_n-x_n'$. Thus $|x_n-x_n'|=\operatorname{dist}_{\mathbb T}(x_n,x_n')$. Put $q_{\delta,x}^{\infty}(y)=\delta^{-1/2}Q((y-x)/\delta)$. We identify the cutoff profile on $\mathbb T$ with its compactly supported lift to $\mathbb R$. Then the cutoff and mass normalization give
\begin{equation*}
\|\bar q_{\delta_n,x_n}-q_{\delta_n,x_n}^{\infty}\|_2
=O(e^{-c/\delta_n}),\qquad \|\bar q_{\delta_n',x_n'}-q_{\delta_n',x_n'}^{\infty}\|_2
=O(e^{-c/\delta_n'}),
\end{equation*}
By Cauchy--Schwarz and exponential decay of $Q$, we have
\begin{equation*}
\left|\left\langle q_{\delta_n,x_n}^{\infty},q_{\delta_n',x_n'}^{\infty}\right\rangle_{L^2(\mathbb R)}-\left\langle \bar q_{\delta_n,x_n},\bar q_{\delta_n',x_n'}\right\rangle_{L^2(\mathbb T)}\right|
\lesssim e^{-c/\delta_n}+e^{-c/\delta_n'}
\to 0.
\end{equation*}
A change of variables $y=x_n+\delta_n v$ gives the explicit formula
\begin{equation}\label{eq:real-overlap}
\frac1{\mc} \left\langle q_{\delta_n,x_n}^{\infty},q_{\delta_n',x_n'}^{\infty}\right\rangle_{L^2(\mathbb R)}
=\frac{\sqrt{\delta_n/\delta_n'}}{\mc}\int_{\mathbb R}Q(v)Q\!\left(\frac{\delta_n}{\delta_n'}v+\frac{x_n-x_n'}{\delta_n'}\right)\,dv
\to 1.
\end{equation}
If $\delta_n/\delta_n'\to0$, then
\begin{equation*}
\frac1{\mc} \left|\left\langle q_{\delta_n,x_n}^{\infty},q_{\delta_n',x_n'}^{\infty}\right\rangle\right|
\leq \frac{\|Q\|_1\|Q\|_\infty}{\mc}\sqrt{\frac{\delta_n}{\delta_n'}}
\longrightarrow0,
\end{equation*}
contradicting \eqref{eq:real-overlap}. Thus, after passing to a subsequence, $\delta_n/\delta_n'$ is bounded away from zero.

If
\begin{equation*}
\frac{\operatorname{dist}_{\mathbb T}(x_n,x_n')}{\min(\delta_n,\delta_n')}\longrightarrow\infty,
\end{equation*}
then, since $\delta_n/\delta_n'$ is bounded away from zero and at most one, $|x_n-x_n'|/\delta_n'\to\infty$. For each fixed $v$,
\begin{equation*}
Q\!\left(\frac{\delta_n}{\delta_n'}v+\frac{x_n-x_n'}{\delta_n'}\right)\longrightarrow0,
\end{equation*}
while the integrand in \eqref{eq:real-overlap} is bounded in absolute value by $\|Q\|_\infty|Q(v)|$, which is integrable. Dominated convergence then shows that the overlap tends to zero, again contradicting \eqref{eq:real-overlap}. Consequently, $\frac{\operatorname{dist}_{\mathbb T}(x_n,x_n')}{\min(\delta_n,\delta_n')}$ is bounded as well.

Passing to a further subsequence, $\delta_n/\delta_n'$ and $(x_n-x_n')/\delta_n'$ converge to some $\lambda_0>0,y_0\in \mathbb R$ respectively. The boundedness just established and the exponential decay of $Q$ allow dominated convergence in \eqref{eq:real-overlap}. In view of \eqref{eq:separation-overlap}, we obtain
\begin{equation*}
\begin{aligned}
\int_{\mathbb R}\left| Q(v)-\sqrt{\frac{\delta_n}{\delta_n'}} Q\!\left(\frac{\delta_n}{\delta_n'}v+\frac{x_n-x_n'}{\delta_n'}\right) \right|^2\,dv&=2\mc-2\sqrt{\frac{\delta_n}{\delta_n'}} \int_{\mathbb R}Q(v)Q\!\left(\frac{\delta_n}{\delta_n'}v+\frac{x_n-x_n'}{\delta_n'}\right)\,dv\\
& \to 2m_{\rm c} - 2\int_{\mathbb{R}} Q(v) \cdot\sqrt{\lambda_0}Q(\lambda_0v+y_0) dv=0.
\end{aligned}
\end{equation*}
Thus $Q(v) = \sqrt{\lambda_0}Q(\lambda_0v+y_0)$. $Q(v)$ has its unique maximum at $v=0$, with value $Q(0)$ while $\sqrt{\lambda_0}Q(\lambda_0v+y_0)$ has its unique maximum at $v=-y_0/\lambda_0$, with value $\sqrt{\lambda_0}Q(0)$. Equality of the limiting profiles therefore gives, respectively,
\begin{equation*}
\frac{x_n-x_n'}{\delta_n}\longrightarrow0, \qquad \sqrt{\frac{\delta_n}{\delta_n'}}\longrightarrow 1.
\end{equation*}
Hence
\begin{equation*}
\left|\log\frac{\delta_n'}{\delta_n}\right|+\frac{\operatorname{dist}_{\mathbb T}(x_n,x_n')}{\min(\delta_n,\delta_n')}
\longrightarrow0.
\end{equation*}

\noindent\emph{Case (2).} Then we consider the case that the two scales do not both tend to zero. After passing to a subsequence, one scale, say $\delta'$, stays bounded away from zero. If $\delta$ tends to zero, the overlap in \eqref{eq:separation-overlap} tends to zero, since
\begin{equation*}
\|\bar q_\delta\|_1\leq C\sqrt{\delta}, \qquad \|\bar q_{\delta'}\|_\infty\leq C,
\end{equation*}
which contradicts \eqref{eq:separation-overlap}. 

Otherwise, a subsequence has both scales converging to positive limits. Compactness and \eqref{eq:separation-overlap} then imply that the limiting complex profiles agree in $L^2(\mathbb T)$. Their unique maximum points identify the centers, and the strict monotonicity of $\bar q_\delta(0)$ on $(0,2\delta_*)$ identifies the scales. The phase convergence in \eqref{eq:separation-overlap} identifies the phases. Thus the scale, center, and phase terms in \eqref{eq:profile-separation} all tend to zero in this case as well.

We have shown in every case that all four terms in the parameter expression in \eqref{eq:profile-separation} tend to zero, contrary to their sum being at least $\eta$. This contradiction proves the existence of $d_\eta>0$.
\end{proof}

\begin{proof}[Proof of Lemma~\ref{lem:E-tube}]
The normal coordinates are determined by the four equations
\begin{equation*}
 G(p,u)=\begin{pmatrix}
 \ip{u-c(p)}{n_0(p)}\\
 \ip{u-c(p)}{n_1(p)}\\
 \ip{u-c(p)}{n_2(p)}\\
 \ip{u-c(p)}{n_3(p)}
 \end{pmatrix}=0.
\end{equation*}
So it suffices to solve this four-dimensional equation for $p$ by the implicit function theorem. For fixed $u$, differentiation on $p$ evaluated at $u=c(p)+w$ gives
\begin{equation}\label{eq:B-identity}
D_pG(p,c(p)+w)=-\mathsf B(p,w),\qquad \mathsf B_{ij}(p,w)=\ip{\partial_{p_j}c(p)}{n_i(p)}-\ip{w}{\partial_{p_j}n_i(p)}.
\end{equation}

\smallskip

\noindent\emph{Step 1: The normalized parameter derivative.} Recall the definition of $c(p)$ and the normal vectors
\begin{equation*}
\begin{aligned}
&\begin{pmatrix}
 \partial_a c&\partial_\delta c&\partial_x c&\partial_\theta c
 \end{pmatrix}
 =\begin{pmatrix}
 e^{i\theta}\bar q_{\delta,x}&ae^{i\theta}\partial_\delta\bar q_{\delta,x}&-ae^{i\theta}\bar q_{\delta,x}'&iae^{i\theta}\bar q_{\delta,x}
 \end{pmatrix},\\
 & \hspace{2.53cm} \begin{pmatrix}n_0\\n_1\\n_2\\n_3\end{pmatrix}
 =\begin{pmatrix}
 e^{i\theta}\bar q_{\delta,x}\\e^{i\theta}\mathsf A\partial_\delta\bar q_{\delta,x}\\
 -e^{i\theta}\mathsf A\bar q_{\delta,x}'\\ie^{i\theta}\mathsf A\bar q_{\delta,x}
 \end{pmatrix}.    
\end{aligned}
\end{equation*}
Since $\bar q_{\delta,x}$ and $\partial_\delta\bar q_{\delta,x}$ are real and even about $x$, while $\bar q_{\delta,x}'$ is real and odd about $x$, we have
\begin{equation*}
\begin{aligned}
\ip{\bar q_{\delta,x}}{\partial_\delta\bar q_{\delta,x}}
&=\frac12\partial_\delta\|\bar q_{\delta,x}\|_2^2=0,\qquad \ip{\bar q_{\delta,x}}{\bar q_{\delta,x}'}=0,\\
\ip{\partial_\delta\bar q_{\delta,x}}{\mathsf A\bar q_{\delta,x}'}
&=0,\qquad \ip{\bar q_{\delta,x}'}{\mathsf A\bar q_{\delta,x}}=\ip{\bar q_{\delta,x}'}{\mathsf A\partial_\delta\bar q_{\delta,x}}=0.
\end{aligned}
\end{equation*},
and $\ip{f}{ig}=0$ for all real $f,g$. Consequently, in the parameter order $(a,\delta,x,\theta)$,
\begin{equation}\label{eq:B-matrix}
 \mathsf B(p,0)=
 \begin{pmatrix}
 \mc&0&0&0\\
 \ip{\bar q_\delta}{\mathsf A\partial_\delta\bar q_\delta}
       &a\|\partial_\delta\bar q_\delta\|_H^2&0&0\\
 0&0&a\|\bar q_\delta'\|_H^2&0\\
 0&0&0&a\|\bar q_\delta\|_H^2
 \end{pmatrix}.
\end{equation}

Then we calculate the scales of these elements. Set $z=y/\delta$ and $\Lambda Q=\frac12Q+zQ'$. The uncut profile obeys
\begin{equation*}
\partial_\delta(\delta^{-1/2}Q(z)) =-\delta^{-3/2}\Lambda Q(z),\qquad \partial_y(\delta^{-1/2}Q(z))=\delta^{-3/2}Q'(z),
\end{equation*}
\begin{equation*}
\partial_y\partial_\delta(\delta^{-1/2}Q(z))
=-\delta^{-5/2}(\Lambda Q)'(z),\qquad \partial_y^2(\delta^{-1/2}Q(z))
=\delta^{-5/2}Q''(z).
\end{equation*}
Since $dy=\delta\,dz$, $\bar q_\delta(y)=\bigl(\mc/M(q_\delta)\bigr)^{1/2}\chi(y)\delta^{-1/2}Q(y/\delta)$, we have
\begin{align}
\|\bar q_\delta\|_H^2 &=\mc+\delta^{-2}\|Q'\|_{L^2(\R)}^2+O(e^{-c/\delta}) =\mc+\mc\delta^{-2}+O(e^{-c/\delta}),\notag\\
\|\bar q_\delta'\|_H^2 &=\delta^{-2}\|Q'\|_{L^2(\R)}^2 +\delta^{-4}\|Q''\|_{L^2(\R)}^2+O(e^{-c/\delta}),\notag\\
\|\partial_\delta\bar q_\delta\|_H^2 &=\delta^{-2}\|\Lambda Q\|_{L^2(\R)}^2 +\delta^{-4}\|(\Lambda Q)'\|_{L^2(\R)}^2+O(e^{-c/\delta}),\notag\\
\ip{\bar q_\delta}{\mathsf A\partial_\delta\bar q_\delta} &=\frac12\partial_\delta\|\bar q_\delta\|_H^2 =-\mc\delta^{-3}+O(e^{-c/\delta}).
\end{align}
In particular,
\begin{equation*}
\begin{gathered}
\delta^2\|\bar q_\delta\|_H^2\longrightarrow\mc,\qquad \delta^4\|\bar q_\delta'\|_H^2 \longrightarrow\|Q''\|_{L^2(\R)}^2>0,\\
\delta^4\|\partial_\delta\bar q_\delta\|_H^2 \longrightarrow\|(\Lambda Q)'\|_{L^2(\R)}^2>0,\qquad \delta^3\ip{\bar q_\delta}{\mathsf A\partial_\delta\bar q_\delta} \longrightarrow-\mc.
\end{gathered}
\end{equation*}
More generally, the same scaling computation gives, for all fixed nonnegative integers $j,k$,
\begin{equation}\label{eq:soliton-derivative}
\|\partial_\delta^j\partial_x^k \bar q_{\delta,x}\|_2
\le C_{j,k}\delta^{-j-k}, \qquad \|\mathsf A\partial_\delta^j\partial_x^k\bar q_{\delta,x}\|_2
\le C_{j,k}\delta^{-j-k-2}.
\end{equation}

To remove the inhomogeneous coefficients of $\delta$, introduce the diagonal scaling matrices
\begin{equation*}
 D_L(\delta)=
 \begin{pmatrix}
 1&0&0&0\\0&\delta^3&0&0\\0&0&\delta^3&0\\0&0&0&\delta^2
 \end{pmatrix},\qquad
 D_R(\delta)=
 \begin{pmatrix}
 1&0&0&0\\0&\delta&0&0\\0&0&\delta&0\\0&0&0&1
 \end{pmatrix}.
\end{equation*}
Then \eqref{eq:B-matrix} becomes
\begin{equation}\label{scaled-matrix}
 D_L(\delta)\mathsf B(p,0)D_R(\delta)
 =\begin{pmatrix}
 \mc&0&0&0\\
 \delta^3\ip{\bar q_\delta}{\mathsf A\partial_\delta\bar q_\delta}
  &a\delta^4\|\partial_\delta\bar q_\delta\|_H^2&0&0\\
 0&0&a\delta^4\|\bar q_\delta'\|_H^2&0\\
 0&0&0&a\delta^2\|\bar q_\delta\|_H^2
 \end{pmatrix},
\end{equation}
Moreover, we have
\begin{equation*}
 D_L(\delta)\mathsf B(p,0)D_R(\delta)
 \xrightarrow[\delta\downarrow0]{}
 \begin{pmatrix}
 \mc&0&0&0\\
 -\mc&a\|(\Lambda Q)'\|_2^2&0&0\\
 0&0&a\|Q''\|_2^2&0\\
 0&0&0&a\mc
 \end{pmatrix}.
\end{equation*}
The convergence is uniform for $a\in\mathcal A$. The limiting diagonal entries are bounded above and below by positive constants, and the remaining entry is bounded. In fact, the inverse of the matrix in \eqref{scaled-matrix} is
\begin{equation*}
 \begin{pmatrix}
 \mc^{-1}&0&0&0\\[1mm]
 -\dfrac{\ip{\bar q_\delta}{\mathsf A\partial_\delta\bar q_\delta}}
 {\mc a\delta\|\partial_\delta\bar q_\delta\|_H^2}
 &\dfrac1{a\delta^4\|\partial_\delta\bar q_\delta\|_H^2}&0&0\\[3mm]
 0&0&\dfrac1{a\delta^4\|\bar q_\delta'\|_H^2}&0\\[3mm]
 0&0&0&\dfrac1{a\delta^2\|\bar q_\delta\|_H^2}
 \end{pmatrix}.
\end{equation*}
Thus, uniformly for $0<\delta<\delta_0$ and $a\in\mathcal A$,
\begin{equation}\label{scaled-inverse}
\big\|\big(D_L(\delta)\mathsf B(p,0)D_R(\delta)\big)^{-1}\big\|\le C.
\end{equation}

Next, by direct differentiation and scaling,
\begin{equation*}
 \begin{pmatrix}
 \|n_0\|_2\\ \|n_1\|_2\\ \|n_2\|_2\\ \|n_3\|_2
 \end{pmatrix}
 \le C\begin{pmatrix}1\\\delta^{-3}\\\delta^{-3}\\\delta^{-2}\end{pmatrix},
 \qquad
 D_uG(p,u)h=\begin{pmatrix}
 \ip{h}{n_0}\\\ip{h}{n_1}\\\ip{h}{n_2}\\\ip{h}{n_3}
 \end{pmatrix},
\end{equation*}
for any Fr\'echet direction $h\in L^2$. And we may remove the inhomogeneous coefficients of $\delta$ by considering
\begin{equation}\label{normal-scaling}
\|D_L(\delta)D_uG(p,u)h\|_{\R^4} \le C\|h\|_2,\qquad \|D_L(\delta)D_uG(p,u)\|_{E\to\R^4}\le C.
\end{equation}

For the $w$-dependent part of $\mathsf B$, the normal derivatives can be displayed as the matrix
\begin{equation*}
 \begin{pmatrix}
 \partial_a n_0&\partial_\delta n_0&\partial_x n_0&\partial_\theta n_0\\
 \partial_a n_1&\partial_\delta n_1&\partial_x n_1&\partial_\theta n_1\\
 \partial_a n_2&\partial_\delta n_2&\partial_x n_2&\partial_\theta n_2\\
 \partial_a n_3&\partial_\delta n_3&\partial_x n_3&\partial_\theta n_3
 \end{pmatrix}
 = e^{i\theta}
 \begin{pmatrix}
 0&\partial_\delta\bar q_{\delta,x}&-\bar q_{\delta,x}'&i\bar q_{\delta,x}\\
 0&\mathsf A\partial_\delta^2\bar q_{\delta,x}&-\mathsf A\partial_\delta\bar q_{\delta,x}'&i\mathsf A\partial_\delta\bar q_{\delta,x}\\
 0&-\mathsf A\partial_\delta\bar q_{\delta,x}'&\mathsf A\bar q_{\delta,x}''&-i\mathsf A\bar q_{\delta,x}'\\
 0&i\mathsf A\partial_\delta\bar q_{\delta,x}&-i\mathsf A\bar q_{\delta,x}'&-\mathsf A\bar q_{\delta,x}
 \end{pmatrix}.
\end{equation*}
The $L^2$ norms of these entries satisfy
\begin{equation*}
 \begin{pmatrix}
 \|\partial_a n_0\|_2&\|\partial_\delta n_0\|_2&\|\partial_x n_0\|_2&\|\partial_\theta n_0\|_2\\
 \|\partial_a n_1\|_2&\|\partial_\delta n_1\|_2&\|\partial_x n_1\|_2&\|\partial_\theta n_1\|_2\\
 \|\partial_a n_2\|_2&\|\partial_\delta n_2\|_2&\|\partial_x n_2\|_2&\|\partial_\theta n_2\|_2\\
 \|\partial_a n_3\|_2&\|\partial_\delta n_3\|_2&\|\partial_x n_3\|_2&\|\partial_\theta n_3\|_2
 \end{pmatrix}
 \le C\begin{pmatrix}
 0&\delta^{-1}&\delta^{-1}&1\\
 0&\delta^{-4}&\delta^{-4}&\delta^{-3}\\
 0&\delta^{-4}&\delta^{-4}&\delta^{-3}\\
 0&\delta^{-3}&\delta^{-3}&\delta^{-2}
 \end{pmatrix}.
\end{equation*}
Therefore, with $p_0=a$, $p_1=\delta$, $p_2=x$, $p_3=\theta$,
\begin{equation*}
 D_L(\delta)\big(\mathsf B(p,w)-\mathsf B(p,0)\big)D_R(\delta)=-\begin{pmatrix}
 0&\delta\ip{w}{\partial_\delta n_0}&\delta\ip{w}{\partial_x n_0}&\ip{w}{\partial_\theta n_0}\\
 0&\delta^4\ip{w}{\partial_\delta n_1}&\delta^4\ip{w}{\partial_x n_1}&\delta^3\ip{w}{\partial_\theta n_1}\\
 0&\delta^4\ip{w}{\partial_\delta n_2}&\delta^4\ip{w}{\partial_x n_2}&\delta^3\ip{w}{\partial_\theta n_2}\\
 0&\delta^3\ip{w}{\partial_\delta n_3}&\delta^3\ip{w}{\partial_x n_3}&\delta^2\ip{w}{\partial_\theta n_3}
 \end{pmatrix}.
\end{equation*}
Each matrix entry on the right has absolute value at most $C\|w\|_2$. Hence
\begin{equation}
\big\|D_L(\delta)\big(\mathsf B(p,w)-\mathsf B(p,0)\big)D_R(\delta)\big\| \le C\|w\|_2.
\end{equation}
Putting $ \mathsf B_*=D_L\mathsf B(p,0)D_R$ and $ E_0=D_L(\mathsf B(p,w)-\mathsf B(p,0))D_R$, we obtain
\begin{equation}\label{general-B-expression}
D_L\mathsf B(p,w)D_R= \mathsf B_*(I+\mathsf B_*^{-1} E_0), \qquad \| \mathsf B_*^{-1} E_0\|\le C\|w\|_2.
\end{equation}
And for $2Cr\le\frac12$, $\|w\|_2<2r$,
\begin{equation*}
(D_L\mathsf B(p,w)D_R)^{-1}=(I+ \mathsf B_*^{-1} E_0)^{-1} \mathsf B_*^{-1}, \quad \big\|(D_L\mathsf B(p,w)D_R)^{-1}\big\|\le2C.
\end{equation*}

Now by the implicit function theorem, we can already derive a neighborhood near some $(p_*,u_*)$ (whose size may depend on $\delta_*$), such that
\begin{equation*}
-\mathsf B(p,w)\,D_up(u)h+D_uG(p,u)h=0,
\end{equation*}
for any direction $h$. Furthermore,
\begin{equation}
\big|D_R(\delta)^{-1}D_up(u)h\big|=\big|(D_L\mathsf B(p,w)D_R)^{-1}D_LD_uG(p,u)h\big|\le C\|h\|_2.
\end{equation}
However, we aim to derive a uniform tube neighborhood. In particular, the local uniqueness and existence radii should be independent of $\delta$.  Therefore, we need the following quantitative version.

\begin{theorem}[{\cite[Theorem F.1]{FeehanMaridakis2021}}]
Let $\mathcal X$, $\mathcal Y$, and $\mathcal Z$ be Banach spaces over $\mathbb K=\mathbb R$ or $\mathbb C$, and let $k\geq1$. Suppose that $\mathcal U\subset\mathcal X$ and $\mathcal V\subset\mathcal Y$ are open neighborhoods of $x_0$ and $y_0$, respectively, and that $f:\mathcal U\times\mathcal V\to\mathcal Z$ is of class $C^k$ and satisfies $f(x_0,y_0)=0$. Assume that
\begin{equation*}
D_2f(x_0,y_0)\in\mathcal L(\mathcal Y,\mathcal Z)
\end{equation*}
is an isomorphism. Set
\begin{equation*}
M=\big\|(D_2f(x_0,y_0))^{-1}\big\|_{\mathcal L(\mathcal Z,\mathcal Y)}.
\end{equation*}
Let $\zeta\in(0,1]$ be such that $B_\zeta(x_0)\subset\mathcal U$ and $B_\zeta(y_0)\subset\mathcal V$, and suppose that
\begin{equation*}
\sup_{(x,y)\in B_\zeta(x_0)\times B_\zeta(y_0)} \big\|D_2f(x,y)-D_2f(x_0,y_0)\big\|_{\mathcal L(\mathcal Y,\mathcal Z)} \leq\frac{1}{2M},
\end{equation*}
\begin{equation*}
L_f:=\sup_{(x,y)\in B_\zeta(x_0)\times B_\zeta(y_0)} \big\|D_1f(x,y)\big\|_{\mathcal L(\mathcal X,\mathcal Z)}<\infty.
\end{equation*}
Then, for every
\begin{equation*}
0<\delta<\min\left\{\zeta,\frac{\zeta}{2L_f M}\right\},
\end{equation*}
there exists a unique $C^k$ map
\begin{equation*}
g:B_\delta(x_0)\longrightarrow B_\zeta(y_0)
\end{equation*}
such that
\begin{equation*}
g(x_0)=y_0,\qquad f(x,g(x))=0\quad\text{for all }x\in B_\delta(x_0).
\end{equation*}
Moreover, for every $x\in B_\delta(x_0)$, $g(x)$ is the unique $y\in B_\zeta(y_0)$ satisfying $f(x,y)=0$, and
\begin{equation*}
Dg(x)=-[D_2f(x,g(x))]^{-1}D_1f(x,g(x)), \qquad \|Dg(x)\|_{\mathcal L(\mathcal X,\mathcal Y)}\leq2L_f M.
\end{equation*}
In particular,
\begin{equation*}
\|g(x_1)-g(x_2)\|_{\mathcal Y} \leq2L_f M\|x_1-x_2\|_{\mathcal X}, \qquad x_1,x_2\in B_\delta(x_0).
\end{equation*}
\end{theorem}

\medskip

\noindent\emph{Step 2: Uniform local existence and uniqueness after rescaling.} Fix $p_*=(a_*,\delta_*,x_*,\theta_*)$ and use the local coordinates
\begin{equation*}
p(s)=\big(a_*+s_0,\ \delta_*e^{s_1},\ x_*+\delta_*s_2,\ \theta_*+s_3\big), \qquad |s|<2\rho,
\end{equation*}
where the translation and phase are represented in fixed local charts. Set
\begin{equation*}
 \mathcal G_*(s,u)=D_L(\delta_*)G(p(s),u),\qquad
 D_sp(s)=\begin{pmatrix}
 1&0&0&0\\
 0&\delta_*e^{s_1}&0&0\\
 0&0&\delta_*&0\\
 0&0&0&1
 \end{pmatrix}.
\end{equation*}
Write $u_*=c(p_*)$, then
\begin{equation*}
D_s\mathcal G_*(0,u_*) =-D_L(\delta_*)\mathsf B(p_*,0)D_R(\delta_*).
\end{equation*}
By \eqref{scaled-inverse}, there is a constant $C_0$, independent of $p_*$ and $\delta_*$, such that
\begin{equation}
\|(D_s\mathcal G_*(0,u_*))^{-1}\|_{\mathcal L(\mathbb R^4)}\leq C_0.
\end{equation}

To control the derivatives throughout a fixed $s$-ball, differentiation with $u$ fixed gives
\begin{equation}\label{eq:second-derivative}
\begin{aligned}
\partial_{s_k}G_i &=-\ip{\partial_{s_k}c}{n_i} +\ip{u-c}{\partial_{s_k}n_i},\\
\partial_{s_\ell}\partial_{s_k}G_i
&=-\ip{\partial_{s_\ell}\partial_{s_k}c}{n_i} -\ip{\partial_{s_k}c}{\partial_{s_\ell}n_i} -\ip{\partial_{s_\ell}c}{\partial_{s_k}n_i} +\ip{u-c}{\partial_{s_\ell}\partial_{s_k}n_i}   
\end{aligned}
\end{equation}
for $k,\ell\in\{0,1,2,3\}$.

We first estimate derivatives of $c(p(s))$ and write $\delta=\delta_*e^{s_1}$. A direct computation shows that
\begin{equation*}
\partial_{s_0}c
=e^{i\theta}\bar q_{\delta,x},\qquad \partial_{s_1}c
=a e^{i\theta}\delta\partial_\delta\bar q_{\delta,x},\qquad \partial_{s_2}c
=a e^{i\theta}\delta_*\partial_x\bar q_{\delta,x}, \qquad \partial_{s_3}c
=ic,
\end{equation*}
\begin{equation*}
\begin{aligned}
D_s^2c(p(s))=e^{i\theta}
\begin{pmatrix}
0& \delta\partial_\delta\bar q_{\delta,x}
& -\delta_*\bar q_{\delta,x}'& i\bar q_{\delta,x}\\[4pt]
\delta\partial_\delta\bar q_{\delta,x}
& a\bigl(\delta\partial_\delta\bar q_{\delta,x}
+\delta^2\partial_\delta^2\bar q_{\delta,x}\bigr)
& -a\delta\delta_*\partial_\delta\bar q_{\delta,x}'
& ia\delta\partial_\delta\bar q_{\delta,x}\\[4pt]
-\delta_*\bar q_{\delta,x}'
& -a\delta\delta_*\partial_\delta\bar q_{\delta,x}'
& a\delta_*^2\bar q_{\delta,x}''
& -ia\delta_*\bar q_{\delta,x}'\\[4pt]
i\bar q_{\delta,x}
& ia\delta\partial_\delta\bar q_{\delta,x}
& -ia\delta_*\bar q_{\delta,x}'
& -a\bar q_{\delta,x}
\end{pmatrix}.
\end{aligned}
\end{equation*}
By \eqref{eq:soliton-derivative}, for every multi-index $\alpha$ with $|\alpha|\leq2$,
\begin{equation}\label{eq:soliton-derivatives}
\|\partial_s^\alpha c(p(s))\|_2\leq C.
\end{equation}

As for derivatives of $n_i$, recall that $\mathsf A=1-\partial_y^2$, we have
\begin{equation*}
\big(\partial_{s_j}n_i(p(s))\big)_{0\le i,j\le3}
=e^{i\theta}\begin{pmatrix}
0&\delta\partial_\delta\bar q_{\delta,x}
&-\delta_*\bar q_{\delta,x}'&i\bar q_{\delta,x}\\
0&\delta\mathsf A\partial_\delta^2\bar q_{\delta,x}
&-\delta_*\mathsf A\partial_\delta\bar q_{\delta,x}'
&i\mathsf A\partial_\delta\bar q_{\delta,x}\\
0&-\delta\mathsf A\partial_\delta\bar q_{\delta,x}'
&\delta_*\mathsf A\bar q_{\delta,x}''
&-i\mathsf A\bar q_{\delta,x}'\\
0&i\delta\mathsf A\partial_\delta\bar q_{\delta,x}
&-i\delta_*\mathsf A\bar q_{\delta,x}'
&-\mathsf A\bar q_{\delta,x}
\end{pmatrix}.
\end{equation*}
Since $n_i$ is independent of $s_0$, each full $4\times4$ Hessian has vanishing first row and column. Its nonzero $3\times3$ block, indexed by $(s_1,s_2,s_3)$, is given by
\begin{equation*}
\begin{aligned}
D_{(s_1,s_2,s_3)}^2n_0(p(s))
&=e^{i\theta}\begin{pmatrix}
\delta\partial_\delta\bar q_{\delta,x}+\delta^2\partial_\delta^2\bar q_{\delta,x}
&-\delta\delta_*\partial_\delta\bar q_{\delta,x}'
&i\delta\partial_\delta\bar q_{\delta,x}\\
-\delta\delta_*\partial_\delta\bar q_{\delta,x}'
&\delta_*^2\bar q_{\delta,x}''
&-i\delta_*\bar q_{\delta,x}'\\
i\delta\partial_\delta\bar q_{\delta,x}
&-i\delta_*\bar q_{\delta,x}'
&-\bar q_{\delta,x}
\end{pmatrix},\\[8pt]
D_{(s_1,s_2,s_3)}^2n_1(p(s))
&=e^{i\theta}\mathsf A\begin{pmatrix}
\delta\partial_\delta^2\bar q_{\delta,x}+\delta^2\partial_\delta^3\bar q_{\delta,x}
&-\delta\delta_*\partial_\delta^2\bar q_{\delta,x}'
&i\delta\partial_\delta^2\bar q_{\delta,x}\\
-\delta\delta_*\partial_\delta^2\bar q_{\delta,x}'
&\delta_*^2\partial_\delta\bar q_{\delta,x}''
&-i\delta_*\partial_\delta\bar q_{\delta,x}'\\
i\delta\partial_\delta^2\bar q_{\delta,x}
&-i\delta_*\partial_\delta\bar q_{\delta,x}'
&-\partial_\delta\bar q_{\delta,x}
\end{pmatrix},\\[8pt]
D_{(s_1,s_2,s_3)}^2n_2(p(s))
&=-e^{i\theta}\mathsf A\begin{pmatrix}
\delta\partial_\delta\bar q_{\delta,x}'+\delta^2\partial_\delta^2\bar q_{\delta,x}'
&-\delta\delta_*\partial_\delta\bar q_{\delta,x}''
&i\delta\partial_\delta\bar q_{\delta,x}'\\
-\delta\delta_*\partial_\delta\bar q_{\delta,x}''
&\delta_*^2\bar q_{\delta,x}'''
&-i\delta_*\bar q_{\delta,x}''\\
i\delta\partial_\delta\bar q_{\delta,x}'
&-i\delta_*\bar q_{\delta,x}''
&-\bar q_{\delta,x}'
\end{pmatrix},\\[8pt]
D_{(s_1,s_2,s_3)}^2n_3(p(s))
&=ie^{i\theta}\mathsf A\begin{pmatrix}
\delta\partial_\delta\bar q_{\delta,x}+\delta^2\partial_\delta^2\bar q_{\delta,x}
&-\delta\delta_*\partial_\delta\bar q_{\delta,x}'
&i\delta\partial_\delta\bar q_{\delta,x}\\
-\delta\delta_*\partial_\delta\bar q_{\delta,x}'
&\delta_*^2\bar q_{\delta,x}''
&-i\delta_*\bar q_{\delta,x}'\\
i\delta\partial_\delta\bar q_{\delta,x}
&-i\delta_*\bar q_{\delta,x}'
&-\bar q_{\delta,x}
\end{pmatrix}.
\end{aligned}
\end{equation*}
In particular, for $|s|\le\rho$, \eqref{eq:soliton-derivative} yields, for $i=0,1,2,3$ and $|\alpha|\le2$,
\begin{equation}\label{eq:normal-derivatives}
\begin{pmatrix}
\|\partial_s^\alpha n_0\|_2\\
\|\partial_s^\alpha n_1\|_2\\
\|\partial_s^\alpha n_2\|_2\\
\|\partial_s^\alpha n_3\|_2
\end{pmatrix}
\le C\begin{pmatrix}1\\\delta_*^{-3}\\\delta_*^{-3}\\\delta_*^{-2}\end{pmatrix}.
\end{equation}

Then by \eqref{eq:second-derivative}, \eqref{eq:soliton-derivatives}, \eqref{eq:normal-derivatives}, and Cauchy--Schwarz,
\begin{equation*}
\begin{aligned}
|\partial_{s_\ell}\partial_{s_k}\mathcal G_{*,i}(s,u)| &\leq (D_L(\delta_*))_{ii} \bigl(\|\partial_{s_\ell}\partial_{s_k}c\|_2\|n_i\|_2 +\|\partial_{s_k}c\|_2\|\partial_{s_\ell}n_i\|_2\\
&\qquad +\|\partial_{s_\ell}c\|_2\|\partial_{s_k}n_i\|_2 +\|u-c\|_2\|\partial_{s_\ell}\partial_{s_k}n_i\|_2\bigr)\\
&\leq C\bigl(1+\|u-c(p(s))\|_2\bigr).
\end{aligned}
\end{equation*}
Since
\begin{equation*}
\|u-c(p(s))\|_2 \leq\|u-u_*\|_2+\|c(p_*)-c(p(s))\|_2 \leq\rho+C\rho
\end{equation*}
for $|s|<\rho$ and $\|u-u_*\|_2<\rho$, we obtain
\begin{equation}\label{eq:G-uniform}
\sup_{\substack{|s|<\rho\\\|u-u_*\|_2<\rho}} \|D_s^2\mathcal G_*(s,u)\|\leq C.
\end{equation}

For the mixed derivative, the first derivative formula gives
\begin{equation*}
D_u\bigl(\partial_{s_k}\mathcal G_{*,i}(s,u)\bigr)[h] =(D_L(\delta_*))_{ii} \ip{h}{\partial_{s_k}n_i(p(s))}.
\end{equation*}
Consequently, \eqref{eq:normal-derivatives} implies
\begin{equation}\label{eq:mixed-derivative}
\sup_{|s|<\rho} \|D_uD_s\mathcal G_*(s,u)\|_{E\to\mathcal L(\mathbb R^4,\mathbb R^4)} \leq C.
\end{equation}
Combining \eqref{eq:G-uniform} and \eqref{eq:mixed-derivative} by the mean value theorem yields
\begin{equation}\label{eq:IFT-bound}
\|D_s\mathcal G_*(s,u)-D_s\mathcal G_*(0,u_*)\| \leq C\bigl(|s|+\|u-u_*\|_2\bigr), \qquad |s|<\rho,\quad \|u-u_*\|_2<\rho.
\end{equation}

Moreover, by \eqref{normal-scaling} and $\delta=\delta_*e^{s_1}$,
\begin{equation*}
D_L(\delta_*)D_uG(p(s),u) =\operatorname{diag}(1,e^{-3s_1},e^{-3s_1},e^{-2s_1}) D_L(\delta)D_uG(p(s),u),
\end{equation*}
so there is a constant $L_1$, independent of $p_*$, such that
\begin{equation}
\sup_{\substack{|s|<\rho\\\|u-u_*\|_2<\rho}} \|D_u\mathcal G_*(s,u)\|_{E\to\mathbb R^4} \leq L_1.
\end{equation}
Choose $C_0\geq1$ and $L_1\geq1$ uniformly. By \eqref{eq:IFT-bound}, we may choose $0<\rho\leq1$, independently of $p_*$ and $\delta_*$, sufficiently small that
\begin{equation*}
C(2\rho)\leq\frac{1}{2C_0}.
\end{equation*}
Thus the hypotheses of the quantitative implicit function theorem hold for
\begin{equation*}
f(u,s)=\mathcal G_*(s,u),\qquad \mathcal X=E,\quad \mathcal Y=\mathcal Z=\mathbb R^4, \quad x_0=u_*=c(p_*),\quad y_0=0, \quad \zeta=\rho,
\end{equation*}
with $\mathcal U=B_E(u_*,\rho)$, $\mathcal V=B_{\mathbb R^4}(0,\rho)$, $M=\|(D_s\mathcal G_*(0,u_*))^{-1}\|\leq C_0$, and $L_f\leq L_1$. Hence we may fix
\begin{equation*}
r_0:=\frac12\min\left\{\rho,\frac{\rho}{2L_1C_0}\right\}>0,
\end{equation*}
independently of $p_*$ and $\delta_*$, and obtain a unique $C^1$ map
\begin{equation*}
s:B_E(u_*,r_0)\longrightarrow B_{\mathbb R^4}(0,\rho)
\end{equation*}
such that
\begin{equation*}
s(u_*)=0,\qquad \mathcal G_*(s(u),u)=0.
\end{equation*}
Furthermore, for every $\|u-u_*\|_2<r_0$,
\begin{equation}\label{eq:IFT-uniqueness}
\mathcal G_*(s,u)=0,\quad |s|<\rho \quad\Longleftrightarrow\quad s=s(u).
\end{equation}

The derivative and Lipschitz estimates in the theorem give
\begin{equation}
\|D_us(u)\|_{E\to\mathbb R^4}\leq2L_f M\leq2L_1C_0,\quad |s(u)|\leq 2L_1C_0\|u-u_*\|_E.
\end{equation}
As $da=ds_0$, $d\delta=\delta\,ds_1$, $dx=\delta_*\,ds_2$, and $d\theta=ds_3$, we have
\begin{equation}
|da|+\delta^{-1}|d\delta|+\delta^{-1}|dx|+|d\theta| =|ds_0|+|ds_1|+e^{-s_1}|ds_2|+|ds_3| \leq C\|du\|_2.
\end{equation}
Moreover, $\|\partial_a c\|_2\leq C$,$\delta\|\partial_\delta c\|_2\leq C$,$\delta\|\partial_x c\|_2\leq C$, and $\|\partial_\theta c\|_2\leq C$, whence
\begin{equation*}
\|D_E(c\circ p)(u)h\|_2=\|D_pc(p(u))D_Ep(u)h\|_2\le C\|h\|_2,\ \operatorname{rank}D_E(c\circ p)(u)\le4.
\end{equation*}

\medskip

\noindent\emph{Step 3: Global uniqueness and the smaller tube.} The preceding argument gives uniqueness only when the parameters lie in one normalized parameter ball. To obtain uniqueness on the entire enlarged tube, choose $0<\eta_0<\rho$, apply Lemma~\ref{lem:profile-separation} with $\eta_0$, and then choose $\delta_0$ and $r$ so that
\begin{equation*}
0<2\delta_0<2\delta_*,\qquad 4r<d_{\eta_0},\qquad 2r<r_0,
\end{equation*}
with $r$ also satisfying the smallness requirements in Step 1. If
\begin{equation*}
u=c(p)+w=c(p')+w',\qquad \|w\|_2,\|w'\|_2<2r,
\end{equation*}
then
\begin{equation*}
\|c(p)-c(p')\|_2=\|w'-w\|_2 \le\|w\|_2+\|w'\|_2<4r<d_{\eta_0}.
\end{equation*}
By Lemma~\ref{lem:profile-separation},
\begin{equation*}
|a-a'|+\left|\log\frac{\delta'}\delta\right| +\frac{\operatorname{dist}_\T(x,x')}{\min(\delta,\delta')} +\operatorname{dist}_{\R/(2\pi\Z)}(\theta,\theta')
<\eta_0.
\end{equation*}
The normalized parameter vector $s$ of $p'$ based on $p$ therefore obeys
\begin{equation*}
\begin{aligned}
s&=\left(a'-a,\ \log\frac{\delta'}\delta,\ \frac{x'-x}{\delta},\ \theta'-\theta\right),\\
|s|&\le |a'-a|+\left|\log\frac{\delta'}\delta\right| +\frac{\operatorname{dist}_\T(x,x')}{\min(\delta,\delta')}+\operatorname{dist}_{\R/(2\pi\Z)}(\theta,\theta') <\eta_0<\rho.
\end{aligned}
\end{equation*}
Both $0$ and the normalized parameter vector $s$ of $p'$ lie in $B_\rho(0)$ and satisfy $\mathcal G_*(\cdot,u)=0$. Since $\|u-c(p)\|_2=\|w\|_2<2r<r_0$, the uniqueness statement \eqref{eq:IFT-uniqueness}, applied with base point $p$, forces $s=0$. Hence
\begin{equation*}
p=p',\qquad w=u-c(p)=u-c(p')=w'.
\end{equation*}

For the coverage result, take
\begin{equation*}
|a_*-a_0|\le\eta, \qquad 0<\delta_*<\delta_0/2, \qquad u\in B_E(c(p_*),\varepsilon), \qquad 0<\varepsilon<r_0.
\end{equation*}
The Lipschitz estimate in the quantitative implicit function theorem yields
\begin{equation*}
|s(u)|
\le C\varepsilon, \qquad |a(u)-a_0|
\le\eta+C\varepsilon, \qquad \delta(u)
=\delta_*e^{s_1(u)}
\le\frac{\delta_0}{2}e^{C\varepsilon},
\end{equation*}
\begin{equation*}
\|w(u)\|_2=\|u-c(p(u))\|_2\le\|u-c(p_*)\|_2+\|c(p_*)-c(p(u))\|_2\le(1+C)\varepsilon.
\end{equation*}
Decrease the fixed $\varepsilon$ if necessary so that
\begin{equation*}
\eta+C\varepsilon<\operatorname{dist}(a_0,\partial\mathcal A), \qquad e^{C\varepsilon}<2, \qquad (1+C)\varepsilon<r.
\end{equation*}
Then $a(u)\in\mathcal A$, $\delta(u)<\delta_0$, and $\|w(u)\|_2<r$. Hence
\begin{equation*}
\bigcup_{\substack{|a-a_0|\le\eta,\ 0<\delta<\delta_0/2\\ x\in\T,\ \theta\in\R/(2\pi\Z)}} B_E(c(a,\delta,x,\theta),\varepsilon)
\subset\mathcal U(\delta_0,r).
\end{equation*}
\end{proof}

\subsection{Exact conditional Gaussian coordinates}\label{app:tube-coordinates}

\begin{proof}[Proof of Lemma~\ref{lem:exact-tube}]
We first prove the change of variables formula on the local level. More precisely, we derive a localized weighted Rice formula. See also \cite[Chapter~6]{AzaisWschebor}. Then join these pieces together by a partition of unity. 

\smallskip

\noindent\emph{Step 1: A fixed Gaussian splitting and a local finite dimensional change of variables.} Fix $p_*=(a_*,\delta_*,x_*,\theta_*)$. For notations in \eqref{covariance-projection}, we write $L_0=L_{\delta_*,x_*,\theta_*}$ and $\Sigma_0=L_0\mathsf C L_0^*$ for short. Define
\begin{equation*}
\mathsf R_0=\mathsf C L_0^*\Sigma_0^{-1}: \R^4\longrightarrow H^2,\qquad Y_0=L_0X,\qquad Z_0=X-\mathsf R_0Y_0.
\end{equation*}
Then $L_0\mathsf R_0=I$, $Y_0\sim N(0,\Sigma_0)$, $Z_0\sim\mu_{\delta_*,x_*,\theta_*}^{\mathrm n}$, and $Y_0,Z_0$ are independent. Denote the Lebesgue density of $Y_0$ by $\mu_0$. 

But this splitting at fixed parameters are not enough for change of variables. Hence, we choose a sufficiently small parameter neighborhood $V$ of $p_*$, such that for $p=(a,\delta,x,\theta)\in V$, the matrix $H_p=L_{\delta,x,\theta}\mathsf R_0$ is still invertible. Moreover, we may shrink $V$ to be contained the open set on which the tube coordinates are valid. 

For fixed $v\in N_{\delta_*,x_*,\theta_*}$, define the change by
\begin{equation*}
y_p(v)=H_p^{-1}L_{\delta,x,\theta}(c(p)-v),\qquad u_p(v)=\mathsf R_0y_p(v)+v,\qquad w_p(v)=u_p(v)-c(p).
\end{equation*}
Thus $L_{\delta,x,\theta} w_p(v)=0$. Differentiating this identity with $v$ fixed gives, for each $i,j$,
\begin{equation*}
\ip{\mathsf R_0\partial_{p_j}y_p(v)}{n_i(p)} -\ip{\partial_{p_j}c(p)}{n_i(p)} +\ip{w_p(v)}{\partial_{p_j}n_i(p)}=0.
\end{equation*}

Recall the definition \eqref{eq:B-identity} and $H_p=L_{\delta,x,\theta}\mathsf R_0$, the differentiation identity then gives $H_pD_py_p(v)=\mathsf B(p,w_p(v))$. Taking determinants yields
\begin{equation*}
|\det H_p|\cdot|\det D_py_p(v)|=|\det \mathsf B(p,w_p(v))|.
\end{equation*}
The orientation can be chosen to make $\det\mathsf B$ positive on the tube, so the absolute value can be dropped. Thus
\begin{equation}
|\det D_py_p(v)|=\frac{\det \mathsf B(p,w_p(v))}{|\det H_p|}.
\end{equation}
 On the neighborhood $V$, the map $p\mapsto y_p(v)$ is injective on the integration domain $V_v = \{p\in V: \|w_p(v)\|_2<r\}$ by the uniqueness in Lemma~\ref{lem:E-tube}. Moreover, its derivative is nonsingular. Thus, for each fixed $v$, we perform the change of variables on $V_v$, which parametrizes precisely those $u=\mathsf R_0y+v\in\mathcal U$ with $p(u)\in V$.

Now we are ready to change the variables. Let $\eta\ge0$ be a parameter cutoff supported in $V$ and let $p(u)$ denote the unique tube coordinate. Splitting $X$ as above, changing $y$ to $p$ for fixed $v$, and using Tonelli gives
\begin{equation}\label{eq:local-split}
\begin{aligned}
& \ \int F(u)\eta(p(u))\,d\mu(u)\\
=& \int F(\mathsf R_0y+v)\eta(p(\mathsf R_0y+v))\mu_0(y)\,dy \,d\mu_{\delta_*,x_*,\theta_*}^{\mathrm n}(v)\\
=&\int_{V}\eta(p)\int\ind_{\{\|w_p(v)\|_2<r\}}F(u_p(v))\det \mathsf B(p,w_p(v))\frac{\mu_0(y_p(v))}{|\det H_p|}\,d\mu_{\delta_*,x_*,\theta_*}^{\mathrm n}(v)\,dp.
\end{aligned}
\end{equation}

\smallskip

\noindent\emph{Step 2: Conditioning at a specified level.} To continue the calculation in \eqref{eq:local-split}, recall notations in \eqref{covariance-projection} and the formula of the conditional Gaussian law \eqref{conditional-gaussian-law}. For fixed $p\in V$ and $\lambda\in\R^4$, set
\begin{equation*}
y_\lambda(v)
=H_p^{-1}(\lambda-L_{\delta,x,\theta} v),\qquad h_{p,\lambda}
=\mathsf C L_{\delta,x,\theta}^*\Sigma_{\delta,x,\theta}^{-1}\lambda.
\end{equation*}
Using the independent splitting $X=\mathsf R_0Y_0+Z_0$, we obtain, for every nonnegative Borel functions $f$ and $\psi$,
\begin{equation*}
\mathbb E[\psi(L_{\delta,x,\theta}X)f(X)]
=\int\!\!\int\psi(H_py+L_{\delta,x,\theta}v)f(\mathsf R_0y+v)\mu_0(y)\,dy\,d\mu_{\delta_*,x_*,\theta_*}^{\mathrm n}(v).
\end{equation*}
For each fixed $v$, the change of variables $\lambda=H_py+L_{\delta,x,\theta}v, y=y_\lambda(v)$ has Jacobian
\begin{equation*}
dy=|\det H_p|^{-1}\,d\lambda.
\end{equation*}
Consequently, Tonelli's theorem gives
\begin{equation*}
\mathbb E[\psi(L_{\delta,x,\theta}X)f(X)]
=\int_{\mathbb R^4}\psi(\lambda) \int f(\mathsf R_0y_\lambda(v)+v)\frac{\mu_0(y_\lambda(v))}{|\det H_p|}\,d\mu_{\delta_*,x_*,\theta_*}^{\mathrm n}(v)\,d\lambda.
\end{equation*}
On the other hand, by \eqref{conditional-gaussian-law},
\begin{equation*}
\begin{aligned}
\mathbb E[\psi(L_{\delta,x,\theta}X)f(X)] &= \mathbb E\Big[ \psi(\lambda)\mathbb E [f(X)|L_{\delta,x,\theta}X=\lambda]\Big]\\
&=\int_{\mathbb R^4}\psi(\lambda) p_{L_{\delta,x,\theta}X}(\lambda) \int f(h_{p,\lambda}+w) \,d\mu_{\delta,x,\theta}^{\mathrm n}(w) \,d\lambda,
\end{aligned}
\end{equation*}
where
\begin{equation*}
p_{L_{\delta,x,\theta}X}(\lambda)
=(2\pi)^{-2}(\det\Sigma_{\delta,x,\theta})^{-1/2} \exp\left( -\frac12\lambda^{\mathsf T} \Sigma_{\delta,x,\theta}^{-1}\lambda \right).
\end{equation*}
Comparing the two expressions for arbitrary $\psi$ yields
\begin{equation}\label{eq:level-conditioning}
\int f(\mathsf R_0y_\lambda(v)+v)\frac{\mu_0(y_\lambda(v))}{|\det H_p|}\,d\mu_{\delta_*,x_*,\theta_*}^{\mathrm n}(v)
=p_{L_{\delta,x,\theta}X}(\lambda)\int f(h_{p,\lambda}+w)\,d\mu_{\delta,x,\theta}^{\mathrm n}(w)
\end{equation}
for almost every $\lambda\in\mathbb R^4$. Moreover, for bounded continuous $f$, both sides are continuous in $\lambda$ by dominated convergence. Hence the identity \eqref{eq:level-conditioning} holds for every $\lambda$. 

For $f=\ind_{B}$, $B\subseteq E$, both sides of \eqref{eq:level-conditioning} define finite Borel measures on $E$. Denote $\nu_{1,\lambda},\nu_{2,\lambda}$ respectively. For every fixed $\lambda$, since $\int f \,d\nu_{1,\lambda} = \int f \,d\nu_{2,\lambda}$ for any bounded continuous $f$, we have $\nu_{1,\lambda}=\nu_{2,\lambda}$. In particular, \eqref{eq:level-conditioning} actually holds for every $\lambda$ even for nonnegative Borel function $f$.

Now we can apply \eqref{eq:level-conditioning} to the inner integral of \eqref{eq:local-split}, with $\lambda=L_{\delta,x,\theta} c(p)$. Write $h_p=h_{p,L_{\delta,x,\theta} c(p)}$ and $k_p=c(p)-h_p$ for short. Then $k_p\in H\cap N_{\delta,x,\theta}$, while $h_p$ is $H$-orthogonal to $H\cap N_{\delta,x,\theta}$. In particular,
\begin{equation*}
\|c(p)\|_H^2=\|h_p\|_H^2+\|k_p\|_H^2, \qquad \ip{\mathsf Ah_p}{w}=0\quad(w\in N_{\delta,x,\theta}),
\end{equation*}
and the gaussian density becomes
\begin{equation*}
\begin{aligned}
p_{L_{\delta,x,\theta} X}(L_{\delta,x,\theta} c(p)) &=(2\pi)^{-2}(\det\Sigma_{\delta,x,\theta})^{-1/2}\exp\!\left[-\frac12 (L_{\delta,x,\theta}c(p))^{\mathsf T} \Sigma_{\delta,x,\theta}^{-1} L_{\delta,x,\theta}c(p)\right]\\
&=(2\pi)^{-2}(\det\Sigma_{\delta,x,\theta})^{-1/2}e^{-\|h_p\|_H^2/2},
\end{aligned}
\end{equation*}
where the last equality follows from $h_p=\mathsf C L_{\delta,x,\theta}^*\Sigma_{\delta,x,\theta}^{-1} L_{\delta,x,\theta}c(p)$ and $\mathsf A\mathsf C=I$. Then
\begin{equation*}
\begin{aligned}
& \ \int F(u)\eta(p(u))\,d\mu(u)\\
=& \int_V\eta(p) \frac{e^{-\|h_p\|_H^2/2}}{(2\pi)^{2}(\det\Sigma_{\delta,x,\theta})^{1/2}}\int\ind_{\{\|w-k_p\|_2<r\}}F(h_p+w)\det \mathsf B(p,w-k_p)\,d\mu_{\delta,x,\theta}^{\mathrm n}(w)\,dp\\
=& \int_V\eta(p) \int\ind_{\{\|w\|_2<r\}}F(c(p)+w)\det \mathsf B(p,w) \frac{e^{-\|h_p\|_H^2/2-\|k_p\|_H^2/2-\langle\mathsf Ak_p,w\rangle}}{(2\pi)^{2}(\det\Sigma_{\delta,x,\theta})^{1/2}}\,d\mu_{\delta,x,\theta}^{\mathrm n}(w)\,dp\\
=& \int_V\eta(p)\int\ind_{\{\|w\|_2<r\}}F(c(p)+w)\mathcal J_a(p,w) e^{-\|c(p)\|_H^2/2-\langle\mathsf Ac(p),w\rangle}\,d\mu_{\delta,x,\theta}^{\mathrm n}(w)\,dp,
\end{aligned}
\end{equation*}
where we used Cameron--Martin formula. This proves a local version of \eqref{eq:exact-tube}.

\medskip

\noindent\emph{Step 3: Globalization and the Jacobian bound.} Take a countable locally finite partition of unity $\{\eta_j\}$ on the four dimensional parameter manifold, subordinate to the preceding charts. By the global uniqueness in Lemma~\ref{lem:E-tube}, $p(u)$ is single-valued on the tube. Applying the local identity with $\eta=\eta_j$ and summing by Tonelli gives \eqref{eq:exact-tube}.

As for the Jacobian bound, note that the covariance matrix is in fact diagonal in the frame $x=\theta=0$. More precisely, $(\Sigma_{\delta,0,0})_{ij} = \langle \Sigma_{\delta,0,0} e_j, e_i\rangle_{\mathbb{R}^4} = \langle \mathsf C n_j, n_i\rangle_{E}$, hence
\begin{equation*}
\Sigma_{\delta,0,0}
=\operatorname{diag}\!\left(\ip{\bar q_\delta}{\mathsf A^{-1}\bar q_\delta}, \ \|\partial_\delta\bar q_\delta\|_H^2, \ \|\bar q_\delta'\|_H^2, \ \|\bar q_\delta\|_H^2\right)
\sim \operatorname{diag}\!\left(\delta, \ \delta^{-4}, \ \delta^{-4}, \ \delta^{-2}\right).
\end{equation*}
Similar bounds hold for general $x,\theta$. Consequently
\begin{equation*}
\det\Sigma_{\delta,x,\theta}
\sim \delta\,\delta^{-4}\,\delta^{-4}\,\delta^{-2}
=\delta^{-9},\qquad \sqrt{\det\Sigma_{\delta,x,\theta}}
\sim\delta^{-9/2}.
\end{equation*}
At $w=0$, \eqref{eq:B-matrix} gives
\begin{equation*}
\det \mathsf B(p,0)
=\mc a^3\|\partial_\delta\bar q_\delta\|_H^2\|\bar q_\delta'\|_H^2\|\bar q_\delta\|_H^2
\sim\delta^{-4}\delta^{-4}\delta^{-2}
=\delta^{-10}.
\end{equation*}
For $w\ne0$, use \eqref{general-B-expression}, $\det D_L=\delta^8$ and $\det D_R=\delta^2$,
\begin{equation*}
\det \mathsf B(p,w) = \delta^{-10}\det( D_L\mathsf B(p,w)D_R)\sim \delta^{-10}
\end{equation*}
uniformly for real $p$ and $\|w\|_2<r$. In particular, it is positive with the chosen orientation . Hence
\begin{equation*}
\det \mathsf B(p,w)\sim\delta^{-10}, \quad \mathcal J_a(p,w)\sim \delta^{-11/2}.
\end{equation*}

For complex $a$ in a fixed neighborhood of the positive amplitude interval, the amplitude column of $D_L\mathsf B(p,w)D_R$ is still independent of $a$, while each of the other three columns is affine in $a$, with uniformly bounded coefficients. Expanding the determinant by columns therefore shows that it is a polynomial of degree at most three in $a$, uniformly bounded on that neighborhood. Since $\Sigma_{\delta,x,\theta}$ does not depend on $a$, this defines a holomorphic extension of $\mathcal J_a$ in $a$, and
\begin{equation*}
|\det \mathsf B(p,w)|\le C\delta^{-10},\quad |\mathcal J_a(p,w)|\le C\delta^{-11/2}.
\end{equation*}
This proves \eqref{eq:tube-J}.
\end{proof}

\subsection{Constrained spectral and determinant bounds}\label{app:tube-spectral}

Let $\Lambda Q=\frac12Q+yQ'$ and
\begin{equation*}
L_+=-\partial_y^2+2-5Q^4,\qquad L_-=-\partial_y^2+2-Q^4.
\end{equation*}
Differentiating the ground state equation in translation and scaling gives
\begin{equation}
L_+Q'=0,\qquad L_+\Lambda Q=-4Q,\qquad L_-Q=0,\qquad \ip{Q}{\Lambda Q}=0.
\end{equation}

Define the real constrained spaces
\begin{align*}
X_+&=\{f\in H^1(\R;\R): \ip{f}{Q}=\ip{f}{-(\Lambda Q)''}=\ip{f}{-Q'''}=0\},\\
X_-&=\{g\in H^1(\R;\R):\ip{g}{-Q''}=0\}.
\end{align*}

\begin{lemma}[A uniform real line gap]\label{lem:linegap}
There is $c_0>0$ such that
\begin{equation*}
\ip{L_+f}{f}\ge c_0\|f\|_{H^1}^2\quad(f\in X_+),\qquad \ip{L_-g}{g}\ge c_0\|g\|_{H^1}^2\quad(g\in X_-).
\end{equation*}
\end{lemma}
\begin{proof}
This is a direct consequence of \cite[Lemma~6.16, (6.7.16)--(6.7.17)]{OST}. Indeed, at unit scale, the scaling and translation tangent vectors are $-\Lambda Q$ and $-Q'$, so their $\dot H^1$ orthogonality conditions are precisely the last two conditions defining $X_+$; the imaginary constraint is $\ip{g}{-Q''}=0$. Thus the spaces $\widetilde V_1,\widetilde V_2$ in \cite{OST} coincide with $X_+,X_-$. Moreover, the operators there satisfy
\begin{equation*}
B_1(0,0)=\tfrac12L_+,\qquad B_2(0,0)=\tfrac12L_-.
\end{equation*}
By \cite[(6.7.23)]{OST}, for some $\theta>0$,
\begin{equation*}
\ip{B_1(0,0)f}{f}\ge\theta\|f\|_2^2, \qquad \ip{B_2(0,0)g}{g}\ge\theta\|g\|_2^2
\end{equation*}
on these respective spaces. Since $Q\in L^\infty(\R)$,
\begin{equation*}
\tfrac12\|f'\|_2^2 \le \ip{B_1(0,0)f}{f}+C\|f\|_2^2 \le (1+C/\theta)\ip{B_1(0,0)f}{f},
\end{equation*}
and the same estimate holds for $g$ with $B_2(0,0)$. Hence the $L^2$ spectral gaps also control the full $H^1$ norms, as claimed.
\end{proof}

\begin{proof}[Proof of Lemma~\ref{lem:four-coercivity}]
First take $\upsilon=B=1$ and argue by contradiction. If there were no uniform positive gap for all sufficiently small $\delta$, then for each $n$ one could choose $0<\delta_n<1/n$ and a nonzero $w_n\in H\cap N_{\delta_n}$ such that
\begin{equation*}
\frac{E_{\delta_n}(w_n)-T_{\delta_n}(w_n)}{E_{\delta_n}(w_n)} <\frac1n,\qquad E_{\delta}(w):=\tfrac12\|w\|_H^2+\delta^{-2}\|w\|_2^2.
\end{equation*}
By homogeneity, rescale $w_n$ so that $\delta_n^2 E_{\delta_n}(w_n)=1$. Then
\begin{equation*}
\delta_n^2(E_{\delta_n}(w_n)-T_{\delta_n}(w_n))<\frac1n.
\end{equation*}

On the expanding circle $\T_{1/\delta_n}$, set $z_n(y)=\sqrt{\delta_n}\,w_n(\delta_n y)$ and $Q_n(y)=\sqrt{\delta_n}\,\bar q_{\delta_n}(\delta_n y)$. Writing $A(z)=\frac12\|z'\|_2^2+\|z\|_2^2$ and
\begin{equation*}
T_n(z)=\int_{\T_{1/\delta_n}}Q_n^4\left(\tfrac52(\Rea z)^2+\tfrac12(\Ima z)^2\right),
\end{equation*}
then we have
\begin{equation*}
\delta_n^2 E_{\delta_n}(w_n) =A(z_n)+\tfrac12\delta_n^2\|z_n\|_2^2=1, \qquad \delta_n^2T_{\delta_n}(w_n)=T_n(z_n).
\end{equation*}
On every fixed interval $[-R_1,R_1]$, the restrictions of $z_n$ are uniformly bounded in $H^1([-R_1,R_1])$ for all sufficiently large $n$. By weak compactness and the Rellich theorem, a diagonal subsequence converges weakly in $H^1([-R_1,R_1])$ and strongly in $L^2([-R_1,R_1])$ for every $R_1>0$ to some $z\in H^1_{\mathrm{loc}}(\mathbb R)$. By lower semicontinuity and the uniform global bound $A(z_n)\le1$, we have $z\in H^1(\mathbb R)$ and $A(z)\le1$.

For the four normal restrictions on $w_n\in N_{\delta,x,\theta}$, let $n\to \infty$. The $L^2$-boundedness of $z_n$, local strong convergence and the exponentially localized cutoff translate the four orthogonality relations into:
\begin{equation*}
\ip{\Rea z}{Q}=\ip{\Rea z}{-(\Lambda Q)''} =\ip{\Rea z}{-Q'''}=0, \qquad \ip{\Ima z}{-Q''}=0.
\end{equation*}
Hence $\Rea z\in X_+$ and $\Ima z\in X_-$ of Lemma~\ref{lem:linegap}.

Meanwhile, the profiles $Q_n$ converge locally to $Q$ and have uniformly exponentially small tails. Local strong $L^2$ convergence and the global $L^2$ bound therefore imply
\begin{equation*}
T_n(z_n)\longrightarrow T(z):=\int_\R Q^4 \left(\tfrac52(\Rea z)^2+\tfrac12(\Ima z)^2\right).
\end{equation*}
By Lemma~\ref{lem:linegap}, 
\begin{equation*}
A(z)-T(z)= \frac12\ip{L_+\Rea z}{\Rea z}+ \frac12\ip{L_-\Ima z}{\Ima z} \ge cA(z)
\end{equation*}
for some $c>0$. Consequently,
\begin{equation*}
\lim_n\delta_n^2(E_{\delta_n}(w_n)-T_{\delta_n}(w_n))=1-A(z)+A(z)-T(z)\ge1-(1-c)A(z)\ge\min\{1,c\}>0.
\end{equation*}
But the left-hand sequence is bounded above by $1/n$, so its limit is nonpositive. This contradiction proves the uniform gap for $\upsilon=B=1$.

For general $\upsilon, B$ near 1, note that 
\begin{equation*}
T_\delta(w)
=\int_{\mathbb T}\bar q_\delta^4 \left(\frac52 w_1^2+\frac12 w_2^2\right)\,dx
\leq \frac52\|\bar q_\delta\|_{L^\infty}^4 \left(\|w_1\|_2^2+\|w_2\|_2^2\right)
\leq C\delta^{-2}\|w\|_2^2
\leq C E_\delta(w),
\end{equation*}
where $w=w_1+iw_2$ and we used the profile bound $\|\bar q_\delta\|_{L^\infty}^4\leq C\delta^{-2}$. Let
\begin{equation*}
E_{\delta,\upsilon}(w)=\frac12\|w\|_H^2+\upsilon\delta^{-2}\|w\|_2^2, \qquad |\upsilon-1|+|B-1|\leq \varepsilon_0.
\end{equation*}
Then
\begin{equation*}
\begin{aligned}
&\left| \left(\frac12\|w\|_H^2+\upsilon\delta^{-2}\|w\|_2^2 -BT_\delta(w)\right) -\left(E_\delta(w)-T_\delta(w)\right) \right|\\
\leq& |\upsilon-1|\delta^{-2}\|w\|_2^2 +|B-1|T_\delta(w)\leq C\varepsilon_0 E_\delta(w).
\end{aligned}
\end{equation*}
Moreover,
\begin{equation*}
\left|E_{\delta,\upsilon}(w)-E_\delta(w)\right|=|\upsilon-1|\delta^{-2}\|w\|_2^2\leq \varepsilon_0 E_\delta(w),
\end{equation*}
and hence
\begin{equation*}
E_{\delta,\upsilon}(w)\leq (1+\varepsilon_0)E_\delta(w).
\end{equation*}
The coercivity already proved for $\upsilon=B=1$ gives $E_\delta(w)-T_\delta(w)\geq cE_\delta(w)$. Consequently,
\begin{equation*}
\begin{aligned}
\frac12\|w\|_H^2+\upsilon\delta^{-2}\|w\|_2^2 -BT_\delta(w) &\geq \left(E_\delta(w)-T_\delta(w)\right) -C\varepsilon_0 E_\delta(w)\\
&\geq (c-C\varepsilon_0)E_\delta(w)\geq \frac{c-C\varepsilon_0}{1+\varepsilon_0} E_{\delta,\upsilon}(w).
\end{aligned}
\end{equation*}
Choose $\varepsilon_0>0$ sufficiently small that $C\varepsilon_0\leq c/2$ and $\varepsilon_0\leq1$. Then, whenever $|\upsilon-1|+|B-1|<\varepsilon_0$, we obtain
\begin{equation*}
\frac12\|w\|_H^2+\upsilon\delta^{-2}\|w\|_2^2-BT_\delta(w)
\geq\frac{c}{2(1+\varepsilon_0)}\left(\frac12\|w\|_H^2+\upsilon\delta^{-2}\|w\|_2^2\right).
\end{equation*}
Thus the desired estimate \eqref{eq:four-coercivity} holds with $c_{0}=\frac{c}{2(1+\varepsilon_0)}>0$.

For the first estimate in \eqref{eq:four-determinant}, \eqref{I^n-bound} gives
\begin{equation*}
\mathcal I_\delta^{\mathrm n}(\upsilon)
\leq (1+2\upsilon\delta^{-2})^2\mathcal I_\delta(\upsilon)
\leq C_\upsilon\delta^{-4}e^{-\frac{\sqrt{2\upsilon}}{\delta}}.
\end{equation*}

For the second estimate, the covariance bound $\mathsf C_{\gamma_{\delta,\upsilon}}\leq(A+2\upsilon\delta^{-2})^{-1}$ implies
\begin{equation*}
\mathsf C_{\gamma_{\delta,\upsilon}}(x,x)\leq \sum_{n\in\mathbb Z}\frac{1}{1+4\pi^2n^2+2\upsilon\delta^{-2}}\leq C_\upsilon\delta
\end{equation*}
by splitting the sum into $|n|\gtrsim \delta^{-1}$ and $|n|\lesssim \delta^{-1}$. Recall $T_\delta(w)=\langle V_\delta w,w\rangle$, applying \eqref{eq:four-coercivity} to $h\in H\cap N_\delta$ gives
\begin{equation*}
BT_\delta(h,h)
\leq \frac12(1-c_{0}) \left(\|h\|_H^2+2\upsilon\delta^{-2}\|h\|_2^2\right)
= \frac12(1-c_0)\|h\|^2_{H_{\gamma_{\delta,\upsilon}}}
\end{equation*}
where $H_{\gamma_{\delta,\upsilon}}$ is the Cameron--Martin space of $\gamma_{\delta,\upsilon}$. Taking $h=\mathsf C_{\gamma_{\delta,\upsilon}}^{1/2}f$ and setting $S=B \mathsf C_{\gamma_{\delta,\upsilon}}^{1/2}V_\delta \mathsf C_{\gamma_{\delta,\upsilon}}^{1/2}$, it follows that
\begin{equation*}
0\leq S\leq\frac12(1-c_0) I
\end{equation*}
as quadratic forms on $E$. Moreover, we have
\begin{equation*}
\operatorname{tr}S=B\int_{\mathbb T}\operatorname{tr}_{\mathbb{R}^2}\left(V_\delta(x)\mathsf C_{\gamma_{\delta,\upsilon}}(x,x)\right)\,dx\leq CB\delta\int_{\mathbb T}\bar q_\delta(x)^4\,dx\leq C',
\end{equation*}
where we used $B\sim1$, $0\leq V_\delta\leq C\bar q_\delta^4$ and $\int_{\mathbb T}\bar q_\delta^4\,dx\leq C\delta^{-1}$. Consequently, the Gaussian quadratic exponential formula and the bound above yield
\begin{equation*}
\begin{aligned}
\int e^{BT_\delta(w)}\,d\gamma_{\delta,\upsilon}(w) &=\det(I-2S)^{-1/2}=\exp\left(-\frac12\sum_j\log(1-2s_j)\right)\\
&\leq\exp\left(\frac{1}{2c_0}\sum_j2s_j\right)=\exp\left(\frac{\operatorname{tr}S}{c_0} \right) \leq C,
\end{aligned}
\end{equation*}
where $s_j$ are the eigenvalues of $S$ and we used $-\log(1-t)\leq t/c_0$ for $0\leq t\leq1-c_0$. This proves the second estimate.
\end{proof}

\subsection{Uniform enhanced integrability outside the tube}\label{app:enhanced-integrability}

\begin{proof}[Proof of Lemma~\ref{prop:inputs}]
By the layer cake formula, it suffices to bound
\begin{equation}\label{off-soliton-measure}
\mu (M\le m',\ \dist_{L^2}(u,\Sg_{m'}(d_*))\ge\varepsilon, \V(u)/6>R) \leq Ce^{-(\beta_{\mathrm c}(m)+2\sigma)R}
\end{equation}
uniformly in $m\leq m'\leq m+\eta$.

We first recall the deterministic strict GNS gap from \cite[Lemma 6.3 and (6.2.1)]{OST} and translate it into our notations. For every fixed sufficiently small $d_*>0$ and $\varepsilon_{\mathrm{GNS}}>0$, with $M(f)\le\mc$ and $\dist_{L^2}(f,\Sg_{\mc}(d_*))\ge\varepsilon_{\mathrm{GNS}}$, there is a $\gamma>0$ such that all dyadic Fourier projections obey
\begin{equation*}
\|P_{\le 2^k}\pi_{\ne0}f\|_6^6\le(C_{\mathrm{GNS}}-\gamma)\mc^2\|P_{\le 2^k}f'\|_2^2,
\end{equation*}
where $\pi_{\ne0}$ removes the zero mode. On the other hand, Young's inequality and $M(f)\le\mc$ give
\begin{equation*}
\|f\|_6^6\le(1+\tau)\|\pi_{\ne0}f\|_6^6+C_\tau\mc^3
\end{equation*}
for any $\tau>0$. Choosing $\tau$ sufficiently small, letting $k$ tend to infinity for $f\in H^1$, and using $C_{\mathrm{GNS}}\mc^2=3$ prove
\begin{equation}\label{eq:gns-gap}
\frac{\V(f)}6\le\left(\frac{1}{2}-c_{0}\right)\|f'\|_2^2+C .
\end{equation}
This deterministic inequality applies to all $H^1$ functions, including the Fourier projections $P_{\le N}X$ below.

Next, for $X\sim\mu$, a computation similar to \eqref{6-expectation} gives $\mathbb E\|P_{>N}X\|_2+\mathbb E\|P_{>N}X\|_6\le CN^{-1/2}$. Moreover, for $F_{N,6}(X)=\|P_{>N}X\|_6$, there is also
\begin{equation*}
|F_{N,6}(X+h)-F_{N,6}(X)|\le\|P_{>N}h\|_6\le CN^{-2/3}\|h\|_H.
\end{equation*} While for $F_{N,2}(X)=\|P_{>N}X\|_2$, we have
\begin{equation*}
|F_{N,2}(X+h)-F_{N,2}(X)|\le\|P_{>N}h\|_2 \le CN^{-1}\|h\|_H.
\end{equation*}

Their Cameron--Martin Lipschitz constants are therefore at most $CN^{-2/3}$ and $CN^{-1}$. For $\lambda\ge 2CN^{-1/2}$, Lemma \ref{lem:gauss-concentration} yields
\begin{equation}\label{eq:freq-tail}
\mu(\|P_{>N}X\|_2>\lambda)\le2e^{-c\lambda^2N^2},\qquad \mu(\|P_{>N}X\|_6>\lambda)\le2e^{-c\lambda^2N^{4/3}}.
\end{equation}

Now we are ready to prove \eqref{off-soliton-measure}. First restrict $m\le m'\le m+\eta_0$ for some fixed $\eta_0>0$, and denote $a_{m'}=\sqrt{m'/\mc}$ and $a_{\max}=\sqrt{(m+\eta_0)/\mc}$. If $M(f)\le m'$ and $\dist_{L^2}(f,\Sg_{m'}(d_*))\ge\varepsilon/2$, then $f/a_{m'}$ has mass at most $\mc$ and
\begin{equation*}
\dist_{L^2}(f/a_{m'},\Sg_{\mc}(d_*)) =a_{m'}^{-1}\dist_{L^2}(f,\Sg_{m'}(d_*)) \ge\varepsilon/(2a_{\max}).
\end{equation*}
Thus \eqref{eq:gns-gap}, with this fixed separation, gives constants $c_{0}>0$ and $C<\infty$ independent of $m'$, with
\begin{equation*}
\V(f)/6\le a_{m'}^4(1/2-c_{0})\|f'\|_2^2+C.
\end{equation*}
For large $R$, take $N=\lceil R^{3/4}\rceil$ and a small fixed $\tau>0$. Take $\lambda = \varepsilon/2$ and $\lambda = \tau(6R)^{1/6}$ respectively in \eqref{eq:freq-tail}, then we have
\begin{equation*}
\|P_{>N}X\|_2\le\varepsilon/2,\qquad \|P_{>N}X\|_6\le\tau(6R)^{1/6}
\end{equation*}
outside an event $\mathcal{B}_{R}$ of probability $O(e^{-cR^{4/3}})$, which is faster than the desired decay in \eqref{off-soliton-measure}.

On the other hand, for $X\in \mathcal{B}_R^c \cap \{M(u)\le m',\ \dist_{L^2}(u,\Sg_{m'}(d_*))\ge\varepsilon, \V(u)/6>R\}$, the projection $P_{\le N}X$ satisfies
\begin{equation*}
M(P_{\le N}X)\le m',\quad \dist_{L^2}(P_{\le N}X, \Sg_{m'}(d_*))\ge\varepsilon/2, \quad \V(P_{\le N}X)/6> (1-\tau)^6R.
\end{equation*}
Consequently
\begin{equation*}
\tfrac12\|P_{\le N}X\|_H^2\ge\frac{(1-\tau)^6}{a_{m'}^4(1-2c_{0})}R-C\ge \frac{(1-\tau)^6}{a_{\max}^4(1-2c_{0})}R-C.
\end{equation*}
In particular, it suffices to bound this event by $Ce^{-(\beta_{\mathrm c}(m)+2\sigma)R}$ under $\mu$ to derive \eqref{off-soliton-measure}. Choose $\tau>0$ sufficiently small and then reduce $\eta_0>0$ so that
\begin{equation*}
\frac{(1-\tau)^6}{a_{\max}^4(1-2c_{0})}=\frac{m_{\rm c}^2(1-\tau)^6}{(m+\eta_0)^2(1-2c_{0})} >\frac{\mc^2}{m^2}=\beta_{\mathrm c}(m).
\end{equation*}
Let $4\sigma = \frac{(1-\tau)^6}{a_{\max}^4(1-2c_{0})}-\beta_{\mathrm c}(m)>0$. Under $\mu$, $\|P_{\le N}X\|_H^2/2$ is the sum of $2N+1$ independent standard exponential variables. Therefore, for $0<\theta<1$,
\begin{equation*}
\mu\left(\tfrac12\|P_{\le N}X\|_H^2\ge (\beta_{\mathrm c}(m)+4\sigma)R-C\right)
\le e^{-\theta (\beta_{\mathrm c}(m)+4\sigma)R+C+(2N+1)\log\frac1{1-\theta} }.
\end{equation*}
Choose $\theta\in \left(\frac{\beta_{\mathrm c}(m)+3\sigma}{(\beta_{\mathrm c}(m)+4\sigma)},1\right)$. Since $N=o(R)$, this event has probability at most $Ce^{-(\beta_{\mathrm c}(m)+2\sigma)R}$, uniformly in $m\le m'\le m+\eta$ for a sufficiently small $\eta>0$. This ends the proof of \eqref{off-soliton-measure} and hence \eqref{off-uniformmoment}.

\medskip

Finally, for \eqref{eq:off-margin}, apply this uniform estimate with $m=m_0$. By Lemma~\ref{lem:E-tube}, there are $d_*,\varepsilon_*>0$ and a sufficiently short interval about $m_0$ such that
\begin{equation*}
\dist_{L^2}(u,\Sg_{m'}(d_*))\ge\varepsilon_*, \quad u\in\mathcal U^c
\end{equation*}
for every $m'$ in that interval. Here $d_*$ is chosen small enough that the original unnormalized $q^{(m')}_{\delta,x}$ and the normalized profiles $a_{m'}\bar q_{\delta,x}$ are close enough in $L^2$, uniformly in $m'$. Shrink $\eta>0$ if necessary, and choose $m_+\in(m_0,m_0+\eta)$ within that interval. Then \eqref{off-uniformmoment} gives
\begin{equation*}
\int_{\mathcal U^c\cap\{M\le m_+\}} e^{(\beta_{\mathrm c}(m_0)+\sigma)\V/6}\,d\mu<\infty.
\end{equation*}
Taking $\beta_+=\beta_{\mathrm c}(m_0)+\sigma$ and any open interval $I\ni m_0$ with $\overline I\subset(0,m_+)$ proves \eqref{eq:off-margin}.
\end{proof}

\section{Laplace and Gamma kernel calculations}\label{app:analytic-kernels}
\subsection{The free Gaussian mass distribution}\label{app:kernels-free}

Since $|g_n|^2\sim \rm{Exp}(1)$ and the summands in $M(X)$ are independent, for $t\ge0$,
\begin{equation*}
\E e^{-tM(X)}=\prod_{n\in\Z}(1+t\lambda_n)^{-1} =\prod_{n\in\Z}\frac{1+4\pi^2n^2}{1+4\pi^2n^2+2t}.
\end{equation*}
The product formula $\sinh(z/2)=(z/2)\prod_{n\ge1}(1+z^2/(4\pi^2n^2))$ gives
\begin{equation}\label{eq:free-laplace}
\E e^{-tM(X)} =\left(\frac{\sinh(1/2)}{\sinh(\sqrt{1+2t}/2)}\right)^2 =4\sinh^2(1/2)\sum_{j\ge1}j e^{-j\sqrt{1+2t}}.
\end{equation}
Here the last equality follows from $\sinh^{-2}(z/2)=4\sum_{j\ge1}j e^{-jz}$ for $\Rea z>0$. The elementary inverse Laplace transform
\begin{equation*}
\mathcal L^{-1}\big[e^{-j\sqrt{1+2t}}\big](s) =\frac{j}{\sqrt{2\pi}s^{3/2}} e^{-j^2/(2s)-s/2}
\end{equation*}
proves \eqref{eq:free-density} by positivity and uniqueness of Laplace transforms.

\begin{proof}[Proof of Lemma~\ref{lem:free-mass}]

Choose the branch of $z^{-3/2}$ on the right half plane. If $K$ is a compact subset of the half plane, then $c_K:=\inf_{z\in K}\Rea(1/z)>0$, and hence
\begin{equation*}
\sup_{z\in K}\sum_{j\ge1}j^2\left|e^{-j^2/(2z)}\right| \le \sum_{j\ge1}j^2e^{-c_Kj^2/2}<\infty.
\end{equation*}
The Weierstrass criterion therefore gives locally uniform convergence of the series in \eqref{eq:free-density}. Since each summand is holomorphic, the Weierstrass theorem implies that $p_0$ is holomorphic on the right half plane. In particular, it is real analytic and strictly positive on $(0,\infty)$.

Now fix $0<\vartheta<\pi/2$. On the sector $|\arg z|\le\vartheta$, $\Rea(1/z)\ge\frac{\cos\vartheta}{|z|}$. Consequently, for $0<|z|<R$,
\begin{equation*}
|p_0(z)|\le C_R|z|^{-3/2}\sum_{j\ge1}j^2e^{-c_\vartheta j^2/|z|}\le C_{R,\vartheta}|z|^{-3/2}e^{-c'_{\vartheta}/|z|}.
\end{equation*}
In particular, $p_0$ is bounded on the sector and tends to zero faster than every power as $z\to0$.

Define the extension of $F_0$ by the formal radial integral
\begin{equation*}
F_0(z):=\int_0^z p_0(w)\,dw =z\int_0^1p_0(tz)\,dt.
\end{equation*}
The preceding exponential bound of $p_0$ makes this integral absolutely convergent, locally uniformly in $z$ on the sector. Differentiation under the integral (or the local primitive theorem) gives $F_0'(z)=p_0(z)$, so $F_0$ is holomorphic on the sector. Moreover,
\begin{equation*}
|F_0(z)|\le C_{R,\vartheta} \int_0^{|z|}r^{-3/2}e^{-c'_{\vartheta}/r}\,dr,
\end{equation*}
which tends to zero faster than every power of $|z|$. Thus setting $F_0(0)=p_0(0)=0$ gives continuous extensions to the vertex. 

On the positive real axis, since $p_0$ is the density of $M(X)$ and $M(X)>0$ almost surely, this integral equals $\int_0^s p_0(r)\,dr=\mu(M(X)\le s)$. Positivity of $F_0(s)$ for $s>0$ follows from the strict positivity of $p_0$.

\end{proof}

\subsection{Frequency-independent Gamma kernel bound}\label{app:kernels-gamma}
\begin{proof}[Proof of Lemma~\ref{lem:gamma-complex}]
Write $T_\alpha=Y_1+\cdots+Y_{3\ell}$, where the $Y_i$ are independent exponential random variables of rates $a_1,\ldots,a_{3\ell}>0$, with densities $f_i(y)=a_i e^{-a_i y}\mathbf 1_{\{y>0\}}$/ Then for $t>0$,
\begin{equation*}
k_\alpha(t)
= f_{1}*\cdots *f_{3\ell}
= \left(\prod_{i=1}^{3\ell} a_i\right) \int_{\substack{y_1,\ldots,y_{3\ell-1}\geq0\\y_1+\cdots+y_{3\ell-1}\leq t}}e^{-\sum_{i=1}^{3\ell-1}a_i y_i-a_{3\ell}(t-\sum_{i=1}^{3\ell-1}y_i)}\,dy_1\cdots dy_{3\ell-1}.
\end{equation*}
Changing variables $y_i=t\theta_i$ in the convolution integral gives, with $\Delta_{3\ell-1}=\{\theta_i\ge0:\sum\theta_i=1\}$ and $d\sigma$ its normalized uniform probability measure,
\begin{equation}\label{eq:joint-simplex}
k_\alpha(t)
=\frac{t^{3\ell-1}\prod_{i=1}^{3\ell} a_i}{(3\ell-1)!} \int_{\Delta_{3\ell-1}} e^{-t\sum_i a_i\theta_i}\,d\sigma(\theta),\qquad t
>0.
\end{equation}
The right-hand side is entire in $t$. For $\Rea z=x>0$, taking absolute values inside the integral and comparing with the same formula at $x$ proves \eqref{eq:gamma-bound}.

\smallskip

Now for fixed $\alpha$, consider the integrand
\begin{equation*}
G_\alpha(z,s) :=zF_0(z(1-s))k_\alpha(zs), \qquad (z,s)\in U\times[0,1],
\end{equation*}
where at $s=1$ we use $F_0(0)=0$. Since $F_0$ extends continuously to the vertex and $k_\alpha$ is entire, $G_\alpha$ is jointly continuous on $U\times[0,1]$. Moreover, for each fixed $s\in[0,1]$, it is holomorphic in $z$ on $U$. Lemma \ref{lem:parameter-integral} therefore implies that
\begin{equation*}
\mathcal Q_\alpha(z)=\int_0^1G_\alpha(z,s)\,ds
\end{equation*}
is holomorphic on $U$.

For real $m>0$, the change of variable $t=ms$ gives
\begin{equation*}
\mathcal Q_\alpha(m) =m\int_0^1F_0(m(1-s))k_\alpha(ms)\,ds =\int_0^mF_0(m-t)k_\alpha(t)\,dt =\E[F_0(m-T_\alpha)].
\end{equation*}
Putting $x=\Rea z$, we obtain
\begin{equation*}
|\mathcal Q_\alpha(z)|\le B|z|\left(\frac{|z|}{\Rea z}\right)^{3\ell-1}\int_0^1k_\alpha(xs)\,ds=B\left(\frac{|z|}{\Rea z}\right)^{3\ell}\int_0^x k_\alpha(t)\,dt =B\left(\frac{|z|}{\Rea z}\right)^{3\ell}\mathbb P(T_\alpha\le x).
\end{equation*}
This proves the bound.

\end{proof}

\end{document}